\documentclass[11pt,a4paper]{article}
\usepackage[utf8]{inputenc}
\usepackage[T1]{fontenc}
\usepackage[english]{babel}
\usepackage{geometry}
\usepackage{amsmath,amssymb,amsthm,mathtools}
\usepackage{booktabs}
\usepackage{tikz}
\usetikzlibrary{arrows.meta}
\usepackage{cite}
\usepackage{lmodern,enumitem,needspace}
\usepackage[colorlinks,
citecolor=red,
urlcolor=blue,
linkcolor=blue,
bookmarksnumbered]{hyperref}
\usepackage[capitalize,noabbrev]{cleveref}
\usepackage{doi}
\usepackage{verbatim}
\usepackage{comment}
\usepackage{xurl}

\numberwithin{equation}{section}
\theoremstyle{plain}
\newtheorem{theorem}{Theorem}[section]
\newtheorem{conjecture}[theorem]{Conjecture}
\newtheorem{proposition}[theorem]{Proposition}
\newtheorem{lemma}[theorem]{Lemma}
\newtheorem{corollary}[theorem]{Corollary}
\theoremstyle{remark}

\title{On the Erd\H{o}s matching conjecture and its rainbow version}
\author{Zhi Ling\thanks{National University of Singapore. Email: \texttt{lingzhi@nus.edu.sg}.}}
\date{16 December 2026}

\begin{document}
\maketitle

\begin{abstract}
We prove the rainbow Erd\H{o}s matching conjecture (REMC) whenever $k+t$ is sufficiently large. We show that there is an absolute constant $K$ such that for all integers $k,t\ge2$ with $k+t\ge K$ and all $n\ge kt$, if $\mathcal{F}_1,\ldots,\mathcal{F}_t\subseteq\binom{[n]}k$ have no rainbow matching, then $\min_i|\mathcal{F}_i|\le\max\{\binom{kt-1}k,\binom nk-\binom{n-t+1}k\}$. We characterise all equality cases and, for $t\ge3$, establish uniform linear stability of REMC. Taking all colours equal gives the Erd\H{o}s matching conjecture with the same threshold. As a consequence, both conjectures hold for all but finitely many triples $(n,k,t)$.
\end{abstract}

\clearpage
\begingroup
\hypersetup{linkcolor=black}
\tableofcontents
\endgroup
\clearpage

\section{Introduction}

Let $k,t\ge2$ and $n\ge kt$ be integers. Write $[n]:=\{1,\ldots,n\}$ and $\binom Vk:=\{E\subseteq V:|E|=k\}$. A \emph{rainbow matching} in a system $\boldsymbol{\mathcal{F}}:=(\mathcal{F}_1,\ldots,\mathcal{F}_t)$ of subfamilies of $\binom{[n]}k$ consists of pairwise disjoint sets $E_i\in\mathcal{F}_i$, one for each colour $i\in[t]$. The system is \emph{cross-dependent} if it has no rainbow matching. Different colours may have the same family.

Put $s:=t-1$ and $N:=kt-1$. For $Q\in\binom{[n]}N$ and $H\in\binom{[n]}s$, define the \emph{clique} and the \emph{union of stars} by
$$
\mathcal{C}(Q):=\binom Qk,\qquad
\mathcal{S}(H):=\left\{E\in\binom{[n]}k:E\cap H\ne\varnothing\right\}.
$$
We call either family a \emph{candidate} and write
$$
C:=\binom Nk,\qquad S:=\binom nk-\binom{n-s}k,\qquad M:=\max\{C,S\}.
$$
When $n$ varies we write $S(n)$ and $M(n)$. Taking the same candidate in every colour gives a cross-dependent system. A rainbow matching would require $kt$ distinct vertices of $Q$ or $t$ distinct centres in $H$.

Aharoni and Howard~\cite{Aharoni2017} conjectured that a rainbow matching exists whenever each family is larger than the largest subfamily of $\binom{[n]}k$ with no matching of size $t$. Independently, Huang, Loh and Sudakov~\cite{Huang2012} proposed the following rainbow version of the Erd\H{o}s matching conjecture with the explicit threshold $M$.

\begin{conjecture}[Rainbow Erdős matching conjecture  (REMC)]\label{conj.rainbow_matching}
If $|\mathcal{F}_i|>M$ for every $i\in[t]$, then $\boldsymbol{\mathcal{F}}$ admits a rainbow matching.
\end{conjecture}

\begin{theorem}[REMC for large $k+t$]\label{thm.rainbow_matching}
There is an absolute constant $K$ such that for $k,t\ge2$, $k+t\ge K$ and $n\ge kt$, every cross-dependent system $\boldsymbol{\mathcal{F}}$ satisfies
\begin{equation}\label{eq.main_bound}
\min_{i\in[t]}|\mathcal{F}_i|
\le\max\left\{\binom{kt-1}k,\binom nk-\binom{n-t+1}k\right\}.
\end{equation}
For $n>2k$, equality holds if and only if all $t$ families are equal to a single candidate of size $M$. If $n=2k$, then $t=2$, and equality holds precisely when $\mathcal{F}_1$ consists of half of the $k$-sets and $\mathcal{F}_2$ consists of the complements of the remaining $k$-sets.

In particular, Conjecture~\ref{conj.rainbow_matching} holds for all but finitely many triples $(n,k,t)$.
\end{theorem}

In a cross-dependent system whose smallest family has size close to $M$, almost all colours are close to the same candidate on the original vertex set. We write $\triangle$ for symmetric difference.

\begin{theorem}[Uniform linear stability of REMC]\label{thm.main_stability}
There are absolute constants $K,L>0$ such that for $k\ge2$, $t\ge3$, $k+t\ge K$ and $n\ge kt$, every cross-dependent system admits a candidate $\mathcal{T}$ satisfying
\begin{equation}\label{eq.stability_bound}
1-\frac{|\mathcal{T}|}{M}
+\frac1t\sum_{i=1}^t\min\left\{1,\frac{|\mathcal{F}_i\triangle\mathcal{T}|}{M}\right\}
\le L\left(1-\frac{\min_i|\mathcal{F}_i|}{M}\right).
\end{equation}
In this range the maximisers in \eqref{eq.main_bound} are precisely the systems in which all colours equal the same candidate of size $M$.
\end{theorem}

Even when $C=S$, equality requires all colours to agree on both the construction and its vertex set. The restriction $t\ge3$ is necessary. For $t=2$ and $n=2k$, take any half of the $k$-sets as $\mathcal{F}_1$ and let $\mathcal{F}_2$ consist of the $k$-sets whose complements lie outside $\mathcal{F}_1$. This gives a cross-dependent pair with $|\mathcal{F}_1|=|\mathcal{F}_2|=M$.

To see why we average and truncate in \eqref{eq.stability_bound}, take $\mathcal{F}_1:=\binom{[n]}k$. Fix a set $H$ of $t-2$ vertices and let $\mathcal{F}_i$ consist of all $k$-sets meeting $H$ for $2\le i\le t$. These $t-1$ colours alone preclude a rainbow matching. For fixed $k$ and $n=kt^3$, as $t\to\infty$ we have
$$
\frac{M}{\binom nk}\sim\frac{k(t-1)}n\sim t^{-2},\qquad
1-\frac{\min_i|\mathcal{F}_i|}M
=\frac{\binom{n-t+1}{k-1}}M\sim\frac1t.
$$
The first colour has truncated distance one from every candidate for large $t$. Its contribution to the average without truncation is at least $(\binom nk/M-1)/t\sim t$.

Now give every colour the same family $\mathcal{F}\subseteq\binom{[n]}k$. A rainbow matching in this system is precisely a matching of size $t$ in $\mathcal{F}$. Write $\nu(\mathcal{F})$ for the maximum number of pairwise disjoint members of $\mathcal{F}$. Erd\H{o}s~\cite{Erdos1965} conjectured the following bound.

\begin{conjecture}[Erdős matching conjecture (EMC)]\label{conj.erdos_matching}
If $\nu(\mathcal{F})\le s$, then $|\mathcal{F}|\le M$.
\end{conjecture}

\begin{corollary}[EMC for large $k+t$]\label{cor.erdos_matching}
There is an absolute constant $K$ such that for $k,t\ge2$, $k+t\ge K$ and $n\ge kt$, every family $\mathcal{F}\subseteq\binom{[n]}k$ with $\nu(\mathcal{F})<t$ satisfies
$$
|\mathcal{F}|\le\max\left\{\binom{kt-1}k,\binom nk-\binom{n-t+1}k\right\}.
$$
For $n>2k$, equality holds if and only if $\mathcal{F}$ is a candidate of size $M$. For $n=2k$, equality holds if and only if $\mathcal{F}$ contains exactly one member of each complementary pair of $k$-sets.

In particular, Conjecture~\ref{conj.erdos_matching} holds for all but finitely many triples $(n,k,t)$.
\end{corollary}

For $t\ge3$ and $k+t\ge K$, Theorem~\ref{thm.main_stability} also gives the equality cases and linear stability for the Erd\H{o}s matching conjecture. Indeed, when all colours equal $\mathcal{F}$, the average in \eqref{eq.stability_bound} reduces to $\min\{1,|\mathcal{F}\triangle\mathcal{T}|/M\}$.

In Corollary~\ref{cor.erdos_matching}, one may take $K=2^{45}$.\footnote{The proof of this explicit value uses computer-assisted certificates. The author will provide further details in the accompanying GitHub repository.}

\subsection{Background and related work}

\paragraph{Rainbow matchings.}
For $t=2$, REMC follows from Pyber's product bound for cross-intersecting families~\cite{Pyber1986}, namely $|\mathcal{F}_1|\,|\mathcal{F}_2|\le\binom{n-1}{k-1}^2$. Matsumoto and Tokushige~\cite{Matsumoto1989} proved the corresponding sharp bound for unequal uniformities whenever $n$ is at least twice the larger uniformity. For $k=2$ the rainbow Erd\H{o}s matching conjecture follows from a theorem of Akiyama and Frankl~\cite{Akiyama1985}. Gao, Lu, Ma and Yu~\cite{Gao2022} proved REMC for $k=3$ and all sufficiently large $n$, uniformly in $t$ with $3t\le n$.

Huang, Loh and Sudakov~\cite{Huang2012} proved REMC for $n>3k^2t$. For $n/k$ sufficiently large in terms of $t$, Keller and Lifshitz~\cite{Keller2021} proved the bound and characterised equality. Frankl and Kupavskii~\cite{Frankl2020} used juntas to obtain the range $n\ge12kt\log(e^2t)$. Kupavskii~\cite{Kupavskii2023} used concentration inequalities to prove the bound for $s>10^7$ and $n>3ekt$. For each fixed $k\ge3$, Lu, Wang and Yu~\cite{Lu2023} proved REMC for all sufficiently large $t$ and all $n>2kt$.

A central question for stability is when all colours must share the same set of centres. Keevash, Lifshitz, Long and Minzer~\cite{Keevash2025} proved that there is an absolute constant $c$ such that whenever $n\ge ckt$, cross-dependent families of size at least $S$ must all be the same union of $s$ stars. Their theorem also allows different uniformities. For each fixed $k$ and all sufficiently large $t$, Lu, Wang and Yu~\cite{Lu2026} showed that if $n>2kt$ and each family in a cross-dependent system has more than $S-\binom{n-s-k}{k-1}+1$ members, then the families have a common cover of size $s$. Theorem~\ref{thm.main_stability} controls the distance to a common candidate even at the transition, where either construction can be extremal.

\paragraph{Families with bounded matching number.}
The cases $s=1$ and $k=2$ of the Erd\H{o}s matching conjecture are the theorems of Erd\H{o}s, Ko and Rado~\cite{Erdos1961} and Erd\H{o}s and Gallai~\cite{Erdos1959}, respectively. At $n=kt$ a random partition gives the bound, as in the work of Kleitman~\cite{Kleitman1968}. For $k=3$, Frankl, R\"odl and Ruci\'nski~\cite{Frankl2012b} proved the conjecture for $n\ge4t$, and \L{}uczak and Mieczkowska~\cite{Luczak2014} proved it for all sufficiently large $n$. Frankl~\cite{Frankl2017a} settled the case $k=3$ in full. Frankl, R\"odl and Ruci\'nski~\cite{Frankl2017c} later gave a shorter proof for $s\ge33$.

For $k=4$, Frankl, Lu, Ma and Wu~\cite{Frankl2026} used a stability argument to prove the conjecture for all sufficiently large $n$ satisfying $n\ge5s$. Hou, Hu and Liu~\cite{Hou2026} proved it for every $s\ge6004$ and all $n\ge4(s+1)$.

For general $k$, Bollob\'as, Daykin and Erd\H{o}s~\cite{Bollobas1976}, Huang, Loh and Sudakov~\cite{Huang2012} and Frankl, \L{}uczak and Mieczkowska~\cite{Frankl2012a} successively extended the range of $n$ for which the union of $s$ stars is known to be extremal. Frankl~\cite{Frankl2013} proved the bound for $n\ge(2k-1)s+k$, while Frankl and Kupavskii~\cite{Frankl2022} proved it for $n\ge(5k-2)s/3$ whenever $s$ exceeds an absolute constant. For results near a perfect matching see Frankl~\cite{Frankl2017b}, Kolupaev and Kupavskii~\cite{Kolupaev2023} and Martin and Patk\'os~\cite{Martin2025}. For $t=3$ and sufficiently large $k$, Bence-Muk~\cite{BenceMuk2026} proved that the union of two stars is the unique extremal family up to relabelling for every $n\ge3k+1$. Near the transition between the clique and the union of stars, the two densities can be arbitrarily close. A stability argument must then distinguish the two constructions without relying on a gap in their sizes.

A fractional vertex cover assigns nonnegative weights to the vertices so that the sum on every edge is at least one. Sampling vertices turns this constraint into a tail event, a connection exploited in the study of fractional matchings~\cite{Alon2012a,Alon2012b,Luczak2017}.

\paragraph{Samuels' and Feige's conjectures.}
Let $X_1,\ldots,X_n$ be independent nonnegative random variables with prescribed means $\mu_1\le\cdots\le\mu_n$, and put $Y:=\sum_{i=1}^n X_i$. For $\lambda>\mathbb{E}Y$, Samuels~\cite{Samuels1966} conjectured that the minimum of $\mathbb{P}(Y<\lambda)$ is attained by taking an initial segment of the variables to be constant at their means and letting each remaining variable take values in $\{0,\lambda-\sum_{i=1}^j\mu_i\}$, where $j\in\{0,\ldots,n-1\}$ is the length of that segment. Feige~\cite{Feige2006} proved that $\mathbb{P}(Y<n+1)\ge1/13$ when all means equal one and conjectured that $1/13$ could be replaced by $1/e$. Fu, Han, Wang, Yan, Zhang and Zhou~\cite{Fu2026} and, independently, Nie and Wei~\cite{Nie2026} proved the sharp bound $\mathbb{P}(Y<n+1)\ge(n/(n+1))^n>1/e$ in this setting. Ling~\cite{Ling2026} proved Samuels' conjecture in full. Han and Nie~\cite{Han2026} subsequently obtained a sharp refinement using the \textit{cap-move} method.

\paragraph{Applications to the Erd\H{o}s matching conjecture.}
For each fixed $k\ge2$ and all sufficiently large $s$, Cao, Liu and Zhang~\cite{Cao2026} proved the Erd\H{o}s matching conjecture for $n\ge(k+1)s$. For fixed $k\ge5$ and sufficiently large $s$, they used Samuels' inequality to extend this range to $n\ge(k+0.6)s$.

For sums of i.i.d.\ nonnegative random variables, Chi, Sun and Wang~\cite{Chi2026} proved the sharp tail bound conjectured by \L{}uczak, Mieczkowska and \v{S}ileikis~\cite{Luczak2017} and characterised all maximising distributions. For each fixed $k\ge3$, they deduced the Erd\H{o}s matching conjecture for all sufficiently large $s$ and every $n\ge k(s+1)$. In Section~\ref{sec.fixed_uniformity}, their equality characterisation restricts the limiting weight distribution to two possibilities at the transition. The colour thresholds then force all but $o(t)$ families to be close to the same candidate.

Wen and Lv~\cite{Wen2026} proved the Erd\H{o}s matching conjecture for $s$ above an absolute constant, uniformly over $k$ and $n\ge k(s+1)$. They also characterised all equality cases in this range. Their proof uses random pairings to reduce the uniformity. For $s=t-1$, their bound and equality cases agree with the specialisation of Corollary~\ref{cor.large_t} to identical families.

\subsection{Organization of the paper}

Section~\ref{sec.common_reductions} reduces uniform linear stability of REMC for large $t$ to a classification of shifted systems and two local estimates on the original vertex set. Section~\ref{sec.fixed_uniformity} proves these results for fixed $k$, and Section~\ref{sec.large_parameters} proves them as $k,t\to\infty$ at arbitrary relative rates. Together they give a purely analytic proof of Corollary~\ref{cor.large_t}. Section~\ref{sec.fixed_colours} treats fixed $t\ge3$ and large $k$. Section~\ref{sec.main_proofs} combines the three ranges and deduces EMC from REMC.

\Needspace{14\baselineskip}
\subsection{Notation}

We set $[0]:=\varnothing$, $\binom mj:=0$ for $0\le m<j$ and $(m)_j:=\prod_{i=0}^{j-1}(m-i)$, with $(m)_0:=1$. Write $\mathcal{F}[U]:=\mathcal{F}\cap\binom Uk$. A partial rainbow matching uses distinct colours and pairwise disjoint edges. The link of a vertex consists of the sets obtained by removing it from the edges containing it. On a uniform layer the link density is the conditional probability of membership given that the vertex is present. All layers carry uniform probability unless stated otherwise.

Write $\mathbf{1}_A$ for the indicator of $A$, $x_+:=\max\{x,0\}$ and $x_-:=\max\{-x,0\}$. All logarithms are natural unless a base is indicated. We denote standard normal measure on $\mathbb{R}^d$ by $\gamma_d$ and its one-dimensional distribution function by $\Phi$. For the two sampling probabilities and their associated limits we use
$$
p_{n,k}:=\frac kn,\qquad p_t:=\frac1t,\qquad
q_t:=(1-p_t)^s,\qquad \alpha_t:=1-q_t,\qquad
q_*:=e^{-1},\qquad \alpha_*:=1-q_*.
$$
Thus $p_{n,k}$ is the actual inclusion probability, $p_t$ is the bias in the independent model, and $(q_t,\alpha_t)\to(q_*,\alpha_*)$ as $t\to\infty$. When $t$ and $\Delta:=n-N$ are fixed, the densities of the clique and the union of stars are $(n-k)_\Delta/(n)_\Delta$ and $1-(n-k)_s/(n)_s$, respectively. As $k\to\infty$, these converge to $(1-p_t)^\Delta$ and $\alpha_t$. Put $a_*:=-\log\alpha_*$.

Limits are taken along arbitrary sequences in the stated range. We pass to subsequences whenever necessary and write $u\asymp v$ if $u/v$ is bounded above and below by positive constants. Subscripts on asymptotic notation indicate the parameters on which the implicit constants may depend.

\paragraph{AI disclosure and author note.}
The author used models in the GPT Astra series, including 6, 6.2 and 6.3, for mathematical discussions and manuscript drafting. The author directed this process, verified and revised the arguments, and takes full responsibility for the content.

On 16 December 2026, while finalizing this manuscript, the author became aware of independent and contemporaneous work by Iarovikova, Koshelev, Kupavskii, Noskov, Shubin, Sokolov, Terekhov and Tian~\cite{Iarovikova2026}. Their preprint was submitted to arXiv on 15 December 2026 and appeared in the list of new submissions on 16 December 2026 (Singapore time). They proved the Erd\H{o}s matching conjecture for all sufficiently large $n$, uniformly over $k,t\ge2$ with $kt\le n$. For $n>2k$ in this range, they obtained the same equality cases as in Corollary~\ref{cor.erdos_matching}. The two proofs were developed independently and differ substantially in how the strategies are organized and in the treatment of key details. Interestingly, the two papers share some similar ideas. For example, we likewise used GPT-6.3 Astra to settle the case of small $t$, also by induction on $t$.

The Lean 4 formalization of our main results and other supplementary materials are available at \url{https://github.com/lingium/REMC}. The proofs of \cref{thm.fixed_uniformity,thm.large_parameters} are purely analytic and require no computer assistance. The proof of \cref{thm.fixed_colours} uses a computational certificate. The author will provide the verifier in the same repository.

\clearpage
\section{Common reductions for large \texorpdfstring{$t$}{t}}\label{sec.common_reductions}

The colours interact through the requirement that their representatives be disjoint. After shifting, this becomes a collection of inequalities on the sums of their prefix counts. Separating these constraints gives one set of vertex weights and a threshold for each colour. The key point in Sections~\ref{sec.fixed_uniformity} and~\ref{sec.large_parameters} is that a bound for the colour with the largest threshold, together with a bound on the sum of the thresholds, identifies a common candidate for all but $o(t)$ colours.

\subsection{Shifts, prefixes and shadows}\label{sec.shifts_shadows}

For $a<b$ replace $b$ by $a$ in each set containing $b$ but not $a$, provided the resulting set is absent from the family. Apply the same shift to all colours. This preserves sizes and cross-dependence~\cite{Frankl1987,Huang2012}. Indeed, a rainbow matching after the shift contains at most one new edge, since all new edges contain $a$. On reversing this change the only possible conflict is with an edge containing $b$. That edge survived the shift and avoids $a$, so its version with $a$ in place of $b$ belonged to its original family. The two replacements give a rainbow matching in the original system.

Each nontrivial shift decreases the sum of all vertex labels over all coloured edges. At termination each family is \emph{shifted}, meaning closed under coordinatewise decreases of the increasing list of an edge. To see this, decrease the coordinates in order from the smallest to the largest. Equivalently, these changes increase all prefix counts $H_x(E):=|E\cap[x]|$ weakly, since the $j$th element is the first $x$ with $H_x(E)\ge j$.

\begin{lemma}[Prefix allocation]\label{lem.prefix_allocation}
A shifted system has a rainbow matching if and only if there are choices $E_i\in\mathcal{F}_i$, possibly overlapping, such that
\begin{equation}\label{eq.prefix_capacity}
\sum_{i=1}^t H_x(E_i)\le x\qquad(0\le x\le N).
\end{equation}
\end{lemma}
\begin{proof}
Necessity follows by disjointness. For sufficiency, list all occurrences with their colours as $v_1\le\cdots\le v_{kt}$. If $v_j<j$, the prefix ending at $v_j\le N$ contains at least $j$ occurrences. Hence $v_j\ge j$ and replacing the $j$th occurrence by $j$ works in every colour.
\end{proof}

This observation gives a useful enlargement in one step. For each $i$, let $\mathcal{R}_i$ consist of all subsets of $[N]$ of size at most $k$ that contain $E\cap[N]$ for some $E\in\mathcal{F}_i$. Replace $\mathcal{F}_i$ by
$$
\left\{D\in\binom{[n]}k:D\cap[N]\in\mathcal{R}_i\right\}.
$$
The new families are shifted. A left move within $[N]$ either leaves a witnessing trace intact or can be applied to the witnessing edge. A move into $[N]$ only enlarges the trace. A rainbow matching in the enlarged system would give witnesses in the original families with no larger counts in \eqref{eq.prefix_capacity}, contradicting Lemma~\ref{lem.prefix_allocation}. We call this operation \emph{completion of traces}. In particular, all choices of the vertices beyond $N$ are now equivalent.

For $\mathcal{A}\subseteq\binom Vr$ let $\partial\mathcal{A}$ denote its lower shadow, the family of all $(r-1)$-subsets of its members. We give the special case of the Kruskal--Katona theorem~\cite{Kruskal1963,Katona1968} that we need.

\begin{lemma}[Propagation of missing sets]\label{lem.shadows}
If $\mathcal{A}$ is closed under moving vertices to the right and $|\mathcal{A}|\ge\binom br$ for integers $b\ge r\ge1$, then $|\partial\mathcal{A}|\ge\binom b{r-1}$. In particular, for a shifted family $\mathcal{F}$ and $\mathcal{A}_m:=\binom{[m]}k\setminus\mathcal{F}$,
\begin{equation}\label{eq.shadow_step}
|\mathcal{A}_m|\ge\binom bk\quad\Longrightarrow\quad
|\mathcal{A}_{m+1}|\ge\binom{b+1}k\qquad(m<n).
\end{equation}
The implication holds also after excluding a fixed set of vertices in $[m]$.
\end{lemma}
\begin{proof}
Induct on $|V|$, the cases $b=r$ and $r=1$ being immediate. Split at the last vertex into the family $\mathcal{A}_0$ avoiding it and its link $\mathcal{A}_1$. Right closure gives $\partial\mathcal{A}_0\subseteq\mathcal{A}_1$. If $|\mathcal{A}_1|<\binom{b-1}{r-1}$, then $|\mathcal{A}_0|>\binom{b-1}r$, and induction on $\mathcal{A}_0$ gives a contradiction. Induction on $\mathcal{A}_1$ now gives
$$
|\partial\mathcal{A}|=|\mathcal{A}_1|+|\partial\mathcal{A}_1|
\ge\binom{b-1}{r-1}+\binom{b-1}{r-2}=\binom b{r-1}.
$$
Every member of $\partial\mathcal{A}_m$ extends to a missing set by adding $m+1$, proving \eqref{eq.shadow_step} by Pascal's identity. Deleting the fixed vertices leaves the same order argument.
\end{proof}

Define the critical size
$$
n_c:=\min\{m\ge kt:S(m)\ge C\}.
$$
The minimum exists because $S(m)$ is strictly increasing and unbounded. The exact bound reduces to $n_c$ and, if $n_c>kt$, $n_c-1$. Below these sizes add isolated vertices up to $n_c-1$. Above them shift and restrict to $[n_c]$. A colour missing at least $\binom{n_c-s}k$ sets there misses at least $\binom{n-s}k$ sets at size $n$ by \eqref{eq.shadow_step}.

\paragraph{REMC for two colours and for fixed $k,t$.}
For $t=2$ we have $C=S(2k)=\tfrac12\binom{2k}k$. At $n=2k$, complementation gives $|\mathcal{F}_1|+|\mathcal{F}_2|\le\binom{2k}k$, and \eqref{eq.shadow_step} propagates the bound to every $n\ge2k$.

For completeness, we give a short proof of REMC for fixed $k,t$ and sufficiently large $n$. Fix $k$ and argue by induction on $t$, starting with $t=2$. Suppose a cross-dependent system has more than $S$ members in each colour and $n$ is sufficiently large in terms of $k,t$. After omitting any colour $i$, we obtain a rainbow matching of the other colours by induction, since $S$ exceeds the corresponding bound for $t-1$ for large $n$. Its $ks$ vertices meet every edge of colour $i$. Let $H_i$ consist of the vertices of degree greater than $kt\binom{n-2}{k-2}$ in this colour. If $|H_i|<s$, counting edges through these $ks$ vertices gives
$$
|\mathcal{F}_i|\le(s-1)\binom{n-1}{k-1}+ks\cdot kt\binom{n-2}{k-2}
<S\sim s\binom{n-1}{k-1},
$$
a contradiction. Unless all the $H_i$ coincide with a single $s$-set, Hall's theorem gives distinct representatives. Complete them greedily, avoiding used vertices and all other representatives. At most $kt$ vertices are forbidden, each excluding at most $\binom{n-2}{k-2}$ completions. If all $H_i$ equal the same $s$-set, take an edge of the first colour disjoint from it, which exists since $|\mathcal{F}_1|>S$. Assign the $s$ common high-degree vertices to the remaining colours and complete them as before. Both alternatives contradict cross-dependence.

\subsection{One critical size for stability}

Until Section~\ref{sec.fixed_colours} we let $t\to\infty$ and consider separately the cases in which $k$ is fixed and in which $k\to\infty$. Let $a_k$ be the unique positive solution in $u$ of
$$
(1+u/k)^k-(1+(u-1)/k)^k=1.
$$
The left-hand side is strictly increasing in $u\ge0$. Its value is less than one at zero and at least one at $1/2$ by the binomial expansion. On bounded intervals it converges uniformly to $e^u(1-e^{-1})$ as $k\to\infty$, so $a_k\to a_*$. In this subsection put $a:=a_k$ when $k$ is fixed and $a:=a_*$ when $k\to\infty$.

For $m=N+\lfloor ut\rfloor$ with $u>0$ fixed, the two candidate densities are
$$
\frac C{\binom mk}=\prod_{j=0}^{k-1}\left(1-\frac{m-N}{m-j}\right),\qquad
\frac{S(m)}{\binom mk}=1-\prod_{j=0}^{k-1}\left(1-\frac{s}{m-j}\right).
$$
For fixed $k$ they tend to $(k/(k+u))^k$ and $1-(1-1/(k+u))^k$. When $k\to\infty$, taking logarithms of the products gives $-u+O_u(1/k+1/t)$ and $-1+O_u(1/k+1/t)$, respectively, by summing the linear and quadratic terms. Comparing at $a\pm\xi$ for each $0<\xi<a$ and using monotonicity yields
\begin{equation}\label{eq.critical_limits}
\frac{n_c-N}t\to a,\qquad
\frac{C}{\binom{n_c}k},\ \frac{S(n_c)}{\binom{n_c}k}\to
\alpha:=\begin{cases}
(k/(k+a_k))^k,&k\text{ fixed},\\
\alpha_*,&k\to\infty.
\end{cases}
\end{equation}
In particular $C\sim S(n_c)$ and $\alpha\ge e^{-1/2}$. Another estimate, valid uniformly for $n\ge kt$, is
\begin{equation}\label{eq.star_scale}
s\binom{n-s}{k-1}\le S(n)=\sum_{j=1}^s\binom{n-j}{k-1}
\le s\binom{n-1}{k-1}\asymp s\binom{n-s}{k-1}.
\end{equation}
Indeed, the ratio of the two binomial coefficients is at most $\exp((s-1)(k-1)/(n-s-k+2))\le e$.

For equal colour sizes $m_0$, write
$$
\epsilon:=\frac{(M-m_0)_+}M,\qquad
d_{\mathrm C}:=\min_{|Q|=N}\frac{\sum_i|\mathcal{F}_i\setminus\mathcal{C}(Q)|}{tM},
\qquad
d_{\mathrm S}:=\min_{|H|=s}\frac{\sum_i|\mathcal{F}_i\setminus\mathcal{S}(H)|}{tM}.
$$
These distances count only edges outside the candidate. In each local argument we first choose a partial rainbow matching from precisely these edges.

\begin{lemma}[From the critical size to all sizes]\label{lem.critical_transfer}
Suppose that at $n_c$ every sequence of shifted cross-dependent systems with each density at least $\alpha-o(1)$ has a subsequence on which
\begin{equation}\label{eq.critical_target}
\frac1{t\binom{n_c}k}\sum_i|\mathcal{F}_i\setminus\mathcal{T}|\to0
\quad\text{for }\mathcal{T}=\mathcal{C}([N])\text{ or }\mathcal{S}([s]).
\end{equation}
Then for shifted cross-dependent systems at arbitrary $n\ge kt$ with all sizes $m_0\sim M$, one of the following holds along a subsequence.
$$
\begin{aligned}
\mathrm{(C)}&\qquad d_{\mathrm C}\to0,\quad C/M\to1,\quad (n-N)/t\le a+o(1),\\
\mathrm{(S)}&\qquad d_{\mathrm S}\to0,\quad S/M\to1,\quad (n-N)/t\ge a-o(1).
\end{aligned}
$$
\end{lemma}
\begin{proof}
Once the relevant distance tends to zero, the candidate size is at least $m_0-o(M)$ by averaging. Comparison at $N+\lfloor(a\pm\xi)t\rfloor$ as in \eqref{eq.critical_limits} then gives the asserted restriction on $n$. For $n\le n_c$, add isolated vertices to reach $n_c$. The extended systems are shifted and $m_0\sim C\sim M(n_c)$, so \eqref{eq.critical_target} gives the result by restriction.

Let $n>n_c$. Complete the traces. For fixed $0<\xi<1$ put $b:=\lceil\xi t\rceil$. If any colour at $n_c$ missed at least $\binom{n_c-s+b}k$ sets, then at $n$ its deficit from $S(n)$ would be at least
$$
\binom{n-s+b}k-\binom{n-s}k\ge b\binom{n-s}{k-1}\ge\frac b{es}S(n)
$$
by Lemma~\ref{lem.shadows} and \eqref{eq.star_scale}. This contradicts $m_0\sim S(n)$. At $n_c$ the excess allowed over $\binom{n_c-s}k$ is at most $b\binom{n_c-1}{k-1}=O(\xi+1/t)\binom{n_c}k$. Letting $\xi\downarrow0$ proves the required uniform density lower bound.

Apply \eqref{eq.critical_target}. Outside the resulting candidate, all but $o(t)$ colours have $o(\binom{n_c}k)$ members, by Markov's inequality. In the star case these colours miss at least $\binom{n_c-s-b}k$ sets avoiding $[s]$, since
$$
\binom{n_c-s}k-\binom{n_c-s-b}k\ge b\binom{n_c-s-b}{k-1}\asymp \xi\binom{n_c}k
$$
for fixed sufficiently small $\xi$, by the product estimates above. Propagating on the complement of $[s]$ shows that each such colour has at most
$$
\binom{n-s}k-\binom{n-s-b}k\le b\binom{n-s}{k-1}\le\frac bs S(n)
$$
outside edges at size $n$.

In the clique case a random $k$-set at $n_c$ has exactly one point beyond $N$ with probability
$$
\frac{(n_c-N)\binom N{k-1}}{\binom{n_c}k}
=\frac{(n_c-N)k}{N-k+1}\frac C{\binom{n_c}k}\to a\alpha>0.
$$
Thus for each nonexceptional colour only $o(\binom N{k-1})$ traces of size $k-1$ belong to $\mathcal{R}_i$. At least $\binom{N-b}{k-1}$ traces are missing, since $\binom{N-b}{k-1}/\binom N{k-1}\le\exp(-b(k-1)/N)$ is bounded away from one. Missing traces are closed under right moves and taking subsets. Repeated application of Lemma~\ref{lem.shadows} and a union bound give, for $0\le j<k$,
$$
\frac{|\mathcal{R}_i\cap\binom{[N]}j|}{\binom Nj}
\le 1-\frac{\binom{N-b}j}{\binom Nj}\le\frac{bj}N.
$$
Conditioning a uniform $E\in\binom{[n]}k$ on $|E\cap[N]|$ now bounds the outside density by $(b/N)\mathbb{E}|E\cap[N]|=bk/n$. Since
$$
\frac{S(n)}{\binom nk}\ge1-e^{-ks/n}\ge(1-e^{-1})ks/n,
$$
this is $O(b/s)$ times the star density. In both cases we return to the original shifted families, where each exceptional colour contributes at most $m_0$. Averaging and then letting $\xi\downarrow0$ proves the lemma.
\end{proof}

\subsection{Returning along the shift sequence}

\begin{proposition}[Local estimates suffice]\label{prop.local_transfer}
Assume \eqref{eq.critical_target} in one of the two limits. In each of the cases $\mathrm{(C)}$ and $\mathrm{(S)}$ of Lemma~\ref{lem.critical_transfer}, suppose that for arbitrary cross-dependent systems of equal sizes $m_0\sim M$ one can exclude
\begin{equation}\label{eq.local_contradiction}
0<d\to0,\qquad \epsilon=o(d),
\end{equation}
where $d$ denotes the corresponding distance. Then \eqref{eq.stability_bound} holds in this range, with a constant depending only on $k$ when $k$ is fixed and an absolute constant when $k,t\to\infty$.
\end{proposition}
\begin{proof}
Put $r:=t$ when $k$ is fixed and $r:=\min\{k,t\}$ otherwise. We claim that there exist $A<\infty$ and $0<\delta<1/2$ such that, for all sufficiently large $r$ and $|m_0/M-1|\le\delta$,
$$
\min\{d_{\mathrm C},d_{\mathrm S}\}\le A\epsilon.
$$
Otherwise, for each $j\ge3$ choose a counterexample with $A=j$, $\delta=1/j$ and $r\ge j$. Shift each system and choose the type supplied by Lemma~\ref{lem.critical_transfer} along a subsequence. The distance $d$ to this type changes at each step by at most
$$
u:=\binom{n-1}{k-1}/M\le e/s=o(1),
$$
since the bound holds before minimising over candidates. If the initial distances tend to zero along a subsequence, the initial systems already satisfy the forbidden conditions \eqref{eq.local_contradiction}. Otherwise the initial distances are bounded away from zero. Write $d_{\rm end}$ for the final distance and put $\tau:=\sqrt{u+d_{\rm end}+\epsilon}$. At the first step with $d\le\tau$ we have $\tau-u\le d\le\tau$ and $\epsilon=o(\tau)$. This again gives \eqref{eq.local_contradiction}, proving the claim.

If every colour has more than $M$ edges, keep just $M+1$ in each. Then $\epsilon=0$, yet each distance is at least $1/M$, a contradiction. We may therefore take $m_0:=\min_i|\mathcal{F}_i|\le M$. For $\epsilon\ge\delta$, a candidate of size $M$ suffices. Otherwise choose arbitrary subfamilies $\mathcal{A}_i\subseteq\mathcal{F}_i$ of size $m_0$. For the candidate given by the claim,
$$
\begin{aligned}
M-|\mathcal{T}|&\le M-m_0+\frac1t\sum_i|\mathcal{A}_i\setminus\mathcal{T}|\le(1+A)\epsilon M,\\
\sum_i|\mathcal{A}_i\triangle\mathcal{T}|
&=t(|\mathcal{T}|-m_0)+2\sum_i|\mathcal{A}_i\setminus\mathcal{T}|\le(1+2A)t\epsilon M.
\end{aligned}
$$
To recover the discarded edges, split the colours into two groups of sizes differing by at most one. For either group $I$, choose new $\mathcal{A}_i'$ of the same size using as many edges of $\mathcal{F}_i\setminus\mathcal{A}_i$ as possible for $i\in I$, and leave the other choices unchanged. Write $\mathcal{T}'$ for the new candidate. Then
$$
\begin{aligned}
(t-|I|)|\mathcal{T}\triangle\mathcal{T}'|
&\le\sum_{i\notin I}(|\mathcal{T}\triangle\mathcal{A}_i|+|\mathcal{A}_i'\triangle\mathcal{T}'|)
=O(t\epsilon M),\\
2\sum_{i\in I}\min\{m_0,|\mathcal{F}_i|-m_0\}
&=\sum_{i\in I}|\mathcal{A}_i\triangle\mathcal{A}_i'|\\
&\le O(t\epsilon M)+|I|\,|\mathcal{T}\triangle\mathcal{T}'|=O(t\epsilon M).
\end{aligned}
$$
Here $t-|I|\ge t/3$. Summing over both groups and using $m_0\ge M/2$ gives \eqref{eq.stability_bound} by
$$
\min\{M,|\mathcal{F}_i\triangle\mathcal{T}|\}
\le|\mathcal{A}_i\triangle\mathcal{T}|+2\min\{m_0,|\mathcal{F}_i|-m_0\}.
$$
\end{proof}

\subsection{A common separating functional}

Both proofs will use the following elementary form of separation. For each colour $i$ let $\mathcal{D}_i$ be a nonempty finite set of vectors in $\mathbb{R}^d$. The averages obtained by choosing a probability distribution in each colour form the compact convex set $t^{-1}\sum_i\operatorname{conv}\mathcal{D}_i$. If no such average is coordinatewise at most $b\in\mathbb{R}^d$, there is a nonzero $u\ge0$ such that
\begin{equation}\label{eq.shared_separator}
\frac1t\sum_i\min_{z\in\mathcal{D}_i}\langle u,z\rangle>\langle u,b\rangle.
\end{equation}
Indeed, strictly separate this compact set from $b-\mathbb{R}_+^d$. The unbounded negative coordinate directions force nonnegative coefficients, and the minimum of a sum separates over the colours. A lower bound on a reward is included by negating that coordinate. The coefficients $u$ are common to all colours even when the minima differ.

\subsection{Choosing the vertex set near a clique}

Near a clique, a vertex with a sparse link can prevent us from completing a partial rainbow matching. We allow the size of the clique to vary so that every vertex kept has a substantial link, while every excluded vertex accounts for few edges on its own.

\begin{lemma}\label{lem.clique_core}
Assume case $\mathrm{(C)}$ of Lemma~\ref{lem.critical_transfer} for a system with equal sizes $m_0\sim M$ on the original vertex set. Put
$$
D(U):=\frac1C\sum_i\left|\mathcal{F}_i\setminus\binom Uk\right|,\qquad
D:=\min_{|Q|=N}D(Q)=\frac{tM}C d_{\mathrm C},\qquad
e_{\mathrm C}:=\frac{t(C-m_0)_+}C .
$$
Suppose $0<D=o(t)$ and $e_{\mathrm C}=o(D)$. Then there is a set $U$ with $b:=N-|U|$ possibly negative, satisfying
$$
|b|=O(D),\qquad D(U)=O(D),\qquad D(U)\ge b-o(D).
$$
In $U$ the average missing density is $O(D/t)$, each colour has density at least $2-e^{1/2}-o(1)$, and at each vertex the average link density is at least $0.09$. For every $w\notin U$,
$$
\frac1t\sum_i|\{E\in\mathcal{F}_i:E\setminus U=\{w\}\}|\le\frac C{10t}.
$$
\end{lemma}
\begin{proof}
Among sets with $|U|\ge N-\lfloor t/10\rfloor$, minimise $D(U)-(N-|U|)/10$. Comparison with an optimal $N$-set gives $D(U)\le D+b/10$. If $b<0$, then $|b|\le10D$. If $b\ge0$, counting edges gives
$$
\begin{aligned}
D(U)&\ge t\left(1-\frac{\binom{N-b}k}{C}\right)-e_{\mathrm C}\\
&\ge t(1-e^{-b/t})-e_{\mathrm C}
\ge b-\frac{b^2}{2t}-e_{\mathrm C}\ge0.95b-e_{\mathrm C},
\end{aligned}
$$
since the ratio of binomial coefficients is at most $(1-b/N)^k$. Thus $|b|=O(D)=o(t)$ and $b^2/t=o(D)$, giving all three size estimates. Adding $w\notin U$ gives the asserted bound on its edges by minimality. The size constraint is now slack, so removing $v\in U$ likewise gives
$$
\frac1t\sum_i|\{E\in\mathcal{F}_i[U]:v\in E\}|\ge\frac C{10t}.
$$
For $m=N+o(t)$ one has $\binom{m+1}k/\binom mk=(m+1)/(m+1-k)=1+O(1/t)$. Consequently
$$
\frac{\binom{|U|}k}{C}=\exp(O(|b|/t)),\qquad
\binom{|U|-1}{k-1}=\frac{k}{|U|}\binom{|U|}k\sim\frac Ct ,
$$
which gives the link bound. By the product estimates at \eqref{eq.critical_limits}, case $\mathrm{(C)}$ gives $C/\binom nk\ge\alpha-o(1)\ge e^{-1/2}-o(1)$. Hence
$$
\begin{aligned}
\frac{|\mathcal{F}_i[U]|}{\binom{|U|}k}
&\ge1-\frac{\binom nk-m_0}{\binom{|U|}k}
\ge2-e^{1/2}-o(1),\\
1-\frac1t\sum_i\frac{|\mathcal{F}_i[U]|}{\binom{|U|}k}
&=1-\frac{m_0-CD(U)/t}{\binom{|U|}k}
\le1-\frac{C(1-(e_{\mathrm C}+D(U))/t)}{\binom{|U|}k}
=O(D/t).
\end{aligned}
$$
\end{proof}

\clearpage
\section{Fixed \texorpdfstring{$k$}{k} and large \texorpdfstring{$t$}{t}}\label{sec.fixed_uniformity}

\begin{theorem}\label{thm.fixed_uniformity}
For each fixed $k\ge2$ there are constants $t_0(k)$ and $A_k$ such that \eqref{eq.stability_bound} holds with $L=A_k$ for every cross-dependent system with $t\ge t_0(k)$ and $n\ge kt$.
\end{theorem}

Throughout this section $k$ is fixed and $t\to\infty$. We verify the three hypotheses of Proposition~\ref{prop.local_transfer} in order.

\subsection{The weight distribution at the transition}

Set $n=n_c$ and assume that the shifted cross-dependent families have densities at least $\alpha-o(1)$, with $\alpha$ as in \eqref{eq.critical_limits}. Put $h:=\lceil t^{2/3}\rceil$. Remove sets meeting $[h]$ from each colour to obtain $\mathcal{G}_i$. Each loses at most $hk/n=o(1)$ in density. Consider probability distributions on the remaining families with
$$
\sum_i\mathbb{E} H_x(E_i)\le x-h\qquad(h<x\le N).
$$
If such distributions exist, take independent samples. Each count lies in $[0,k]$, so Hoeffding's inequality~\cite{Hoeffding1963} gives
$$
\mathbb{P}\left(\exists x\le N:\sum_iH_x(E_i)>x\right)
\le N\exp\left(-\frac{2h^2}{tk^2}\right)=o(1).
$$
Lemma~\ref{lem.prefix_allocation} would give a rainbow matching. Thus \eqref{eq.shared_separator} supplies nonnegative coefficients $u_x$ on these prefixes. For $v>h$ put $c_v:=\sum_{v\le x\le N}u_x$ and $b_i:=\min_{E\in\mathcal{G}_i}\sum_{v\in E}c_v$. Then
$$
\sum_i b_i=\sum_i\min_{E\in\mathcal{G}_i}\sum_{x=h+1}^N u_xH_x(E)
>\sum_{x=h+1}^N(x-h)u_x=\sum_{v>h}c_v.
$$
Let $b:=\max_i b_i>0$, $a_i:=b_i/b$ and take $w_v:=1$ on $[h]$, $w_v:=\min\{1,c_v/b\}$ elsewhere. Every edge affected by either the removal or the truncation has weight at least one. Hence
\begin{equation}\label{eq.fixed_weights}
\begin{aligned}
1=w_1\ge\cdots\ge w_n\ge0,\qquad &0\le a_i\le1,\qquad\max_i a_i=1,\\
\sum_v w_v\le h+\sum_i a_i,\qquad &\sum_{v\in E}w_v\ge a_i\quad(E\in\mathcal{F}_i).
\end{aligned}
\end{equation}

We use the following theorem of Chi, Sun and Wang~\cite{Chi2026}. If $X_1,\ldots,X_k$ are i.i.d.\ nonnegative variables with $\mathbb{E} X_1\le x\le1/k$, then
$$
\mathbb{P}\left(\sum_jX_j\ge1\right)\le\max\{1-(1-x)^k,(kx)^k\}.
$$
Equality requires a law attaining the maximum among
$$
(1-x)\delta_0+x\delta_1,\qquad (1-kx)\delta_0+kx\delta_{1/k},
$$
where $\delta_y$ denotes unit mass at $y$. This includes the point where the two values agree.

Take $x:=1/(k+a_k)$ and pass to a subsequence on which $\mu_t:=n^{-1}\sum_v\delta_{w_v}$ converges weakly to a law $\mu$ on $[0,1]$. By \eqref{eq.fixed_weights} its mean is at most $\lim(t+h)/n=x$. Choose a colour $i$ with $a_i=1$. Each of its edges yields $k!$ ordered samples with weight sum at least one. For the closed set $D:=\{z\in[0,1]^k:\sum_j z_j\ge1\}$, weak convergence of product measures gives
$$
\alpha\le\liminf_t\frac{k!|\mathcal{F}_i|}{n^k}
\le\limsup_t\mu_t^{\otimes k}(D)
\le\mu^{\otimes k}(D)
\le\max\{1-(1-x)^k,(kx)^k\}=\alpha.
$$
In either equality case the mean is exactly $x$. Consequently
$$
\sum_v w_v=nx+o(n)=t+o(t),\qquad
0\le\sum_i(1-a_i)\le t+h-\sum_v w_v=o(t).
$$

Let $z$ be the positive atom of $\mu$, put $\delta:=1/(4k^2)$ and let $P:=\{v:|w_v-z|<\delta\}$. This is a prefix up to $o(n)$ exceptional vertices, since the weights are decreasing and all but $o(n)$ weights are either in this interval or below $\delta$. All but $o(t)$ colours have $a_i\ge1-\delta$. Consider an edge of any such colour that avoids the exceptional vertices. If $z=1$, this edge must meet $P$, since $k\delta<1-\delta$. If $z=1/k$, it must lie in $P$, since
$$
(k-1)(1/k+\delta)+\delta=1-1/k+k\delta<1-\delta.
$$
The positive masses give $|P|=t+o(t)$ and $|P|=kt+o(t)$, respectively. Replacing $P$ by $[s]$ or $[N]$ changes $o(n)$ vertices and affects at most $o(n)\binom{n-1}{k-1}=o(\binom nk)$ sets. This proves \eqref{eq.critical_target}.

\subsection{Completion near a clique}

We first record a switching argument. For fixed $k$, deleting $o(r)$ vertices on a ground set of size $kr+o(r)$ changes every density and every surviving link density by $o(1)$. Indeed the chance that a uniform set of size at most $k$ meets the deleted vertices is $o(1)$. Deleting $o(r)$ colours also changes each average link density by $o(1)$.

\begin{lemma}\label{lem.fixed_completion}
Let $r\to\infty$ and let $r$ families on $m=kr+o(r)\ge kr$ vertices have average density $1-o(1)$. If each density and the average link density at every vertex are bounded below by a positive constant, there is a rainbow matching.
\end{lemma}
\begin{proof}
Discard $m-kr$ vertices and recompute densities. Put $\delta:=1/(10(k+1))$. Call a colour or vertex exceptional when its density or average link density, respectively, is below $1-\delta$. The average over vertices equals the average over colours by double counting, so both exceptional sets have size $o(r)$. Cover the exceptional vertices one at a time with unused nonexceptional colours, avoiding the other exceptional vertices. Then give each exceptional colour a disjoint edge. The positive lower bounds survive the exclusion of $o(r)$ vertices and colours at each step.

Write $r$ again for the number of remaining colours. On the remaining $kr$ vertices all colour densities and average link densities are at least $1-2\delta$. Partition the vertices into $r$ labelled blocks of size $k$, minimising the number of blocks missing from their colours. Suppose $B_0=\{v_1,\ldots,v_k\}$ is missing. Choose an ordered uniform sample $B_1,\ldots,B_k$ of distinct other blocks. Keep the colour labels of the $k+1$ positions. Send $v_j$ to position $j$, and let each $B_j$ with $j\ge1$ distribute its vertices by an independent uniform bijection to the other $k$ positions.

Position zero receives a uniform transversal of $k$ distinct blocks outside $B_0$. Conditional on $B_j$, position $j$ receives $v_j$ and a uniform transversal of $k-1$ blocks outside $B_0,B_j$. In either case the transversal law is uniform sampling conditioned on avoiding at most two blocks and repeated block labels. The probability of violating these conditions is at most
$$
\frac{2k^2}{kr-1}+\binom k2\frac{k-1}{kr-2}=O_k(1/r).
$$
Thus the failure probability at position zero is at most $2\delta+O_k(1/r)$. At position $j$, average over its colour, uniform outside the colour of $B_0$, and use the average link density of $v_j$ to obtain the same bound. The sum over $k+1$ positions is less than one. A successful switch decreases the number of missing blocks, a contradiction.
\end{proof}

Suppose now that case $\mathrm{(C)}$ and \eqref{eq.local_contradiction} hold. Use $D(U),D,e_{\mathrm C}$ from Lemma~\ref{lem.clique_core}. Since $D=tMd_{\mathrm C}/C$ and $e_{\mathrm C}\le tM\epsilon/C=o(D)$, we can choose $U$ as in that lemma. Write $b:=N-|U|=O(D)=o(t)$. Lemma~\ref{lem.fixed_completion} rules out $b<0$. A partial rainbow matching of $b+1$ edges outside $\binom Uk$ would leave at least
$$
|U|-(k-1)(b+1)=k(t-b-1)
$$
vertices in $U$. Since $b=o(t)$, the same lemma would complete it.

Add one new vertex $c_i$ per colour and form the $(k+1)$-uniform hypergraph $\mathcal{H}$ of all $\{c_i\}\cup E$ with $E\in\mathcal{F}_i\setminus\binom Uk$. A matching in $\mathcal{H}$ corresponds to a partial rainbow matching outside $\binom Uk$, since distinct edges in the matching use distinct colour vertices. Thus $\nu(\mathcal{H})\le b$ and the maximum pair degree of $\mathcal{H}$ satisfies
$$
\Delta_2\le\max\left\{\binom{n-1}{k-1},t\binom{n-2}{k-2}\right\}=O_k(C/t).
$$
Its maximum degree $\Delta$ is at most $4C/5$ for large $t$. Indeed, for $v\in U$ an edge needs another vertex outside $U$, while for $v\notin U$ the link inside $U$ has density at most $1/10+o(1)$. Thus
$$
\begin{aligned}
\deg(c_i)&\le\binom nk-\binom{|U|}k\le(e^{1/2}-1+o(1))C,\\
\deg(v)&\le t\left[\binom{n-1}{k-1}-\binom{|U|-1}{k-1}\right] &&(v\in U),\\
\deg(v)&\le t\left[\binom{n-1}{k-1}-\binom{|U|}{k-1}+\frac{C}{10t}\right] &&(v\notin U).
\end{aligned}
$$
For the last two bounds use $t\binom{n-1}{k-1}/C\le(1+a_k/k)^{k-1}+o(1)$ and $t\binom{|U|-1}{k-1}/C\to1$.

Let $W$ be the union of a maximum matching in $\mathcal{H}$, so $|W|\le(k+1)b$. If $b>0$, at most one vertex on each matching edge has degree greater than $2(k+1)b\Delta_2$. Otherwise choose an edge through the first such vertex avoiding the rest of $W$, then one through the second avoiding the rest of $W$ and the new edge. At most $(k+1)(b+1)-1\le2(k+1)b$ vertices are forbidden at either step, and each eliminates at most $\Delta_2$ choices. Replacing one edge by these two increases the matching. Since $W$ meets every edge, we obtain, also for $b=0$,
$$
\begin{aligned}
CD(U)=|\mathcal{H}|&\le b\Delta+2(k+1)^2b^2\Delta_2\le(4/5+o(1))bC,\\
CD(U)&\ge t\left(C-\binom{N-b}k\right)-Ce_{\mathrm C}
\ge tb\binom{N-b}{k-1}-Ce_{\mathrm C}.
\end{aligned}
$$
The last lower bound is $C((1-o(1))b-e_{\mathrm C})$. Thus $b=O(e_{\mathrm C})$. Enlarging $U$ to size $N$ yields $D\le D(U)=O(e_{\mathrm C})=o(D)$, a contradiction.

\subsection{Completion near a union of stars}

Suppose case $\mathrm{(S)}$ and \eqref{eq.local_contradiction} hold. Choose a minimising centre set $H$ and let $V:=[n]\setminus H$, $m:=|V|$ and $L:=\binom m{k-1}$. Put $B_i:=|\mathcal{F}_i[V]|$ and $e_{\mathrm S}:=(S-m_0)_+/L$. By \eqref{eq.star_scale},
$$
M\asymp tL,\qquad e_{\mathrm S}=O(t\epsilon)=o(t),\qquad
\sum_i B_i=tM d_{\mathrm S}=o(t^2L).
$$
Let $\ell_{i,v}$ denote the fraction of $(k-1)$-sets in $V$ completing $v\in H$ to an edge of colour $i$ and write $\bar\ell_v:=t^{-1}\sum_i\ell_{i,v}$. Counting missing edges meeting $H$ just once gives
$$
\Gamma_i:=\sum_{v\in H}(1-\ell_{i,v})
\le\frac{S-m_0+B_i}L\le e_{\mathrm S}+B_i/L,\qquad
\sum_i\Gamma_i=o(t^2).
$$
Let $\eta:=1/(20k)$, $P:=\{v\in H:\bar\ell_v<\eta\}$, $b:=|P|$ and $U:=V\cup P$. Then $b(1-\eta)t\le\sum_i\Gamma_i$, so $b=o(t)$.

If $b>0$, swap a fixed $v\in P$ with any $w\in V$. Optimality of $H$ implies that the number of coloured edges in $V$ containing $w$ is at most the number through $v$ completed in $V\setminus\{w\}$, which is less than $\eta tL$. For $w\in P$ the same bound for completions in $V$ holds by definition. Allowing further vertices from $P$ therefore gives
\begin{equation}\label{eq.fixed_star_degree}
\max_{w\in U}\sum_i|\{E\in\mathcal{F}_i[U]:w\in E\}|
\le\eta tL+tb\binom{m+b-2}{k-2}\le2\eta tL.
\end{equation}

Put $\gamma:=a_k/2$, so $n\ge(k+\gamma)t$ eventually. Set $\theta:=\gamma/(2(k+\gamma))$, $\zeta:=(\theta/2)^{k-1}$ and $I:=\{i:B_i\ge\zeta tL/16\}$. We have $|I|=o(t)$ and $\Gamma_i\le\zeta t/8$ for $i\notin I$. We claim that any partial rainbow matching in $U$ of size $q=o(t)$ covering $I$ with $q\ge b+1$ extends to all colours.

Choose $t-q$ centres in $H\setminus P$. Only $o(t)$ have $\bar\ell_v<1-\zeta/4$. For each such centre at least $\eta t/2$ colours have $\ell_{i,v}\ge\eta/2$. Assign them distinct unused colours and disjoint completions in $V$ greedily, since only $o(t)$ colours and vertices have been used. On the remaining centres and colours join $v$ to $i$ when $\ell_{i,v}\ge1-\zeta$. A centre misses at most $t/4$ colours and a colour at most $t/8$ centres. The two sides have equal size $t-o(t)$ and minimum degree greater than half this size, so Hall's theorem gives a bijection. Even at the last step at least
$$
m-kq-(k-1)(t-q-1)=n-kt+k-q\ge\theta m
$$
vertices of $V$ remain. Since $\binom{\lfloor\theta m\rfloor}{k-1}/L\to\theta^{k-1}>\zeta$, a completion exists at every step. This proves the claim.

First give every colour of $I$ an edge in $V$ greedily. Avoiding the previously used $o(t)$ points rules out at most $o(t)L$ edges per colour. The claim forces $|I|\le b$. Extend in $U$ until no further edge can be added or the size reaches $b+1$. By the claim the resulting partial rainbow matching has size $r\le b$. Let $J$ and $W$ be its colours and vertices. Every unused colour has all its edges in $U$ meeting $W$. If $b=0$ this gives $\sum_iB_i=0$. Otherwise each colour satisfies
$$
|\mathcal{F}_i[U]|\ge m_0-\binom nk+\binom{m+b}k
\ge\binom{m+b}k-\binom mk-e_{\mathrm S}L\ge(b-e_{\mathrm S})L.
$$
Using \eqref{eq.fixed_star_degree} on the $kr$ vertices of $W$ gives
$$
(t-r)(b-e_{\mathrm S})L\le\sum_{i\notin J}|\mathcal{F}_i[U]|
\le2\eta kr tL\le btL/10.
$$
Hence $b\le2e_{\mathrm S}$ and $\sum_iB_i\le r m_0+btL/10=O(e_{\mathrm S}tL)$. Dividing by $tM$ gives $d_{\mathrm S}=O(\epsilon)$, a contradiction. Proposition~\ref{prop.local_transfer} now proves Theorem~\ref{thm.fixed_uniformity}.\hfill$\square$

\clearpage
\section{Large \texorpdfstring{$k$}{k} and \texorpdfstring{$t$}{t}}\label{sec.large_parameters}

\begin{theorem}\label{thm.large_parameters}
There are absolute constants $K_{\mathrm R}$ and $L_{\mathrm R}$ such that every cross-dependent system with $k,t\ge K_{\mathrm R}$ and $n\ge kt$ satisfies \eqref{eq.stability_bound} with $L=L_{\mathrm R}$.
\end{theorem}

\begin{figure}[!ht]
\centering
\begin{tikzpicture}[>=Latex,
  box/.style={draw=black!55,rounded corners=2pt,align=center,font=\small,
    text width=4.28cm,inner sep=4pt,minimum height=1.42cm},
  globalbox/.style={box,draw=blue!55!black,fill=blue!4},
  localbox/.style={box,draw=teal!65!black,fill=teal!6},
  flow/.style={->,semithick,draw=black!75}]
\node[globalbox] (prefix) at (0.0,0) {Shifts and prefixes\\Lemma~\ref{lem.prefix_allocation}};
\node[globalbox] (bridge) at (5.2,0) {Gaussian selection and\\bridge coupling\\Lemma~\ref{lem.fibre_lifting}};
\node[localbox] (slice) at (10.4,0) {Disjoint samples\\and entropy\\Section~\ref{sec.disjoint_samples}};
\node[globalbox] (weights) at (0.0,-2.2) {Common weights and\\colour thresholds\\Lemma~\ref{lem.score_envelope}};
\node[globalbox] (laws) at (5.2,-2.2) {Equality for infinitely\\divisible laws\\Proposition~\ref{prop.scalar_equality}};
\node[localbox] (moments) at (10.4,-2.2) {Random restrictions\\Lemmas~\ref{lem.restriction_moment}, \ref{lem.link_variation} and~\ref{lem.block_frequency}};
\node[globalbox] (shifted) at (0.0,-4.4) {Classification at $n_c$\\Proposition~\ref{prop.large_shifted}};
\node[localbox] (dense) at (5.2,-4.4) {Dense completion\\Lemma~\ref{lem.dense_completion}};
\node[localbox] (sparse) at (10.4,-4.4) {Partial rainbow matchings\\in sparse systems\\Lemma~\ref{lem.sparse_partial}};
\node[globalbox] (sizes) at (0.0,-6.6) {Shadows and all sizes\\Lemma~\ref{lem.critical_transfer}};
\node[localbox,text width=6.9cm] (near) at (7.8,-6.6) {Local bounds near the stars and the clique\\Propositions~\ref{prop.local_star} and~\ref{prop.local_clique}};
\node[box,text width=5.2cm] (transfer) at (5.2,-8.8) {Return along the shift sequence\\Proposition~\ref{prop.local_transfer}};
\node[box,fill=black!4,thick,text width=7.5cm] (final) at (5.2,-11) {Uniform linear stability of REMC\\Theorem~\ref{thm.large_parameters}};
\draw[flow] (prefix)--(weights);
\draw[flow] (bridge.south west)--(weights.north east);
\draw[flow] (weights)--(shifted);
\draw[flow] (laws.south west)--(shifted.north east);
\draw[flow] (shifted)--(sizes);
\draw[flow] (slice)--(moments);
\draw[flow] (moments.south west)--(dense.north east);
\draw[flow] (moments)--(sparse);
\draw[flow] (dense)--(near);
\draw[flow] (sparse)--(near);
\draw[flow] (sizes)--(transfer);
\draw[flow] (near)--(transfer);
\draw[flow] (transfer)--(final);
\end{tikzpicture}
\caption{Proof of Theorem~\ref{thm.large_parameters}. Proposition~\ref{prop.local_transfer} combines the classification of shifted families with the local estimates on the original vertex set.}
\label{fig.large_proof}
\end{figure}
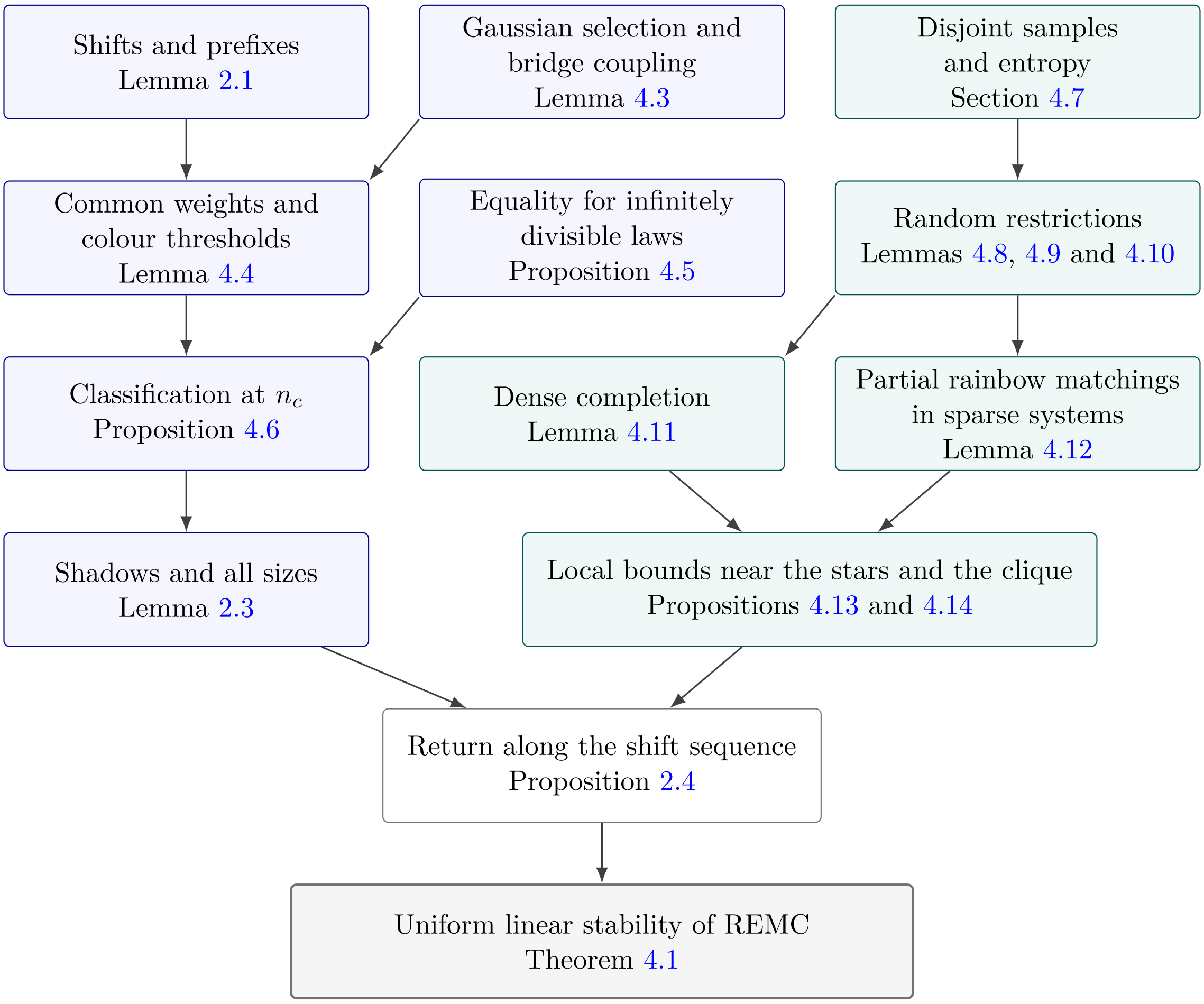

We let $k,t\to\infty$ with no restriction on the ratio $k/t$. Figure~\ref{fig.large_proof} shows the two parts of the proof. The first balances prefix counts in shifted families. The second constructs a partial rainbow matching for which the remaining families satisfy the hypotheses of the completion lemma.

\subsection{Balancing the central part of an edge}

The prefix counts of a uniform subset form a Bernoulli random walk conditioned on its endpoint. For strong approximations of random walk bridges by Brownian bridges see Dimitrov and Wu~\cite{Dimitrov2021}. Here the sampling probability can tend to zero and the central interval can be arbitrarily long relative to $t$. We need a coupling error that depends only on the expected number of sampled points between the current position and the nearer endpoint. We absorb this error by translating the Gaussian sets before choosing one path per colour.

\paragraph{Gaussian selection.}
Suppose $A_1,\ldots,A_l$ are compact subsets of $\mathbb{R}^d$ of positive Gaussian measure and $\omega_i>0$ with $2\max_i\omega_i\le\sum_i\omega_i$. Then
\begin{equation}\label{eq.gaussian_selection}
\sum_i\omega_i\Phi^{-1}(\gamma_d(A_i))>0
\quad\Longrightarrow\quad
0\in\sum_i\omega_i A_i,
\end{equation}
where the sum of sets consists of all $\sum_i\omega_i x_i$ with $x_i\in A_i$. We use Borell's extension~\cite{Borell2008} of Ehrhard's Gaussian inequality~\cite{Ehrhard1983} to linear combinations of Borel sets. The functional form stated by Shenfeld and van Handel~\cite[Theorem~2.1]{Shenfeld2018} applies to $\lambda_i:=\omega_i/\omega_l$ for $i<l$, since $\sum_{i<l}\lambda_i\ge1$ and $2\max_{i<l}\lambda_i\le1+\sum_{i<l}\lambda_i$. Thus for $B:=\sum_{i<l}\lambda_i A_i$,
$$
\Phi^{-1}(\gamma_d(B))\ge\sum_{i<l}\lambda_i\Phi^{-1}(\gamma_d(A_i))
>-\Phi^{-1}(\gamma_d(A_l)).
$$
To obtain the set inequality from its functional form, take a parameter $z>0$ and functions with values $\Phi(z)$ on $A_i$ and $\Phi(-z^2)$ elsewhere. On $B$ use the value one and off $B$ use $\Phi(z\sum_{i<l}\lambda_i-z^2\min_{i<l}\lambda_i)$. Outside $B$ every representation misses some $A_i$, so the required pointwise comparison holds. Let $z\to\infty$.

Hence $\gamma_d(B)+\gamma_d(-A_l)>1$, so the two sets intersect. This works on the linear support of any centred Gaussian law by a linear change of coordinates.

We also use $\Phi^{-1}(\gamma_d(A+u))\ge\Phi^{-1}(\gamma_d(A))-\|u\|_2$. For $u\ne0$ take a half-space $B:=\{x:\langle x,u\rangle\ge c\}$ of the same measure as $A$. The density ratio $w(x):=\exp(-\langle x,u\rangle-\|u\|_2^2/2)$ is at least its boundary value on $A\setminus B$ and at most that value on $B\setminus A$. Thus
$$
\gamma_d(A+u)=\int_A w\,d\gamma_d\ge\int_B w\,d\gamma_d
=\Phi\big(\Phi^{-1}(\gamma_d(A))-\|u\|_2\big).
$$

\begin{lemma}[Bridge coupling]\label{lem.bridge_coupling}
Let $E$ be uniform on $\binom{[m]}r$, put $p:=r/m\le1/4$ and $\lambda_j:=p\min(j,m-j)$. For $L$ sufficiently large and $r\ge8L$ there is a coupling of $H_j:=|E\cap[j]|$ and a centred Gaussian bridge $G$ with
$$
\mathbb{E}[G_iG_j]=p(1-p)(\min(i,j)-ij/m).
$$
For an absolute constant $c_0$, with probability at least $1-\varepsilon_L$, where $\varepsilon_L:=c_0 L^{-1/8}\log^3(eL)$, simultaneously for all $j$,
$$
|H_j-pj-G_j|\le
\begin{cases}
c_0\lambda_j^{3/8}\log(e\lambda_j),&\lambda_j\ge L,\\
20L,&\lambda_j<L.
\end{cases}
$$
The first bound is majorised by a nonnegative path $h_p$ vanishing at both ends, nondecreasing in $p$ at each $j$, with Gaussian translation norm at most $\varrho_L:=c_1 L^{-1/8}\log(eL)$ for an absolute $c_1$.
\end{lemma}

\begin{proof}
Use the coordinate $y=pj$, so block lengths in this coordinate equal expected counts. Make the two end blocks of physical length $\lfloor L/p\rfloor$. In either half of the remaining interval, divide each band of distances $[u,2u]$ from its endpoint, $u=2^aL$ for integers $a\ge0$, into blocks of expected length comparable to $u^{3/4}$. Merge a final incomplete band of length less than half its lower endpoint with the preceding band. Divide a band of length $w$ into $\lceil w/u^{3/4}\rceil$ equal pieces and round boundaries to the nearest physical integer. The change in expected length is at most $2p$. There are $O(u^{1/4})$ blocks at scale $u$, each with mean $\mu\asymp u^{3/4}$ and distances comparable to $u$. Assign the two end blocks scale $L$, with mean $L+O(1)$.

\paragraph{Coupling at block boundaries.}
For consecutive blocks of lengths $n_i$, means $\mu_i:=pn_i$ and scales $u_i$, the counts $C_i$ have probabilities
$$
\mathbb{P}(C_i=c_i\text{ for all }i)
=\frac{\prod_i\mathbb{P}(\operatorname{Bin}(n_i,p)=c_i)}
{\mathbb{P}(\operatorname{Bin}(m,p)=r)}
\qquad\left(\sum_i c_i=r\right).
$$
Indeed independent Bernoulli variables conditioned on their sum give the uniform layer. The Gaussian counterpart uses independent normal increments of variances $\mu_i(1-p)$ conditioned to sum to zero. Their cumulative sums have the stated bridge covariance. In the coordinates of all but the final cumulative sum their density is the product of the increment densities divided by the density at zero of their sum. The triangular change of variables has determinant one.

For a single block of length $l$ and mean $\mu=lp$, restrict to $|c-\mu|\le\sqrt\mu\log u$. Stirling's formula with remainder~\cite{Robbins1955} gives, with $y:=c/l$,
$$
\begin{aligned}
\log\mathbb{P}(\operatorname{Bin}(l,p)=c)
&=-l\left(y\log\frac yp+(1-y)\log\frac{1-y}{1-p}\right)
-\tfrac12\log(2\pi ly(1-y))+O(1/\mu)\\
&=-\frac{(c-\mu)^2}{2\mu(1-p)}-\tfrac12\log(2\pi\mu(1-p))
+O(\mu^{-1/2}\log^3 u).
\end{aligned}
$$
For the second equality $p/2\le y\le3p/2$, the third derivative of the relative entropy in $y$ is $O(p^{-2})$, and the logarithmic prefactor changes by $O(|c-\mu|/\mu)$. The denominator at its mean contributes $O(1/r)$ to the log error.

Add the means to the Gaussian cumulative sums and round to integers. Each unit cube of cumulative values changes any increment by at most one from its central value, so the quadratic terms in its log density change by $O(\sum_i\mu_i^{-1/2}\log u_i)$. The total error in comparing the two log probabilities is bounded by a constant times
$$
\begin{aligned}
\sum_i\mu_i^{-1/2}\log^3u_i
&=O\left(L^{-1/2}\log^3L+\sum_{a\ge0}(2^aL)^{-1/8}\log^3(2^aL)\right)\\
&=O(L^{-1/8}\log^3(eL)).
\end{aligned}
$$
The hypergeometric Chernoff bound~\cite{Hoeffding1963} and the normal tail bound make the probability of any atypical block at most $\sum_i O(\exp(-c\log^2u_i))$ for some $c>0$, also after rounding. This is smaller than the preceding error. Summing on the typical cubes gives the same bound on total variation. Coupling the common mass makes all boundary errors at most $1/2$ simultaneously.

\paragraph{Filling the blocks.}
Conditional on the block counts the discrete samples in different blocks are independent and uniform. In a block of length $l$ with count $z$, let $D_j$ count the first $j$ positions. For $j\le l/2$ the process
$$
M_j:=\frac{D_j-jz/l}{1-j/l}
$$
is a martingale. Its increment is the next indicator minus its conditional mean $(z-D_{j-1})/(l-j+1)$, divided by $1-j/l$. Its absolute value is at most two and the sum of conditional variances is bounded by $4\sum_{j\le l/2}z/(l-j+1)\le4z$. Freedman's inequality~\cite{Freedman1975} and reversal of the block give
$$
\mathbb{P}\left(\max_{j\le l}|D_j-jz/l|\ge x\mid z\right)
\le4\exp\left(-\frac{x^2}{2(4z+2x/3)}\right).
$$
The conditional Gaussian fluctuations are bridges on the separate blocks. Their maximum absolute value has tail at most $2\exp(-2x^2/(\mu(1-p)))$ by reflection. Taking $x$ a sufficiently large constant times $\sqrt\mu\log u$ on typical blocks and summing the tails gives the claimed interior error. On each end block $z\le2L$ and the Gaussian fluctuation is at most $L$ except on an event of probability $O(e^{-cL})$. Together with the boundary errors this gives $20L$.

\paragraph{Cost of the translation.}
Define $v(y):=y^{3/8}\log(ey)$ for $y\ge L$ and interpolate linearly from zero to $v(L)$ on $[0,L]$. Take $h_p(j):=c_0v(\lambda_j)$. The bridge density in increments on the zero-sum subspace and Cauchy--Schwarz on each interval give
$$
\begin{aligned}
\|h_p\|_{\rm br}^2
&=\frac1{p(1-p)}\sum_{j=1}^m(h_p(j)-h_p(j-1))^2
\le\frac{2c_0^2}{1-p}\int_0^\infty|v'(y)|^2\,dy\\
&=O\left(L^{-1/4}\log^2(eL)+\int_L^\infty y^{-5/4}\log^2(ey)\,dy\right)
=O(L^{-1/4}\log^2(eL)).
\end{aligned}
$$
This proves the norm estimate and the definition gives monotonicity.
\end{proof}

\begin{lemma}[Choosing edges in the central interval]\label{lem.fibre_lifting}
Let $J:=\{a+1,\ldots,b\}$ have length $m:=b-a$. In colour $i$ fix $R_i\subseteq[n]\setminus J$ and let $r_i:=k-|R_i|$. Put
$$
\mathcal{L}_i:=\left\{A\in\binom J{r_i}:A\cup R_i\in\mathcal{F}_i\right\},\quad
\alpha_i:=\frac{|\mathcal{L}_i|}{\binom m{r_i}},\quad
\omega_i:=\sqrt{\frac{r_i(1-r_i/m)}{k(1-k/m)}}.
$$
Suppose prefix capacity holds outside the interior of $J$ and has slack at least $100Lt$ at $a,b$. Suppose also that $k/m\le1/4$, $r_i\ge8L$, $2\max_i\omega_i\le\sum_i\omega_i$ and $\alpha_i>2\varepsilon_L$ for every $i$. A shifted system has a rainbow matching if
$$
\frac1t\sum_i\omega_i\Phi^{-1}(\alpha_i-2\varepsilon_L)>\varrho_L.
$$
\end{lemma}
\begin{proof}
Take the reference bridge with parameter $k/m$. The bridge of row $i$ has the law of $\omega_i$ times this bridge. Let $B_i$ consist of reference paths for which some $A\in\mathcal{L}_i$ satisfies the bounds of Lemma~\ref{lem.bridge_coupling} after this scaling. This is a finite union of closed sets, of measure at least $\alpha_i-\varepsilon_L$. Take a compact subset of measure greater than $\alpha_i-2\varepsilon_L$ and translate it by $h_{k/m}/\omega_i$. The loss in its Gaussian quantile is at most $\varrho_L/\omega_i$. By \eqref{eq.gaussian_selection} the original paths $g_i$ can thus be chosen with $\sum_i\omega_i g_i=-t h_{k/m}$.

For their witnessing sets the error in each row is at most $h_{k/m}(j)+20L$. Hence the total count at $a+j$ is at most
$$
\begin{aligned}
&\sum_i|R_i\cap[a]|+\frac jm\sum_i r_i+\sum_i\omega_i g_i(j)+t h_{k/m}(j)+20Lt\\
&\quad=\left(1-\frac jm\right)\sum_i|R_i\cap[a]|+\frac jm\sum_i(|R_i\cap[a]|+r_i)+20Lt\\
&\quad\le(1-j/m)a+(j/m)b-80Lt\le a+j.
\end{aligned}
$$
The first inequality interpolates the two slack conditions. Lemma~\ref{lem.prefix_allocation} finishes the proof.
\end{proof}

\subsection{One random score for all colours}

We now use Lemma~\ref{lem.fibre_lifting} to replace an entire central path by a single real number. The remaining information about a set consists of its counts in short intervals at the ends of $[N]$ and its count outside $[N]$. For a fixed number of disjoint intervals whose lengths divided by $t$ converge to positive constants, the counts converge jointly to independent Poisson variables. The central quantile contributes a normal variable. Put $\psi(x):=\min\{x^2,|x|\}$.

\begin{lemma}\label{lem.score_envelope}
At $n=n_c$, let the shifted cross-dependent families have densities at least $\alpha_*-o(1)$. Along a subsequence there are disjoint consecutive blocks $I$ covering two end intervals of $[N]$, numbers $\sigma\ge0$ and $r\in[0,1]$, and weights $d_v$ on $[N]$ decreasing weakly from left to right. They are constant on each block $I$, with value $d_I$. They vanish in the middle and are at least $-r$ everywhere. They satisfy
\begin{equation}\label{eq.score_normalisation}
\mathcal{E}:=\sigma^2+\frac1t\sum_{v\le N}\psi(d_v)\le1,\qquad
\max\{r,\mathcal{E}\}=1.
\end{equation}
Take independent $G\sim\mathcal{N}(0,1)$, $P_I\sim\operatorname{Pois}(|I|/t)$ and $Z\sim\operatorname{Pois}(a_*)$, and put
$$
X:=\sigma G+\sum_I d_I(P_I-|I|/t),\qquad Y:=X-rZ.
$$
There are thresholds $\lambda_i$ with $\sum_i\lambda_i=0$ and an error $h=o(1)$ such that, for a uniform $k$-set $E$,
\begin{equation}\label{eq.marked_bound}
\mathbb{P}(E\in\mathcal{F}_i,\ B)\le\mathbb{P}(Y\ge\lambda_i-h,\ B')+o(1).
\end{equation}
Here $B$ is any event determined by $(|E\cap I|)_I$ and $|E\setminus[N]|$, and $B'$ is the same event for $(P_I)_I$ and $Z$. The error is uniform over all colours and events.
\end{lemma}

\begin{proof}
Complete traces, which only increases the left side. We give the construction for each fixed precision index $j$ and then choose $j\to\infty$ sufficiently slowly. Put $\delta:=1/j$ and $\ell:=j^{-3}$. Choose $L$ with $\varepsilon_L<\delta/10$ and $\varrho_L<\delta$, then a multiple $W$ of $\ell$ with $L/\sqrt W<\delta$, and finally an integer $R>jW$. Both end intervals have length $\lfloor Wt\rfloor$. Divide each into consecutive blocks of lengths $\ell t+O(1)$ by rounding the multiples of $\ell t$. Denote the intervening interval by $J:=\{a+1,\ldots,b\}$.

\paragraph{Types and their central families.}
Discard sets hitting the first $\delta/\ell$ blocks on the left, hitting the first block of the right interval in increasing order, or having more than $R$ vertices outside $J$. The probability of discarding a uniform set is at most
$$
p_{n,k}\left(\delta t+\ell t+O(1)+\frac{2Wt+n-N}R\right)=O(\delta)
$$
by \eqref{eq.critical_limits}. A type $\tau$ records the block counts and the exterior count $z_\tau:=|E\setminus[N]|$. Its central rank is $r_\tau:=k-|E\setminus J|$. In each colour take the union of all central families at that type, over all choices of its vertices outside $J$. Write $\alpha_{i,\tau}$ for its density on $\binom J{r_\tau}$ and $\omega_\tau$ for the factor of Lemma~\ref{lem.fibre_lifting}.

All central members in this union can use the same outside vertices. Move the selected vertices of each end block to the last available positions of the preceding block in its own interval. The first block of each interval is empty and all blocks have length greater than $R$ for large $t$. These are left moves. Put the $z_\tau$ exterior vertices at the very end of $[n]$, using completion of traces. Thus the union is realised with these prescribed choices.

Retain in colour $i$ only types with $\alpha_{i,\tau}\ge4\delta$. Write $\mathcal{D}_i$ for these types and $\pi_\tau$ for the uniform probability of the source type. Conditional on a type the central set is uniform. Consequently
\begin{equation}\label{eq.type_mass}
\mathbb{P}(E\in\mathcal{F}_i,\ B)\le O(\delta)+
\sum_{\tau\in\mathcal{D}_i}\pi_\tau\mathbf{1}_B(\tau)\alpha_{i,\tau}.
\end{equation}
Each $\mathcal{D}_i$ is nonempty for large $j$. Assign the reward
$$
g_{i,\tau}:=\omega_\tau\Phi^{-1}\big(\min\{\alpha_{i,\tau},1-\delta\}-2\varepsilon_L\big).
$$
For fixed $j$ these rewards are bounded by a constant depending only on $j$, and $\omega_\tau\to1$ uniformly since $k-R\le r_\tau\le k$.

\paragraph{The prefix constraints.}
Check the end blocks at their right boundaries $x$, including $N$, and check both cuts $a,b$. Ignore a boundary strictly before the first block that can receive any point. On a block ending at $x$ with $l$ target points, the prefix contribution within the block at position $y$ is $(y-x+l)_+$. This is convex, so the endpoint inequalities imply all intermediate inequalities. Beyond $N$ capacity is automatic. Each target count at $x$ equals the source count at a boundary $\widehat x$. At an internal division take the next boundary in the same interval, and set $\widehat x:=x$ at $a,b,N$. At $b$ this uses the empty first block of the right interval before moving. In particular,
$$
0\le\widehat x-x\le\ell t+2,\qquad \widehat x\ge\delta t-O(1).
$$
Let $H_{\widehat x}(\tau)$ be this source count. It lies in $[0,R]$ on the left and $[k-R,k]$ on the right.

Put $\zeta:=t^{-1/3}$ and ask for a distribution on $\mathcal{D}_i$ in each colour such that
$$
\frac1t\sum_i\mathbb{E} H_{\widehat x}(\tau_i)
\le b_x:=x/t-100L\mathbf{1}_{\{x=a\text{ or }b\}}-\zeta,\qquad
\frac1t\sum_i\mathbb{E} g_{i,\tau_i}\ge g_0:=\varrho_L+2\zeta.
$$
At fixed $j$ the number of inequalities and the oscillations of all variables are bounded independently of $k,t$. Independent sampling and Hoeffding's inequality would make all deviations at most $\zeta$ with probability $1-O_j(\exp(-c_jt^{1/3}))$ for some $c_j>0$. Lemma~\ref{lem.fibre_lifting} would then give a rainbow matching. Indeed $k/|J|\to0$, the central ranks exceed $8L$ and the weights tend uniformly to one. This proves infeasibility.

\paragraph{Separation and scale.}
Apply \eqref{eq.shared_separator} to the counts and the negative reward. Let $u_x,\sigma_0\ge0$ be the multipliers, not all zero, and set
$$
\begin{aligned}
c_v&:=\sum_{x:\widehat x\ge v}u_x,\qquad c(E):=\sum_{v\in E}c_v,\\
m_i&:=\min_{\tau\in\mathcal{D}_i}\left(\sum_x u_xH_{\widehat x}(\tau)-\sigma_0g_{i,\tau}\right),
\qquad\bar m:=\frac1t\sum_i m_i>\sum_xu_x b_x-\sigma_0 g_0.
\end{aligned}
$$
The coefficients $c_v$ are nonincreasing, constant with value $c_J$ on $J$ and zero beyond $N$. For a retained source set $E$ of type $\tau$, put $\Delta:=\sigma_0g_0+\sum_xu_x(\widehat x/t-b_x)$. We obtain
$$
\begin{aligned}
\sigma_0g_{i,\tau}
&\le c(E)-m_i\\
&\le c(E)-\frac1t\sum_{v\le N}c_v-(m_i-\bar m)+\Delta\\
&=\sum_{v\le N}(c_v-c_J)(\mathbf{1}_{\{v\in E\}}-p_t)
-c_J z_\tau+\frac{c_J}t-(m_i-\bar m)+\Delta,
\end{aligned}
$$
since $k-N/t=1/t$.

Divide by the smallest positive $D$ with $D\ge c_J$ and
$$
(\sigma_0/D)^2+\frac1t\sum_{v\le N}\psi((c_v-c_J)/D)\le1.
$$
Such a minimum exists by monotonicity and continuity, since $c_1=\sum_xu_x$ and at least one multiplier is positive. Put $r:=c_J/D$, $\sigma:=\sigma_0/D$, $d_v:=(c_v-c_J)/D$ and $\lambda_i:=(m_i-\bar m)/D$. This gives \eqref{eq.score_normalisation}. The first $\delta t-O(1)$ vertices all have value $c_1$, since every $\widehat x$ is at least $\delta t-O(1)$. Also the multipliers at $a,b$ give deviations from $c_J$ of at least $u_a$ throughout the left interval and at least $u_b$ in absolute value throughout the right interval. Hence
$$
\begin{aligned}
(\delta-o(1))\psi(d_1)&\le1,\qquad \sum_xu_x/D=d_1+r=O(1+\delta^{-1}),\\
(W-o(1))\psi(u_x/D)&\le1\quad(x=a,b),\qquad (u_a+u_b)/D=O(W^{-1/2}),\\
h:=\Delta/D+r/t&\le\varrho_L+O\big(\ell(1+\delta^{-1})+L/\sqrt W\big)+o_j(1).
\end{aligned}
$$
Here $o_j(1)$ tends to zero at fixed $j$ as $k,t\to\infty$. In the last line, the rounding buffer costs $\zeta\sum_x u_x/D$, and the slack at the two cuts costs $100L(u_a+u_b)/D$. The choices of $\ell,W,L$ give $h\to0$ in the successive limits.

\paragraph{Replacing the counts.}
Write $y_\tau:=\sum_I d_I(|E\cap I|-|I|/t)-rz_\tau$. We have $\sigma g_{i,\tau}\le y_\tau-\lambda_i+h$. For $\sigma>0$ inversion of the quantile gives
$$
\alpha_{i,\tau}\le\delta+2\varepsilon_L+
\Phi\left(\frac{y_\tau-\lambda_i+h}{\sigma\omega_\tau}\right)
\le O(\delta)+\mathbb{P}(\sigma G+y_\tau\ge\lambda_i-h)+o_j(1),
$$
since $\sup_z|\Phi(z/\omega)-\Phi(z)|\to0$ as $\omega\to1$. When $\sigma=0$ the probability is one on every retained type, so the same bound holds. Insert this in \eqref{eq.type_mass} and enlarge the sum of probabilities to all types.

For completeness, take any fixed number of disjoint windows of lengths $b_l$ with $b_l/t\to\theta_l>0$, including the exterior window. For prescribed counts $c_l$ put $B_0:=\sum_l b_l$ and $c:=\sum_l c_l$. Counting gives
$$
\begin{aligned}
\mathbb{P}(\text{counts }c_l)
&=\frac{\binom{n-B_0}{k-c}\prod_l\binom{b_l}{c_l}}{\binom nk}
=\frac{(k)_c\prod_l(b_l)_{c_l}}{\prod_l c_l!}\frac{(n-k)_{B_0-c}}{(n)_{B_0}},\\
\log\frac{(n-k)_{B_0}}{(n)_{B_0}}
&=\sum_{i=0}^{B_0-1}\log\left(1-\frac{k}{n-i}\right)
=-\frac{kB_0}n+O\left(\frac{k B_0^2+B_0 k^2}{n^2}\right)\to-\sum_l\theta_l .
\end{aligned}
$$
The remaining factors satisfy
$$
\frac{(k)_c}{(n-k-B_0+c)_c}\prod_l\frac{(b_l)_{c_l}}{c_l!}
=(1+o(1))\prod_l\frac{(kb_l/n)^{c_l}}{c_l!}\longrightarrow\prod_l\frac{\theta_l^{c_l}}{c_l!}.
$$
Truncate the total count using its bounded expectation to get total variation convergence to independent Poisson variables. The same holds with the current block means $|I|/t$ and exterior mean $a_*$ by \eqref{eq.critical_limits}. This comparison is uniform in the event and applies even to varying weights. For each $j$ choose a term farther along the original sequence than the previous choice, with every fixed-$j$ error at most $1/j$. This gives \eqref{eq.marked_bound}.
\end{proof}

\subsection{The two limiting distributions}

We identify the two possible limits of the score before proving the analytic inequality that distinguishes them. Use the compact interval $[-1,\infty]$ with coordinate $x/(1+|x|)$. For a finite nonnegative measure
$$
\eta:=g\delta_0+\psi(x)\Pi(dx)+c_\infty\delta_\infty
$$
on this interval, where $\Pi$ is supported on finite nonzero points, let $X$ have characteristic exponent
\begin{equation}\label{eq.levy_law}
\log\mathbb{E} e^{iuX}:=-gu^2/2+
\int(e^{iux}-1-iux)\,\Pi(dx)-ic_\infty u.
\end{equation}
By the L\'evy--Khintchine formula~\cite{Sato1999}, $X$ has Gaussian variance $g$, L\'evy measure $\Pi$ and mean $-c_\infty$. We call the mass $\mathcal{E}:=g+\int\psi\,d\Pi+c_\infty$ its energy. The kernel $(e^{iux}-1-iux)/\psi(x)$ extends continuously to $-u^2/2$ at zero and $-iu$ at infinity. Thus bounded energy gives subsequential weak compactness of the measures, and weak convergence of these measures implies convergence in distribution of the variables.

\begin{proposition}[The scalar inequality]\label{prop.scalar_equality}
Let $X$ have law \eqref{eq.levy_law} and let $Z\sim\operatorname{Pois}(a_*)$ be independent of $X$.
\begin{enumerate}[label=\textup{(\roman*)}]
\item If $X$ has no negative jumps and $\mathcal{E}=1$, then $\mathbb{P}(X<0)\ge q_*$. Equality holds only for $\eta=\delta_1$, when $X$ has law $\operatorname{Pois}(1)-1$.
\item If $\mathcal{E}>0$, then $\mathbb{P}(X-Z<0)>q_*$.
\end{enumerate}
\end{proposition}

\begin{proposition}\label{prop.large_shifted}
For $k,t\to\infty$ the critical classification \eqref{eq.critical_target} holds.
\end{proposition}
\begin{proof}[Proof assuming Proposition~\ref{prop.scalar_equality}]
Take the score in Lemma~\ref{lem.score_envelope}. Index the sequence by $j$. Its measures are
$$
\eta_j:=\sigma_j^2\delta_0+\frac1t\sum_{v\le N}\psi(d_v)\delta_{d_v}.
$$
Choose a subsequence with $\eta_j\Rightarrow\eta$ and $r_j\to r$. Let $X$ have the infinitely divisible law associated with $\eta$ in \eqref{eq.levy_law}. Choosing a colour of maximum threshold in \eqref{eq.marked_bound} gives $\mathbb{P}(Y_j<-h_j)\le q_*+o(1)$ since $\max_i\lambda_i\ge0$. For every $\xi>0$,
$$
\mathbb{P}(X-rZ<-\xi)\le\liminf_j\mathbb{P}(Y_j<-\xi)
\le\liminf_j\mathbb{P}(Y_j<-h_j)\le q_*.
$$
Let $\xi\downarrow0$. If $r>0$, the jumps of $X/r$ are at least $-1$, and part (ii) forces $\eta=0$. By \eqref{eq.score_normalisation}, $r=1$. If $r=0$, the measures have mass one eventually, the limit has no negative jumps, and part (i) gives $\eta=\delta_1$.

In the two cases the limiting score $Y$ has law $-Z$ or $\operatorname{Pois}(1)-1$. Hence $\mathbb{P}(Y>0)$ is zero or $1-2/e$, both strictly below $\alpha_*$. If $\max_i\lambda_i\ge\xi>0$ along a subsequence, \eqref{eq.marked_bound} gives
$$
\alpha_*\le\limsup_j\mathbb{P}(Y_j\ge\xi/2)
\le\mathbb{P}(Y\ge\xi/2)<\alpha_*.
$$
It follows that $t^{-1}\sum_i|\lambda_i|=2t^{-1}\sum_i(\lambda_i)_+\le2\max_i\lambda_i=o(1)$. All but $o(t)$ colours therefore have $\lambda_i\ge-1/4$. For these colours the right side of \eqref{eq.marked_bound} is bounded by $\mathbb{P}(Y_j\ge-1/2,B')+o(1)$.

In the first case choose $B$ to be the event of using an exterior point. Then
$$
\mathbb{P}(Y_j\ge-1/2,Z\ge1)\le\mathbb{P}(X_j\ge r_j-1/2)=o(1).
$$
In the second case let $H_j:=\{v\le N:d_v\ge1/2\}$, a prefix consisting of whole blocks. Since the limiting measure has no atom at $1/2$,
$$
\frac{|H_j|}t=\int_{[1/2,\infty]}\frac{d\eta_j(x)}{\psi(x)}\to1,\qquad
\frac1t\sum_{v\in H_j}d_v=\int_{[1/2,\infty]}\frac{x}{\psi(x)}\,d\eta_j(x)\to1,
$$
with the two integrands extended at infinity by zero and one, respectively. Take $B$ to be avoidance of $H_j$. Conditional on $B'$, the corresponding Poisson variables vanish, their centring terms sum to $-1+o(1)$, and the remaining independent part has energy $o(1)$. Thus $Y_j$ tends to $-1$ in conditional probability. Replacing $H_j$ by $[s]$ costs at most $p_{n,k}\big||H_j|-s\big|=o(1)$ in probability. Averaging proves \eqref{eq.critical_target} in both cases.
\end{proof}

\subsection{A comparison with unit positive jumps}

We prove Proposition~\ref{prop.scalar_equality}. An atom at zero can affect the equality cases, so we track the strict inequality throughout the integration by parts argument. For a centred infinitely divisible variable $V$ of finite variance, Gaussian variance $g$ and jump measure $\Pi$, and an independent random variable $D$, put $Y:=V+D$. The identity we use is
\begin{equation}\label{eq.poisson_parts}
\mathbb{E}[Vf(Y)]=g\mathbb{E} f'(Y)
+\int x\,\mathbb{E}[f(Y+x)-f(Y)]\,\Pi(dx).
\end{equation}
See also~\cite{Arras2019,Last2018}. For finite jump intensity this follows by conditioning on the number of jumps and using $l\mathbb{P}(P=l)=\lambda\mathbb{P}(P=l-1)$ for $P\sim\operatorname{Pois}(\lambda)$, followed by Gaussian integration by parts. For a jump in $f$ at zero the Gaussian term includes $g(f(0+)-f(0-))f_Y(0)$, where $f_Y$ is the density of $Y$ when $g>0$. Omit this term when $g=0$. For infinite intensity truncate only the centred jump sum multiplying $f(Y)$ on the left, retaining the full $Y$ in the test function. This is valid by independence of the omitted jumps. The left side converges by $L^2$ convergence, and the jump integrand has one sign for each monotone test used below. Monotone convergence proves the identity. The exponential tests below have finite second moments by \eqref{eq.levy_law} and bounded jumps in the relevant direction.

\begin{lemma}\label{lem.unit_comparison}
Let $V$ be a centred infinitely divisible variable with jumps in $(0,1]$ and variance $v\le1$, allowing a Gaussian part. Then
$$
\mathbb{P}(V<1-v)\ge e^{-v},
$$
with equality precisely for the law $\operatorname{Pois}(v)-v$.
\end{lemma}
\begin{proof}
The case $v=0$ is immediate. Let $a:=1-v$, $Y:=V-a$, $F:=\mathbb{P}(Y<0)>0$, and give $G$ the conditional law of $-Y$ given $Y<0$. Put $m:=\mathbb{E} G$. Applying \eqref{eq.poisson_parts} to $-Y_-$ gives
$$
m^2\le\mathbb{E} G^2
=am+g+\int_{(0,1]}u\,\mathbb{E}\min\{u,G\}\,\Pi(du)
\le am+v.
$$
Thus $(m-1)(m+v)\le0$ and $m-a\le v$. For $z\ge0$ put $T(z):=\mathbb{E} e^{zG}$ and $K(z):=\log\mathbb{E} e^{-zY}$. Apply \eqref{eq.poisson_parts} to $-e^{-zY}\mathbf{1}_{\{Y<0\}}$. The contributions away from crossings of zero combine with the derivative of $K$, giving
$$
\begin{aligned}
T'(z)-K'(z)T(z)
&=\frac{g f_Y(0)}F+
\int_{(0,1]}\frac uF\,\mathbb{E}[e^{-z(Y+u)}\mathbf{1}_{\{-u\le Y<0\}}]\,\Pi(du)\\
&\le T'(0)-K'(0)T(0)=m-a\le v .
\end{aligned}
$$
For $z>0$, the function
$$
u\longmapsto\frac{e^{-zu}-1+zu}{u^2}
=z^2\int_0^1(1-y)e^{-zuy}\,dy
$$
is strictly decreasing on $[0,1]$ with its continuous value at zero. Consequently
$$
K(z)=az+gz^2/2+\int(e^{-zu}-1+zu)\,\Pi(du)
\ge az+v(e^{-z}-1+z)=z+v(e^{-z}-1).
$$
This is strict for every $z>0$ if $g>0$ or there is any mass in $(0,1)$. Since the contribution from $Y\ge0$ to $\mathbb{E} e^{-zY}$ is at most one and that from $Y<0$ diverges, $T(z)e^{-K(z)}\to1/F$. Integration now gives
$$
\begin{aligned}
1/F-1&=\int_0^\infty(T'-K'T)e^{-K}\,dz
\le v\int_0^\infty e^{-K(z)}\,dz\\
&\le v\int_0^\infty e^{-z+v(1-e^{-z})}\,dz
=v\int_0^1 e^{v(1-y)}\,dy=e^v-1.
\end{aligned}
$$
Equality leaves only jumps of size one, of intensity $v$. Conversely $\mathbb{P}(\operatorname{Pois}(v)<1)=e^{-v}$.
\end{proof}

For part (i) of Proposition~\ref{prop.scalar_equality}, split off the uncompensated sum of jumps larger than one, with intensity $\lambda$ and mean $m_+$. The remaining centred variable $V$ has variance $v$ satisfying $v+m_++c_\infty=1$. When the sum is empty, $X=V-(1-v)$. Therefore
$$
\mathbb{P}(X<0)\ge e^{-\lambda}\mathbb{P}(V<1-v)
\ge e^{-\lambda-v}=\exp(-1+c_\infty+m_+-\lambda)\ge e^{-1}.
$$
Equality requires $c_\infty=0$ and no jumps larger than one, so $v=1$ and Lemma~\ref{lem.unit_comparison} gives the claim.

\subsection{Excluding a mixture of the two constructions}

We turn to part (ii). The extra variable $Z$ counts points outside the clique. At $X=0$ the failure probability is $\mathbb{P}(Z>0)=q_*$. We will show that every other model has strictly larger failure probability. Write $a:=a_*$ in this proof, so $e^{-a}=\alpha_*$.

\paragraph{Existence of a minimiser.}
Suppose the assertion fails. Minimise $F:=\mathbb{P}(X-Z<0)$ over \eqref{eq.levy_law}, allowing zero energy. If the infimum equals $q_*$, a counterexample already attains it. If the infimum is smaller, a minimising sequence $X_j$ has bounded energies. Indeed, otherwise pass to a subsequence with $\mathcal{E}(X_j)\to\infty$. By continuity choose $D_j>1$ such that
$$
1=\mathcal{E}(X_j/D_j)\ge D_j^{-2}\mathcal{E}(X_j),
$$
using $\psi(x/D_j)\ge\psi(x)/D_j^2$. For each fixed $X$, dominated convergence gives $\mathcal{E}(X/D)\to0$ as $D\to\infty$. Thus $D_j\to\infty$, and along a further subsequence the scaled laws have a limit $V$ of energy one with no negative jumps. Part (i) gives
$$
\liminf_j\mathbb{P}(X_j-Z<0)\ge\liminf_j\mathbb{P}(X_j/D_j<0)
\ge\mathbb{P}(V<0)\ge q_*,
$$
a contradiction. Compactness of the measures and lower semicontinuity on the open negative half-line now give a minimiser. In either case we have a minimiser of positive energy with $0<F\le q_*$, where strict positivity follows from the unbounded support of $Z$.

The minimiser has $c_\infty=0$. Otherwise transfer a mass $\varepsilon\le c_\infty$ from infinity to a jump of size $u>1$. This adds $u\operatorname{Pois}(\varepsilon/u)$ to $X$, with no drift change after compensation. The right derivative of $F$ is $-\mathbb{P}(-u\le X-Z<0)/u<0$ for large $u$. Hence $X$ is centred and nonconstant.

\paragraph{First variations.}
For $u>0$ and $0<z\le1$ let
$$
U(u):=\mathbb{P}(-u\le X-Z<0),\qquad W(z):=\mathbb{P}(0\le X-Z<z).
$$
Add independent jumps $u,-z$ with intensities $\varepsilon/u,\varepsilon/z$. The compensating drifts cancel. The probability of two or more added jumps is $O_{u,z}(\varepsilon^2)$, so
$$
0\le\left.\frac{dF}{d\varepsilon}\right|_{0+}
=\frac{W(z)}z-\frac{U(u)}u,\qquad
0<\sup_{u>0}\frac{U(u)}u\le\inf_{0<z\le1}\frac{W(z)}z\le1 .
$$
For $\Pi$-almost every $x>0$, the ratio $U(x)/x$ attains the supremum. For $\Pi$-almost every $x<0$, the ratio $W(-x)/(-x)$ attains the infimum. Indeed, moving positive first moment from $x$ to $u$ gives derivative $U(x)/x-U(u)/u$. For a transfer from negative magnitude $x$ to negative magnitude $z$ the corresponding derivative is $W(z)/z-W(x)/x$. To justify removal for an arbitrary jump measure, restrict it to a bounded set separated from zero, normalise this restriction to unit absolute first moment, and subtract a small multiple. The derivative is the average of the indicated derivatives with weights proportional to $|x|\Pi(dx)$. This follows by expanding the removed finite Poisson component to first order, with the remainder bounded in total variation by $O(\varepsilon^2)$, as in Poisson perturbation theory~\cite{Last2014}. More explicitly, if $\nu$ is the signed change in jump intensity per unit of the perturbation, then $\int x\,\nu(dx)=0$. Write $\nu=\nu^+-\nu^-$ and remove $\varepsilon\nu^-$ first. The old and new laws are convolutions of the same residual law with the Poisson sums of intensities $\varepsilon\nu^-$ and $\varepsilon\nu^+$, respectively. The two drifts agree because the first moments cancel. Expanding the probabilities of zero and one jump gives
$$
F'(0+)=\int\big[\mathbb{P}(X-Z+x<0)-F\big]\,\nu(dx).
$$
The residual law can be replaced by the original law in this derivative since the probability of any removed jump is $O(\varepsilon)$. This argument respects atoms at the threshold. Any positive measure set separated from the optimum would give a strictly improving move.

If both signs occur, removing equal first moments on the two sides reverses the first inequality and gives a common value. If a Gaussian part occurs, both ratios tend at zero to the same density, also forcing equality. Let $d$ be the common value if the two ratios have equal extrema. Otherwise only one sign of jump is present, and we use the extremal ratio on that side. Set $\rho:=d/F$, $Y:=\rho(X-Z)$ and
$$
H(u):=\mathbb{P}(-u\le Y<0)/F,\qquad P(z):=\mathbb{P}(0\le Y<z)/F .
$$
We have proved
\begin{equation}\label{eq.contact_windows}
H(u)\le u\quad(u>0),\qquad P(z)\ge z\quad(0<z\le\rho),
\end{equation}
with equality almost everywhere for the corresponding jump magnitudes of $\rho X$. Also $f_Y(0)=F$ if there is a Gaussian part. Since $H(u)\le1$, the positive jumps of $\rho X$ are at most one. Its negative jumps have magnitudes at most $\rho$. In particular all its moments exist.

\paragraph{Moments at the minimum.}
Use $g$ for the Gaussian variance of $\rho X$ and $\Pi_+,\Pi_-$ for the measures of its positive and negative jump magnitudes. Put
$$
v:=\operatorname{Var}(\rho X),\qquad b:=g+\int z^2\,\Pi_-(dz),\qquad
\Lambda:=\frac{1-F}F,\qquad w:=P(\rho).
$$
Let $G$ have the law of $-Y$ given $Y<0$ and put $m:=\mathbb{E} G$. Applying \eqref{eq.poisson_parts} to $-\mathbf{1}_{\{Y<0\}}$ and using \eqref{eq.contact_windows} yields
$$
\begin{aligned}
\frac{\mathbb{E}[-\rho X\mathbf{1}_{\{Y<0\}}]}F
&=g f_Y(0)/F+\int uH(u)\,\Pi_+(du)+\int zP(z)\,\Pi_-(dz)\\
&=g+\int u^2\,\Pi_+(du)+\int z^2\,\Pi_-(dz)=v,\\
m&=v+\rho\,\mathbb{E}[Z\mathbf{1}_{\{Y<0\}}]/F
=v+a\rho\,\mathbb{P}(Y<\rho)/F=v+a\rho(1+w).
\end{aligned}
$$
Here and below the term with the density is omitted when $g=0$. For $z>0$ put $J_z:=\mathbb{E}[(z-Y)\mathbf{1}_{\{0\le Y<z\}}]/F\le zP(z)$. Apply \eqref{eq.poisson_parts} to $-Y_-$ and use the Poisson identity for $Z$. A shift by $-z$ increases the negative part by $z$ on $Y<0$ and by $z-Y$ on $0\le Y<z$. Therefore
$$
\begin{aligned}
m^2\le\mathbb{E} G^2
&=g+\int u\,\mathbb{E}\min(G,u)\,\Pi_+(du)
+\int(z^2+zJ_z)\,\Pi_-(dz)+a\rho(m+\rho+J_\rho)\\
&\le v+\rho b+a\rho m+a\rho^2(1+w)\\
&\le(1+\rho)(m-a\rho(1+w))+a\rho m+a\rho^2(1+w)\\
&=[1+(1+a)\rho]m-a\rho(1+w).
\end{aligned}
$$
Since $w\ge\rho$, it follows that $(m-1-\rho)(m-a\rho)\le0$. In particular
\begin{equation}\label{eq.contact_variance}
m\le1+\rho,\qquad v=m-a\rho(1+w)\le1+(1-a)\rho-a\rho^2.
\end{equation}

\paragraph{A lower bound on the upper tail.}
We need a quantitative contribution from $X\ge Z+1$. First put
$$
L:=\frac{\rho+\sqrt{\rho^2+4v}}2 .
$$
We claim $\mathbb{E}[-\rho X\mid X<0]\le L$. Indeed $V:=-\rho X$ is centred with positive jumps bounded by $\rho$. For $f(y):=(y-\rho)_+$, \eqref{eq.poisson_parts} gives
$$
\mathbb{E}[V(V-\rho)_+]\le \left(g+\int x^2\,\Pi_V(dx)\right)\mathbb{P}(V>0)
=v\mathbb{P}(V>0),
$$
where $\Pi_V$ is the jump measure of $V$. For each jump the product $x(f(V+x)-f(V))$ lies between zero and $x^2$, and vanishes for $V\le0$. Conditional Jensen applied to $y(y-\rho)_+$ on $y>0$ gives the claim since $L(L-\rho)=v$.

For $l\ge0$ write $p_l':=\mathbb{P}(l\le X<l+1)$ and $S_l':=\sum_{i=0}^l a^i/i!$. Expanding in $Z$ gives
$$
\begin{aligned}
\alpha_*\le1-F
&=\alpha_*\sum_{l\ge0}p_l'S_l'
=\alpha_*\left[1-\mathbb{P}(X<0)+\sum_{l\ge1}p_l'(S_l'-1)\right],\\
F(\Lambda-w)&=\mathbb{P}(X\ge Z+1)=\alpha_*\sum_{l\ge1}p_l'S_{l-1}' .
\end{aligned}
$$
Since $a<1$, $S_l'-1\le al$. Centring and the claim imply
$$
0<\mathbb{P}(X<0)\le\sum_{l\ge1}p_l'(S_l'-1)
\le a\mathbb{E} X_+=a\mathbb{E} X_-\le(aL/\rho)\mathbb{P}(X<0).
$$
Thus $L\ge\rho/a$ and $v=L(L-\rho)\ge(1-a)\rho^2/a^2$, giving $\rho\le0.625\sqrt v$. Retaining the contribution of $X\ge1$ to the first moment on the failure event gives the sharper estimate
$$
\begin{aligned}
vF&=\mathbb{E}[-\rho X\mathbf{1}_{\{X<Z\}}]\\
&\le L\mathbb{P}(X<0)-\rho\sum_{l\ge1}l p_l'\mathbb{P}(Z\ge l+1)\\
&\le\sum_{l\ge1}p_l'\big[L(S_l'-1)-\rho l\mathbb{P}(Z\ge l+1)\big]\\
&\le a(L-0.168\rho)\sum_{l\ge1}p_l'S_{l-1}'.
\end{aligned}
$$
For $l=1$ the last line uses $[1-\alpha_*(1+a)]/a>0.168$. For $l\ge2$ the weighted average
$$
\frac{S_l'-1}{aS_{l-1}'}
=\frac{\sum_{i=0}^{l-1}(a^i/i!)/(i+1)}{\sum_{i=0}^{l-1}a^i/i!}
\le\frac{1+a/2}{1+a}<0.85<1-0.168\rho/L
$$
decreases as terms are added. With $c:=a(\Lambda-w)$ and $u:=(v-1)/\rho$, the last estimate and \eqref{eq.contact_variance} give
\begin{equation}\label{eq.numeric_bounds}
\begin{aligned}
v&\le1+(1-a)^2/(4a)<1.161,\qquad \rho\le0.625\sqrt v<0.675,\\
c&\ge\frac{\alpha_*v}{L-0.168\rho}
=\frac{\alpha_*\sqrt v}{\sqrt{1+\rho^2/(4v)}+0.332\rho/\sqrt v}>0.503\sqrt v,\\
u&\le1-a(1+\rho)<0.542-0.458\rho,\\
c-u&=a(\Lambda+1)-(m-1)/\rho\ge ae-1>0.246.
\end{aligned}
\end{equation}
We use $2.71828<e<2.71829$ and $0.45867<a<0.45868$. The exponential series through degree ten with remainder at most $3/11!$ gives the former. For the latter use $\sum_{i=1}^{16}y^i/i$ at $y=1/e$ with remainder bounded by $y^{17}/(17(1-y))$.

\subsection{The differential inequality at the minimum}

Put $f(z):=z-1+e^{-z}$ for $z\ge0$ and define
$$
\begin{aligned}
K(z)&:=\log\mathbb{E} e^{-zY},\qquad T(z):=\mathbb{E} e^{zG},\\
K_0(z)&:=(v-b)f(z)+bz^2/2+a(e^{\rho z}-1),\\
A(z)&:=v+\rho bz+a\rho w e^{\rho z}.
\end{aligned}
$$
In $K_0$ all positive jump variance is assigned to unit jumps, and the Gaussian term absorbs the variance of the negative jumps of $\rho X$. Differentiating the exponents gives
$$
\begin{aligned}
K'-K_0'&=\int u^2\left[\frac{1-e^{-zu}}u-(1-e^{-z})\right]\Pi_+(du)
+\int y(e^{zy}-1-zy)\,\Pi_-(dy)\ge0,
\end{aligned}
$$
since $0<u\le1$. Apply \eqref{eq.poisson_parts} to $-e^{-zY}\mathbf{1}_{\{Y<0\}}$ as in Lemma~\ref{lem.unit_comparison}. To see exactly which terms remain, for a shift $h$ write
$$
\begin{aligned}
e^{-z(Y+h)}\mathbf{1}_{\{Y+h<0\}}-e^{-zY}\mathbf{1}_{\{Y<0\}}
&=(e^{-zh}-1)e^{-zY}\mathbf{1}_{\{Y<0\}}\\
&\quad+e^{-z(Y+h)}(\mathbf{1}_{\{Y+h<0\}}-\mathbf{1}_{\{Y<0\}}).
\end{aligned}
$$
The first term is included in $K'T$. In the second, a positive jump crossing zero has exponential weight at most one. A negative jump of magnitude $y$ crossing zero has weight at most $e^{zy}$. The independent variable $Z$ supplies the last crossing term below. Using $P(y)=y$ for $\Pi_-$-almost every $y$ gives
$$
\begin{aligned}
T'-K'T
&\le g+\int uH(u)\,\Pi_+(du)+\int y e^{zy}P(y)\,\Pi_-(dy)+a\rho w e^{\rho z}\\
&=v+\int y^2(e^{zy}-1)\,\Pi_-(dy)+a\rho w e^{\rho z}\\
&\le v+\rho bz+\rho\int y(e^{zy}-1-zy)\,\Pi_-(dy)+a\rho w e^{\rho z}\\
&\le A+\rho(K'-K_0').
\end{aligned}
$$
It is therefore enough to construct a bounded differentiable function $B$ such that
\begin{equation}\label{eq.comparison_goal}
B(0)=\Lambda,\qquad B\ge\rho,\qquad K_0'B-B'>A\quad(z\ge0).
\end{equation}
Indeed, these conditions imply $T'-K'T<K'B-B'$, so $(T+B)e^{-K}$ is strictly decreasing. Its initial value is $1+\Lambda=1/F$, while its limit is also $1/F$, since $\mathbb{E}[e^{-zY}\mathbf{1}_{\{Y\ge0\}}]\le1$ and $\mathbb{E} e^{-zY}\to\infty$.

\paragraph{The comparison function.}
Write $x:=e^{-z}$. If $v\le0.68$, take $B:=\Lambda-v(1-x)$. Since $\Lambda\ge e-1$ and $\rho\le0.625\sqrt{0.68}$, checking $x=0,1$ gives $B-\rho\ge(1+x)/2$ and $B>1$. Moreover $B-w\ge c/a-v>0$ by \eqref{eq.numeric_bounds}. Convexity of the exponential gives $1-x=\int_0^z e^{-y}\,dy\le z(1+x)/2$, whence
$$
K_0'B-B'-A
=(v-b)(B-1)(1-x)+b[(B-\rho)z-(1-x)]+a\rho e^{\rho z}(B-w)>0.
$$

Suppose $v>0.68$. For $v=1$ and $b=\rho=0$ the comparison equation is $(1-x)R-R'=1$. Its bounded solution suggests the choice
$$
R(z):=\frac{e^x-1}x,\qquad D(z):=-R'(z)=e^x-R(z),\qquad B:=R+\Lambda-(e-1).
$$
Then $B(0)=\Lambda$ and $B\ge1>\rho$. Using $K_0'=v(1-x)+bf+a\rho e^{\rho z}$ and $(1-x)R+D=1$ gives
$$
\begin{aligned}
K_0'B-B'-A
&=(1-v)D+v(1-x)(\Lambda-e+1)+b(Bf-\rho z)+a\rho e^{\rho z}(B-w)\\
&\ge (1-v)D+b(Rf-\rho z)+\rho e^{\rho z}\big[c-a(e-2)+a(R-1)\big].
\end{aligned}
$$

We first show $Rf\ge0.85z^2/(1+z)$. Use $R\ge1+x/2+x^2/6+x^3/24$ and $(1+z)f=z^2-1+(1+z)x$. In
$$
120e^{4z}\left[(z^2-1+(1+z)x)(1+x/2+x^2/6+x^3/24)-0.85z^2\right]
$$
the constant and linear terms vanish. For $l\ge2$ the coefficient of $z^l/l!$ is
$$
\sum_{j=0}^3\frac{120}{(j+1)!}
\left[(l(l-1)-(4-j)^2)(4-j)^{l-2}+(3-j)^l+l(3-j)^{l-1}\right]
-102l(l-1)4^{l-2}.
$$
For $2\le l\le10$ the values are $1,77,711,5235,35185,223249,1350883,7834679,43740765$. For $l\ge11$, $1-16/(l(l-1))>0.85$, so the first term for $j=0$ suffices and all others are nonnegative.

For $0<r\le0.675$ set $H_r(z):=e^{-rz}(z-0.85z^2/(r(1+z)))_+$. This is nondecreasing in $r$, since on its positive set
$$
\partial_r H_r(z)=\frac{z^2e^{-rz}}{1+z}
\left[\frac{0.85}{r^2}-1+\left(\frac{0.85}r-1\right)z\right]\ge0.
$$
Writing $\tau:=ue^{-\rho z}$ and using $0\le b\le v$, we obtain
\begin{equation}\label{eq.final_scalar}
\frac{K_0'B-B'-A}{\rho v e^{\rho z}}
\ge \frac{c-a(e-2)+a(R-1)-\tau D}{v}-H_\rho(z).
\end{equation}
For $\tau\ge0$, holding $\tau$ fixed while $x$ varies gives
$$
\frac{a(R-1)-\tau D}{x}
=\sum_{l\ge1}\frac{a-l\tau}{(l+1)!}x^{l-1}
\ge\min\{(a-\tau)/2,a(e-2)-\tau\}.
$$
Indeed, the derivative coefficients can change sign only once, from positive to negative. Dividing the derivative by the power at the first negative term makes each summand nonincreasing. The minimum is therefore at an endpoint. For $\tau\le0$ we simply have $a(R-1)-\tau D\ge ax/2$.

\paragraph{Three elementary upper bounds.}
The table gives $H_r(z)<A_0+B_0e^{-z}$ for all $z\ge0$. To verify a row, take the tangent to the convex function $E(z):=A_0e^{rz}+B_0e^{-(1-r)z}$ at $z_0$. The entries satisfy $p\le E(z_0)-z_0E'(z_0)$ and $d\le E'(z_0)$. Hence
$$
(1+z)(E(z)-z)+0.85z^2/r
\ge p+(p+d-1)z+(0.85/r-1+d)z^2>0 .
$$
The last column is a lower bound for $4p(0.85/r-1+d)-(1-p-d)^2$. All tangent bounds follow by using $\sum_{i=0}^{10}y^i/i!$ with error at most $3/11!$ for $|y|\le1$.
\begin{center}
\begin{tabular}{@{}rrrrrrr@{}}
\toprule
$r$&$A_0$&$B_0$&$z_0$&$p$&$d$&Lower bound\\
\midrule
$0.625$&$0.120$&$0.220$&$0.75$&$0.314$&$0.057$&$0.120$\\
$0.500$&$0.172$&$0$&$0.45$&$0.166$&$0.107$&$0.007$\\
$0.675$&$0.172$&$0.080$&$0.71$&$0.222$&$0.166$&$0.003$\\
\bottomrule
\end{tabular}
\end{center}

To apply the table put $A_v:=(c-a(e-2))/v$. From \eqref{eq.numeric_bounds},
$$
A_v>\frac{0.503\sqrt v-0.330}{v},
\qquad
\frac{d}{dv}\frac{0.503\sqrt v-0.330}{v}
=\frac{0.330-0.503\sqrt v/2}{v^2}>0.
$$
For $0.68<v\le1$ we have $A_v>0.120$, $\tau\le0$ and $\rho\le0.625$. The first term on the right of \eqref{eq.final_scalar} is at least $A_v+ax/(2v)>0.120+0.220x$, so the first row suffices.

For $v\ge1$ we have $A_v>0.172$ and $0\le\tau\le u$. By the endpoint bound the first term in \eqref{eq.final_scalar} is at least
$$
\min\left\{A_v+\frac{a-\tau}{2v}x,\ (1-x)A_v+x\frac{c-\tau}v\right\}.
$$
When $\rho\le0.5$, the second entry of the minimum is at least $\min\{A_v,(c-u)/v\}>0.172$ by \eqref{eq.numeric_bounds}. For $\tau\le a$ the first entry is at least $A_v$. For $\tau>a$, it is at least the second entry since $(a-\tau)/2-(a(e-2)-\tau)=a(5/2-e)+\tau/2>0$. Thus the second row applies.

Finally suppose $\rho>0.5$. Then $u<0.313$ and $(a-\tau)/(2v)>0.062$. For $z\ge0.35$ we have $\tau\le0.84u$ and
$$
\begin{aligned}
\frac{a-\tau}{2v}&>\frac{0.458-0.84\cdot0.313}{2\cdot1.161}>0.080,\\
\frac{c-\tau}v&\ge0.84\frac{c-u}v+0.16\frac cv
>0.84\frac{0.246}{1.161}+0.16\frac{0.503}{\sqrt{1.161}}>0.252.
\end{aligned}
$$
The third row now suffices. For $0\le z\le0.35$, $(c-\tau)/v>0.246/1.161>0.211$, so the lower bound is at least $0.172+0.039e^{-0.35}>0.199$. On this interval $H_{0.675}$ increases to a value below $0.187$. Indeed, for $h(z):=z-0.85z^2/(0.675(1+z))$ we have $h''<0$ and $h'(0.35)>0.675h(0.35)>0$, so $h'-0.675h>0$ throughout. This proves \eqref{eq.comparison_goal} in all cases. The contradiction proves Proposition~\ref{prop.scalar_equality}(ii) and completes the classification.\hfill$\square$

\subsection{Disjoint samples and the linear term}\label{sec.disjoint_samples}

We now work on the original vertex set. Both local arguments start with a few edges outside the proposed extremal family and try to complete them to a rainbow matching. Two issues arise when $k$ grows. The union of a few edges can meet almost every $k$-set, and even a small loss of density can isolate a vertex. We first give estimates that account for both effects.

For a function $f$ on $\binom Vr$, write $f[U]$ for its average on $\binom Ur$ whenever $U\subseteq V$ and $|U|\ge r$. Write $d_v(f)$ for its mean conditional on containing $v$, and $d_v(f,U)$ for the corresponding mean on $U$ when $v\in U$. For an indicator these are link densities. All norms on a slice use uniform probability.

\paragraph{Orthogonal decomposition.}
Here are the facts about harmonic analysis on the slice that we need, with a derivation for completeness. See also Filmus \cite{Filmus2016}. Identify subsets of $[m]$ with their indicator vectors and put $x_I:=\prod_{i\in I}x_i$. For degree $0\le d\le m/2$, call $P(x):=\sum_{|I|=d}c_Ix_I$ harmonic if $\sum_i\partial_iP=0$, or equivalently if
$$
\sum_{i\notin J}c_{J\cup\{i\}}=0\qquad (|J|=d-1).
$$
Iteration gives $\sum_{I\supseteq J}c_I=0$ for $|J|<d$. Also $P(x+u\mathbf{1})=P(x)$ for real $u$, so $P(\mathbf{1}-x)=(-1)^dP(x)$.

On the $r$-slice, let $X$ be uniform. The expectation $\mathbb{E}[X_I X_J]$ depends only on $|I|,|J|$ and $|I\cap J|$. For $|I|=d$ and $|J|\le d$, expand this dependence on the intersection size in the basis $\binom{|I\cap J|}{j}$. All terms with $j<d$ vanish after summing against $c_I$, since
$$
\sum_{|I|=d}c_I\binom{|I\cap J|}{j}
=\sum_{\substack{B\subseteq J\\|B|=j}}\sum_{I\supseteq B}c_I=0.
$$
Thus $P$ is orthogonal to lower degrees. When $|J|=d\le m/2$, the coefficient of the last term is the $d$th finite difference
$$
\begin{aligned}
\sum_{j=0}^d(-1)^{d-j}\binom dj\frac{(r)_{2d-j}}{(m)_{2d-j}}
&=\mathbb{P}\big([d]\subseteq X,\ X\cap\{d+1,\ldots,2d\}=\varnothing\big)\\
&=\frac{(r)_d(m-r)_d}{(m)_{2d}},
\end{aligned}
$$
by inclusion and exclusion. With $h_{m,r,d}:=(r)_d(m-r)_d/(m)_{2d}$ we get $\|P\|_2^2=h_{m,r,d}\sum_I c_I^2$.

These spaces span the slice. Indeed the orthogonal complement of the harmonic coefficient vectors in degree $d$ is spanned by the rows of the displayed coefficient constraints. Each row represents $\sum_{i\notin J}x_{J\cup\{i\}}=(r-d+1)x_J$ on the slice. Repeating this reduction suffices since point indicators have degree at most $\min(r,m-r)$, using either included or excluded coordinates. Write $f_d$ for the degree $d$ component and $W_d(f):=\|f_d\|_2^2$, with absent degrees set to zero. In particular, if $\beta:=\mathbb{E} f$ and $0<r<m$, then
\begin{equation}
\begin{aligned}
f_1(X)&=\frac{m-1}{m-r}\sum_{v\in X}(d_v(f)-\beta),\\
W_1(f)&=\frac{r(m-1)}{m(m-r)}\sum_v(d_v(f)-\beta)^2 .
\end{aligned}
\label{eq.link_projection}
\end{equation}
Indeed the coefficients sum to zero and the inner products with $X_v$ equal $(r/m)(d_v(f)-\beta)$ by the norm formula in degree one.

Let $(X_1,X_2)$ be a uniform disjoint pair of positive ranks $r_1,r_2$ with $r_1+r_2\le m$. Conditional on $X_1$, each monomial of degree $d$ on $X_2$ has expectation $(r_2)_d/(m-r_1)_d$ times the corresponding monomial on $\mathbf{1}-X_1$. Hence for harmonic $P$ of degree $d$,
$$
\mathbb{E}[P(X_2)\mid X_1]
=(-1)^d\frac{(r_2)_d}{(m-r_1)_d}P(X_1).
$$
Taking the ratio of norms gives the singular value
\begin{equation}
\sigma_d(r_1,r_2):=
\left(\frac{(r_1)_d(r_2)_d}{(m-r_1)_d(m-r_2)_d}\right)^{1/2}
\label{eq.disjoint_spectrum}
\end{equation}
on common degrees, and zero on other degrees. These values decrease with $d$ since $r_1\le m-r_2$ and $r_2\le m-r_1$. Replacing $X_2$ by its complement shows that averaging over uniform $k$-sets containing a given $j$-set multiplies the squared norm in degree $d$ by
\begin{equation}
\frac{(j)_d(m-k)_d}{(k)_d(m-j)_d}\le (j/k)^d
\label{eq.inclusion_spectrum}
\end{equation}
on the common degrees.

\paragraph{A bound for positive correlations.}
For $0\le f\le1$ with $\beta:=\mathbb{E} f>0$ on the $r$-slice, put $p:=r/m$, $x_v:=d_v(f)/\beta$ and $\chi(x):=x\log x-x+1$ for $x\ge0$, with $0\log0:=0$. We claim that
\begin{equation}
p\sum_v\chi(x_v)\le\log(1/\beta).
\label{eq.link_entropy}
\end{equation}
For nonnegative $z_v$, averaging two coordinates preserves their sum and increases their product. Thus, by repeatedly averaging the largest and smallest coordinates,
$$
\mathbb{E}\prod_{v\in X}z_v\le\left(\frac1m\sum_v z_v\right)^r .
$$
Write $\mathbb{E}_f$ for expectation under the density $f/\beta$. Since $\sum_v x_v=m$, Jensen's inequality gives
$$
\begin{aligned}
p\sum_v\chi(x_v)
&=p\sum_v x_v\log x_v
=\mathbb{E}_f\log\prod_{v\in X}x_v\\
&\le\log\mathbb{E}_f\prod_{v\in X}x_v
\le\log\left(\frac1\beta\mathbb{E}\prod_{v\in X}x_v\right)
\le\log(1/\beta).
\end{aligned}
$$
Coordinates with $x_v=0$ are absent almost surely under this density.

For $x,y\ge0$ we have $-(x-1)(y-1)\le\chi(x)+\chi(y)$. It suffices to take $x\ge1$ and $y=1-u$ with $0\le u\le1$. The difference between the right and left sides is minimised at $x=e^u$, where it equals $1+2u+(1-u)\log(1-u)-e^u$. This vanishes at zero and its derivative $1-\log(1-u)-e^u$ is nonnegative by comparing power series.

Now take functions $f,g$ with values in $[0,1]$ on the two slices, of positive means $\beta,\gamma$, respectively. Set $\pi_j:=r_j/m$ for $j=1,2$, and $x_v:=d_v(f)/\beta$, $y_v:=d_v(g)/\gamma$. The covariance of the two inclusion indicators at the same coordinate is $-\pi_1\pi_2$, and at distinct coordinates it is $\pi_1\pi_2/(m-1)$. Thus \eqref{eq.link_projection} and \eqref{eq.link_entropy} give
$$
\begin{aligned}
\mathbb{E}[f_1(X_1)g_1(X_2)]
&=-\frac{m(m-1)\beta\gamma \pi_1\pi_2}{(m-r_1)(m-r_2)}
  \sum_v(x_v-1)(y_v-1)\\
&\le\frac{m(m-1)\beta\gamma}{(m-r_1)(m-r_2)}
  \left(\pi_2\log\frac1\beta+\pi_1\log\frac1\gamma\right).
\end{aligned}
$$
By \eqref{eq.disjoint_spectrum} and Cauchy--Schwarz the absolute contribution of degrees at least two is at most $\sigma_2(r_1,r_2)\sqrt{\beta\gamma}$. In particular for $\pi_1,\pi_2\le1/4$,
\begin{equation}
\mathbb{E}[f(X_1)g(X_2)]
\le\beta\gamma\left(1+2\pi_2\log\frac1\beta+2\pi_1\log\frac1\gamma\right)
  +\sigma_2(r_1,r_2)\sqrt{\beta\gamma}.
\label{eq.disjoint_entropy}
\end{equation}

A second consequence of \eqref{eq.link_entropy} is useful for sparse families. Return to a single $r$-slice and set $p:=r/m$. If $p\le1/4$, $\max_v d_v(f)\le\delta\le e^{-2}$ and $0<\beta\le\delta^2$, then
\begin{equation}
W_1(f)\le6\delta\beta.
\label{eq.small_links}
\end{equation}
Indeed put $R:=\delta/\beta$. For $0\le x\le R$,
$$
\frac{\chi(x)}{(x-1)^2}=\int_0^1\frac{1-u}{1+u(x-1)}\,du
\ge\frac{\chi(R)}{(R-1)^2}
\ge\frac{\log R-1}{R}\ge\frac{\log(1/\beta)}{4R},
$$
with the quotient at one interpreted by continuity. Since $x_v\le R$, this yields
$$
W_1(f)=\frac{m-1}{m-r}\,p\beta^2\sum_v(x_v-1)^2
\le\frac43\cdot4R\beta^2\le6\delta\beta .
$$

\subsection{Random restrictions}

The partial rainbow matchings we construct may occur with exponentially small probability. We will control the unused vertices in the original probability space with an even smaller probability of error.

\begin{lemma}[Moments after deletion]\label{lem.restriction_moment}
Let $f$ be a real function on $\binom{[m]}r$, let $U$ be a uniform $(m-\ell)$-set, and suppose $0<p:=r/m\le1/4$ and $0<\theta:=\ell/m\le1/4$. For some absolute $L$ and every $Q\ge2$,
\begin{equation}
\|f[U]-\mathbb{E} f\|_Q^2\le\sum_{d\ge1}z^d W_d(f),
\qquad z:=\frac{LQp}{\log(1/\theta)}.
\label{eq.restriction_moment}
\end{equation}
In particular the right side is at most $z\operatorname{Var}(f)$ if $z\le1$. Under the hypotheses of \eqref{eq.small_links} it is then at most $\beta(6\delta z+z^2)$.
\end{lemma}

\begin{proof}
We first show that for an absolute $L_1$,
\begin{equation}
\|f\|_Q^2\le\sum_{d\ge0}
\left(\frac{L_1Q}{p\log(1/p)}\right)^d W_d(f).
\label{eq.slice_moment}
\end{equation}
We first work on the product space using the usual tensorisation argument for Boolean functions~\cite{ODonnell2014}. Start with a Bernoulli variable $B$ of mean $p$ and put $\xi:=(B-p)/\sqrt{p(1-p)}$ and $u:=\log(1/p)$. Since $|\xi|\le1/\sqrt p$, for $|a|\le\sqrt p\,u/2$ Taylor's formula gives
$$
\log\mathbb{E} e^{a\xi}\le\tfrac12 a^2 e^{|a|/\sqrt p}
\le a^2/(2\sqrt p)\le2a^2/(pu).
$$
For larger $|a|$ use $|a|/\sqrt p\le2a^2/(pu)$. Also $\|\xi\|_Q^2\le p^{2/Q-1}\le Q/(pu)$ by $\mathbb{E}\xi^2=1$ and the bound on $|\xi|$. If $w:=Qb^2/(pu)\le1$, then $|1+x|^Q\le e^{Qx}+|x|^Q$ gives
$$
\|1+b\xi\|_Q^2\le(\mathbb{E} e^{Qb\xi})^{2/Q}+b^2\|\xi\|_Q^2
\le e^{4w}+w\le1+e^4w .
$$
For $w>1$ use $(1+\sqrt w)^2\le4w$. By homogeneity and the triangle inequality in $L^{Q/2}$, for functions $g_0,g_1$ of the remaining independent coordinates,
$$
\|g_0+\xi g_1\|_Q^2
\le\big\||g_0|^2+e^4Q|g_1|^2/(pu)\big\|_{Q/2}
\le\|g_0\|_Q^2+\frac{e^4Q}{pu}\|g_1\|_Q^2 .
$$
Iteration weights the squared norm in degree $d$ on the product space by $(e^4Q/(pu))^d$. A homogeneous harmonic polynomial is still homogeneous after centring the coordinates, by translation invariance.

To compare the product measure with the uniform measure on the slice we use a random increasing chain, as in Filmus and Mossel~\cite{Filmus2019}. Let $X_j$ be the set of the first $j$ elements of a uniform random permutation of $[m]$ and take $Y\sim\operatorname{Bin}(m,p)$ independently. Then $X_Y$ has independent Bernoulli coordinates. Consider the operator $g\mapsto\mathbb{E}[g(X_Y)\mid X_r]$. On harmonic polynomials of degree $d\le r$, the multiplier is
$$
\lambda_d:=\mathbb{E}\left[
\frac{(Y)_d}{(r)_d}\mathbf{1}_{\{Y\le r\}}
+\frac{(m-Y)_d}{(m-r)_d}\mathbf{1}_{\{Y>r\}}\right].
$$
The first term follows by taking a uniform subset of $X_r$. The second follows by taking a uniform subset of its complement.

We have $\lambda_0=1$ and $\lambda_d\ge e^{-12d}$ for $d\ge1$. Indeed, if $r\ge8$ and $d\le r/4$, then $\mathbb{P}(r/2\le Y\le2r)\ge1-4/r\ge1/2$ by Chebyshev's inequality. Each factor in the relevant quotient is then at least $1/4$. Otherwise $r\le8d$, so
$$
\lambda_d\ge\mathbb{P}(Y=r)
=\binom mr p^r(1-p)^{m-r}\ge(1-p)^{m-r}\ge e^{-r},
$$
using $\binom mr\ge(m/r)^r$ and $\log(1-p)\ge-p/(1-p)$.

The ratio of the slice and product squared norms of a nonzero harmonic polynomial of degree $d$ is
$$
\frac{h_{m,r,d}}{[p(1-p)]^d}
=\frac{(r)_d}{r^d}\frac{(m-r)_d}{(m-r)^d}\frac{m^{2d}}{(m)_{2d}}
\ge (2/(3e))^d ,
$$
since $(r)_d/r^d\ge d!/d^d\ge e^{-d}$ for $d\ge1$ and $m-r\ge3r$. Extend each $f_d$ by its harmonic polynomial. Taking $g:=\sum_d f_d/\lambda_d$ and using conditional Jensen gives
$$
\begin{aligned}
\|f\|_Q^2
&=\|\mathbb{E}[g(X_Y)\mid X_r]\|_Q^2
\le\|g(X_Y)\|_Q^2\\
&\le\sum_d\left(\frac{e^4Q}{pu}\right)^d
 \lambda_d^{-2}\|f_d(X_Y)\|_2^2
\le\sum_d\left(\frac{3e^{29}Q}{2pu}\right)^d W_d(f).
\end{aligned}
$$
This proves \eqref{eq.slice_moment}. Apply it on the $\ell$-slice to the centred mean after deleting the sampled set. By \eqref{eq.disjoint_spectrum} the factor multiplying $W_d(f)$ for $d\ge1$ is at most
$$
\left(\frac{L_1Q}{\theta\log(1/\theta)}\right)^d
\frac{(r)_d(\ell)_d}{(m-r)_d(m-\ell)_d}
\le\left(\frac{2L_1Qp}{\log(1/\theta)}\right)^d .
$$
This gives \eqref{eq.restriction_moment}. The last two estimates follow by summing the degrees and applying \eqref{eq.small_links}.
\end{proof}

\begin{lemma}[Variation of the links]\label{lem.link_variation}
Suppose $f:\binom{[m]}k\to[0,1]$, $U$ is obtained by deleting $\ell=o(m)$ uniformly chosen vertices, $k\ge2$, $Q\ge2$ and $Qk/m=o(1)$. For $v\in U$, put $\Delta_v:=d_v(f,U)-d_v(f)$ and let $\bar\Delta$ be the average of these differences over $U$. Then
$$
\left\|\sum_{v\in U}(\Delta_v-\bar\Delta)^2\right\|_{Q/2}
=O\big(Q\operatorname{Var}(f)\big).
$$
\end{lemma}

\begin{proof}
For $v\ne w$ and $A\in\binom{[m]\setminus\{v,w\}}{k-1}$, put $g_{vw}(A):=f(A\cup\{v\})-f(A\cup\{w\})$. For $d\ge1$, if $f_d$ has harmonic coefficients $c_I$, the corresponding difference has degree $d-1$ and coefficients $c_{J\cup\{v\}}-c_{J\cup\{w\}}$. They satisfy the harmonic constraints since the terms containing both $v$ and $w$ cancel. For each $J$ of size $d-1$, the coefficients $c_{J\cup\{v\}}$ sum to zero over $v\notin J$. Hence
$$
\begin{aligned}
\sum_{v<w}W_{d-1}(g_{vw})
&=h_{m-2,k-1,d-1}\sum_{|J|=d-1}(m-d+1)\sum_{v\notin J}c_{J\cup\{v\}}^2\\
&=\frac{m(m-1)}{k(m-k)}d(m-d+1)W_d(f).
\end{aligned}
$$

Conditional on $v,w\in U$, the deletion is uniform on the remaining $m-2$ vertices. Write $G_{vw}:=g_{vw}[U\setminus\{v,w\}]$ and $\bar g_{vw}:=\mathbb{E} g_{vw}$. For $\ell>0$, apply \eqref{eq.restriction_moment} with $z=O(Qk/m)=o(1)$ to obtain
$$
\begin{aligned}
\frac1m\sum_{v<w}\|G_{vw}-\bar g_{vw}\|_{Q\mid v,w\in U}^2
&\le\frac1m\sum_{d\ge2}z^{d-1}\sum_{v<w}W_{d-1}(g_{vw})\\
&=O\left(\frac mk\sum_{d\ge2}d z^{d-1}W_d(f)\right)
=O\big(Q\operatorname{Var}(f)\big).
\end{aligned}
$$
The same identity for $d=1$ gives $m^{-1}\sum_{v<w}\bar g_{vw}^2=O((m/k)W_1(f))$. Terms containing both vertices cancel in the link difference, so
$$
\Delta_v-\Delta_w=\frac{|U|-k}{|U|-1}G_{vw}-\frac{m-k}{m-1}\bar g_{vw}.
$$
The coefficients differ by $O(k/m)$. Thus the last two bounds give the result by the triangle inequality in $L^{Q/2}$ applied to
$$
\sum_{v\in U}(\Delta_v-\bar\Delta)^2
=\frac1{|U|}\sum_{v<w}\mathbf{1}_{\{v,w\in U\}}(\Delta_v-\Delta_w)^2 .
$$
For $\ell=0$ the left side is zero.
\end{proof}

For related concentration inequalities, see Frankl, Kiselev and Kupavskii~\cite{Frankl2023} for densities under random restrictions and Frankl and Kupavskii~\cite{Frankl2022} for the number of members of a family in a random matching.

\begin{lemma}[Densities and block frequencies]\label{lem.block_frequency}
Let $f:\binom{[m]}r\to[0,1]$, and delete vertices in a uniform random order until $u_0\ge2r$ remain. Write $V_u$ for the set of $u$ remaining vertices. For fixed $\xi>0$ there is a constant $c_\xi>0$ such that
$$
\mathbb{P}\left(\max_{u_0\le u\le m}|f[V_u]-\mathbb{E} f|>\xi\right)
\le2\exp(-c_\xi u_0/r).
$$
Let $l\to\infty$ with $lr\le m/2$ and choose an ordered $l$-tuple of pairwise disjoint $r$-sets uniformly at random. The probability that the average of $f$ over the $l$ sets differs from $\mathbb{E} f$ by more than $\xi$ is at most $\exp(-c_\xi l)$, after decreasing $c_\xi$ if necessary.
\end{lemma}

\begin{proof}
Deleting a uniform $v\in V_u$ gives a martingale difference
$$
f[V_{u-1}]-f[V_u]=\frac{r}{u-r}\big(f[V_u]-d_v(f,V_u)\big).
$$
Its absolute value is at most $2r/u_0$. By \eqref{eq.link_projection}, the sum of the conditional variances is at most
$$
\sum_{u>u_0}\left(\frac r{u-r}\right)^2\frac{u-r}{r(u-1)}
=\sum_{u>u_0}\frac r{(u-r)(u-1)}\le\frac{2r}{u_0}.
$$
Applying Freedman's inequality~\cite{Freedman1975} to both signs of the martingale gives the first bound.

Reveal the disjoint blocks in order. The conditional means are the current remaining densities and thus stay within $\xi/2$ of $\mathbb{E} f$ except with probability at most $2\exp(-c_{\xi/2}l)$. The differences from these conditional means are bounded by one, so another application of Freedman's inequality bounds the probability that their sum exceeds $l\xi/2$ in absolute value by $2e^{-l\xi^2/16}$ for $0<\xi\le1$.
\end{proof}

\subsection{Completing a rainbow matching in a dense system}

\begin{lemma}[Dense completion]\label{lem.dense_completion}
Let $k,l\to\infty$ and let $\mathcal{A}_1,\ldots,\mathcal{A}_l$ be families of $k$-sets on $m\ge kl$ vertices. Suppose that each density is at least a fixed $\gamma>0$ and the average density is $1-o(1)$. A rainbow matching exists if, for some fixed $\eta>0$, either
\begin{enumerate}[label=(\roman*)]
\item at every vertex the average link density is at least $\eta$, or
\item $m-kl\ge\eta l$.
\end{enumerate}
\end{lemma}

\begin{proof}
We first prove (i) for $m=kl$ and take $0<\gamma,\eta\le1$. Call a $k$-set good if it belongs to at least $(1-\gamma/4)l$ colours. The remaining sets form a family $\mathcal{D}$ of density $o(1)$. By Markov's inequality, a uniform random partition has $o(l)$ bad blocks with probability $1-o(1)$. To repair one, we split it into two parts and exchange one part with a segment of a fresh block. We need a bound ensuring that even a recursive repair uses only $o(l)$ fresh blocks.

\paragraph{Short subsets.}
On any ground set of size $m$ with $m/k\to\infty$, let $\mathcal{D}$ have density $\beta=o(1)$ and put
$$
b(A):=\mathbb{P}(E\in\mathcal{D}\mid A\subseteq E)
$$
for a uniform $k$-set $E$. If $a>0$ is fixed and $\max_v b(\{v\})\le a/100$, then for a uniform $j$-set $A$, $1\le j\le k$,
\begin{equation}
\mathbb{P}(b(A)>a)=O_a\big(\beta(j/k)^2\big).
\label{eq.short_subsets}
\end{equation}
Indeed, by \eqref{eq.inclusion_spectrum} the part of $b(A)$ in degrees at least two has squared norm at most $\beta(j/k)^2$. By \eqref{eq.link_projection} its linear part is $\sum_{v\in A}c_v$ where, with $B:=a/20$,
$$
c_v:=\frac{m-1}{m-j}(b(\{v\})-\beta),\qquad
\sum_v c_v=0,\qquad |c_v|\le B .
$$
In particular $V:=(j/m)\sum_v c_v^2\le2\beta j/k$, by the degree one bound in \eqref{eq.inclusion_spectrum}. Applying the product bound used in \eqref{eq.link_entropy} to $e^{\lambda c_v}$ gives, for $\lambda\ge0$,
$$
\begin{aligned}
\log\mathbb{E}\exp\left(\lambda\sum_{v\in A}c_v\right)
&\le\frac jm\sum_v(e^{\lambda c_v}-1-\lambda c_v)\\
&\le\frac{V}{B^2}(e^{\lambda B}-1-\lambda B),
\end{aligned}
$$
by expanding the exponential. If $V>0$, take $\lambda:=B^{-1}\log(1+aB/(3V))$. Then
$$
\mathbb{P}\left(\sum_{v\in A}c_v>a/3\right)
\le e^{a/(3B)}(1+aB/(3V))^{-a/(3B)}=O_a(V^2).
$$
The probability vanishes for $V=0$. Since $\beta<a/3$ eventually, Chebyshev's inequality for the higher degrees proves \eqref{eq.short_subsets}.

\paragraph{Separating exceptional vertices.}
Choose $0<\varepsilon_0<\eta/100$ and define
$$
\varepsilon_{d+1}:=\varepsilon_d-\min\{\varepsilon_d/5,10\cdot2^{-d/2}\},
\qquad \varepsilon_\infty:=\inf_d\varepsilon_d .
$$
We have $\varepsilon_\infty>0$ since $\varepsilon_d\ge(4/5)^d\varepsilon_0$ whereas the total decrease after depth $d$ is $O(2^{-d/2})$. Returning to $m=kl$, put
$$
P:=\{v:b(\{v\})>\varepsilon_\infty/400\},\qquad h:=|P|,\qquad V:=[m]\setminus P .
$$
For the bad family of density $\beta$, \eqref{eq.link_projection} gives
$$
h(\varepsilon_\infty/800)^2
\le\sum_v(b(\{v\})-\beta)^2
=\frac{m(m-k)}{k(m-1)}W_1(\mathbf{1}_{\mathcal{D}})
\le l\beta=o(l).
$$

Recompute $b$ and $\beta$ on $V$. We still have $\beta=o(1)$, $\max_{v\in V}b(\{v\})\le\varepsilon_\infty/100$ and colour densities at least $\gamma-o(1)$, since a uniform set hits $P$ with probability at most $kh/m=o(1)$, or at most $(k-1)h/(m-1)$ given a retained vertex. For $v\in P$, a uniform $(k-1)$-set from $V$ together with $v$ belongs to at least $\eta l/2$ colours with probability at least $\eta/3$. Indeed the expected fraction of available colours is at least $\eta-o(1)$.

Permute $V$ uniformly into $l-h$ full blocks of size $k$ and $h$ short blocks of size $k-1$. Recursively bisect the positions of each block as evenly as possible down to singletons. A node $A$ at depth $d$, starting at depth zero, passes if $b(A)\le\varepsilon_d$. Every singleton passes. There are at most $l2^d$ nodes at depth $d$, each of size at most $2k/2^d$. By \eqref{eq.short_subsets} with $a=\varepsilon_\infty$, the expected number of failures at depth $d$ is $O_{\varepsilon_\infty}(l\beta\,2^{-d})$. Thus with probability $1-o(1)$ there are $o(l)$ failures in total and none at depth at least $D:=\lceil3\log_2 l\rceil$. In particular the bound is independent of the height of the full trees.

\paragraph{The exchange.}
Starting at a failing root, descend only through failing nodes and repair them from the bottom up. Suppose that the two children $A,B$ of a failing node at depth $d$ now pass at depth $d+1$. From an untouched full block take its first $|B|$ vertices $T$ and denote the rest by $U$. We want the exchange
$$
(A\cup B,\ T\cup U)\longmapsto(A\cup T,\ B\cup U)
$$
to give $b(A\cup T)\le\varepsilon_d$ and $B\cup U\notin\mathcal{D}$.

For fixed $A$ and uniform $T$ in $V\setminus A$, we have $\mathbb{E} b(A\cup T)=b(A)\le\varepsilon_{d+1}$. If $\varepsilon_{d+1}=4\varepsilon_d/5$, the first test succeeds with probability at least $1/5$ by Markov's inequality. Otherwise apply \eqref{eq.inclusion_spectrum} on $V\setminus A$ to the indicator of the bad completions of $A$. Its nonconstant degrees give
$$
\operatorname{Var}(b(A\cup T))
\le\frac{|B|}{k-|A|}\operatorname{Var}(\mathbf{1}_{\mathcal{D}}(E)\mid A\subseteq E)
\le6\cdot2^{-d},
$$
since $|A|\le\lceil k/2\rceil$ and $|B|\le2k/2^d$. The threshold gap is $10\cdot2^{-d/2}$, so Chebyshev's inequality bounds failure by $6/100$. For fixed $B$ and uniform $U$ in $V\setminus B$ the second test fails with probability $b(B)\le\varepsilon_0$.

\paragraph{Simultaneous availability.}
Use the first $l_0:=\lfloor l/4\rfloor$ full blocks as candidates for exchanges. For the first test condition only on the positions and values of $A$ in the original permutation, excluding candidates meeting those positions. Their remaining initial segments of length $|B|$ form a uniform disjoint sample in $V\setminus A$. For the second test condition only on $B$ and use the final segments in $V\setminus B$. In each case Lemma~\ref{lem.block_frequency} bounds the probability of a frequency error greater than $\eta/100$ by $\exp(-c_\eta l)$ for a constant $c_\eta>0$.

To allow adaptive choices, list the possible position sets before revealing any values. Only original nodes down to depth $D+1$ are needed. Each repaired node consists of its left child, possibly repaired, followed by an initial segment of an original candidate. Following the left children shows that at most $D+2$ segments suffice. A segment is an original node or a candidate prefix of a length occurring at some depth up to $D+1$. At each depth there are at most two lengths, so each segment has $l^{O(1)}$ possibilities. Each position set meets $O(\log l)$ original blocks and there are at most
$$
(l^{O(1)})^{D+2}=\exp(O(\log^2 l))
$$
such sets. For each fixed position set, conditioning on its values leaves a uniform permutation on the other positions. Integrating the conditional bound and taking a union bound over the sets and lengths gives the required frequencies simultaneously with probability $1-o(1)$.

We also impose three conditions, with the same probability estimate. For every $v\in P$, replacing the first point of a candidate by $v$ gives a block with at least $\eta l/2$ available colours for a fraction at least $\eta/3-\eta/100$ of the candidates. For every short block $A$ that can pass the test at depth zero, the fraction of candidates whose first point $x$ gives $A\cup\{x\}\in\mathcal{D}$ is at most $\varepsilon_0+\eta/100$, after excluding blocks meeting its positions. Both follow by the same frequency argument. Finally each colour occurs in at least $3\gamma l/4$ original full blocks. For this, split the full blocks into four nearly equal groups, apply Lemma~\ref{lem.block_frequency} in each, and sum the error probabilities over all colours.

\paragraph{Finishing the partition.}
Fix a permutation with all these properties. Exclude from the candidate pool all initially failing full blocks and all candidates already used. At most $o(l)$ candidates are lost this way, since each repair uses one candidate. The number available for both tests at each step is at least
$$
l_0(1/5-\eta/100)-l_0(\varepsilon_0+\eta/100)-O(\log l)-o(l)>0 .
$$
Each exchange produces one good full block and a passing node for the next step. A full block that passes the test at depth zero is good, since its conditional probability of being bad is either zero or one.

Pair the $h$ short blocks, all of which now pass the test at depth zero, arbitrarily with the vertices of $P$. For each pair $(A,v)$ use a fresh candidate $\{x\}\cup U$ with first vertex $x$, producing $A\cup\{x\}$ and $U\cup\{v\}$. The two extra frequency bounds and $\varepsilon_0<\eta/100$ allow us to make the former good and the latter available to at least $\eta l/2$ colours. All vertices are now partitioned and only $o(l)$ original full blocks have changed.

Assign distinct colours greedily to the $h=o(l)$ blocks containing vertices of $P$. Each remaining colour has at least $\gamma l/2$ available blocks and each remaining block lacks at most $\gamma l/4$ colours. Any nonempty set of at most $\gamma l/2$ colours has at least its size in neighbours, and every larger set meets the neighbourhood of every block. Hall's theorem gives a rainbow matching.

\paragraph{Extra vertices.}
If $m-kl=o(l)$ in (i), delete the excess arbitrarily. Every colour density and every retained average link density changes by $o(1)$ by the same hitting probability estimate as above. For (ii) first restrict uniformly to $kl+\lfloor\min(\eta,\gamma/16)l\rfloor$ vertices. Lemma~\ref{lem.block_frequency} and a union bound preserve all densities above $\gamma/2$ with probability $1-o(1)$. The average missing density remains $o(1)$ with probability $1-o(1)$ by Markov's inequality. On this set apply \eqref{eq.link_projection} to the average missing indicator. Only $o(l)$ vertices have conditional missing density above $\gamma/100$. Delete these and then arbitrary vertices down to $kl$. The probability of meeting a deleted vertex, also conditional on containing a specified retained vertex, is at most $\gamma/8$. Thus all colour densities and all average link densities have positive lower bounds, and the average missing density remains $o(1)$ since the conditioning event has probability bounded away from zero. This reduces (ii) to the perfect case. For arbitrary excess in (i), pass to a subsequence where either the excess is $o(l)$ or (ii) applies.
\end{proof}

\subsection{Finding a partial rainbow matching in a sparse system}

We next construct the partial rainbow matching that we will extend using Lemma~\ref{lem.dense_completion}. It matters how likely a successful choice is under uniform sampling, since we also need to preserve densities on the unused vertices.

Let $\mathcal{B}_i\subseteq\binom Vk$ for $i\in[t]$, where $m:=|V|$ and $T:=m/k\ge t/2$. Define
$$
\beta_i:=\frac{|\mathcal{B}_i|}{\binom mk},\qquad
A:=\frac Tt\sum_i\beta_i .
$$
Thus $A$ is the expected number of hits for $T$ uniform blocks with uniformly chosen colours when $T$ is integral. Suppose $\inf A>0$ and $A=o(t)$. First set aside the densest colours, then the vertices with the largest remaining links. More precisely put
$$
\begin{aligned}
\delta&:=(A/t)^{1/8},\qquad
I:=\{i:\beta_i>\delta t/T\},\qquad J:=[t]\setminus I,\qquad h:=|I|,\\
f&:=\frac1{|J|}\sum_{i\in J}\mathbf{1}_{\mathcal{B}_i},\qquad
a:=T\mathbb{E} f,\qquad P:=\{v:d_v(f)\ge\delta\},\qquad b:=|P|,\\
V_0&:=V\setminus P,\qquad a_0:=Tf[V_0],\qquad q_0:=h+b .
\end{aligned}
$$
For $q\ge q_0$ such that $qk-b\le|V_0|$, choose an ordered $q$-tuple of pairwise disjoint blocks in $V_0$ uniformly at random, with the first $b$ of size $k-1$ and the remaining $q-b$ of size $k$. Call the sample successful if, by adjoining distinct vertices of $P$ to the first $b$ blocks, one can obtain a partial rainbow matching in the $\mathcal{B}_i$ with the following assignments. The extended blocks use colours from $J$, the next $h$ blocks use all of $I$, and the last $q-q_0$ use colours from $J$. The order of assignment within each group is free.

\begin{lemma}[Partial rainbow matchings in sparse systems]\label{lem.sparse_partial}
With the notation above, $q_0=o(\delta t)$, $a\le(1+o(1))A$ and
\begin{equation}
a_0\le(1+o(1))a,\qquad a\le a_0+\sum_{v\in P}d_v(f).
\label{eq.sparse_account}
\end{equation}
For $q=q_0$ the probability of success is at least $\exp(-Lq\log(eT/q))$ for an absolute $L$, with probability one for $q=0$. If $q_0=O(A)$ and $a_0\ge cA$ for a fixed $c>0$, the same bound holds for $q=q_0+\lceil2A\rceil$, with $L$ allowed to depend on $c$ and the bound on $q_0/A$.
\end{lemma}

\begin{proof}
By counting, $h\le A/\delta=o(t)$ and $a\le tA/(t-h)=(1+o(1))A$. We have $a/T=o(\delta)$, so by \eqref{eq.link_projection},
$$
\frac{b\delta^2}{4}
\le\sum_{v\in V}(d_v(f)-a/T)^2
\le T\operatorname{Var}(f)\le a .
$$
Thus $q_0/(\delta t)=O(A/(\delta^3t))=o(1)$. A uniform $k$-set misses $P$ with probability at least $1-b/T=1-o(1)$, giving the first part of \eqref{eq.sparse_account}. Counting the sets that meet $P$ once for each vertex of $P$ they contain gives the second.

\paragraph{Covering the specified colours and vertices.}
For each $v\in P$, at least $\delta |J|/2$ colours in $J$ have link density at least $\delta/2$ at $v$. Choose distinct such colours greedily, since $b=o(\delta t)$. Avoiding all other vertices of $P$ costs $O(b/T)=o(\delta t/T)=o(\delta)$ in density. The chosen links on $V_0$ therefore have density at least $\delta/3$, and each colour of $I$ has density at least $\delta t/(2T)$ there.

Put $l:=\lfloor T/4\rfloor$. Choose an ordered tuple of pairwise disjoint blocks in $V_0$ uniformly at random, with $l$ blocks of size $k-1$ followed by $l$ of size $k$. For a specified family of density $\mu$, let $G$ count the sampled blocks of the appropriate size that belong to this family. By \eqref{eq.disjoint_spectrum}, each pair of hit indicators has covariance at most $O(\mu/T)$. Consequently
$$
\mathbb{E} G=l\mu,\qquad
\operatorname{Var}(G)\le l\mu+O(l^2\mu/T)=O(l\mu),\qquad
\mathbb{P}(G<l\mu/2)=O(1/(\delta t)).
$$
With probability $1-o(1)$ every specified family has more than $q_0$ available blocks, so we can choose distinct representatives greedily. If $\mu_0$ is the success probability for $q_0$ blocks, exchangeability now gives
$$
\binom lb\binom lh\,\mu_0\ge1-o(1).
$$
Indeed we need only choose the two subcollections of blocks, since their assignments are free. For $q_0>0$ this gives $-\log\mu_0=O(q_0\log(eT/q_0))$ by $\binom lj\le(el/j)^j$ and concavity. For $q_0=0$ take $\mu_0=1$.

\paragraph{Adding further blocks.}
Assume $q_0=O(A)$ and $a_0\ge cA$. Let $\mu_u$ denote the success probability for $q_0+u$ blocks, $0\le u\le\lceil2A\rceil$. Fix one assignment for each successful sample. Before conditioning on success, the unused set $U$ in $V_0$ is obtained by uniformly deleting $b(k-1)+(h+u)k$ vertices, a proportion $\theta=O(A/T)$. Let $\beta_i(U)$ denote the density of $\mathcal{B}_i$ in $U$ and put $\beta_0:=a_0/T$. On $V_0$, all links of $f$ have density at most $2\delta$ since conditioning on avoiding $P$ reduces the denominator by a factor $1-o(1)$, and $\beta_0=O(A/T)\le(2\delta)^2$. Also $\beta_i(V_0)\le2\delta t/T$ for $i\in J$.

Take $Q:=\lceil L_0 A\log(eT/A)\rceil$ with $L_0$ a sufficiently large fixed constant. For $\theta>0$ the factor $z$ in \eqref{eq.restriction_moment} is
$$
z=\frac{LQk}{|V_0|\log(1/\theta)}=O_{L_0}(A/T)=o(1).
$$
Here the logarithm permits $T/t$ to be unbounded. By Lemma~\ref{lem.restriction_moment},
$$
\begin{aligned}
\frac{\|f[U]-\beta_0\|_Q^2}{\beta_0^2}
&\le\frac{12\delta z+z^2}{\beta_0}=O_{c,L_0}(\delta+A/T)=o(1),\\
\frac{\|\beta_i(U)-\beta_i(V_0)\|_Q^2}{(t/T)^2}
&\le\frac{z\,\beta_i(V_0)}{(t/T)^2}
\le\frac{2z\delta T}t=o(1)\qquad(i\in J).
\end{aligned}
$$
Both deviations are zero for $\theta=0$. Hence, for any fixed $\xi>0$, Markov's inequality gives
$$
f[U]\ge\beta_0/2,\qquad
\max_{i\in J}\beta_i(U)\le(2\delta+\xi)t/T
$$
except with probability at most $(t+1)e^{-3Q}$.

On a successful sample satisfying both bounds, the proportion of next blocks admitting some unused colour is at least
$$
\frac1{|J|}\sum_{\substack{i\in J\\ i\ \mathrm{unused}}}\beta_i(U)
\ge\frac{\beta_0}2-\frac{b+u}{t-h}(2\delta+\xi)\frac tT
\ge\frac{\beta_0}4 ,
$$
by taking $\xi$ small enough, since $b+u=O(A)$ and $\beta_0\ge cA/T$. Uniformly in $u$,
$$
-\log\big(\mu_0(\beta_0/8)^u\big)=O(A\log(eT/A)),\qquad
\log t=O(A\log(eT/A)),
$$
using $\inf A>0$, $A=o(t)$ and $T\ge t/2$. We can therefore fix $L_0$ so that $(t+1)e^{-3Q}\le\mu_0(\beta_0/8)^u/2$. Induction gives
$$
\mu_{u+1}\ge\frac{\beta_0}4\big(\mu_u-(t+1)e^{-3Q}\big)
\ge\frac{\beta_0}8\mu_u\ge\mu_0(\beta_0/8)^{u+1}
$$
for $u<\lceil2A\rceil$. This proves the asserted bound since $q_0+\lceil2A\rceil\asymp A$.
\end{proof}

\subsection{The local argument for a union of stars}

We return to cross-dependent systems with $|\mathcal{F}_i|=m_0$ for every $i$ and $m_0/M\to1$. We use the distances $d_{\mathrm S},d_{\mathrm C}$ and the relative deficit $\epsilon$ defined earlier.

\begin{proposition}\label{prop.local_star}
If $S/M\to1$ and $(n-N)/t\ge a_*-o(1)$, then $0<d_{\mathrm S}\to0$ and $\epsilon=o(d_{\mathrm S})$ cannot hold simultaneously.
\end{proposition}

\begin{proof}
Suppose otherwise. Choose $H$ of size $s$ minimising the total number of edges avoiding it. Write $V:=[n]\setminus H$, $m:=|V|$ and $T:=m/k\ge(1-o(1))t$. Take $\mathcal{B}_i:=\mathcal{F}_i[V]$ with densities $\beta_i$ and parameter $A$ as above. By \eqref{eq.star_scale},
$$
S\asymp t\binom m{k-1}
=\frac{t}{T-1+1/k}\binom mk .
$$
Thus $M\sim S\asymp(t/T)\binom mk$ and
$$
0<A=\frac{TM}{\binom mk}d_{\mathrm S}\asymp t d_{\mathrm S}=o(t),\qquad
e_{\mathrm S}:=\frac{(S-m_0)_+}{\binom m{k-1}}=O(t\epsilon)=o(A).
$$
For $v\in H$ let $\ell_{i,v}$ be the probability that a uniform $(k-1)$-set from $V$ together with $v$ belongs to $\mathcal{F}_i$. Counting missing edges meeting exactly one centre gives
\begin{equation}
\Gamma_i:=\sum_{v\in H}(1-\ell_{i,v})
\le\frac{S-m_0+|\mathcal{B}_i|}{\binom m{k-1}}
\le e_{\mathrm S}+T\beta_i .
\label{eq.missing_centres}
\end{equation}

\paragraph{When $A$ tends to zero.}
Choose $i_*$ with $\beta:=\beta_{i_*}=\max_i\beta_i\ge A/T$. Choose a tuple of pairwise disjoint blocks in $V$ uniformly at random, consisting of one $k$-set $E$ and $s$ sets of size $k-1$ indexed by $H$. Assign the remaining colours by an independent uniform bijection to $H$. Let $W$ count the failed links. Conditional on $E\in\mathcal{B}_{i_*}$ we must have $W\ge1$. Set $\Gamma:=s^{-1}\sum_{i\ne i_*}\Gamma_i\le tA/s+e_{\mathrm S}$. Apply \eqref{eq.disjoint_entropy} to $\mathcal{B}_{i_*}$ and each missing link, then divide by $\beta$ and average over the bijection. The $s^2$ missing densities sum to $s\Gamma$, so concavity of $x\log(1/x)$ and $\sqrt x$ gives
$$
\begin{aligned}
1\le\mathbb{E}[W\mid E\in\mathcal{B}_{i_*}]
&\le\Gamma+\frac2T\left(\Gamma\log\frac1\beta+\Gamma\log\frac{s}{\Gamma}\right)
 +\sigma_2(k,k-1)\sqrt{\frac{s\Gamma}{\beta}}\\
&=O(A)+O\left(\frac A T\log\frac{eT}A\right)+O(1/T)=o(1).
\end{aligned}
$$
Here $\sigma_2(k,k-1)=O(T^{-2})$ and zero terms are interpreted by continuity. This contradiction allows us to assume $\inf A>0$.

\paragraph{A partial rainbow matching outside $H$ forces weak centres.}
Use the notation of Lemma~\ref{lem.sparse_partial}. For $v\in H$ put $\bar\ell_v:=(t-h)^{-1}\sum_{i\in J}\ell_{i,v}$, and order these numbers as $\bar\ell_{(1)}\ge\cdots\ge\bar\ell_{(s)}$. Whenever the lemma gives a successful sample of $1\le q=o(t)$ blocks with probability at least $\exp(-o(T))$, we claim that
\begin{equation}
\bar\ell_{(t-q)}=o(1),\qquad
q(1-o(1))\le\frac1{t-h}\sum_{i\in J}\Gamma_i\le a+e_{\mathrm S}.
\label{eq.weak_centres}
\end{equation}

Indeed, suppose $\bar\ell_{(t-q)}\ge\eta>0$ along a subsequence and use the $t-q$ centres of largest mean. We first ensure that a successful sample preserves every link density up to $o(1)$. Avoiding $P$ changes these densities by $O(b/T)=o(1)$. Before conditioning on success the union of the blocks in $V_0$ is a uniform set of size $qk-b$. By Lemma~\ref{lem.block_frequency}, at any fixed tolerance $\xi>0$ the failure probability for the at most $t^2$ links is bounded by $2t^2\exp(-c_\xi T)$ for a suitable $c_\xi>0$, since $(m-qk)/(k-1)\sim T$. This is smaller than the success probability. Taking $\xi$ to zero sufficiently slowly gives a successful sample with the desired control.

All unused colours belong to $J$. By \eqref{eq.missing_centres} each row $i\in J$ has $\Gamma_i\le\delta t+e_{\mathrm S}=o(t)$. Choose $\xi\downarrow0$ so slowly that $\max_{i\in J}\Gamma_i=o(\xi t)$. Thus only $o(t)$ centres have $\bar\ell_v<1-\xi$. For each such selected centre at least $\eta|J|/2$ colours have $\ell_{i,v}\ge\eta/2$, so assign them distinct unused colours greedily. Pair the remaining colours and centres using links of density at least $1-\sqrt\xi$. Each colour misses at most $\Gamma_i/\sqrt\xi=o(t)$ centres and each centre misses at most $\sqrt\xi|J|=o(t)$ colours. Both sides have size $t-o(t)$, hence Hall's theorem gives the pairing.

After deletion the chosen links still have densities bounded below by a positive constant and average density $1-o(1)$. The unused vertices of $V$ number
$$
m-qk=(k-1)(t-q)+(n-N-q)
\ge (k-1)(t-q)+(a_*/2)(t-q).
$$
Lemma~\ref{lem.dense_completion}(ii) gives a rainbow matching of these $(k-1)$-uniform links. Adding their assigned centres contradicts cross-dependence. This proves $\bar\ell_{(t-q)}=o(1)$. At least $q$ centres have means no larger than this, so summing their deficiencies and using \eqref{eq.missing_centres} proves \eqref{eq.weak_centres}.

\paragraph{Exchanging a centre.}
Apply Lemma~\ref{lem.sparse_partial} first with $q=q_0$. Since $q_0=o(t)$, the probability bound is $\exp(-o(T))$. By \eqref{eq.weak_centres}, $q_0\le(1+o(1))(a+e_{\mathrm S})$, also true for $q_0=0$. Each $\beta_i\le m_0/\binom mk=O(t/T)$, so
$$
a\le(1+o(1))A,\qquad
A=\frac Tt\sum_{i\in I}\beta_i+\frac{t-h}t a
\le a+O(h)\le a+O(a+e_{\mathrm S}).
$$
It follows that $a\asymp A$ and $q_0=O(A)$.

If $b>0$, choose a centre $v$ of smallest $\bar\ell_v=o(1)$ by \eqref{eq.weak_centres}. Replacing $v$ in $H$ by any $w\in V$ removes from the count of edges avoiding $H$ all those containing $w$. The new edges counted contain $v$ and otherwise lie in $V\setminus\{w\}$. By minimality of $H$,
$$
\begin{aligned}
(t-h)\binom{m-1}{k-1}d_w(f)
&\le\sum_i|\{E\in\mathcal{B}_i:w\in E\}|
\le\binom m{k-1}\sum_i\ell_{i,v},\\
\max_{w\in V} d_w(f)
&\le\frac m{m-k+1}\left(\bar\ell_v+\frac h{t-h}\right)=o(1).
\end{aligned}
$$
Thus $\sum_{w\in P}d_w(f)=o(A)$ since $b=O(A)$, with the sum empty when $b=0$. By \eqref{eq.sparse_account}, $a_0\ge a-o(A)\ge cA$ for some $c>0$. Lemma~\ref{lem.sparse_partial} now gives $q=q_0+\lceil2A\rceil$ with success probability at least $\exp(-o(T))$. Another application of \eqref{eq.weak_centres} yields the contradiction
$$
2A(1-o(1))\le q(1-o(1))\le a+e_{\mathrm S}\le(1+o(1))A.
$$
\end{proof}

\subsection{The local argument for a clique}

\begin{proposition}\label{prop.local_clique}
If $C/M\to1$ and $(n-N)/t\le a_*+o(1)$, then $0<d_{\mathrm C}\to0$ and $\epsilon=o(d_{\mathrm C})$ cannot hold simultaneously.
\end{proposition}

\begin{proof}
Suppose otherwise. Set $\pi:=C/\binom nk$. Since $n-N=O(t)$ and $k,t\to\infty$,
$$
\pi=\prod_{j=N+1}^n(1-k/j)
=\exp(-(n-N)/t+o(1))\ge\alpha_*-o(1).
$$
With the notation of Lemma~\ref{lem.clique_core}, our assumptions give
$$
0<D=\frac{tM}C d_{\mathrm C}=o(t),
\qquad e_{\mathrm C}\le\frac{tM}C\epsilon=o(D).
$$

\paragraph{When $D$ tends to zero.}
Take a minimising $Q$ and set $\beta_i:=1-|\mathcal{F}_i[Q]|/C$. Choose a colour $i$ maximising $D_i:=|\mathcal{F}_i\setminus\binom Qk|/C$ and hence also $\beta_i$. Then
$$
D_i\ge D/t,\qquad \beta_i=D_i+1-m_0/C\le D_i+e_{\mathrm C}/t,\qquad
\sum_j\beta_j\le D+e_{\mathrm C}=o(1).
$$
For a fixed nonempty $J\subseteq[n]\setminus Q$ of size $j\le k$, let $\rho_J$ be the density of $(k-j)$-sets in $Q$ that form a colour $i$ edge with $J$. Choose an ordered tuple of pairwise disjoint blocks in $Q$ uniformly at random, with one block of size $k-j$ for colour $i$ and $s$ blocks of size $k$ for the other colours. If the first block completes $J$, one of the others must fail. By \eqref{eq.disjoint_spectrum} with $m=N$ and a union bound,
$$
\begin{aligned}
\rho_J&\le\rho_J\sum_{u\ne i}\beta_u+
 \sigma_1(k-j,k)\sqrt{\rho_J}\sum_{u\ne i}\sqrt{\beta_u}\\
&\le o(1)\rho_J+(1+o(1))\sqrt{\rho_J\beta_i},
\end{aligned}
$$
since $s\sigma_1(k-j,k)\le sk/(N-k)=1+o(1)$. If $j=k$ the first block is deterministic and its covariance is zero. Hence $\rho_J\le(1+o(1))\beta_i$ uniformly in $J$. Summing over all nonempty traces $J$ with $|J|\le k$ gives
$$
\begin{aligned}
D_i&=\frac1C\sum_J\binom N{k-|J|}\rho_J
\le(1+o(1))\frac{1-\pi}{\pi}\beta_i\\
&\le\left(\frac1{e-1}+o(1)\right)D_i,
\end{aligned}
$$
which contradicts $D_i>0$. We may therefore assume $\inf D>0$.

Take $U$ from Lemma~\ref{lem.clique_core} and write $b_*:=N-|U|$. If $|U|\ge kt$, Lemma~\ref{lem.dense_completion}(i) already contradicts cross-dependence. Thus $b_*\ge0$, and enlarging $U$ to $N$ vertices gives
$$
D\le D(U)=O(D),\qquad b_*\le D(U)+o(D).
$$

\paragraph{Using outside vertices.}
Apply Lemma~\ref{lem.sparse_partial} to $\mathcal{B}_i:=\mathcal{F}_i\setminus\binom Uk$ on all of $[n]$. Here
$$
T=n/k\sim t,\qquad A=(T/t)\pi D(U)\asymp D .
$$
Each $\beta_i\le1-\pi+o(1)$. For $v\in U$ the link density of $\mathcal{B}_i$ is at most
$$
1-\frac{\binom{|U|-1}{k-1}}{\binom{n-1}{k-1}}=1-\pi+o(1)
$$
since the edge must contain an outside vertex. For $w\notin U$ count separately the edges with no further outside vertex, using the last bound in Lemma~\ref{lem.clique_core}. The average link density is at most
$$
1-\frac{\binom{|U|}{k-1}}{\binom{n-1}{k-1}}
+\frac{C}{10t\binom{n-1}{k-1}}
=1-0.9\pi+o(1)<0.44 .
$$
Removing $h=o(t)$ colours keeps every average below $0.45$. By \eqref{eq.sparse_account},
$$
A=\frac Tt\sum_{i\in I}\beta_i+\frac{t-h}t a
\le0.45h+0.45b+a_0 .
$$
If $q_0\ge2A$, take $q=q_0$. Otherwise $a_0\ge0.10A$ and we take $q=q_0+\lceil2A\rceil$. In both cases the lemma yields $2A\le q=o(t)$ and success probability at least $\exp(-Lq\log(et/q))$ for some absolute $L$.

Since $T/t\to1$ and $A\asymp D$, we have
$$
b_*\le D(U)+o(D)=\left(\frac1\pi+o(1)\right)A
\le(1/\alpha_*+o(1))A\le0.81q .
$$
Each chosen edge uses at least one outside vertex. Let $U'$ consist of those vertices of $U$ lying outside $P$ and the sampled blocks. On success,
\begin{equation}
|U'|\ge |U|-q(k-1)=k(t-q)+q-1-b_*\ge k(t-q),
\label{eq.clique_capacity}
\end{equation}
since $b_*<q$ and both are integers. When $q\to\infty$ the excess is at least $0.18q$.

\paragraph{Preserving the links.}
First remove the prescribed vertices $P$ and write $U_0:=U\setminus P$. This changes each colour density and each retained average link density by $o(1)$ since $|P|=o(t)$. The average missing density remains $O(D/t)$ because the fraction of $k$-sets retained is $1-o(1)$. Before conditioning on success, given the number of additional vertices deleted from $U_0$, their set is uniform by symmetry and has size at most $qk=o(|U_0|)$.

On $\binom{U_0}k$ let $g:=t^{-1}\sum_i(1-\mathbf{1}_{\mathcal{F}_i})$. Choose
$$
Q:=\lceil(2L+1)q\log(et/q)\rceil=o(t),
$$
and let $Z$ be the sum of squared centred link changes for $g$ in Lemma~\ref{lem.link_variation}. Uniformly in the number of deletions,
$$
\|Z\|_{Q/2}=O(Q\operatorname{Var}(g))=O(QD/t)=o(D),\qquad
\mathbb{P}(Z>e^4\|Z\|_{Q/2})\le e^{-2Q}.
$$
Lemma~\ref{lem.block_frequency} also preserves each colour density up to $o(1)$ except with probability $o(e^{-Q})$. Indeed at fixed tolerance $\xi>0$ the union bound is $2t\exp(-c_\xi t)$ for a suitable $c_\xi>0$, and $Q=o(t)$ allows $\xi$ to tend slowly to zero. Averaging over the number of deletions, the total error probability is smaller than the success probability. Fix a successful sample for which both conclusions hold.

The centring term for the link changes of $g$ is $o(1)$. In fact
$$
\frac1{|U'|}\sum_{v\in U'} d_v(g,U')=g[U']=o(1),
\qquad
0\le\frac1{|U'|}\sum_{v\in U'} d_v(g)
\le\frac{|U_0|}{|U'|}g[U_0]=o(1).
$$
A vertex whose average link density in the original colours on $U'$ is below $0.04$ therefore contributes at least $0.03^2$ to $Z$, since it started with density at least $0.09-o(1)$. There are at most $Z/0.03^2=o(D)=o(q)$ such vertices. For bounded $q$ there are eventually none. For $q\to\infty$ we can delete all of them by \eqref{eq.clique_capacity} while retaining at least $k(t-q)$ vertices.

Deleting $o(q)$ vertices changes each colour density and each remaining link density by $o(1)$, since even conditional on containing a retained vertex the probability of meeting the deleted set is at most $(k-1)o(q)/(|U'|-1)=o(1)$. Omitting the $q=o(t)$ used colours changes averages by $o(1)$ as well. Thus all remaining colours have density at least $0.3$, all remaining vertices have average link density at least $0.03$, and the average missing density is $o(1)$. Lemma~\ref{lem.dense_completion}(i) supplies the other $t-q$ edges, a contradiction.
\end{proof}

\begin{proof}[Conclusion of the proof of Theorem~\ref{thm.large_parameters}]
Proposition~\ref{prop.large_shifted} gives the hypothesis of Lemma~\ref{lem.critical_transfer} at the critical size. In the two resulting cases, Propositions~\ref{prop.local_clique} and~\ref{prop.local_star} exclude \eqref{eq.local_contradiction} on the original vertex set. Proposition~\ref{prop.local_transfer} therefore gives \eqref{eq.stability_bound} with absolute constants.
\end{proof}

\begin{corollary}[Uniform linear stability of REMC for large $t$]\label{cor.large_t}
There are absolute constants $t_\ast$ and $L_0$ such that \eqref{eq.stability_bound} holds with $L=L_0$ for every cross-dependent system with $k\ge2$, $t\ge t_\ast$ and $n\ge kt$.
\end{corollary}
\begin{proof}
For $k\ge K_{\mathrm R}$ apply Theorem~\ref{thm.large_parameters}. For each $2\le k<K_{\mathrm R}$ apply Theorem~\ref{thm.fixed_uniformity}. Take $t_\ast$ to be the maximum of $K_{\mathrm R}$ and the finitely many $t_0(k)$, and $L_0$ the maximum of $L_{\mathrm R}$ and the corresponding $A_k$. Both proofs are purely analytic and require no computer verification.
\end{proof}

\clearpage
\section{Fixed \texorpdfstring{$t$}{t} and large \texorpdfstring{$k$}{k}}\label{sec.fixed_colours}

\begin{theorem}\label{thm.fixed_colours}
For each fixed $t\ge3$ there are constants $k_0(t)$ and $B_t$ such that for $k\ge k_0(t)$ and $n\ge kt$ every cross-dependent system admits a candidate $\mathcal{T}$ of size $M$ satisfying
$$
\min\left\{1,\max_{i\in[t]}\frac{|\mathcal{F}_i\triangle\mathcal{T}|}M\right\}
\le B_t\left(1-\frac{\min_i|\mathcal{F}_i|}M\right).
$$
\end{theorem}

Throughout this section $t\ge3$ is fixed and $k\to\infty$. The two candidate densities now cross between consecutive integers with a gap bounded away from zero on either side. We first show that it suffices to identify the limiting structure of shifted families at these two integers. Section~\ref{sec.coupling} transfers this classification problem to a product space. There we must distinguish a constant function from the event of hitting a common set of centres. For three and four colours we recover it from a linear projection. For five or more colours we distribute coordinates among the colours in two different orders and compare the resulting bounds one colour at a time.

Figure~\ref{fig.fixed_proof} shows where the two arguments enter. The finite calculations in Appendix~\ref{sec.spectral_checks} establish the quadratic form estimates for three and four colours. Appendices~\ref{sec.rec_checks} and~\ref{sec.alloc_checks} verify the inequalities for the recurrences and allocations, treating $5\le t\le19$ individually and covering $0\le1/t\le1/20$ by closed intervals. The size of these calculations is independent of $n$ and $k$.

\begin{figure}[!ht]
\centering
\begin{tikzpicture}[>=Latex,
  box/.style={draw=black!55,rounded corners=2pt,align=center,font=\small,
    text width=4.28cm,inner sep=4pt,minimum height=1.42cm},
  globalbox/.style={box,draw=blue!55!black,fill=blue!4},
  localbox/.style={box,draw=teal!65!black,fill=teal!6},
  flow/.style={->,semithick,draw=black!75}]
\node[globalbox] (sizes) at (0,0) {The two critical sizes\\Lemma~\ref{lem.two_sizes}};
\node[globalbox] (couple) at (5.2,0) {Coupling of prefix counts\\Lemma~\ref{lem.count_coupling}};
\node[localbox] (spectrum) at (10.4,0) {Disjoint samples\\Section~\ref{sec.disjoint_samples}};
\node[globalbox,text width=6.9cm] (cube) at (2.6,-2.2) {Three levels on a product space\\Lemma~\ref{lem.rainbow_transfer}};
\node[localbox] (defect) at (10.4,-2.2) {Cancellation of degree one\\Lemma~\ref{lem.two_rows}};
\node[globalbox] (small) at (0,-4.4) {Quadratic forms, $t=3,4$\\Lemmas~\ref{lem.three_energy} and~\ref{lem.four_energy}};
\node[globalbox] (large) at (5.2,-4.4) {Section costs, $t\ge5$\\Section~\ref{sec.negative_induction}};
\node[globalbox] (common) at (0,-6.6) {Common centres from\\the linear projection\\Lemma~\ref{lem.atom}};
\node[globalbox] (allocate) at (5.2,-6.6) {Allocations and the\\five-colour clique\\Sections~\ref{sec.two_orders} to~\ref{sec.centres}};
\node[localbox] (local) at (10.4,-6.6) {Local estimates near\\each candidate\\Section~\ref{sec.reverse}};
\node[globalbox,text width=6.9cm] (classification) at (2.6,-8.8) {Classification at $n_c-1$ and $n_c$\\and propagation by shadows};
\node[localbox] (reverse) at (10.4,-8.8) {Reversing a shift\\Section~\ref{sec.reverse}};
\node[box,text width=6.9cm] (transfer) at (5.2,-11) {Return to the original vertex set\\Proposition~\ref{prop.fixed_transfer}};
\node[box,fill=black!4,thick,text width=7.5cm] (final) at (5.2,-13.2) {Linear stability in every colour\\Theorem~\ref{thm.fixed_colours}};
\draw[flow] (sizes)--(cube);
\draw[flow] (couple)--(cube);
\draw[flow] (cube)--(small);
\draw[flow] (cube)--(large);
\draw[flow] (small)--(common);
\draw[flow] (large)--(allocate);
\draw[flow] (common)--(classification);
\draw[flow] (allocate)--(classification);
\draw[flow] (spectrum)--(defect);
\draw[flow] (defect.south west)--(large.north east);
\draw[flow] (defect)--(local);
\draw[flow] (local)--(reverse);
\draw[flow] (reverse)--(transfer);
\draw[flow] (classification)--(transfer);
\draw[flow] (transfer)--(final);
\end{tikzpicture}
\caption{Proof of Theorem~\ref{thm.fixed_colours}. The estimate for small defects applies both to a random partition in the product space and to disjoint sets of prescribed sizes on the original vertex set.}
\label{fig.fixed_proof}
\end{figure}
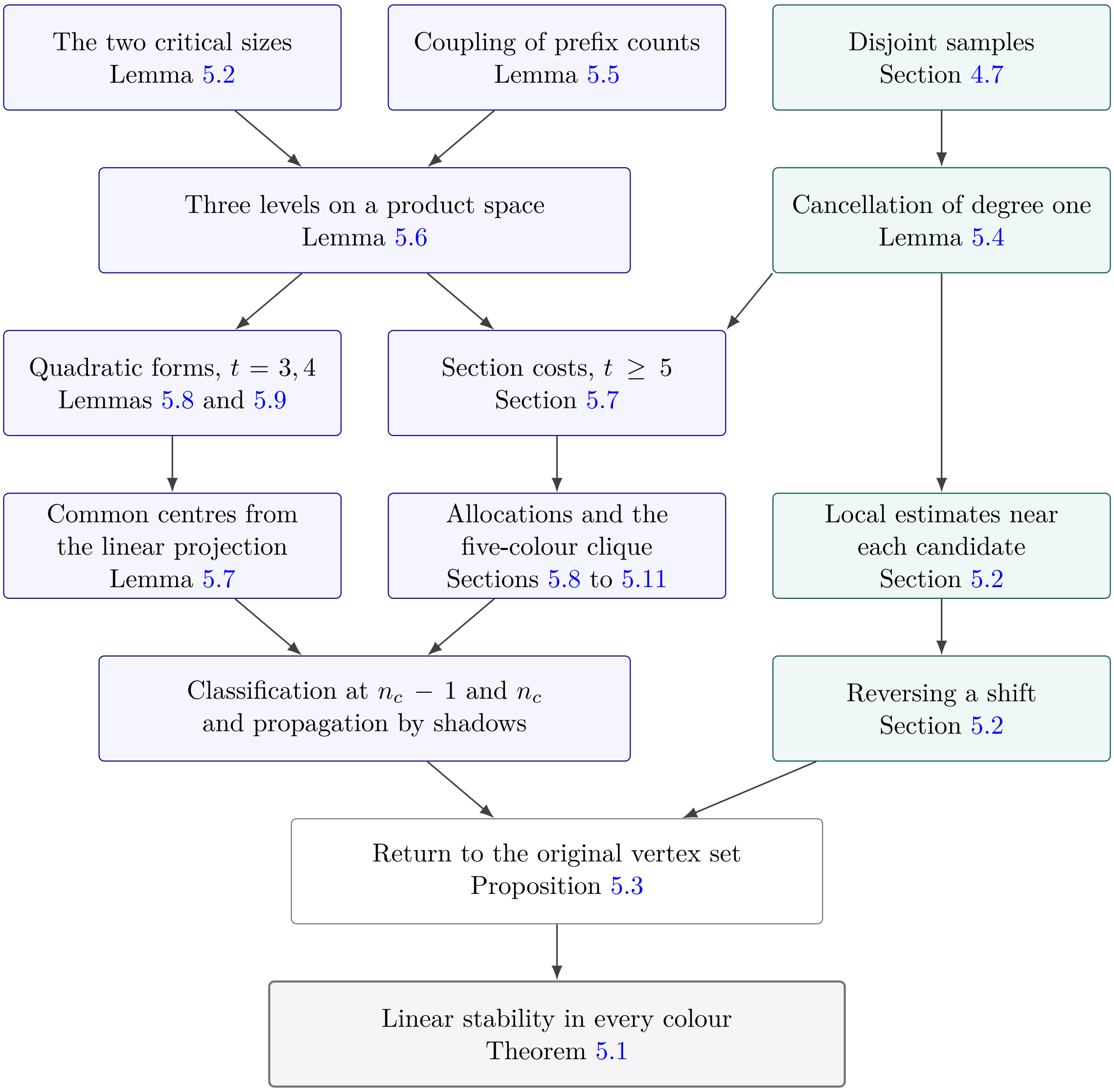

\subsection{The two critical sizes}

For the product calculations in this section and the appendices we use the abbreviations
$$
p:=p_t,\qquad q:=1-p,\qquad b:=q_t=q^s,\qquad x:=\alpha_t=1-b.
$$
In particular $p$ is the bias in the product space. On the uniform layer the inclusion probability is $p_{n,k}$. For an integer $\Delta\ge1$ put $r_\Delta:=q^\Delta$ and set
$$
\Delta_{\mathrm C}:=\lfloor\log x/\log q\rfloor,\qquad
\Delta_{\mathrm S}:=\Delta_{\mathrm C}+1,\qquad
r_{\mathrm C}:=r_{\Delta_{\mathrm C}},\qquad r_{\mathrm S}:=r_{\Delta_{\mathrm S}}.
$$

\begin{lemma}\label{lem.two_sizes}
We have $r_{\mathrm C}>x>r_{\mathrm S}$. For all sufficiently large $k$,
$$
n_c-1=N+\Delta_{\mathrm C},\qquad n_c=N+\Delta_{\mathrm S},
$$
and $C\ne S(n)$ for every integer $n\ge kt$.
\end{lemma}
\begin{proof}
We have $b>1-sp=p$ by strict convexity, so $x<q$ and $\Delta_{\mathrm C}\ge1$. If $q^\Delta=x$, then $s^\Delta t^s=(t^s-s^s)t^\Delta$. Modulo $s$ the two sides are zero and one, respectively. Thus the inequalities are strict. At $n=N+\Delta$ with $\Delta$ fixed,
$$
\frac C{\binom nk}=\frac{(n-k)_\Delta}{(n)_\Delta}\to r_\Delta,\qquad
\frac{S(n)}{\binom nk}=1-\frac{(n-k)_s}{(n)_s}\to x.
$$
Apply this at the two consecutive offsets and use strict monotonicity of $S(n)$.
\end{proof}

Write
$$
\epsilon:=\left(1-\frac{\min_i|\mathcal F_i|}M\right)_+,\qquad
d(\boldsymbol{\mathcal F}):=\min_{\mathcal T:\,|\mathcal T|=M}
\max_i\frac{|\mathcal F_i\triangle\mathcal T|}M,
$$
where the minimum runs over candidates. Taking the positive part allows us to treat a possible violation of the exact bound at the same time as equality.

\begin{proposition}\label{prop.fixed_transfer}
Suppose that for shifted cross-dependent systems at $n=n_c-1$ and $n=n_c$, whenever $\epsilon\to0$ we have
\begin{equation}\label{eq.shift_hyp}
\max_i|\mathcal F_i\triangle\mathcal T_0|=o(M),\qquad
\mathcal T_0:=\begin{cases}
\mathcal C([N]),&n<n_c,\\
\mathcal S([s]),&n\ge n_c .
\end{cases}
\end{equation}
Then the conclusion of Theorem~\ref{thm.fixed_colours} holds.
\end{proposition}

\paragraph{Propagation by shadows.}
We first extend \eqref{eq.shift_hyp} to every $n\ge kt$ for shifted systems. When $n<n_c$ add isolated vertices up to $n_c-1$. For the star side we need \eqref{eq.shadow_step} with a real upper argument, where $\binom ur:=(u)_r/r!$ for $u\ge r-1$.

Indeed the proof of Lemma~\ref{lem.shadows} works for every real $u\ge r$ in place of its integer parameter. In the split at the last vertex, if $|\mathcal A_1|<\binom{u-1}{r-1}$, then $|\mathcal A_0|>\binom{u-1}r$. For $u\ge r+1$ apply induction to $\mathcal A_0$ at $u-1$. For $r\le u<r+1$ one member already gives $|\partial\mathcal A_0|\ge r\ge\binom{u-1}{r-1}$. Both contradict $\partial\mathcal A_0\subseteq\mathcal A_1$. Induction on $\mathcal A_1$ at $u-1$ now finishes the proof as before.

Since $\binom uk$ is convex for $u\ge k-1$ by the product formula, the slopes of its chords satisfy, for $m\ge k$ and $0<|h|\le1$,
$$
\binom{m-1}{k-1}
=\binom mk-\binom{m-1}k
\le\frac{\binom{m+h}k-\binom mk}{h}
\le\binom{m+1}k-\binom mk
=\binom m{k-1}.
$$
For $m=n-s$ and $n\ge n_c$ both ends are comparable to $S(n)$ with constants depending only on $t$, by \eqref{eq.star_scale} and $(m-k+1)/m\ge1/2$ for large $k$.

If a colour restricted to $[n_c]$ fell short of $S(n_c)$ by a fixed positive fraction along a subsequence, it would therefore miss at least $\binom{n_c-s+h}k$ sets for some fixed $0<h<1$. Propagation to $n$ would give a deficit of at least $\binom{n-s+h}k-\binom{n-s}k\gg_t hS(n)$, contradicting $\epsilon\to0$. Thus \eqref{eq.shift_hyp} applies at $n_c$. Outside $[s]$ each colour now misses $\binom{n_c-s}k-o(S(n_c))$ sets, at least $\binom{n_c-s-h}k$ for every fixed $0<h<1$ and sufficiently large $k$. Propagate again on the complement of $[s]$ to get
$$
|\mathcal F_i\setminus\mathcal T_0|
\le\binom{n-s}k-\binom{n-s-h}k
\le h\binom{n-s}{k-1}\le hM .
$$
Let $h\downarrow0$ and use $|\mathcal F_i\triangle\mathcal T_0|=2|\mathcal F_i\setminus\mathcal T_0|+M-|\mathcal F_i|$.

\subsection{Local estimates and reversal of shifts}\label{sec.reverse}

The following estimate will also control the error from truncating a cost in the product space.

\begin{lemma}[Small defects]\label{lem.two_rows}
Let $X,Y_1,\ldots,Y_s$ be random subsets of a finite set under either of the following assumptions.
\begin{enumerate}[label=\textup{(\roman*)}]
\item Each $(X,Y_j)$ is a uniform disjoint pair of ranks $r_1,r_2\in[1,m/2]$ on $m\ge110$ points. Put $\sigma:=\sigma_1(r_1,r_2)$ as in \eqref{eq.disjoint_spectrum}.
\item Assign each point independently and uniformly to one of $t$ parts and take $X,Y_1,\ldots,Y_s$ to be the parts. Put $\sigma:=1/s$.
\end{enumerate}
Let $F(X),G_j(Y_j)$ take values in $[0,1]$ with $\sum_j G_j\ge1$ whenever $F>0$. If $R:=\sum_j\mathbb E G_j\le1/125$, then
\begin{equation}\label{eq.defect_bound}
\mathbb E F\le\tfrac32 s\sigma^4 R .
\end{equation}
\end{lemma}
\begin{proof}
Write $D$ for conditional averaging from $Y_j$ to $X$. We add a positivity preserving operator to $D$ to cancel degree one. The resulting operator $L$ multiplies constants by at most $11$ and has norm at most $10\sigma^2/9$ on their orthogonal complement.

On the slices denote $D$ by $D_{r_1,r_2}$. Take $h:=\lfloor m/10\rfloor$ and set
$$
L:=D+\frac{m-h}{h}D_{r_1,h}D_{h,r_2}.
$$
By the harmonic polynomial calculation preceding \eqref{eq.disjoint_spectrum}, the composition on degree $d$ is $(-1)^d(h)_d/(m-h)_d$ times $D$, with multiplier zero for $d>h$. Thus $L$ multiplies constants by $m/h\le11$, kills degree one and in higher degrees has norm at most
$$
\sigma_d(r_1,r_2)\left(1+\frac h{m-h}\right)\le\frac{10}9\sigma^2 .
$$
Here $\sigma_d\le\sigma^d$ follows by bounding each factor in the falling factorial ratios of \eqref{eq.disjoint_spectrum} by its first factor. For the random partition let $\mathcal R_z$ retain each bit independently with probability $z$ and otherwise resample it from its marginal. On products of $d$ distinct centred bits, $L:=D+9\mathcal R_{1/(9s)}$ has multiplier $(-1/s)^d+9/(9s)^d$, since a centred bit has multiplier $-1/s$ under $D$. These products form an orthogonal basis and give the same bounds.

Put $u:=\mathbb E F$. Separating constants and applying Cauchy--Schwarz twice gives
$$
\begin{aligned}
u&\le\sum_j\langle F,DG_j\rangle\le\sum_j\langle F,LG_j\rangle\\
&\le11uR+\frac{10}9\sigma^2\sqrt u\sum_j\sqrt{\mathbb E G_j}
\le11uR+\frac{10}9\sigma^2\sqrt{suR}.
\end{aligned}
$$
For $u>0$ divide by $\sqrt u$ and square, using $(10/9)^2/(1-11/125)^2<3/2$.
\end{proof}

\paragraph{The local estimate.}
Write $d:=d(\boldsymbol{\mathcal F})$. We exclude $0<d\to0$ with $\epsilon=o(d)$. Relabel a minimising candidate as $\mathcal T_0$ and put $D:=\max_i|\mathcal F_i\setminus\mathcal T_0|/M$. Then $D\le d\le2D+\epsilon$, so $D>0$ and $\epsilon=o(D)$.

Suppose first that $\mathcal T_0=\mathcal S(H)$. Put $V:=[n]\setminus H$, $m:=n-s$ and, for $A$ uniform on $\binom V{k-1}$, set
$$
\beta_i:=\frac{|\mathcal F_i[V]|}{\binom mk},\qquad
\delta_{ij}:=\mathbb P(A\cup\{j\}\notin\mathcal F_i)\quad(j\in H).
$$
Choose $a$ with $\beta_a=\max_i\beta_i$. Counting missing edges with exactly one centre gives
$$
\binom m{k-1}\sum_{j\in H}\delta_{ij}
\le M-|\mathcal F_i|+\beta_i\binom mk
\le(\epsilon+D)M=(1+o(1))\beta_a\binom mk .
$$
Average over bijections $\pi:[t]\setminus\{a\}\to H$ to choose one with
$$
R:=\sum_{i\ne a}\delta_{i,\pi(i)}
\le\frac1s\sum_{i\ne a}\sum_{j\in H}\delta_{ij}
\le(1+o(1))\frac{m-k+1}k\beta_a=o(1),
$$
where the last step uses $M=O_t(\binom m{k-1})$ by \eqref{eq.star_scale}. Sample a $k$-set $E$ and $s$ sets $A_i$ of size $k-1$ uniformly subject to disjointness in $V$. This requires $k+s(k-1)=kt-s\le m$ points. If $E\in\mathcal F_a$, some $A_i\cup\{\pi(i)\}$ is missing in its colour. Apply \eqref{eq.defect_bound} to these indicators to obtain
$$
\begin{aligned}
0<\beta_a
&\le\tfrac32 s\left(\frac{k(k-1)}{(m-k)(m-k+1)}\right)^2 R\\
&\le(\tfrac32+o(1))s\left(\frac k{m-k}\right)^3\beta_a
\le\left(\frac3{2s^2}+o(1)\right)\beta_a ,
\end{aligned}
$$
a contradiction since $s\ge2$.

For $\mathcal T_0=\mathcal C([N])$ pass to a subsequence with $\Delta\le\Delta_{\mathrm C}$ fixed. We have $r_\Delta>x>1/2$ since $b=(1+1/s)^{-s}<1/2$. Put $V:=[n]\setminus[N]$ and, for $Y$ uniform on $\binom{[n]}k$, let
$$
\beta_i:=1-\frac{|\mathcal F_i\cap\mathcal C([N])|}M,\qquad
\lambda:=\max_{i,\,\varnothing\ne J\subseteq V}\mathbb P(Y\in\mathcal F_i\mid Y\cap V=J).
$$
Every conditioning event has positive limiting probability. Hence $\lambda=o(1)$, and
$$
\beta_i\le D+\epsilon=(1+o(1))D
\le(1+o(1))\left(\frac{\binom nk}M-1\right)\lambda
=\left(\frac{1-r_\Delta}{r_\Delta}+o(1)\right)\lambda .
$$
Choose $a,J$ attaining $\lambda$. Sample disjoint sets of ranks $k-|J|,k,\ldots,k$ uniformly in $[N]$, possible since $kt-|J|\le N$. If the first set together with $J$ belongs to $\mathcal F_a$, one of the others is missing. Lemma~\ref{lem.two_rows} gives
$$
0<\lambda\le\tfrac32s(1/s+o(1))^4\sum_{i\ne a}\beta_i
\le\left(\frac3{2s^2}\frac{1-r_\Delta}{r_\Delta}+o(1)\right)\lambda ,
$$
again a contradiction.

\paragraph{Reversing one shift.}
For fixed $t$ a shift can change a positive fraction of the edges. We show directly that if $\boldsymbol{\mathcal F}'$ results from a simultaneous $(a,c)$-shift and $d(\boldsymbol{\mathcal F}')\to0$, then $d(\boldsymbol{\mathcal F})\to0$. Let $\mathcal T$ minimise the distance after the shift. On every orbit of the transposition of $a,c$ the number of edges of each colour is preserved. Thus we need only consider orbits on which $\mathcal T$ selects exactly one of the two sets.

In this case exactly one of $a,c$ lies in the set of centres or the clique vertex set. Call that point the inside point. The orbits in question are the pairs $A\cup\{a\},A\cup\{c\}$ with $A\in\binom V{k-1}$, where $V$ excludes $a,c$ and the other $s-1$ centres in the star case, and consists of the clique vertices except the inside point in the clique case. In both cases $\binom{|V|}{k-1}\asymp_t M$, by \eqref{eq.star_scale} or $\binom{N-1}{k-1}/M=k/N$. Before the shift each colour therefore selects exactly one edge on all but $o(M)$ of these pairs. Let $h_i(A)$ indicate that it selects the edge through $a$, choosing either bit on exceptional pairs.

Fix $i\ne j$ and sample disjoint $(k-1)$-sets $A,B$ uniformly in $V$. Complete this sample uniformly to disjoint sets in $V$ by taking a further $t-2$ sets of size $k-1$ in the star case and $k$ in the clique case. The total required is $t(k-1)\le n-t$ or $kt-2=N-1$, respectively. In the star case give the remaining colours distinct remaining centres. Each of the resulting $t-2$ edges is sampled from a full section of $\mathcal T$ of size $\asymp_t M$ unaffected by the shift. With probability $1-o(1)$ all are present and neither pair is exceptional. On this event different choices for $A,B$ would give a rainbow matching. Thus, writing $\mu_i:=\mathbb E h_i$ and $v_i:=\mu_i(1-\mu_i)$, we have by \eqref{eq.disjoint_spectrum}
$$
\begin{aligned}
o(1)&=\mathbb E[(h_i(A)-h_j(B))^2]\\
&\ge(\mu_i-\mu_j)^2+v_i+v_j-2\frac{k-1}{|V|-k+1}\sqrt{v_iv_j}\\
&\ge(\mu_i-\mu_j)^2+(1-1/s-o(1))(v_i+v_j).
\end{aligned}
$$
All colours therefore agree up to $o(M)$ exceptions on a common choice of one point. Either $\mathcal T$ or its image under the transposition works before the shift.

\begin{proof}[Proof of Proposition~\ref{prop.fixed_transfer}]
If $\min(1,d)\le B_t\epsilon$ fails for every choice of constants, choose systems with $k\ge j$ and $\min(1,d)>j\epsilon$ as $j\to\infty$. Then $\epsilon\to0$ and $\epsilon=o(d)$. The distance $d_{\rm end}$ at the end of shifting tends to zero by propagation. By the local estimate the initial distance stays bounded away from zero. Put $\tau:=\sqrt{\epsilon+d_{\rm end}+1/j}$ and stop at the first distance at most $\tau$. The preceding distance exceeds $\tau$ and tends to zero by reversal of one shift. Since $\epsilon$ is unchanged and $\epsilon=o(\tau)$, this contradicts the local estimate.

If the smallest family has size at least $M$, the inequality just proved gives $d=0$, so every family equals the same candidate of size $M$. This rules out strict excess and removes the positive part in $\epsilon$.
\end{proof}

\subsection{From uniform layers to product spaces}\label{sec.coupling}

Fix $\Delta\ge1$, set $n:=N+\Delta$ and put $H:=[s]$, $V:=[n]\setminus[N]$. The two candidate events are hitting $H$ and avoiding $V$. We shall preserve the conditional means given the bits on $H\cup V$. Write $\mu_z$ for product measure with inclusion probability $z$ on the current finite ground set. Unless specified otherwise a random subset has law $\mu_p$. Write $d_p(f,g):=\mathbb P(f(X)\ne g(X))$ for $X\sim\mu_p$.

\begin{lemma}[Coupling of prefix counts]\label{lem.count_coupling}
For shifted cross-dependent families there are Boolean functions $f_i$ on $2^{[n]}$, shifted on each layer, increasing in $H$ and decreasing in $V$, such that disjoint $X_i$ with $f_i(X_i)=1$ leave at least $\Delta$ points uncovered. There is a common coupling of $X\sim\mu_p$ and a uniform $k$-set $Y$ with
\begin{equation}
\max_i\mathbb{P}(f_i(X)\ne\mathbf{1}_{\mathcal F_i}(Y))=o(1),\qquad
\max_{j\in[n]}\mathbb{P}(j\in X\triangle Y)=o(1) .
\label{eq.slice_coupling}
\end{equation}
\end{lemma}
\begin{proof}
Put $m:=\lfloor n^{1/3}\rfloor$. Correct the total count to $k$ by linear interpolation, leaving the first and last $m$ positions free of any change in the increments. Define
$$
w(r):=\min\left(1,\max\left(0,\frac{r-m}{n-2m}\right)\right),
\qquad L_X(r):=H_r(X)+w(r)(k-|X|).
$$
Set $f_i(X):=1$ if some $E_i\in\mathcal F_i$ satisfies $H_r(E_i)\le L_X(r)$ for every $0\le r\le n$, and zero otherwise. A left move only increases the prefix counts weakly. For $j\notin X$,
$$
L_{X\cup\{j\}}(r)-L_X(r)=\mathbf1_{\{r\ge j\}}-w(r),
$$
which is nonnegative for $j\le m$ and nonpositive for $j>n-m$. This gives the monotonicities since $m\ge\max(s,\Delta)$ eventually. If disjoint accepted sets covered at least $n-\Delta+1=kt$ points, their witnesses would satisfy
$$
\sum_i H_r(E_i)\le\sum_i L_{X_i}(r)
=\sum_i H_r(X_i)+w(r)\left(kt-\sum_i|X_i|\right)\le r.
$$
This contradicts Lemma~\ref{lem.prefix_allocation}.

Given $X\sim\mu_p$, add or delete $\ell:=\big||X|-k\big|$ uniformly chosen points to obtain $Y$. By symmetry $Y$ is uniform and $D:=X\triangle Y$ is uniform conditional on $\ell$. In particular
$$
\mathbb P(j\in D)=\frac{\mathbb E\ell}n\le\frac{\sqrt{npq}+|np-k|}n=O(n^{-1/2}).
$$
We construct $k$-sets $Y^-,Y^+$ such that with probability $1-o(1)$, simultaneously for all $r$,
$$
H_r(Y^-)\le\min\{L_X(r),H_r(Y)\}\le\max\{L_X(r),H_r(Y)\}\le H_r(Y^+),
$$
and each family gives the same decision at both ends.

\paragraph{Two scales for the error.}
Let $J_a:=H_a(D)-a\ell/n$. Given $\ell$ and the first $a$ indicators of $D$, the conditional probability of the next success is $(\ell-H_a(D))/(n-a)$. Hence $M_a:=J_a/(n-a)$ is a martingale for $0\le a<n$. For $b'\le n/2$ and $d>0$,
$$
\mathbb{P}\left(\max_{a\le b'}|J_a|\ge d\ \middle|\ \ell\right)
\le\frac{n^2\mathbb{E}[J_{b'}^2\mid\ell]}{d^2(n-b')^2}
\le\frac{4b'\ell}{nd^2}\qquad(d>0).
$$
Indeed on the event $A_j$ that $|J_a|$ first reaches or exceeds $d$ at $j$, conditional Jensen gives
$$
\mathbb E[M_{b'}^2\mid\ell]\ge\sum_{j=1}^{b'}\mathbb E[\mathbf1_{A_j}M_j^2\mid\ell]\ge\frac{d^2}{n^2}\sum_{j=1}^{b'}\mathbb P(A_j\mid\ell).
$$
Distinct inclusion indicators have nonpositive covariance, so $\mathbb E[J_{b'}^2\mid\ell]\le b'\ell/n$. The same proof applies in reverse order.

For $R=m,m^2$ put $b_R:=\min(mR,\lfloor n/2\rfloor)$ and $d_R:=\lceil n^{-1/24}\sqrt R\rceil$. Taking $b'=b_R$ and $d=d_R/2$ and averaging gives an upper bound of
$$
\frac{16b_R\mathbb{E}[\ell]}{nd_R^2}
\le\frac{16mR\cdot O(\sqrt n)}{n\cdot n^{-1/12}R}
=O(n^{-1/12}).
$$
Since $|w(r)-r/n|\le m/n$ and all changes have the same sign,
$$
|H_r(Y)-L_X(r)|=|H_r(D)-w(r)\ell|
\le |J_r|+m\ell/n .
$$
The error $m\ell/n$ tends to zero in mean. For $r>n/2$, $J_r$ is the negative of the reversed centred count at $n-r$. Thus with probability $1-o(1)$ both scales satisfy
$$
|H_r(Y)-L_X(r)|\le d_R\qquad\big(R\le\min(r,n-r)\le b_R\big).
$$
Together they cover $m\le\min(r,n-r)\le\lfloor n/2\rfloor$. Elsewhere equality of the counts holds unless $D$ meets the first or last $m$ points, an event of probability at most $2m\mathbb E\ell/n=o(1)$.

\paragraph{Random chains.}
At scale $R$, pair each $i$ with $n+1-i$ for $R/2\le i<R$. The two groups are disjoint. Reveal the unpaired bits of $Y$ and the number of selected points in each pair. Write $L_R$ for the number of pairs with exactly one selected point in group $R$. The probabilities that one specified pair or two specified pairs have this property are $2k(n-k)/(n)_2$ and $4(k)_2(n-k)_2/(n)_4$, respectively. Hence $\mathbb E L_R\asymp_t R$ and $\operatorname{Var}(L_R)=O(R+R^2/n)$, so $L_R\ge\mathbb E L_R/2$ with probability $1-o(1)$.

Conditionally the remaining choices are independent fair bits. Equivalently, independently in each group take a uniform ordering of these $L_R$ pairs and an independent $Z_R\sim\operatorname{Bin}(L_R,1/2)$. Choose the left point in the first $Z_R$ pairs and the right point elsewhere. Given $Y$, realise the ordering by randomly ordering the left choices first and the right choices last. Keeping the orderings, replace each $Z_R$ by $(Z_R-d_R)_+$ or $\min(L_R,Z_R+d_R)$ to get $Y^-$ or $Y^+$.

The largest binomial atom is at most $1/\sqrt{L_R+1}$. For $L_R=2j$ square the central probability $\prod_{i=1}^j(2i-1)/(2i)$ and use $((2i-1)/(2i))^2\le(2i-1)/(2i+1)$. For $2j+1$ the probability gains a factor $(2j+1)/(2j+2)$. Since $d_R=o(\sqrt R)$, with probability $1-o(1)$ neither change is truncated. Each of the $d_R$ left moves crosses every cut with $\min(r,n-r)\ge R$ and decreases no prefix count. The right moves give the reverse inequalities. This proves the simultaneous bounds.

Change the two counts in turn from their lower to their upper values. Given the revealed data, both orderings and the other count, membership in a shifted family is a threshold in the current count. At most $2d_R$ values of $Z_R$ can change the decision, with total conditional probability at most $2d_R/\sqrt{L_R+1}$. Summing over both groups and the fixed number of colours gives agreement with probability $1-o(1)$. Whenever the simultaneous bounds hold, $Y^-\in\mathcal F_i$ supplies a witness, and any witness forces $Y^+\in\mathcal F_i$ by shifting. Thus $f_i(X)$ and $\mathbf1_{\mathcal F_i}(Y)$ lie between the same two indicators, proving \eqref{eq.slice_coupling}.
\end{proof}

\paragraph{Three levels.}
Call $t$ functions $\varphi_i:2^\Omega\to\{0,1,2\}$ on a common finite ground set \emph{cross-feasible} if all pairwise disjoint $X_i$ with $\varphi_i(X_i)\ge1$ satisfy
\begin{equation}\label{eq.cross_feasible}
\sum_{i=1}^t\mathbf{1}_{\{\varphi_i(X_i)=2\}}
\le\left|\Omega\setminus\bigcup_{i=1}^t X_i\right| .
\end{equation}
We call each colour and its function a row. For one row put
$$
B:=\mathbf1_{\{\varphi\ge1\}},\qquad K:=\mathbf1_{\{\varphi=2\}},\qquad
w_z(\varphi):=zB+(1-z)K\quad(0\le z\le1).
$$
Thus $\varphi=B+K$ and the three weights are $0,z,1$. Superscripts in brackets identify the row, as in $B^{[i]},K^{[i]}$. Subscripts will indicate positions in a partition.

For a function $h$ and $A\subseteq\Omega\setminus\{i\}$ write
$$
h_i^0(A):=h(A),\qquad h_i^1(A):=h(A\cup\{i\}),\qquad
\partial_i h:=h_i^1-h_i^0 .
$$
Call $i$ increasing or decreasing according as $\partial_i\varphi\ge0$ or $\partial_i\varphi\le0$ pointwise. An irrelevant coordinate may be assigned either direction. Write $\varphi_{ij}^{ab}$ for the section with bits $i,j$ fixed at $a,b$. Say $i$ has priority over $j$ if $\varphi_{ij}^{10}\ge\varphi_{ij}^{01}$ pointwise.

In \emph{common standard form} all rows have the same assigned directions and the same ordering within each direction, strongest first. Earlier increasing coordinates have priority over later ones, and later decreasing coordinates have priority over earlier ones. We also require $\partial_i\varphi\ge-1$ on every decreasing coordinate. As on the slice, let $H$ denote the first $s$ increasing coordinates, padding with irrelevant ones if necessary. Put
$$
\varphi_{\mathrm C}(X):=1,\qquad
\varphi_{\mathrm S}(X):=2\mathbf1_{\{X\cap H\ne\varnothing\}} .
$$
Our task at each critical offset is to deduce from
\begin{equation}\label{eq.cross_near}
\liminf\min_{i\in[t]}\mathbb E w_{r_\Delta}(\varphi_i)\ge\max\{r_\Delta,x\}
\end{equation}
the corresponding conclusion
\begin{equation}\label{eq.cross_stability}
\begin{aligned}
r_\Delta>x&\quad\Longrightarrow\quad\max_i d_p(\varphi_i,\varphi_{\mathrm C})\longrightarrow0,\\
r_\Delta<x&\quad\Longrightarrow\quad\max_i d_p(\varphi_i,\varphi_{\mathrm S})\longrightarrow0 .
\end{aligned}
\end{equation}

\begin{lemma}\label{lem.rainbow_transfer}
Fix either critical offset. Let the shifted cross-dependent systems satisfy $\epsilon\to0$. They give rise to cross-feasible rows in common standard form satisfying \eqref{eq.cross_near}. For these rows \eqref{eq.cross_stability} implies \eqref{eq.shift_hyp}.
\end{lemma}
\begin{proof}
Take the functions of Lemma~\ref{lem.count_coupling}. Their means are at least $\max(x,r_\Delta)-o(1)$ by \eqref{eq.slice_coupling}.

\paragraph{Splitting the middle coordinates.}
Adding an irrelevant coordinate to all functions preserves the bound on the number of uncovered points, since projection back can only decrease that number. A simultaneous shift replaces the $10,01$ sections by their pointwise maximum and minimum. The exchange argument of Section~\ref{sec.shifts_shadows} applies unchanged, preserving disjointness and the size of the union.

Pair every coordinate outside $H\cup V$ with a fresh irrelevant coordinate and shift towards the original one. If the old sections at a point are $a_0,a_1$, the new values in order $00,10,01,11$ are
$$
a_0,\qquad\max(a_0,a_1),\qquad\min(a_0,a_1),\qquad a_1.
$$
Thus the original coordinate is increasing and its copy decreasing. Maxima and minima preserve monotonicity in other coordinates. Within each direction order the middle coordinates by simultaneous shifts. The procedure terminates since giving preferred coordinates larger integer weights makes the total weight of accepted inputs increase at each nontrivial shift.

The centres retain priority over all middle coordinates, and all middle coordinates retain priority over $V$. Indeed these comparisons hold before splitting by the original shifts and monotonicity on $H,V$. If $i$ has priority over both coordinates $a,c$ being shifted, suppressing all other bits gives $f(i)\ge\max(f(a),f(c))$ and $\min(f(ia),f(ic))\ge f(ac)$. Both survive the shift. The reverse comparisons follow by reversing the inequalities, and comparisons disjoint from the shifted pair are preserved by maxima and minima. In particular $V$ consists of the strongest $\Delta$ decreasing coordinates. Every operation preserves each conditional mean given the bits of $H\cup V$.

\paragraph{Removing the outside points.}
Continue to write $f_i$ for the transformed functions. On the remaining ground set $\Omega$ put
$$
\varphi_i(A):=\begin{cases}
0,& f_i(A)=0,\\
1,& f_i(A)=1\text{ and } f_i(A\cup\{j\})=0\text{ for all }j\in V,\\
2,& f_i(A\cup\{j\})=1\text{ for some }j\in V.
\end{cases}
$$
Monotonicity on $V$ makes these cases disjoint. Both positive levels inherit the directions and orders. If $\varphi_i(A)=2$ then $f_i(A\cup\{h\})=1$ for every $h\in\Omega\setminus A$, by monotonicity or by replacing an admissible outside point by $h$. Thus a decreasing step cannot take $2$ to $0$.

If \eqref{eq.cross_feasible} failed, give each uncovered point of $\Omega$ to a different row at level two and give a further such row one admissible point of $V$. This leaves just $\Delta-1$ points uncovered. Hence the rows are cross-feasible. Conditional on $A$, the success probability at level one is exactly $q^\Delta$, and the upper bounds at levels zero and two are zero and one. Thus
$$
\max(x,r_\Delta)-o(1)\le\mathbb E f_i\le\mathbb E w_{r_\Delta}(\varphi_i).
$$
If $r_\Delta>x$, conclusion \eqref{eq.cross_stability} forces level one with probability tending to one, where success is precisely avoidance of $V$. If $r_\Delta<x$, it gives $\mathbb P(\varphi_i=1)\to0$ and $\mathbb E K^{[i]}\to x$. Thus $\mathbb E f_i\to x$ and
$$
\mathbb P(f_i\ne K^{[i]})=\mathbb E K^{[i]}-\mathbb E f_i+2\mathbb P(f_i=1,K^{[i]}=0)
\le\mathbb E K^{[i]}-\mathbb E f_i+2\mathbb P(\varphi_i=1)\to0 .
$$
The probability of disagreement with either candidate depends only on the conditional means given $H\cup V$, so the conclusion holds before splitting. By \eqref{eq.slice_coupling} the decision and all these finitely many bits agree with their counterparts on the slice with probability $1-o(1)$. Since $M\asymp_t\binom nk$, this proves \eqref{eq.shift_hyp}.
\end{proof}

\subsection{A common criterion for three and four colours}\label{sec.small_common}

For $t=3,4$ we have $q>x>q^2$, so the critical offsets are $1,2$. At both offsets use the same intermediate weight
$$
G^{[a]}:=w_x(\varphi_a)=xB^{[a]}+bK^{[a]} .
$$
By \eqref{eq.cross_near}, $\mathbb E G^{[a]}\ge\max(x,r_\Delta)-(r_\Delta-x)_+-o(1)=x-o(1)$. We balance the rows by lowering some twos to ones. If the mean exceeds $x$, retain level two only on an increasing event of probability $z$ in fresh coordinates private to this row. The new mean $x\mathbb E B^{[a]}+bz\mathbb E K^{[a]}$ brackets $x$ at $z=0,1$. A final segment of a linear extension of inclusion on $m$ new bits approximates any desired probability within the largest atom $q^m$.

The balanced rows remain cross-feasible, with common directions and decreasing differences at least $-1$. We use the common order only on returning to the original rows. Keeping the same notation, put $m_a:=\mathbb P(\varphi_a=1)$ and $\bar m:=t^{-1}\sum_a m_a$. Since $B^{[a]}-K^{[a]}=\mathbf1_{\{\varphi_a=1\}}$ and $\mathbb E G^{[a]}=x+o(1)$,
\begin{equation}\label{eq.rainbow_marginals}
\mathbb E B^{[a]}=x+bm_a+o(1),\qquad \mathbb E K^{[a]}=x-xm_a+o(1).
\end{equation}

\paragraph{Recovering the centres.}
Under $\mu_p$ let $\chi_i:=(\mathbf1_{\{i\in X\}}-p)/\sqrt{pq}$ and $\chi_S:=\prod_{i\in S}\chi_i$. Independence gives an orthonormal basis. With the inner product $\langle f,g\rangle:=\mathbb E[fg]$ put
$$
\widehat f(S):=\langle f,\chi_S\rangle,\qquad
\Pi_j f:=\sum_{|S|=j}\widehat f(S)\chi_S.
$$
If $D$ indicates avoidance of $\ell$ points then $\mathbb E D=q^\ell$ and $\Pi_1D=\ell p q^{\ell-1}$ wherever $D=1$. An asymptotic version of this identity suffices to recover all the points.

\begin{lemma}\label{lem.atom}
Fix $\ell\ge1$ with $d:=q^\ell>p$ and put $c:=\ell pd/q$. On a sequence of finite product spaces let $0\le D\le1$ have a fixed direction of monotonicity in each coordinate. Put $c_i:=\widehat D(\{i\})$ and $Z:=\Pi_1D$. If
$$
\mathbb E D\longrightarrow d,\qquad
\mathbb E[D(Z-c)^2]\longrightarrow0,
$$
then for all sufficiently large indices there are $\ell$ decreasing coordinates forming a set $H'$ with $\mathbb E|D-\mathbf1_{\{X\cap H'=\varnothing\}}|\to0$. If $D$ averages a fixed number of indicators, each has the same approximation.
\end{lemma}
\begin{proof}
By orthogonality and Cauchy--Schwarz,
$$
\sum_i c_i^2=\mathbb E[D Z]\longrightarrow cd=\ell p d^2/q.
$$
For any coordinate with $|c_i|$ bounded below along a subsequence, condition on all other bits. The conditional variance of $Z$ is $c_i^2$, so
$$
c_i^2\mathbb E\min(D_i^0,D_i^1)\le\mathbb E[D(Z-c)^2]\to0.
$$
The smaller section must eventually be $D_i^1$, since $\mathbb E D_i^0\to0$ would force $\limsup\mathbb E D\le p$ along that subsequence. Thus
$$
\mathbb E D_i^1\to0,\qquad c_i=\sqrt{p/q}\,(\mathbb E D_i^1-\mathbb E D)\longrightarrow-d\sqrt{p/q}.
$$
Order the coefficients by decreasing magnitude, padding with zeros. Take a subsequence on which the first $\ell+1$ converge. The sum of squares allows at most $\ell$ nonzero limits. If there are fewer, the remaining coefficients have maximum magnitude tending to zero and sum of squares tending to some $v>0$. For fixed $u$, using $1-\cos w\ge w^2/4$ for $|w|\le1$, each remaining factor eventually satisfies
$$
|\mathbb E e^{\mathrm i u c_i\chi_i}|^2
=1-2pq\big(1-\cos(uc_i/\sqrt{pq})\big)\le e^{-u^2c_i^2/2}.
$$
Independence gives $|\mathbb E e^{\mathrm i u(Z-c)}|\le e^{-vu^2/8}$ eventually. For a positive integer $m$ and $T>0$ put $K(y):=|m^{-1}\sum_{j=0}^{m-1}e^{\mathrm i jTy}|^2$. Expand the square and use $0\le1-K(y)\le m^2T^2 y^2$ to get
$$
d=\lim\mathbb E[DK(Z-c)]\le\limsup\mathbb E K(Z-c)
\le 1/m+e^{-vT^2/8}.
$$
Taking $m$ and then $T$ large gives a contradiction.

Take $H'$ to index the largest $\ell$ coefficients in magnitude. The integral of $D$ on hitting $H'$ tends to zero by the section estimates. Since $\mathbb E D\to q^\ell$, the integral of $1-D$ on avoiding $H'$ also tends to zero. This choice works on the full sequence by the subsequence argument. The absolute error of an average against an indicator is the average of the absolute errors.
\end{proof}

\paragraph{The two alternatives.}
Put $\overline B:=t^{-1}\sum_aB^{[a]}$ and $Y:=\Pi_1\overline B$. We need only show that every subsequence has a further subsequence with
\begin{equation}\label{eq.small_goal}
\begin{aligned}
&\bar m\to1,\\
\text{or}\quad &\bar m\to0,\qquad \mathbb E[(1-\overline B)(Y+b)^2]\to0 .
\end{aligned}
\end{equation}
In the first case level zero has vanishing probability in each row and was unchanged by balancing. In a uniform independent colouring, a two in the original system forces a zero elsewhere by \eqref{eq.cross_feasible}. Thus the original rows all tend to one in probability.

In the second case apply Lemma~\ref{lem.atom} to $D:=1-\overline B$ with $\ell:=s$. Indeed $\mathbb E D\to b=q^s>p$ by \eqref{eq.rainbow_marginals}, $\Pi_1D=-Y$ and $spb/q=b$. Hence the positive sets all approach hitting the same $s$ increasing coordinates $H'$. These are original coordinates since the positive sets ignore auxiliary bits. Level one was only enlarged, so the original rows approach $\varphi_{H'}(X):=2\mathbf1_{\{X\cap H'\ne\varnothing\}}$. In the original system
$$
d_p(\varphi_a,\varphi_{H'})=\mathbb E B^{[a]}-\mathbb E[(\varphi_a-1)\mathbf1_{\{X\cap H'\ne\varnothing\}}].
$$
Pair inputs interchanging one point of $H'$ and an increasing coordinate of higher priority outside $H'$. The latter replacement can only increase the last expectation. Thus $H'$ may be replaced by $H$ simultaneously in every row. The weights of $\varphi_{\mathrm C}$ and $\varphi_{\mathrm S}$ have means $r_\Delta$ and $x$, respectively. Only the larger is allowed by \eqref{eq.cross_near}, giving \eqref{eq.cross_stability}.

\subsection{Random partitions for three colours}\label{sec.three_case}

Here $p=1/3$, $q=2/3$, $x=5/9$ and $b=4/9$. Colour each coordinate of the enlarged ground set independently and uniformly with $0,1,2$, giving parts $X_0,X_1,X_2$. Independently choose a uniform permutation $(L_0,L_1,L_2)$ of $[3]$. Put
$$
B_i:=B^{[L_i]}(X_i),\qquad K_i:=K^{[L_i]}(X_i),\qquad
\mathbb{E}_0[\cdot]:=\mathbb{E}[\cdot\mid X_0,L_0].
$$
These labelled parts are exchangeable. By cross-feasibility, $K_i=1$ forces $B_j=0$ at one of the other positions.

\paragraph{Orthogonal components.}
We distinguish the coordinates being coloured, called ordinary coordinates, from the random labels. At fixed label, $\chi_i(1)-\chi_i(0)=1/\sqrt{pq}$ gives
$$
\sqrt{pq}\,\partial_i f=\sum_{S\ni i}\widehat f(S)\chi_{S\setminus\{i\}},\qquad
pq\sum_i\|\partial_i f\|_2^2=\sum_{j\ge1}j\|\Pi_j f\|_2^2 .
$$
Here the section norms use the remaining bits. On the full colouring space split each ordinary factor into constants and its mean-zero subspace, then take tensor products. The ordinary support $S$ consists of the mean-zero factors. Conditioning on $X_0$ preserves support since it projects each factor onto constants and the centred indicator of colour zero. The operator $\mathcal R_\rho$ keeps the labels and independently retains each ordinary coordinate with probability $\rho$, resampling it otherwise. It preserves nonnegativity and multiplies support $S$ by $\rho^{|S|}$.

For an orthonormal basis $h_1,h_2$ of the mean-zero functions on uniform $[3]$, if $i\ne j$ then
$$
\mathbb{E}[h_\ell(L_j)\mid L_i]=-\tfrac12 h_\ell(L_i),\qquad
\mathbb{E}[h_\ell(L_i)h_d(L_j)]=-\tfrac12\mathbf{1}_{\{\ell=d\}} .
$$
The six-dimensional space of functions of the permutation therefore splits orthogonally into constants, the two planes
$$
\operatorname{span}\{h_\ell(L_0),h_\ell(L_1),h_\ell(L_2)\},\qquad \ell=1,2,
$$
and the span of the sign of the permutation. Indeed the three vectors in each plane sum to zero and have pairwise inner products $-1/2$. Fixing any one label leaves two permutations of opposite signs. Each plane is isometric, under permutation of positions, to the mean-zero space of one ordinary coordinate. Conditioning on $L_0$ projects it onto $h_\ell(L_0)$ and kills the sign component. Thus between two positions a single nonconstant label factor changes the conditional expectation multiplier to
$$
(-1/2)^{|S|}\cdot(-1/2)=(-1/2)^{|S|+1}.
$$
The extra degree from the label does not enter the sum of ordinary differences.

\paragraph{The quadratic form.}
Read position indices modulo three. For distinct positions $i,j$ put
$$
Q_{ij}:=B_iB_j,\qquad P_{ij}:=K_iK_j+B_iK_j+K_iB_j.
$$
Both vanish unless $B_i=B_j=1$, when $P_{ij}$ is $0,1,3$ according as $K_i+K_j$ is $0,1,2$. The two factors below vanish on $B_0=0$ and $B_0=1$, respectively, so
$$
\langle \mathbb{E}_0[-4Q_{01}+12P_{01}],\mathbb{E}_0[B_1-Q_{01}]\rangle=0.
$$
We add two nonpositive terms to control the labels. Define
$$
\mathcal D_L f:=\mathbb E[f\mid X_0,L_0,L_1,L_2]-\mathbb E_0[f],\qquad
\mathcal D_0 f:=\mathbb E_0[f]-\mathbb E[f\mid X_0].
$$
For two vectors $v,w\in\mathbb R^2$ put
$$
\mathcal H(v,w):=
\begin{pmatrix}v\\w\end{pmatrix}^{\!\top}
\begin{pmatrix}
0&0&-5&-3\\
0&0&-4&-4\\
-5&-4&6&3\\
-3&-4&3&4
\end{pmatrix}
\begin{pmatrix}v\\w\end{pmatrix}.
$$
Take $v:=\mathcal D_L(B_1,K_1)$ and $w:=\mathcal D_L(Q_{01},P_{01})$. According as position zero has level $0,1,2$, the vector $w$ equals $0,v,(v_1,v_1+2v_2)$, respectively. Indeed $Q_{01}=B_0B_1$ and $P_{01}=K_0 B_1+(B_0+K_0)K_1$, with $B_0,K_0$ fixed under both conditionings. Substitution gives $0,-4(v_1+v_2)^2,0$ for the form, whence
$$
\mathcal J:=\mathbb E[\mathcal H(v,w)]\le0 .
$$
The second term is
$$
\mathcal J':=\frac12\left\langle \mathcal D_0 K_0,\
\mathcal D_0\{B_0-3K_0+3(P_{01}-2Q_{01}+B_1-K_1)\}\right\rangle\le0 .
$$
Indeed fix $X_0$ and let $b_a',k_a'$ be the conditional means of $B_1,K_1$ given $X_0,L_0=a$. The conditional mean of the expression in braces at levels $0,1,2$ is respectively
$$
3(b_a'-k_a'),\qquad 1-3b_a',\qquad -2+3k_a' .
$$
If $\varphi_a(X_0)=2$, at most one other position is positive, so $k_a'\le1/2$ and the last value is below every value of the first kind. If another label $b'$ has level one, let $c'$ be the remaining label and $U,W$ the remaining parts. Assigning $a$ and then $b'$ to position zero gives
$$
B^{[b']}(U)+B^{[c']}(W)\le1,\qquad B^{[a]}(U)+K^{[c']}(W)\le1 .
$$
Lower the first summand to $K^{[b']}(U)$, add, take expectations and divide by two. Exchangeability gives $k_a'+b_{b'}'\le1$, so $-2+3k_a'\le1-3b_{b'}'$. Thus the conditional covariance over labels with $K_0$ is nonpositive.

Fix an ordinary coordinate $e$, put $Y_i:=X_i\setminus\{e\}$ and set
$$
\begin{aligned}
D_B&:=|\partial_eB^{[L_0]}(Y_0)|,\qquad D_K:=|\partial_eK^{[L_0]}(Y_0)|,\\
H_e&:=\mathbb{E}\big[D_K(K^{[L_1]}+B^{[L_1]})(Y_1)+D_B K^{[L_1]}(Y_1)\mid Y_0,L_0\big].
\end{aligned}
$$
Here $H_e$ is the conditional mean absolute change of $P_{01}$ on moving $e$ from position two to zero. If $D_K=1$, use the section giving level two at zero, assigning $e$ there or leaving it uncovered. If both other positions are positive they must both have level one by \eqref{eq.cross_feasible}. In every case their values sum to at most two. If $D_B=1$, use the section making position zero positive. At most one other position has level two. Conditional exchangeability of the two other labelled parts now gives $2H_e\le2D_K+D_B$, so
$$
\mathcal I:=\frac29\sum_e\int_0^1
\langle\mathcal R_\rho(12D_B+6D_K),2H_e-2D_K-D_B\rangle\,d\rho\le0 .
$$
The inner product uses $(Y_0,L_0)$ and resampling keeps $L_0$ fixed.

For $z=(z_B,z_K)$, $w=(w_B,w_K)$ and $u=(u_Q,u_P)$ put
$$
\begin{aligned}
\mathcal A(z,w)&:=38z_Bw_B+37z_Bw_K+27z_Kw_K,\\
\mathcal B(z,w)&:=25z_Bw_B+38z_Bw_K+17z_Kw_K,\\
\mathcal C(z,u)&:=(-8z_B+21z_K)u_Q+(-32z_B-31z_K)u_P,\\
\mathcal D(z,u)&:=(6z_B+2z_K)u_Q+12z_B u_P .
\end{aligned}
$$
With $F_i:=(B_i,K_i)$ and $G_{ij}:=(Q_{ij},P_{ij})$ define
$$
\begin{aligned}
\mathcal R&:=\mathbb{E}\big[\mathcal A(F_0,F_0)+\mathcal B(F_0,F_1)+\mathcal C(F_0,G_{01})
+\mathcal D(F_0,G_{12})+4|G_{01}|^2\big],\\
\mathcal Q&:=\mathcal R+\langle \mathbb{E}_0[-4Q_{01}+12P_{01}],\mathbb{E}_0[B_1-Q_{01}]\rangle
+\mathcal I+\mathcal J+\mathcal J'\le\mathcal R .
\end{aligned}
$$
We now bound the contribution to $\mathcal Q$ from each orthogonal component. A difference at $e$ retains only supports containing $e$. Since every row has the same direction at $e$, the common sign converting absolute differences to signed differences cancels in the inner product. We can therefore add the contributions over ordinary supports and the four label spaces.

\begin{lemma}\label{lem.three_energy}
Let $\pi_{ijk}$ be the probability that the three levels in increasing order are $(i,j,k)$. Along any subsequence on which these probabilities converge, either $\pi_{111}\to1$ or $(\pi_{002},\pi_{022})\to(1/3,2/3)$ and
\begin{equation}\label{eq.three_projection}
B_0-\mathbb E_0[Q_{01}]=\tfrac34(Y(X_0)+b)+o_{L^2}(1).
\end{equation}
\end{lemma}

Appendix~\ref{sec.three_check} proves the lemma by identifying the kernels of the forms. The first alternative gives $\bar m\to1$. In the second, $\bar m\to0$ and the left side of \eqref{eq.three_projection} vanishes when $B_0=0$. Integrating the squared error there and averaging over $L_0$ gives $\mathbb E[(1-\overline B)(Y+b)^2]\to0$, as required in \eqref{eq.small_goal}.

\subsection{Complementary pairs for four colours}\label{sec.four_case}

Here $p=1/4$, $q=3/4$, $x=37/64$ and $b=27/64$. We use all pairings of the four labels. Complementation lets us combine two rows into a third position with a prescribed mean and a parity constraint in every degree.

\paragraph{Combining rows.}
For nonempty $I\subseteq[4]$ consider all ordered partitions $(A_i)_{i\in I}$ of $A$, allowing empty parts, with $\varphi_i(A_i)\ge1$ for all $i$. Define $\Psi_I(A)$ as the largest level attained by any part in such a partition, or zero if there is no such partition. In particular $\Psi_{\{i\}}=\varphi_i$.

An increasing coordinate may be added to any part, and a decreasing one removed from the part containing it. Neither operation lowers the value. At level two a new decreasing coordinate may be given to a part at level two, leaving it positive. Hence the directions and the bound on decreasing differences persist. The dual $\psi^\dagger(A):=2-\psi(\Omega\setminus A)$ has the same properties.

For a pair $J$ of labels put $J^c:=[4]\setminus J$. Joining two partitions gives $\Psi_J\le\Psi_{J^c}^\dagger$ by \eqref{eq.cross_feasible}. For each complementary pair choose one side and put $h_J:=\Psi_J$, $h_{J^c}:=\Psi_J^\dagger$. Then for either side
\begin{equation}\label{eq.four_dual}
\Psi_J\le h_J\le\Psi_{J^c}^\dagger,\qquad h_J(A)+h_{J^c}(\Omega\setminus A)=2 .
\end{equation}
For $\{a,c\}=J^c$ the three rows $\varphi_a,\varphi_c,h_J$ are cross-feasible. Indeed on a full partition with the first two rows positive their union has $\Psi_{J^c}$ at least the larger of their levels. Thus if all three are positive they all equal one. A partial partition violating \eqref{eq.cross_feasible} would give a full violation by assigning each missing point to a different part at level two.

Assign each coordinate independently to positions $0,1,2$ with probabilities $p_0=p_1:=1/4$, $p_2:=1/2$, obtaining $X_0,X_1,X_2$. Independently take a uniform permutation of $[4]$ with first two entries $L_0,L_1$ and remaining unordered pair $L_2$. Write $L:=(L_0,L_1,L_2)$ and put
$$
f_0:=\varphi_{L_0}(X_0),\qquad f_1:=\varphi_{L_1}(X_1),\qquad f_2:=h_{L_2}(X_2).
$$
Let $F_i:=(B_i,K_i):=(\mathbf1_{\{f_i\ge1\}},\mathbf1_{\{f_i=2\}})$. Since $X_2$ and its complement have the same law, \eqref{eq.four_dual} gives $\mathbb E[B_2+K_2]=1$. For $i=0,1$ balancing gives $\mathbb E[xB_i+bK_i\mid L_i]=x+o(1)$.

\paragraph{The quadratic form.}
Put $G_{ij}:=F_i\otimes F_j$ with indices $0,1$ for $B,K$, and write $G_h:=G_{ij}$ for $\{i,j,h\}=\{0,1,2\}$ with $i<j$. Set
$$
Z:=(F_0,F_1,F_2,G_0,G_1,G_2)^\top .
$$
Number the entries from $0$ to $17$ in the displayed order, using lexicographic order within tensors. For a level triple $u$ write $Z(u)$ for this deterministic vector. The permutation $\mathfrak s$ induced by exchanging positions $0,1$ swaps $F_0,F_1$ and $G_0,G_1$ and transposes $G_2$.

Appendix~\ref{sec.four_tables} specifies the coefficients below. Starting with the symmetric matrix $A$ and $\mathcal R:=\mathbb E[Z^\top A Z]$, add the following three corrections to obtain $\mathcal Q$.

\paragraph{Conditional projections.}
Let $P_i$ condition on $X_i,L_i$, and $P_i'$ denote conditioning on $X_i,L$ minus $P_i$. Let $j<k$ be the other positions. For $P=P_i,P_i'$ take four vectors of length four,
$$
\begin{aligned}
T&:=P(F_j,F_k),& V&:=P G_{jk},\\
D&:=P[(B_i-K_i)(F_j,F_k)],& E&:=P[K_i(F_j,F_k)].
\end{aligned}
$$
For five matrices $J_1,\ldots,J_5$ of order four let
\begin{equation}\label{eq.four_projform}
\begin{aligned}
\mathcal U(T,V,D,E):={}&2(T-D)^\top J_1D+2(T-E)^\top J_2E\\
&+2D^\top J_3E+2V^\top J_4D+2V^\top J_5E .
\end{aligned}
\end{equation}
The first row of $J_4$ is zero. At $f_i=0$ we have $D=E=0$. At $f_i=1$ we have $D=T$, $E=0$ and only the first entry of $V$ can be nonzero. At $f_i=2$ we have $D=0$, $E=T$ and $V=0$. These claims follow from cross-feasibility for both projections since $f_i$ is measurable given $X_i,L_i$. Thus \eqref{eq.four_projform} vanishes. Sum its expectation over the three positions and both projections, with coefficient sets indexed by $u,v$ for $P_i,P_i'$ respectively.

\paragraph{Exchanging labels.}
For each ordered pair $i\ne j$, exchange one uniformly chosen label from each position, keeping the ordinary coordinates fixed. Denote the new variables by primes. Add
$$
\frac14\sum_{i\ne j}\mathbb E[(F_i-F_i')^\top Y_{ij}(Z-Z')].
$$
Both level triples are feasible and agree at the untouched position. For $ij\in\{01,02,20\}$ the matrices $Y_{ij}$ make each product nonpositive by the enumeration in Appendix~\ref{sec.four_check}. Exchanging $0,1$ gives the other three.

\paragraph{Differences in ordinary coordinates.}
Fix a coordinate $e$. Write $D_{ij}^e$ for the difference between placing it at $i$ and at $j$, fixing all other coordinates and labels. For functions of position $i$ alone this is $\partial_e$. Write $F_{i,0}:=B_i$, $F_{i,1}:=K_i$ and for $a,c\in\{0,1\}$ set
$$
S_{ij}^{ac}:=D_{ik}^e(F_{i,a} F_{j,c})
=(\partial_e F_{i,a})F_{j,c}^0,\qquad \{i,j,k\}=\{0,1,2\}.
$$
The superscript zero means that $j$ does not receive $e$. Put
\begin{equation}\label{eq.four_deficit}
\begin{aligned}
R_i^B&:=\sum_{j\ne i}S_{ij}^{01}-\partial_e B_i,\\
R_i^C&:=\sum_{j\ne i}(S_{ij}^{10}+S_{ij}^{11})-2\partial_e K_i .
\end{aligned}
\end{equation}
Multiplying all differences by the common sign of the direction at $e$ makes $\partial_e F_{i,a}$ and $S_{ij}^{ac}$ nonnegative and $R_i^B,R_i^C$ nonpositive. Indeed if $B_i$ changes, use the section where position $i$ is positive. The other two positions cannot both be at level two even if $e$ is uncovered. If $K_i$ changes, use level two at $i$. Then the other two levels sum to at most two, as in the three-colour argument.

On the remaining coordinates let $T_h$ condition on part $h$ and all labels. Let $\mathcal R_\rho$ resample the bits of part $h$ with retention probability $\rho$, keeping all labels. Let $J_{\mathrm s}$ be the identity and $J_{\mathrm a}$ average over labels. For $\omega\in\{\mathrm s,\mathrm a\}$ set
$$
[U,V]_{h,\rho,\omega}:=\langle T_h U,\mathcal R_\rho J_\omega T_h V\rangle .
$$
Write $\rho=*$ for the integral over $0\le\rho\le1$. The third correction is a nonnegative linear combination of the following terms summed over $e$, with coefficients one quarter of the corresponding integers specified in Appendix~\ref{sec.four_tables},
\begin{equation}\label{eq.four_mark}
\begin{aligned}
&[\partial_e F_{h,a},R_i^r]_{h,\rho,\omega}
&&\text{with index }d(a,r,i,h),\\
&[S_{ij}^{ac},R_i^r]_{i,\rho,\omega}
&&\text{with index }e(a,c,r,i,j),\qquad r\in\{B,C\}.
\end{aligned}
\end{equation}
Here $d,e$ index the two coefficient lists. All the operators preserve nonnegativity, so the correction is nonpositive and $\mathcal Q\le\mathcal R$.

\paragraph{Equality and the centres.}
As before, split each ordinary factor into constants and its mean-zero space and take tensor products. The degree is the size of the ordinary support. Split off constants in the label space as well. Appendix~\ref{sec.four_check} proves the following lemma.

\begin{lemma}\label{lem.four_energy}
Let $\pi$ be the distribution of $(f_0,f_1,f_2)$ after sorting the first two entries in increasing order, and let $\mathcal Q_\varnothing$ be the contribution constant in both coordinates and labels.
\begin{enumerate}
\item If $\mathbb E[xB_i+bK_i]=x$ for $i=0,1$ and $\mathbb E[B_2+K_2]=1$, then $\mathcal Q_\varnothing-\mathcal R\ge0$. Equality requires concentration at $111$ or $\pi=\pi_*$, where
$$
(\pi_{*,002},\pi_{*,020},\pi_{*,022},\pi_{*,220}):=(4,7,12,9)/32 .
$$
All other entries vanish. This is the law obtained by assigning three centres independently with probabilities $(1/4,1/4,1/2)$ and giving level two when the respective counts reach $1,1,2$, and zero otherwise.
\item Each nonconstant component contributes at least a fixed positive constant times the squared norm of its projection orthogonal to the kernel. The only nontrivial kernels are constant in the labels and have ordinary degrees $1,2,3$. On each such support the kernel is spanned by the projection of the eighteen entries of the three-centre construction with that support contained in its centres. Deviations of $o(1)$ in the four row means allow a total error of $o(1)$ in the pure label terms.
\end{enumerate}
\end{lemma}

Pass to a subsequence on which $\pi$ converges. By continuity the constant contribution satisfies $\mathcal Q_\varnothing-\mathcal R\ge-o(1)$. Since $\mathcal Q\le\mathcal R$, the limiting distribution must be one of the two specified, and the sum of squared distances to the respective kernels tends to zero. Concentration at $111$ gives $\bar m\to1$ by uniformity of $L_0$.

If $\pi\to\pi_*$ then $\bar m\to0$. Evaluate $Y=\Pi_1\overline B$ at $X_0$. In the three-centre construction, with $j$ centres in position zero,
$$
3B_0-3\mathbb E[B_0B_1\mid X_0]-\tfrac34\mathbb E[B_0B_2\mid X_0]=j,\qquad
Y=q^2j-b.
$$
For $j=0$ the first identity is immediate. For $j=1,2,3$ substitute $1-(2/3)^{3-j}$ and $\mathbb P(\operatorname{Bin}(3-j,2/3)\ge2)$ for the conditional expectations. Conditioning also on $L_0$ changes neither. Project these identities onto each ordinary support. Every kernel satisfies the resulting homogeneous relation and the constant terms converge by $\pi\to\pi_*$. Conditional expectation contracts the norm and preserves ordinary supports, so summing the squared errors gives
$$
Y+b=q^2\{3B_0-3P_0(B_0B_1)-\tfrac34P_0(B_0B_2)\}+o_{L^2}(1).
$$
The braces vanish when $B_0=0$. Integrating the squared error on this event and averaging over labels gives $\mathbb E[(1-\overline B)(Y+b)^2]\to0$. This proves \eqref{eq.small_goal} and hence \eqref{eq.cross_stability} for four colours.

\subsection{Recurrences for decreasing and increasing coordinates}\label{sec.negative_induction}

Suppose henceforth that $t\ge5$. We assign a cost to each row so that cross-feasibility forces the sum of the costs to be at least $t$. We start with the weakest coordinate in the decreasing order and the strongest in the increasing order. In each case the order lets us compare the four sections obtained by fixing two successive coordinates.

\paragraph{Decreasing coordinates.}
For $k_1,k_2\ge0$ with $1+3k_1+9k_2\le t$ and $0\le a\le d$ put
$$
\begin{aligned}
\chi(h)&:=k_1h^2+k_2h^8,\qquad L_-(a,h):=h-(a-1+ph)\chi(h),\\
T_-(a,d)&:=a+p\max_{0\le h\le\min(1,d-a)}L_-(a,h),\qquad V_-(a):=T_-(a,a+1).
\end{aligned}
$$
For a row in standard form with only decreasing coordinates, start with costs $t,1,0$ at levels $0,1,2$ when there are no coordinates. Otherwise take the weakest coordinate and compute recursively the costs $a,d$ with this coordinate absent and present, respectively. Set $D_-(\varphi):=T_-(a,d)$.

\begin{lemma}\label{lem.negative_cost}
Suppose $R$ is nonincreasing on $[0,\infty)$ with $R(0)=1$, $0<R\le1$ and
\begin{equation}\label{eq.negative_travel}
V_-(a+R(a))-T_-(a,a+R(a))\le R(T_-(a,a+R(a))).
\end{equation}
Then $D_-$ is nonincreasing in the row and unchanged by irrelevant coordinates. Unless the row is one at the empty set and zero elsewhere, its section costs satisfy
\begin{equation}\label{eq.negative_cap}
0\le d-a\le R(a).
\end{equation}
For cross-feasible decreasing rows in common standard form, $\sum_i D_-(\varphi_i)\ge t$.
\end{lemma}
\begin{proof}
Put $A:=k_1+k_2$ and $B:=1+2k_1+8k_2$, so $A+B\le t$. For $0\le h\le1$ we have $\partial_h L_-\le B$ and $\partial_a L_-\ge-A$. With $d$ fixed, take $h$ to be a fixed fraction of $\min(1,d-a)$. The slope in $a$ of each candidate $a+pL_-(a,h)$ is at least $1-p(A+B)\ge0$. Increasing $d$ enlarges the interval of maximisation. Moreover
$$
0\le T_-(a,d)-a\le pB(d-a)\le d-a .
$$
The asserted monotonicity follows by induction and $T_-(a,a)=a$.

For one coordinate \eqref{eq.negative_cap} follows from the difference bound and $R(0)=1$. For two or more, use the weakest and next weakest coordinates in that order to index four section costs. By priority, $d_{00}\le d_{10}\le d_{01}\le d_{11}$. If the section with the weakest point absent is exceptional, the present section is either identical or zero, so the coordinate is irrelevant or the row itself is exceptional. Otherwise let $v:=d_{00}$, $w:=d_{01}$. Induction gives $w\le v+R(v)$ and
$$
a=T_-(v,w),\qquad d=T_-(d_{10},d_{11})\le V_-(w).
$$
The slopes of $V_-$ are at least $1-pA$ and those of $T_-(v,\cdot)$ at most $pB$. Thus $V_-(w)-T_-(v,w)$ is nondecreasing in $w$. Increasing $w$ to $v+R(v)$ and using \eqref{eq.negative_travel} gives
$$
d-a\le V_-(v+R(v))-T_-(v,v+R(v))\le R(T_-(v,v+R(v)))\le R(a).
$$

For the total cost, with no coordinates some row is zero or every row is one. If no row can reach two, each costs at least one. Otherwise put $h:=\min_i(d_i-a_i)$, which is at most one by \eqref{eq.negative_cap} for a row attaining two. Give the weakest coordinate to a minimising row. Cross-feasibility persists, so induction gives $\sum_i a_i+h\ge t$. Using this $h$ in every maximum yields
$$
\begin{aligned}
\sum_i D_-(\varphi_i)-t
&\ge\sum_i a_i+h-t-p\chi(h)\sum_i(a_i-1+ph)\\
&=(1-p\chi(h))\left(\sum_i a_i+h-t\right)\ge0 .
\end{aligned}
$$
\end{proof}

\paragraph{A correction at the endpoints.}
The following truncation allows us to rescale the costs without losing the sum inequality.

\begin{lemma}\label{lem.rare_price}
For cross-feasible decreasing rows as above let $D_i:=D_-(\varphi_i)$, $0\le\theta\le1-1/s$ and $u_i:=\mathbb E w_\theta(\varphi_i)$. For $0\le\eta<1$ and $0<\tau\le1/50$ put
\begin{equation}\label{eq.universal_clip}
P_i:=\max\left\{\min\left(\frac{D_i-\eta}{1-\eta},t-\min(\tau,\tfrac53s^3u_i)\right),\min(\tau,\tfrac52(1-u_i))\right\}.
\end{equation}
Then $P_i\in[0,t]$ is nonincreasing in the row and $\sum_i P_i\ge t$.
\end{lemma}
\begin{proof}
The range and monotonicity follow from the formula. If no rescaled cost is lowered, the sum is at least $(\sum_i D_i-t\eta)/(1-\eta)\ge t$. Otherwise some $P_i\ge t-\tau$. If the sum were less than $t$, every other $P_j$ would be less than $\tau$, giving
$$
R:=\sum_{j\ne i}(1-u_j)\le\tfrac25\sum_{j\ne i}P_j<1/125.
$$
Assign each point independently and uniformly to a row. When row $i$ is positive, another row is zero or all rows are one. Since $s(1-\theta)\ge1$, the other weight deficits sum to at least one. Apply Lemma~\ref{lem.two_rows} to the weight at $i$ and the other deficits to get
$$
\sum_{j\ne i}P_j\ge\tfrac52 R\ge\tfrac53s^3u_i\ge t-P_i,
$$
a contradiction.
\end{proof}

\paragraph{Increasing coordinates.}
Start with any cost $P\in[0,t]$ on decreasing rows that is nonincreasing in the row, ignores irrelevant coordinates and sums to at least $t$ on cross-feasible systems in common standard form. For a row with increasing coordinates, let $a,v$ be the recursive costs with the strongest increasing coordinate absent and present. Take $c:=T_+(a,v)$ as the parent cost, where $T_+$ is nondecreasing in each argument and $v\le c\le a$. This preserves monotonicity and invariance under irrelevant coordinates.

\begin{lemma}\label{lem.positive_price}
Suppose a nonnegative function $\psi$ satisfies, for each update and every $h\ge a-v$,
\begin{equation}\label{eq.pos_motion}
a-c\le p\{h+(c-1)\psi(h)\}.
\end{equation}
Then cross-feasibility gives $\sum_iP_i\ge t$.

In addition, let $u$ be a row statistic whose value is the average of its section values with weights $q,p$. Write $P^{+}$ for the cost with the strongest increasing coordinate present, taking $P^{+}:=P$ when none remain. Suppose $U$ is nonincreasing in its second variable and $u\le U(P,P)$ when there are no increasing coordinates. Then $u\le U(P,P^{+})$ provided that for $0\le r\le e\le a\le t$, with $v:=T_+(e,r)$ and $c:=T_+(a,v)$,
\begin{equation}\label{eq.pos_bound}
U(c,v)\ge qU(a,e)+pU(v,r).
\end{equation}
\end{lemma}

\begin{proof}
Give the strongest increasing coordinate to a row attaining $h:=\max_i(a_i-v_i)$. By induction $\sum_i a_i-h\ge t$. Summing \eqref{eq.pos_motion} gives
$$
(1+p\psi(h))\left(\sum_i c_i-t\right)\ge\sum_i a_i-h-t\ge0.
$$
For the second assertion use induction on the number of increasing coordinates, appending an irrelevant one if only one remains. Fixing the first two gives $\varphi^{00}\le\varphi^{01}\le\varphi^{10}\le\varphi^{11}$. Put $a:=P(\varphi^0)$, $e:=P(\varphi^{10})$ and $r:=P(\varphi^{11})$. Then $a\ge P(\varphi^{01})\ge e\ge r$, $P^{+}=v$ and $P=c$. The section bounds give
$$
u\le qU(a,P(\varphi^{01}))+pU(v,r)\le qU(a,e)+pU(v,r)\le U(c,v).
$$
\end{proof}

\paragraph{A family of updates.}
Let $T$ be differentiable on $[0,1]$ with
$$
\begin{aligned}
&T(0)=0,\qquad T(1)=1,\qquad 0\le T'\le 2,\\
&(1-y)(T(z)-T(y))\le z-y\qquad(0\le y\le z\le1).
\end{aligned}
$$
The last inequality gives $T(z)\le z$ at $y=0$ and $(1-y)T'(y)\le1$ as $z\downarrow y$. For convex $T$ it follows from the chord joining $y$ to $1$. For $0\le v\le a\le t$ put $h:=a-v$. To maintain monotonicity for large $v$, use
$$
\begin{aligned}
\sigma(v)&:=\min\{1,s/(2v)\}\quad(v>0),\qquad \sigma(0):=1,\\
\psi(h)&:=\begin{cases}T(qh)/q,&qh\le1,\\ h,&qh\ge1,\end{cases}\\
\psi_*(h,v)&:=\begin{cases}\sigma(v)\psi(h),&qh\le1,\\ h-(1-\sigma(v))/q,&qh\ge1,\end{cases}\\
c&:=T_+(a,v):=\frac{qa+pv+p\psi_*(h,v)}{1+p\psi_*(h,v)} .
\end{aligned}
$$
Since $0\le\psi_*\le\psi\le h$, we have $v\le c\le a$ and
$$
a-c=p\{h+(c-1)\psi_*(h,v)\}.
$$
Indeed $c-v=(qh-p(v-1)\psi_*)/(1+p\psi_*)\ge0$ since $v\le t$, and $a-c\ge p(h-\psi_*)$. Writing $W:=\psi_*(a-v,v)$, differentiation gives
$$
(1+pW)c_a=q-p(c-1)W_a,\qquad
(1+pW)c_v=p-p(c-1)W_v.
$$
For $c\ge1$ we have $W_v\le0$. If $qh\le1$ then $c\le v+qh$, so $c-1\le v$ and $p(c-1)W_a\le2pv\sigma(v)\le q$. For $qh\ge1$ use $W_a=1$ and $c\le t$. When $c<1$ we have $\sigma(v)=1$ and $c\ge v+qh$, so $W_a=-W_v=T'(qh)$ and $(1-c)T'(qh)\le1$. Both derivatives are therefore nonnegative throughout the pieces, which agree at the boundaries.

To check \eqref{eq.pos_motion} replace $h$ by any $H'\ge h$. For $c\ge1$ use $\psi_*\le\psi$ and monotonicity of $\psi$. For $c<1$ and $qH'\le1$ we have
$$
(1-c)(\psi(H')-\psi(h))\le(1-qh)(T(qH')-T(qh))/q\le H'-h .
$$
If $qH'>1$ first compare up to $1/q$, beyond which $H'+(c-1)\psi(H')=cH'$ is nondecreasing. This proves \eqref{eq.pos_motion}.

\paragraph{Allocating the strongest coordinates.}
Write $\varphi_{i,A}$ for the section of row $i$ with the input on $H$ fixed at $A\subseteq H$. For every ordered partition $(A_i)_{i=1}^t$ of $H$, adjoining the $A_i$ to a partial partition outside $H$ preserves the number of uncovered points. Hence Lemma~\ref{lem.positive_price} gives
\begin{equation}\label{eq.slot_partition}
\sum_{i=1}^t P(\varphi_{i,A_i})\ge t.
\end{equation}
Moreover, for $A\subsetneq H$ and $j\in H\setminus A$,
\begin{equation}\label{eq.slot_shadow}
P^{+}(\varphi_{i,A})\ge P(\varphi_{i,A\cup\{j\}}).
\end{equation}
Indeed replace the strongest increasing point outside $H$ by $j$, then allow the replaced point to be present again. Neither operation decreases the function, so neither increases the cost. If there is no outside point use monotonicity alone.

We shall average \eqref{eq.slot_partition} with a different distribution of the number of points for each row. The following construction gives the necessary joint distribution.

\begin{lemma}\label{lem.allocation_five}
Let $t\ge3$, $|H|=s=t-1$ and $\varnothing\ne I\subseteq\{2,\ldots,s\}$. Put
$$
\overline r_l:=\min_{1\le m\le l}\frac{1-mp}{m(l+1-m)} .
$$
Given caps $r_l^*\ge0$ with $\sum_{l\in I}r_l^*/\overline r_l\le1$, choose $r_l\in[0,r_l^*]$ separately for each row, suppressing the row index. Set
$$
r_1:=q-\sum_{l\in I}l r_l,\qquad r_0:=p+\sum_{l\in I}(l-1)r_l.
$$
There is a random ordered partition of $H$ among the $t$ rows giving each row its prescribed count distribution on $\{0,1\}\cup I$, with a uniform subset conditional on its count.
\end{lemma}
\begin{proof}
The prescribed masses sum to one and give mean $q$. Taking $m=1$ gives $l\overline r_l\le q$, so $\sum_l l r_l\le q$. First allow just one extra count $l$ and prescribe probability zero or $\overline r_l$ in each row. Independent randomisation of these prescriptions will give every intermediate probability.

Suppose $m$ rows prescribe $\overline r_l$. If $m=0$ leave one uniformly chosen row empty and give each other row one point. Otherwise write $m=ul+m_0$ with $1\le m_0\le l$ and put $d:=l+1-m_0$. Among the remaining $t-m$ rows leave $J$ uniformly chosen rows empty and give the rest one point each. Take $\mathbb E J=1-mp$, using values $0,d$ if $d\le t-m$, values $0,1$ if $0<t-m<d$, and zero if $m=t$.

Distribute the remaining $m-1+J$ points to the designated rows in groups of $l$ and then singletons, permuting the counts uniformly. For $J\le1$ there are at most $m$ points. For $J=d$ there are $u+1\le m$ full groups and no remainder. The designated rows receive $mq$ points in expectation and each other row is empty with probability $p$, so every row has mean $q$.

If $d\le t-m$ the probability of count $l$ for a designated row is
$$
\frac{u+(1-mp)/d}{m}
=\frac{ul}{m}\frac1l+\frac{m_0}m\frac1{m_0d}-\frac pd
\ge\frac{1-m_0p}{m_0d}\ge \overline r_l ,
$$
since $m_0d\ge l$. If $t-m<d$ then $m_0\le l-(t-m)$, hence $m_0/m\le l/t$. The probability is at least $u/m=(1-m_0/m)/l\ge(1-lp)/l\ge\overline r_l$. Mix with the uniform single empty row construction to reduce this probability to $\overline r_l$, preserving every mean.

Finally use the construction for $l$ with probability $r_l^*/\overline r_l$, prescribing $\overline r_l r_l/r_l^*$ in each row and skipping zero caps. Use the single empty row construction with the remaining probability. The mean determines the two outstanding masses at zero and one. A uniform permutation of $H$ supplies the required subsets.
\end{proof}

\subsection{A common cost for the two allocations}\label{sec.two_orders}

Fix a critical offset and take the rows of Lemma~\ref{lem.rainbow_transfer}. Keep $V$ for the $\Delta$ points removed there. In the remaining set take the strongest $s$ increasing coordinates $H$ and the strongest $s$ decreasing coordinates $L$, padding at the weak end if necessary. We use the same cost $P$ in two ways. Allocating $H$ or $L$ first and then averaging the costs of the resulting sections gives $P_H$ or $P_L$, each with sum at least $t$ over the rows. We shall bound a weighted average of the two by one in each row and identify equality. The table gives the cases needed.

\begin{center}
\begin{tabular}{@{}lll@{}}
\toprule
Colours & Clique endpoint & Star endpoint\\
\midrule
$5$ & Spectral estimate in Section~\ref{sec.five_clique} & Allocate $H$\\
$6,7,8$ & Allocate $H,L$ & Allocate $H$\\
$t\ge9$ & Allocate $H,L$ & Allocate $H,L$\\
\bottomrule
\end{tabular}
\end{center}
When only $H$ is allocated put $P_L:=1$. The two partitions may be sampled separately.

\paragraph{Four states.}
Besides $B,K$ use an indicator $J$ with the same directions and priority orders such that
$$
J\le K,\qquad J(X)=1\ \Longrightarrow\ K(X\cup\{j\})=1\quad(j\notin X).
$$
In the construction of Lemma~\ref{lem.rainbow_transfer}, let $J(X)$ indicate that the Boolean function accepts $X$ together with some two distinct points of $V$. Replacing one of those two points by a decreasing coordinate outside $V$ proves the extra implication for that direction. For increasing coordinates it follows from monotonicity. The witnesses also preserve the orders.

For $0<\theta<x<\alpha<1$ as in Appendix~\ref{sec.cross_checks}, set
$$
g_*:=\theta B+(\alpha-\theta)K,\qquad
g:=g_*+(1-\alpha)J=w_\theta(\varphi)-(1-\alpha)(K-J).
$$
The four states have weights $0,\theta,\alpha,1$ according as the level is zero, one, two with $J=0$, or two with $J=1$.

All probabilities are first computed on the finite product spaces. Pass to a subsequence along which the bounded quantities below converge and use the same letters for their limits. Even taking all sections on $H\cup L$ involves only finitely many choices since $t$ is fixed. Denote the limiting probabilities of levels zero, one and two in a row by $d,m,\kappa$ and put
$$
g_x:=w_x(\varphi)-(1-\alpha)(K-J),\qquad e:=d+\kappa=1-m .
$$
At level one the original Boolean success probability is $r_\Delta$. When $K=1,J=0$ at most one point of $V$ can be selected, so this probability is at most $q^\Delta+\Delta pq^{\Delta-1}=r_\Delta(1+\Delta/s)$. By Appendix~\ref{sec.cross_checks},
$$
\alpha\ge\max\{x(1+\Delta_{\mathrm C}/s),\ r_{\mathrm S}(1+\Delta_{\mathrm S}/s)\}.
$$
At the clique endpoint the contribution outside level one must be at least $r_{\mathrm C}(1-m)=r_{\mathrm C}e$. On these states $g_x$ dominates the conditional success probability times $\min\{1,\alpha/(r_{\mathrm C}(1+\Delta_{\mathrm C}/s))\}$. At the star endpoint it dominates the success probability everywhere, with a gain of $x-r_{\mathrm S}$ at level one. Put
$$
\begin{aligned}
\gamma_{\mathrm C}&:=\min\{r_{\mathrm C},\alpha/(1+\Delta_{\mathrm C}/s)\}-x,\\
\delta_0&:=x-\theta,\qquad
\rho(e):=\begin{cases}
\gamma_{\mathrm C} e,&\Delta=\Delta_{\mathrm C},\\
(x-r_{\mathrm S})(1-e),&\Delta=\Delta_{\mathrm S} .
\end{cases}
\end{aligned}
$$
Thus $\rho(e)\ge0$ and
\begin{equation}\label{eq.base_rates}
\begin{aligned}
\mathbb E g_x&\ge x+\rho(e),&\quad \mathbb E g&\ge x-\delta_0(1-e)+\rho(e),\\
d+(1-\alpha)\mathbb E[K-J]&\le be-\rho(e),& \kappa&\ge xe+\rho(e).
\end{aligned}
\end{equation}
Indeed $\mathbb E g=\mathbb E g_x-\delta_0m$ and $\mathbb E g_x=\kappa+xm-(1-\alpha)\mathbb E[K-J]$. At the clique endpoint we also have $\kappa\ge r_{\mathrm C}e$ by bounding the success probability at level two by one. In estimating fees we may replace $\rho$ by any nonnegative lower bound. At the star endpoint for $5\le t\le8$ we have $r_{\mathrm S}\le\theta$, so $\mathbb E g\ge x$.

\paragraph{Two bounds on decreasing rows.}
Use $k_1,k_2,R$ from Appendix~\ref{sec.cross_checks}, which verifies \eqref{eq.negative_travel} and the hypotheses of Lemma~\ref{lem.negative_cost}. The two nonincreasing functions $F_-,G_-$ there satisfy $F_-\ge G_-$, $F_-(0)=1$, $G_-(0)=\alpha$, $F_-(1)=G_-(1)=\theta$ and are nonnegative at $t$. We claim
\begin{equation}\label{eq.flag_mean}
\mathbb E g\le F_-(D_-(\varphi)),\qquad
\mathbb E g_*\le G_-(D_-(\varphi)).
\end{equation}
Write $a,d'$ for the costs of the absent and present sections in a decreasing update. Choose a maximiser $h$ for $L_-(a,h)$ and put $u:=a+pL_-(a,h)$. Take $z:=a+h$ in the ordinary case and $z:=d'=t$ for the exception in Lemma~\ref{lem.negative_cost}. The comparisons verified in Appendix~\ref{sec.cross_checks} are
\begin{equation}\label{eq.flag_motion}
\begin{aligned}
G_-(u)&\ge qG_-(a)+pG_-(z),\\
F_-(u)&\ge q\min\{F_-(a),F_-^{(1)},F_-^{(2)}\}+pF_-(z),\\
F_-^{(1)}&:=G_-(a)+\frac{1-\alpha}{\alpha}G_-(z),\\
F_-^{(2)}&:=G_-(a)+\frac{1-\alpha}{\alpha-\theta}
 \left(G_-(z)-\frac{\theta}{\alpha-\theta}(G_-(a)-\theta)\right).
\end{aligned}
\end{equation}
The last bound retains the weight at level one when a two drops to a one.

We prove the induction step allowing the same nonnegative addition to both means. Suppose the two bounds hold on section $i=0,1$ with an addition $\mathcal E_i\le\theta\mathbb P(\varphi^i=0)$, and set $\mathcal E:=q\mathcal E_0+p\mathcal E_1$. Write $u_i:=\mathbb E[g_*^i]+\mathcal E_i$, $\kappa_i:=\mathbb E K^i$. Since $J^0\le K^1$ and a two cannot fall to zero,
$$
\begin{aligned}
\mathbb E[g^0]+\mathcal E_0&\le u_0+(1-\alpha)\kappa_1,\\
u_0&\le\theta+(\alpha-\theta)\kappa_0,\qquad
u_1\ge\theta\kappa_0+(\alpha-\theta)\kappa_1 .
\end{aligned}
$$
Using $\kappa_1\le u_1/\alpha$ gives $F_-^{(1)}$. Eliminating $\kappa_0$ gives
$$
\kappa_1\le\frac1{\alpha-\theta}\left(u_1-\frac{\theta}{\alpha-\theta}(u_0-\theta)\right).
$$
After substitution the coefficient of $u_0$ in the bound on $\mathbb E[g^0]+\mathcal E_0$ is nonnegative since $\theta(1-\alpha)\le(\alpha-\theta)^2$. Thus we may use $u_0\le G_-(a)$ and $u_1\le G_-(d')\le G_-(z)$, giving $F_-^{(2)}$. Averaging and applying \eqref{eq.flag_motion} proves the induction step. Starting with constant functions and zero additions proves \eqref{eq.flag_mean}.

\paragraph{The gain from forbidden pairs and triples.}
Number $L$ from strongest to weakest. Fix the input $Y$ outside $L$ and let $Z$ have law $\mu_p$ on $L$. Call $A\subseteq L$ admissible if $\varphi(Y\cup A)>0$. Group the points according to the largest admissible set containing them, distinguishing no such set, a singleton, a pair and size at least three. Replacing a stronger point in a witness by a weaker one preserves admissibility, and if both already occur the witness suffices. Thus these four groups occur in order. Write $h,j,k'$ for the first three cumulative sizes, with $0\le h\le j\le k'\le s$.

Let $d_Y,m_Y$ be the conditional probabilities of levels zero and one. Define
$$
D(h,j,k'):=1-q^{k'}-b\left(\frac{k'-h}{s}
 +\frac{k'-j}{s}\left(1-\frac{k'+j+1}{2s}\right)\right).
$$
Then $d_Y\ge D(h,j,k')$. Indeed an admissible set meeting the first $k'$ points is one of $k'-h$ singletons or a pair meeting the third group. There are at most $\binom{k'-j}2+(k'-j)(s-k')$ such pairs. Each specified singleton or pair has probability $b/s$ or $b/s^2$, respectively.

If $\varphi(Y)=0$ then $d_Y=1$, and if $\varphi(Y)=1$ then $m_Y=1-d_Y$. For $\varphi(Y)=2$ we have $h=0$ and
$$
m_Y\ge \frac b{1-2b}d_Y .
$$
Indeed take the first $\operatorname{Bin}(s,p)$ points of an independent uniform ordering. If the first zero occurs at length $l$, then $l\ge2$ and the preceding level is one. The successive ratios of binomial masses decrease. Hence the tail starting at $l$ divided by the mass at $l-1$ is at most the tail starting at two divided by the mass at one, namely $(1-2b)/b$. Average over the orderings.

We now retain an explicit addition $\mathcal E(Y)$ throughout the decreasing induction. Put $A_0:=1$, $A_{i+1}:=T_-(A_i,t)$ and for $0\le h\le j\le s$ start at $a_{h,h}:=A_h$ and iterate
$$
a_{h,l+1}:=T_-(a_{h,l},A_l)\qquad(h\le l<j).
$$
Starting at $a'_{0,0}:=0$ gives $a'_{0,j}$ by the same recurrence. The cost $a_{h,j}$ is for a row on the first $j$ points equal to one at the empty set and at the last $j-h$ singletons and zero elsewhere. The second, used only when $h=0$, changes the empty level to two. Indeed selecting the last allowed singleton forces the earlier input to be empty, giving cost $A_l$.

For $1\le j\le s$ put
$$
\mathcal E_{-}(h,j):=q^{s-j}\left(G_-(a_{h,j})-\theta q^j\left(1+\frac{j-h}s\right)\right).
$$
When $h=0$ take the minimum also with $q^{s-j}(G_-(a'_{0,j})-q^j(\alpha+\theta j/s))$. Put $\mathcal E_-(0,0):=0$. These quantities are nonnegative by \eqref{eq.flag_mean}. We may decrease any of them or their sum to a nonnegative lower bound. Set $\mathcal E(Y):=0$ when $\varphi(Y)=0$ or $j=0$, and otherwise set
\begin{equation}\label{eq.prefix_extra}
\mathcal E(Y):=\min\left\{\frac1{16},\frac{D(h,j,k')}{4},
 \mathcal E_{-}(h,j)+\frac1s\sum_{l=j+1}^{k'}\min_{j\le i<l} \mathcal E_{-}(i,l-1)\right\}.
\end{equation}

To justify this addition, first run the induction on $L$. If a singleton gave level two, every other point could join it in an admissible pair, contradicting $j>0$. Therefore $J(Y)=0$ and $g=g_*$ on the whole section. When the last $s-j$ points are absent the remaining row is one of the two just described. The linear bound $G_-(u)\ge qG_-(a)+pG_-(d')$ carries any gain in a subtree to the root multiplied by the probability of reaching it. This gives the term $\mathcal E_-(h,j)$.

For $j<l\le k'$ consider instead the subtree with last selected point $l$. On the first $l-1$ points the empty input has level one, only singletons can also be positive and the first $j$ are forbidden. Hence the first model applies with $j\le i\le l-1$ forbidden points. This subtree has probability $pq^{s-l}=q^{s-(l-1)}/s$. All the subtrees used are disjoint, giving \eqref{eq.prefix_extra}. Since $F_-\ge G_-$ and the weights here coincide, we can add this gain to both means. The bound $\mathcal E(Y)\le d_Y/4$ allows the induction with additions to continue through the remaining decreasing coordinates. Thus with the increasing bits fixed,
\begin{equation}\label{eq.neg_enhanced}
\mathbb E[g]+\mathbb E \mathcal E(Y)\le F_-(D_-(\varphi)).
\end{equation}

\paragraph{A further gain.}
For $t\in\{6,7,8,9,11,13,15\}$ we strengthen the estimate when $j>0$ and $\varphi(Y)>0$. Write $\mathcal E_{\mathrm{base}}$ for the third entry in \eqref{eq.prefix_extra}, allowing nonnegative lower bounds for its terms, and put
$$
A_{j,k'}:=q^{k'}-b+\frac{b(k'-j)(s-k')}{s^2}.
$$
This is the probability of a nonempty set entirely beyond $k'$ or a pair with one point in the third group and one beyond $k'$. None was counted as forbidden in $D_0:=D(h,j,k')$. Thus the admissible mass among them is at least $A_{j,k'}-(d_Y-D_0)$.

Fix a nonempty input beyond $j$ whose last point lies beyond $k'$. If positive with the first $j$ points absent, it has level one and none of those first $j$ points can be added. The conditional success probability is $q^j$ and the gain is $G_-(A_j)-\theta q^j$, at least $\mathcal E_-(j,j)/b$ times that probability. These subtrees are disjoint from the earlier ones. For the indicated values of $t$ add
$$
\frac{\mathcal E_{-}(j,j)}b\big(A_{j,k'}-(d_Y-D(h,j,k'))\big)_+
$$
to the third entry before taking the minimum.

For later use choose $C_{j,k'}\ge0$ with
$$
C_{j,k'}\le A_{j,k'} \mathcal E_{-}(j,j)/b,\qquad
\mathcal E_{\mathrm{base}}+C_{j,k'}\le\min(1/16,D_0/4).
$$
For $j=0$ use $\mathcal E_{\mathrm{base}}=C_{0,k'}=A_{0,k'}:=0$, and when the extra gain is unused take $C_{j,k'}:=0$. For every $z\ge0$ we have, on $\varphi(Y)>0$,
\begin{equation}\label{eq.extra_dual}
\mathcal E(Y)+z d_Y\ge \mathcal E_{\mathrm{base}}+zD_0+\min(C_{j,k'},z A_{j,k'}).
\end{equation}
Indeed as $w:=d_Y-D_0$ runs from zero to $A_{j,k'}$, the extra gain is bounded below by the line from $C_{j,k'}$ to zero, which respects both caps. After adding $zw$ the minimum occurs at an endpoint. Beyond this interval $zw$ alone covers the extra term.

\paragraph{One cost for both allocations.}
With all increasing coordinates fixed put $u_0:=\mathbb E w_\theta(\varphi)$ and use \eqref{eq.universal_clip} with $\eta$ from Appendix~\ref{sec.cross_checks} and $\tau:=1/50$. Since $\theta<x<2/3$, Lemma~\ref{lem.rare_price} gives $\sum_iP_i\ge t$. To control the mean take the nonnegative function $U(c,v)$ on $0\le v\le c\le t$ of Appendix~\ref{sec.positive_aux}. It is nonincreasing in $v$ and satisfies
$$
\begin{aligned}
U(c,c)&\ge F_-(\eta+(1-\eta)c) && (0\le c\le t-\tau),\\
U(c,c)&\ge 1-3c/10 && (0\le c\le\tau),\\
U(c,c)&\ge (1-pc)/s^2 && (t-\tau\le c\le t).
\end{aligned}
$$
We claim $\mathbb E g+\mathbb E\mathcal E(Y)\le U(P,P)$. If the first entry of the maximum in \eqref{eq.universal_clip} is active and $P\le t-\tau$, use $D_-\ge\eta+(1-\eta)P$ and \eqref{eq.neg_enhanced}. If the second is active then $\mathcal E(Y)\le d_Y/4$ gives
$$
\mathbb E g+\mathbb E\mathcal E(Y)\le u_0+(1-u_0)/4\le1-3P/10 .
$$
Finally $P>t-\tau$ implies $u_0\le3(t-P)/(5s^3)$. If $\mathcal E(Y)>0$, the event $Z=\varnothing$ alone contributes at least $b\theta$ to the conditional mean of $w_\theta$. Using $b>0.367$, $\theta>0.577$ and $q\ge4/5$ gives
$$
\begin{aligned}
\mathbb E g+\mathbb E \mathcal E(Y)
 &\le\left(1+\frac1{16b\theta}\right)u_0\le\frac{39(t-P)}{50s^3}\\
 &\le\frac{q(t-P)}{s^3}=\frac{1-pP}{s^2}\le U(P,P).
\end{aligned}
$$
For increasing coordinates take $T(z):=z^2\Phi_{+}(z)$ in the update of Section~\ref{sec.negative_induction}, where $\Phi_{+}$ is the cubic spline in Appendix~\ref{sec.positive_aux}. Appendix~\ref{sec.pair_check} verifies \eqref{eq.pos_bound}. Lemma~\ref{lem.positive_price} now gives
\begin{equation}\label{eq.double_price}
\sum_i P_i\ge t,\qquad
\mathbb E g+\mathbb E \mathcal E(Y)\le U(P,P^{+}).
\end{equation}
The first bound applies to every cross-feasible system in common standard form. The second applies row by row. The addition is averaged over increasing coordinates with the original probabilities, so it needs no monotonicity. For any other four-state row we may always take the addition to be zero.

\subsection{The five-colour clique}\label{sec.five_clique}

For $t=5$, $\Delta=\Delta_{\mathrm C}=2$ we have $r_{\mathrm C}=0.64$, $\alpha=0.96$ and $\theta=0.5774$. Thus \eqref{eq.base_rates} gives in each row
$$
\kappa\ge0.64 e,\qquad \mathbb E g\ge0.5774+0.0626 e .
$$
Let $\bar\kappa,\bar d,\bar e$ be the row averages. We first show that either $\bar e=0$ or $\bar e>0.39$.

Choose a uniform row $i$ independently of $X\sim\mu_p$. On $(i,X)$ the indicators $K,1-B$ record levels two and zero. Let $A$ average over a uniform other row $j$ and its part $X'$ in an independent uniform colouring conditional on part $i$ being $X$. A two forces a zero elsewhere, so $\mathbb E K\le s\langle K,A(1-B)\rangle$. The label transition and each bit transition have eigenvalues $1,-1/s$ on constants and mean-zero functions. Taking products gives spectrum in $[-1/s,1/s^2]$ off the constants. Thus $sA+\frac{s-1}{2s}I$ has norm at most $(s+1)/(2s)$ there. Adding the identity term leaves the inner product unchanged since $K(1-B)=0$. Separate constants, apply Cauchy--Schwarz and take limits to get
$$
\bar\kappa\le\frac{35}{8}\bar\kappa\bar d+
 \frac58\sqrt{\bar\kappa(1-\bar\kappa)\bar d(1-\bar d)} .
$$
If $0<z:=\bar e\le0.39$, then $\bar\kappa\ge0.64z$, $\bar d\le0.36z$, $\bar d/\bar\kappa\le9/16$ and $\bar\kappa\bar d\le0.64\cdot0.36z^2$. Divide by $\bar\kappa$, use $(1-\bar\kappa)(1-\bar d)=1-z+\bar\kappa\bar d$ and square to obtain
$$
(1-35\cdot0.36z/8)^2-\frac{225}{1024}(1-0.64z)(1-0.36z)\le0 .
$$
The polynomial decreases on $[0,0.39]$ and equals $452467/64000000>0$ at the right endpoint.

Conversely Appendix~\ref{sec.positive_aux} gives $U(c,0)<0.5774$ for $c\ge1.052$, so \eqref{eq.double_price} gives $P<1.052$ in every row. For $0.917\le c\le1.052$ it gives $U(c,0)\le0.6018+0.47(1-c)$. Below $0.917$ this line already exceeds $0.64$. Hence in every row
$$
0.5774+0.0626e\le0.6018+0.47(1-P).
$$
Averaging and using $\sum_iP_i\ge t$ gives $\bar e\le0.0244/0.0626<0.39$. Thus $\bar e=0$ and all five rows tend to one.

\subsection{Allocating the decreasing coordinates}\label{sec.fee_lemma}

It remains to consider the star endpoint for $t=5$ and both endpoints for $t\ge6$. At the star endpoint for $5\le t\le8$ set $P_L:=1$ and proceed directly to Section~\ref{sec.centres}. In the other cases we first allocate $L$.

Give each point of $L$ to a different row and designate the remaining row by $*$. For a row with label $i\in L$ the requirement at input $Y$ outside $L$ is $\varphi(Y\cup\{i\})\ge1$. For label $*$ it is $\varphi(Y)=2$. Each requirement gives four states on the remaining ground set. A failed requirement gives level zero. A satisfied requirement gives level one if no further point of $L$ may be added while preserving it, and level two otherwise. Set the extra indicator to one if two further points can be added.

These rows are cross-feasible. Otherwise distribute uncovered points outside $L$ to distinct rows at level two, preserving all requirements. Restoring the assigned points produces a full partition in the original system with all rows positive and one at level two. The directions and priorities persist by using the same witnesses. Replacing an available extra point of $L$ by a weaker decreasing coordinate proves both the difference bound and the extra indicator property.

Let $v_*,v_i$ be the costs for these labels in one row. The state for $i$ is at least the state for $*$. Indeed if $l=0,1,2$ points can be added while keeping level two, add one further point so that the $l+1$ points include $i$. The original row stays positive by the difference bound. Thus $0\le v_i\le v_*$. Put $\bar v:=s^{-1}\sum_{i\in L}v_i$ and use bracketed superscripts for rows. Designate any row by $*$ and choose a uniform bijection for the others. Averaging \eqref{eq.double_price} and minimising over the designated row gives
\begin{equation}\label{eq.min_reserve}
\sum_{\nu=1}^t \bar v^{[\nu]}+\min_\nu(v_*^{[\nu]}-\bar v^{[\nu]})\ge t .
\end{equation}

Let $\widehat U_p(c)$ be the nonincreasing upper bound on $U(c,0)$ in Appendix~\ref{sec.positive_aux}, with $\widehat U_p(0)=1$ and $\widehat U_p(t)=0$. Write $u_*,u_i$ for the corresponding means of $g$. In the second and third states of $*$, the original row can attain level two only for $Z=\varnothing$ and $|Z|\le1$, respectively. The probabilities are $b\le\theta$ and $2b\le\alpha$. Thus
$$
x e\le\kappa\le u_*\le \widehat U_p(v_*),\qquad
u_*\le u_i\le \widehat U_p(v_i).
$$
For label $i$, the four groups of points used in \eqref{eq.prefix_extra} give weights $0,\theta,\alpha,1$ in order. Membership in the first group forces $d_Y\ge D(i,i,i)$ since the first $i$ singletons are forbidden. In the next two groups we have respectively $d_Y\ge D(0,i,i)$ and $d_Y\ge D(0,0,i)$ since none of the first $i$ points can belong to an admissible pair or triple, respectively. Consequently, setting
$$
\rho_i:=\min\left\{D(i,i,i),\frac{D(0,i,i)}{1-\theta},\frac{D(0,0,i)}{1-\alpha}\right\}
$$
gives $d\ge\rho_i(1-u_i)$ by averaging.

\paragraph{A fee bound for each row.}
With $H_0>0$ and $\omega\ge0$ as in Appendix~\ref{sec.cross_checks}, set
$$
P_L:=\bar v+p\min\{v_*-\bar v,H_0\}.
$$
Appendix~\ref{sec.verify_negative} proves the following bounds in the cases using both allocations.
\begin{enumerate}
\item We have $q\bar v+pv_*\le1.57$. If $v_*\ge1+qH_0$, then $q\bar v+pv_*\le1$, with equality possible only at $v_*=t$.
\item For $e\ge e_0$ and $0\le\beta\le0.068$,
\begin{equation}\label{eq.price_fee}
\delta_0(1-e)-\rho(e)-\mathbb E \mathcal E(Y)+\beta(P_L-1)\le \mathcal D_p(e_0,\beta).
\end{equation}
Here $e_0$ is one of the listed thresholds and the right side is a piecewise affine upper bound in $\beta$.
\end{enumerate}

If every row has $v_*-\bar v>H_0$, rows with $v_*<1+qH_0$ satisfy $q\bar v+pv_*=v_*-q(v_*-\bar v)<1$ and all others satisfy the weak inequality. Replacing the minimum in \eqref{eq.min_reserve} by the average forces equality in every row. Thus $v_*=t$, so $xe\le\widehat U_p(t)=0$ in every row. This gives the clique. Otherwise $h_*:=\min_\nu(v_*^{[\nu]}-\bar v^{[\nu]})\le H_0$. Each truncated difference is at least $h_*$, so
$$
\sum_\nu P_L^{[\nu]}\ge\sum_\nu\bar v^{[\nu]}+tp h_*\ge t,\qquad
P_L\le q\bar v+pv_*\le1.57 .
$$

\subsection{Allocating the centres}\label{sec.centres}

Apply Lemma~\ref{lem.allocation_five} to $H$ with $I:=\{2,3,4,5\}\cap[s]$. For $t\ge20$ take
$$
(r_2^*,r_3^*,r_4^*,r_5^*):=(0.240002,0.066002,0.019002,0.003602).
$$
Each $\overline r_l$ is nondecreasing in $t$, so it suffices to check the cap condition at $t=20$. For $5\le t\le19$ use the table in Appendix~\ref{sec.verify_positive}. At the five-colour star endpoint put $\omega:=0$, $\mathcal D_p:=0$ and $r_5:=0$, padding the absent fifth level by zero. At the star endpoint for $5\le t\le8$ we have $\delta_0(1-e)\le\rho(e)$ since $r_{\mathrm S}\le\theta$. With $P_L=1$ and $\mathcal E(Y)\ge0$ this gives \eqref{eq.price_fee} for any nonnegative right side.

In one row write $P(A)$ for the section cost when $X\cap H=A$. Take a uniform random ordering of $H$ and let $A_l$ be its first $l$ points. Set
$$
C_l:=P(A_l),\quad a:=C_0,\quad c_{\max}:=\max_{i\in H}P(\{i\}),\quad
P_H:=\min_{(r_l)}\sum_{l=0}^5 r_l\mathbb E C_l ,
$$
minimising over the allowed distributions. Lemma~\ref{lem.allocation_five} realises the minimisers for all rows simultaneously, so \eqref{eq.slot_partition} gives $\sum_\nu P_H^{[\nu]}\ge t$. Unless \eqref{eq.min_reserve} already gave the clique, the bound on $\sum_\nu P_L^{[\nu]}$ gives
$$
\sum_{\nu=1}^t\big(P_H^{[\nu]}+\omega(P_L^{[\nu]}-1)\big)\ge t .
$$

\begin{lemma}\label{lem.row}
Unless the decreasing allocation has already given the clique, $P_H+\omega(P_L-1)\le1$ in every row, with equality only if that row tends to $\varphi_{\mathrm S}$.
\end{lemma}
\begin{proof}
Suppose in one row that
\begin{equation}\label{eq.row_hard}
P_H+\omega(P_L-1)\ge1 .
\end{equation}
Then $a\ge P_H\ge1-0.57\omega$. Put $y_j:=a-j(a-1)/q$ for $0\le j\le5$. The line through $(0,a),(q,1)$ has these heights, so $\sum_j r_jy_j=1$ since every allowed distribution has mean $q$. Taking only zero and one gives
$$
c_{\max}\ge\mathbb E C_1\ge y_1-\frac{\omega(P_L-1)}q,\qquad y_1=\frac{1-pa}q.
$$
Let $\pi_l:=\mathbb P(|X\cap H|=l)$. Then $\pi_0=\pi_1=b$ and $\pi_l/\pi_{l-1}=(1-lp)/(ql)$ for $1\le l\le5$, with $\pi_5=0$ for five colours. By \eqref{eq.slot_shadow}, the cost with the strongest remaining increasing coordinate present is at least the next section cost along the chain. At the empty section it is at least $c_{\max}$. Apply \eqref{eq.double_price} conditionally and average, using monotonicity in the second argument, to obtain
\begin{equation}\label{eq.head_expect}
\mathbb E g+\mathbb E\mathcal E(Y)-x
\le bU(a,c_{\max})-\sum_{l=1}^5\pi_l\mathbb E[1-U(C_l,C_{l+1})].
\end{equation}
Here $C_6:=0$ gives the trivial lower bound at the last step. Higher levels contribute at most their mass because $\mathbb E[g\mid Y]+\mathcal E(Y)\le1-d_Y+d_Y/4\le1$.

Put $\varepsilon_0:=\mathbb E[g_x\mid X\cap H=\varnothing]$. Then
\begin{equation}\label{eq.head_shadow_rates}
\mathbb E[(1-g_x)\mathbf1_{\{X\cap H\ne\varnothing\}}]\le b\varepsilon_0,\qquad
m\le\frac{\varepsilon_0}x,\qquad
\varepsilon_0\le\frac x\theta U(a,c_{\max}).
\end{equation}
The first bound follows from $\mathbb E g_x\ge x$. Use $x(B-K)\le g_x$ on the empty section and $b(B-K)\le1-g_x$ elsewhere to get $m\le b\varepsilon_0/x+\varepsilon_0=\varepsilon_0/x$. The third bound uses $\theta g_x\le xg$ and \eqref{eq.double_price}. Since $c_{\max}\ge\max(0,y_1-0.57\omega/q)$, in \eqref{eq.price_fee} we may always take threshold zero or any listed threshold at most
$$
1-U(a,\max(0,y_1-0.57\omega/q))/\theta .
$$

\paragraph{Bounded empty section cost.}
Put $a_{\max}:=4.6$ for $t=5,6,8$, $a_{\max}:=5.6$ for $t=7$ and $a_{\max}:=8$ otherwise. Suppose $a\le a_{\max}$ and, if $a\ge4.6$, also $c_{\max}\le2$. Put $c_{\mathrm{ref}}:=\min(a,y_1)$. Appendix~\ref{sec.verify_positive} specifies cutoffs $c_{\mathrm{lo}},c_{\mathrm{hi}}$ and five nonnegative weights $\tau_j$ depending on $a,c_{\max}$, with $\tau_5=0$ for five colours. In the first case $c_{\mathrm{lo}}=c_{\mathrm{ref}}$ and $c_{\max}\le c_{\mathrm{hi}}$. If $c_{\max}<c_{\mathrm{ref}}$, then $-\partial_2 U(a,v)\le M_2$ between these values and $c_{\mathrm{ref}}-c_{\max}\le\omega(P_L-1)_+/q$. In the second case $c_{\mathrm{lo}}\le c_{\max}\le c_{\mathrm{hi}}$ and we set $M_2:=0$. Since $C_1\le c_{\max}$, both give
$$
U(a,c_{\max})\le U(a,\max(C_1,c_{\mathrm{lo}}))+\frac{M_2}q\omega(P_L-1)_+ .
$$
Thus a large cost at any one singleton can improve the bound on every chain.

Put $\lambda:=\sum_{j=1}^5 j\tau_j/q$. Appendix~\ref{sec.verify_positive} verifies that $\lambda>0$ and $r_j:=\tau_j/\lambda$ for $1\le j\le5$ obey the constraints of Lemma~\ref{lem.allocation_five} with $r_0:=1-\sum_{j=1}^5r_j$. From \eqref{eq.row_hard},
$$
\sum_{j=1}^5\tau_j(\mathbb E C_j-y_j)
=\lambda\left(\sum_{j=0}^5r_j\mathbb E C_j-1\right)
\ge-\lambda\omega(P_L-1).
$$
Put $\beta_-:=b\omega\lambda$ and $\beta_+:=b\omega(\lambda+M_2/q)$. For $0\le c_5\le\cdots\le c_1\le c_{\mathrm{hi}}$ and $c_6:=0$, Appendix~\ref{sec.verify_positive} verifies
\begin{equation}\label{eq.head_test}
\begin{aligned}
&bU(a,\max(c_1,c_{\mathrm{lo}}))-\sum_{j=1}^5 \pi_j(1-U(c_j,c_{j+1}))
 +b\sum_{j=1}^5\tau_j(c_j-y_j)\\
&\hspace{22mm}+\max_{\beta\in\{\beta_-,\beta_+\}}\mathcal D_p(e_0,\beta)<0 .
\end{aligned}
\end{equation}
Take $\beta:=\beta_-$ if $P_L\le1$ and $\beta:=\beta_+$ otherwise. Set $c_j=C_j$ in \eqref{eq.head_test} and average. Combining the preceding inequalities gives
$$
\begin{aligned}
\mathbb E g+\mathbb E\mathcal E(Y)-x
&< b\lambda\omega(P_L-1)+\frac{bM_2\omega}q(P_L-1)_+-\mathcal D_p(e_0,\beta)\\
&=\beta(P_L-1)-\mathcal D_p(e_0,\beta)\\
&\le-\delta_0(1-e)+\rho(e)+\mathbb E\mathcal E(Y),
\end{aligned}
$$
where the last step is \eqref{eq.price_fee}. This contradicts \eqref{eq.base_rates}.

\paragraph{Large empty section cost.}
In the remaining range $a\ge4.6$. The bound $J_+(a,v)\le1$ in Appendix~\ref{sec.positive_aux} gives
$$
U(a,v)\le\frac{1-pa}{q(a+1/2)}G(v),\qquad
G(v):=\frac{2}{1+v+1/(1+v)} .
$$
In particular $G(v)\le1$ and $vG(v)\le2$.

First suppose $5\le t\le8$ at the star endpoint. Since $\mathbb E g\ge x$, keeping just the first level of \eqref{eq.head_expect} gives $\mathbb E[1-U(C_1,0)]\le U(a,c_{\max})$. Using $1-U(c,0)\ge\min(c/5,3/5)$ from Appendix~\ref{sec.verify_negative} and $P_L=1$ gives
$$
1-pa\le q\mathbb E C_1\le q\max(5,5c_{\max}/3)U(a,c_{\max}) .
$$
If $a<t$, insert the bound on $U$ and cancel $1-pa$ to obtain
$$
5.1\le a+1/2\le\max\{5G(c_{\max}),5c_{\max}G(c_{\max})/3\}\le5 .
$$
Hence $a=t$.

At the clique endpoint only $t=6,7,8$ remain in this range of colours. By \eqref{eq.base_rates} and \eqref{eq.head_shadow_rates}, $b\varepsilon_0\ge\gamma_{\mathrm C}e\ge\gamma_{\mathrm C}(1-\varepsilon_0/x)$, whence
$$
\frac{\gamma_{\mathrm C}}{b+\gamma_{\mathrm C}/x}\le\varepsilon_0\le
 \frac x\theta\frac{1-pa}{q(a+1/2)}G(c_{\max}).
$$
For $t=6,7,8$ the left side exceeds $0.14,0.059,0.11$, respectively, by substitution of the parameters in Appendix~\ref{sec.cross_checks}. For $t=6,8$ the right side at $a=4.6$, $G=1$ is less than $0.06,0.10$, respectively. For $t=7$ either $a\ge5.6$ or $a\ge4.6$ and $c_{\max}>2$, in which case $G(c_{\max})\le3/5$. Both bounds are less than $0.05$. This excludes the clique endpoint here.

Finally suppose $t\ge9$. Then either $a>8$ or $4.6\le a\le8$ and $c_{\max}>2$. By \eqref{eq.head_shadow_rates},
$$
\varepsilon_0\le\frac x\theta\frac{1-pa}{q(a+1/2)}\,G(c_{\max}) .
$$
Let $\varepsilon_1:=\mathbb E[1-g_x\mid |X\cap H|=1]$. Since $\pi_1=b$, we have $\varepsilon_1\le\varepsilon_0$. Using $1-g\le(1+(x-\theta)/b)(1-g_x)$ and the bound on $1-U(c,0)$ gives
$$
\mathbb E C_1\le \max(5,5c_{\max}/3)\left(1+\frac{x-\theta}{b}\right)\varepsilon_0 .
$$
We need the same scale for $P_L-1$. First $\kappa\ge x(1-m)\ge x-\varepsilon_0$. We have $x/\theta\le1.03$ and $(1-pa)/q\le1$. Hence $\varepsilon_0\le1.03/8.5$ in the first range and $\varepsilon_0\le1.03\cdot0.6/5.1=1.03/8.5$ in the second. Since $x>0.61$ and $\widehat U_p(1.7)<0.46$, all label costs are at most $v_*<1.7$.

For any such label let $c$ be a cost in the increasing recursion, with children $A,d'$ for absence and presence. For $c\ge1$ we claim
$$
\frac1c-\frac1A\ge p(1-\min(1,d')) .
$$
It suffices to consider $d'<1$. Write $h:=A-d'$, so $\sigma(d')=1$. For $qh\ge1$ the left side equals $p(1-d'/A)$. For $qh<1$ use $T(1)=1$, $T'\le2$ and $1\le c\le d'+qh$ to obtain $h-\psi(h)\le(1-qh)/q\le d'/q$. Also
$$
c-1=\frac{q(A-1)+p(d'-1)}{1+p\psi(h)}\le q(A-1) .
$$
Consequently
$$
\frac1p\left(\frac1c-\frac1A\right)
=1-\frac{d'}A-\frac{(c-1)(h-\psi(h))}{cA}
\ge1-\frac{d'}A-\frac{(A-1)d'}A=1-d'.
$$

If the root cost $P$ of this label exceeds one, follow the branch on which all points of $H$ are absent. Every parent cost exceeds one and the last cost is at most $t$. Each side branch fixes one point present and the stronger ones absent. Setting the weaker points of $H$ absent as well can only increase the cost. On this singleton section the labelled mean of $g$ dominates the probability that the original row is two, as proved for $u_*$ and $u_i$. Since $1-g_x\ge b(1-K)$ and $1-U(c,0)\ge\min(c/5,3/5)$, each $\min(1,d')$ is at most $5/b$ times the corresponding conditional mean of $1-g_x$. Telescoping over $H$ yields
$$
\frac1P-p\ge p\sum_{j=1}^s(1-\min(1,d'_j))\ge q-\frac{5q}b\varepsilon_1,
$$
where $d'_j$ denotes the side cost at step $j$. Thus $P-1\le5Pq\varepsilon_1/b\le8.5q\varepsilon_0/b$, a bound valid also for $P\le1$. As $P_L\le q\bar v+pv_*$, it follows that $P_L-1\le8.5q\varepsilon_0/b$.

Substituting in \eqref{eq.row_hard} and using $P_H\le pa+q\mathbb E C_1$ gives
$$
1-pa\le q\varepsilon_0\left(\max(5,5c_{\max}/3)\left(1+\frac{x-\theta}b\right)+\frac{8.5\omega}b\right).
$$
If $8<a<t$, use $G(v)\le1$, $vG(v)\le2$, $b>0.367$, $\omega\le0.104$ and $x-\theta\le0.017$. Cancelling $1-pa$ gives
$$
8.5\le a+1/2\le1.03\left(5\left(1+\frac{0.017}{0.367}\right)+\frac{8.5\cdot0.104}{0.367}\right)<8.5 .
$$
If $4.6\le a\le8$ and $c_{\max}>2$, then $a<t$. Now $G(c_{\max})\le3/5$ and $c_{\max}G(c_{\max})\le2$ give
$$
5.1\le a+1/2\le1.03\left(\frac{10}3\left(1+\frac{0.017}{0.367}\right)+\frac{0.6\cdot8.5\cdot0.104}{0.367}\right)<5.1 .
$$
Both are impossible.

Thus \eqref{eq.row_hard} forces $a=t$, giving $U(a,c_{\max})=0$ and $\varepsilon_0=0$. By \eqref{eq.head_shadow_rates} the row approaches $\varphi_{\mathrm S}$. On each singleton section, which has fixed positive probability, the mean of $g_x$ tends to one. Since $\alpha<1$, this forces $J=1$ with probability tending to one, so the mean of $g$ tends to one as well. The bound on $1-U(c,0)$ gives $\mathbb E C_1=0$. Thus $P_H\le pa+q\mathbb E C_1=1$. When both allocations are used the preceding bound gives $P_L-1\le8.5q\varepsilon_0/b=0$, and otherwise $P_L=1$. This proves the lemma.
\end{proof}

\begin{proof}[Proof of Theorem~\ref{thm.fixed_colours}]
At either critical size take a sequence of shifted cross-dependent systems with $\epsilon\to0$ and form the rows of Lemma~\ref{lem.rainbow_transfer}. For $t=3,4$, Sections~\ref{sec.three_case} and~\ref{sec.four_case} prove \eqref{eq.small_goal}, so Section~\ref{sec.small_common} gives \eqref{eq.cross_stability}. For $t\ge5$, pass to a subsequence on which the quantities in Section~\ref{sec.two_orders} have limits. The spectral estimate in Section~\ref{sec.five_clique} gives the clique at the five-colour clique endpoint. Section~\ref{sec.fee_lemma} also gives the clique whenever the decreasing allocation is used and $v_*-\bar v>H_0$ in every row. In all remaining cases
$$
t\le\sum_{\nu=1}^t\big(P_H^{[\nu]}+\omega(P_L^{[\nu]}-1)\big)\le t
$$
by Lemma~\ref{lem.row}. Each row attains equality and hence approaches the union of stars with the first $s$ increasing coordinates as centres. Thus every subsequence has a further subsequence on which all rows approach the same candidate. Their limiting means under $w_{r_\Delta}$ are $r_\Delta$ for the clique and $x$ for the stars. By \eqref{eq.cross_near} and Lemma~\ref{lem.two_sizes} only the larger is possible. This proves \eqref{eq.cross_stability} along the full sequence.

Lemma~\ref{lem.rainbow_transfer} now gives \eqref{eq.shift_hyp} on the uniform layers, and Proposition~\ref{prop.fixed_transfer} gives the result for all $n\ge kt$ on the original vertex set.
\end{proof}

\clearpage
\section{Proofs of the main theorems}\label{sec.main_proofs}

\begin{proof}[Proof of Theorem~\ref{thm.main_stability}]
Let $t_\ast,L_0$ be as in Corollary~\ref{cor.large_t}, increasing $t_\ast$ to at least four if necessary. For each $3\le j<t_\ast$ take $k_0(j)$ and $B_j$ from Theorem~\ref{thm.fixed_colours}. Set
$$
K:=\max_{3\le j<t_\ast}\bigl(j+k_0(j)\bigr),\qquad
L:=\max\bigl(\{L_0\}\cup\{B_j:3\le j<t_\ast\}\bigr).
$$
These constants are independent of $n,k,t$. Suppose $k\ge2$, $t\ge3$, $k+t\ge K$ and $n\ge kt$. If $t\ge t_\ast$, Corollary~\ref{cor.large_t} gives \eqref{eq.stability_bound}. If $t<t_\ast$, then
$$
k\ge K-t\ge \bigl(t+k_0(t)\bigr)-t=k_0(t).
$$
Theorem~\ref{thm.fixed_colours} now gives \eqref{eq.stability_bound} with a candidate of size $M$, since the average of the truncated distances is at most their maximum.

If $\min_i|\mathcal{F}_i|=M$, every term on the left of \eqref{eq.stability_bound} vanishes. Thus $|\mathcal{T}|=M$ and $\mathcal{F}_i=\mathcal{T}$ for every $i$. Conversely, every such system is cross-dependent and attains $M$.
\end{proof}

\begin{proof}[Proof of Theorem~\ref{thm.rainbow_matching}]
For $t\ge3$, Theorem~\ref{thm.main_stability} gives both \eqref{eq.main_bound} and its equality cases, with the same $K$. For $t=2$, Section~\ref{sec.shifts_shadows} gives the bound for all $n\ge2k$.

Suppose $t=2$ and equality holds. At $n=2k$, complementation gives $|\mathcal{F}_1|+|\mathcal{F}_2|\le\binom{2k}k=2M$. Thus both sizes equal $M$ and $\mathcal{F}_2$ consists of the complements of all sets outside $\mathcal{F}_1$. Every such pair attains equality.

For $n>2k$, put $f_i:=\mathbf{1}_{\mathcal{F}_i}$ and $p_i:=|\mathcal{F}_i|/\binom nk\ge k/n$ for $i=1,2$. For a uniform ordered pair $(X_1,X_2)$ of disjoint $k$-sets, cross-dependence and \eqref{eq.disjoint_spectrum} with $m=n$ and $r_1=r_2=k$ give
$$
\begin{aligned}
p_1p_2
&=-\mathbb{E}\big[(f_1(X_1)-p_1)(f_2(X_2)-p_2)\big]\\
&\le\frac{k}{n-k}\sqrt{p_1(1-p_1)p_2(1-p_2)}
\le p_1p_2,
\end{aligned}
$$
since $(1-p_i)/p_i\le(n-k)/k$. Hence $p_1=p_2=k/n$. The singular values in \eqref{eq.disjoint_spectrum} decrease strictly for $n>2k$, so both centred indicators have degree one. On this space the disjointness operator acts by $-k/(n-k)$. Equality in Cauchy--Schwarz and equality of the norms therefore give $f_1=f_2$.

Put $f:=f_1=f_2$ and write $f(E)=b+\sum_{v\in E}a_v$. Exchanging two vertices shows that $a_v-a_w\in\{-1,0,1\}$ for all $v,w$. Since $f$ is nonconstant, there are exactly two coefficient values. If each occurred at least twice, two $k$-sets sharing $k-2$ vertices could differ in value by two. Thus one coefficient occurs only once, and $f$ depends only on membership of that vertex. Its mean $k/n<1/2$ forces both families to be the full star at that vertex. Conversely, two copies of the same full star attain equality.

Only finitely many pairs $(k,t)$ satisfy $k+t<K$. For each of them the argument in Section~\ref{sec.shifts_shadows} proves the bound for all sufficiently large $n$. Hence only finitely many triples can violate REMC.
\end{proof}

\begin{proof}[Proof of Corollary~\ref{cor.erdos_matching}]
Let $K$ be the constant in Theorem~\ref{thm.rainbow_matching}. For $k+t\ge K$ and $n\ge kt$, take a family $\mathcal{F}\subseteq\binom{[n]}k$ with $\nu(\mathcal{F})<t$. The system defined by $\mathcal{F}_i:=\mathcal{F}$ for every $i\in[t]$ is cross-dependent. By \eqref{eq.main_bound},
$$
|\mathcal{F}|=\min_{i\in[t]}|\mathcal{F}_i|\le M.
$$
For $n>2k$, the equality cases follow from Theorem~\ref{thm.rainbow_matching}. For $n=2k$, each of the $M$ complementary pairs contributes at most one set to $\mathcal{F}$, so equality holds exactly when each contributes one. Finally, any counterexample to EMC would give a counterexample to REMC at the same triple $(n,k,t)$ by this choice of identical families. The finiteness assertion follows from Theorem~\ref{thm.rainbow_matching}.
\end{proof}

\clearpage
\appendix
\begingroup
\small
\allowdisplaybreaks[2]
\setlength{\emergencystretch}{1.5em}
\setlength{\abovedisplayskip}{8.5pt plus 2pt minus 4pt}
\setlength{\belowdisplayskip}{8.5pt plus 2pt minus 4pt}

\section{Finite verification and interval arithmetic}\label{sec.replay}
\subsection{The certificate}
The checks in these appendices are independent of $n$, $k$ and the dimension of the product space. All terminating decimals denote exact rational numbers unless explicitly marked as approximations. Appendix~\ref{sec.three_check} determines the three-colour forms directly. The supplementary integer tables E.1 to E.4 specify the four-colour matrices, the splines for the section inequalities and the weights for the two allocations. We give all remaining parameters where they enter the argument. Thus one can construct the matrices and functions directly without solving an optimisation problem. We express each spline piece in the Bernstein basis and use its coefficients to bound the function and its derivatives. We round interval endpoints outwards and use bounds on the second derivatives to control the error when interpolating between vertices of a box.

\begin{center}
\begin{tabular}{@{}p{.18\linewidth}p{.34\linewidth}p{.41\linewidth}@{}}
\toprule
Task & Construction & Conditions to check\\
\midrule
\raggedright Quadratic forms (Appendix~\ref{sec.spectral_checks}) & Enumerate the partition states and form the matrices for each label type and ordinary degree. & Check the constant term and its zeros. Check the kernel identities and positive pivots after removing the kernel.\\
\raggedright Recurrences (Appendix~\ref{sec.rec_checks}) & Recover Bernstein coefficients and derivative bounds from the control values. & Check the diagonal, the gap between sections and the update inequalities in every applicable branch.\\
\raggedright Allocations (Appendix~\ref{sec.alloc_checks}) & Bound the fees at each middle rank, then maximise backwards along the chain of centres. & Check feasibility and prove that \eqref{eq.head_test} remains strict after interpolation errors.\\
\bottomrule
\end{tabular}
\end{center}

\paragraph{Order of verification.}
The three-colour and four-colour calculations are independent. For $t\ge5$ we first verify the decreasing update. We then treat $5\le t\le19$ individually and cover $t\ge20$ by four closed intervals of biases, checking each common endpoint in both intervals. The two-section recurrence and the chain of centres can be checked separately. For $t\ge6$ the latter uses the fee bounds from the allocation of decreasing coordinates.

\subsection{Covering the parameter domain}

Write each test as $f\ge0$ or $f>0$. Start with closed boxes covering its domain. The minimum in the decreasing update gives a choice of upper bounds, so one certified bound suffices. In the increasing update the input determines the branch. We check every branch unless we can exclude it on the whole box. Both calculations use the following rule.

\begin{enumerate}
\item Discard a box if the domain constraints exclude all its points. Otherwise list every branch still possible.
\item Evaluate each such formula on the whole box by interval arithmetic. First try the direct lower bound, then monotonicity or bounds at vertices with a remainder. Where the difference has known zeros, first remove the vanishing factor as described below. A zero lower bound cannot certify strict positivity.
\item Accept the box if every required test succeeds. Otherwise bisect in a direction contributing a large error and require both children to pass. A denominator interval containing zero, an inconclusive enclosure or a depth limit never certifies a test.
\end{enumerate}

Each accepted leaf proves the claim throughout its intersection with the domain. Each internal box is the union of its two closed children, so induction up the tree gives the claim on the entire domain. The order of subdivision only affects the work required.

In \eqref{eq.pos_bound} equality is possible at $a=e=r$. We factor out the square of the range and bound the continuous extension of the quotient. Excluding a region by \eqref{eq.head_test} requires strict negativity even after adding all errors. For a four-colour matrix with a prescribed kernel, we check the kernel equations over the rationals before testing strict positivity on a complement.

\subsection{Bounds at vertices and interval arithmetic}

All intervals are closed. We take the smallest enclosing interval when combining ranges. Suppose that on a box with side lengths $d_i$ the pure second partial derivatives of $Y$ are bounded above by $M_i$. Then
\begin{equation}\label{eq.box_rule}
\min Y\ge \min_{\text{vertices}} Y-\frac18\sum_i (M_i)_+d_i^2 .
\end{equation}
Indeed, subtract $\sum_i (M_i)_+(x_i-c_i)^2/2$ from $Y$, where $c_i$ is the midpoint in direction $i$. The resulting function is concave in each variable separately and attains its minimum at a vertex. It suffices that along each coordinate the first derivative is continuous and the second derivative satisfies the bound on each of finitely many pieces. Apply the same argument to $-Y$ for an upper bound. One can retain the multiaffine interpolation of the vertex values in place of their minimum, with the same error. In a direction of known monotonicity one uses the appropriate face with zero error.

\paragraph{Using both endpoint values.}
For the two-section test we also use \eqref{eq.box_rule} one direction at a time. Given lower bounds $l\le r$ at the ends of an edge and $E:=(M_i)_+d_i^2/8$, the preceding concavity argument and completion of the square give the lower bound
$$
\min_{0\le w\le1}\{l+(r-l)w-4Ew(1-w)\}
=\begin{cases}
l,&E=0,\\
l-(4E-r+l)_+^2/(16E),&E>0 .
\end{cases}
$$
Using a second derivative bound valid on the whole box, combine corresponding vertices of opposite faces in pairs. This bounds the function uniformly along each parallel edge. Repeat in the remaining directions. Retaining the difference of the two endpoint bounds reduces the number of subdivisions near equality.

\paragraph{Outward rounding.}
For the recurrences and allocations, except for the two-section test itself, the endpoints are multiples of $2^{-43}$. Round rational inputs and each arithmetic operation down at the lower endpoint and up at the upper endpoint, taking the mathematical floor also for negative quotients. Products use signed $128$-bit integers. A divisor interval must exclude zero. One can use an approximate quotient provided the integer remainder determines the floor. The tables of bivariate derivatives use the same rules.

The two-section test uses dyadic intervals with IEEE~754 binary64 endpoints. Store $[l,r]$ as $(-l,r)$ and round each primitive operation towards $+\infty$. Addition is componentwise. For multiplication take the maximum of the four endpoint products and the maximum of their negatives, each rounded upwards. For $0<l\le r$ the reciprocal has stored endpoints $(-1/r,1/l)$ rounded upwards. A square has lower bound zero when the interval contains zero. We use separate multiplication and addition, check the rounding direction on both positive and negative quotients, and exclude invalid operations, overflow, underflow and division by zero. Dyadic subdivision points $u$ used for parameter interpolation have at most $48$ fractional bits, so $1-u$ is exact there. Every comparison uses the resulting bound without any tolerance.

Equivalently one can use integers throughout. Represent an endpoint as an integer times a power of two. Align exponents for addition and subtraction, and multiply significands and add exponents for multiplication. For a nonzero exact result $v$ in the normal range put $\delta:=2^{\lfloor\log_2|v|\rfloor-52}$. Upward rounding returns $\delta\lceil v/\delta\rceil$. Apply the same rule to the exact fraction in division. This reduces each enclosure to an integer comparison.

\paragraph{Derivative bounds.}
In each direction retain intervals for the value and first two derivatives. Addition and subtraction act componentwise. Use $(UV)''=U''V+2U'V'+UV''$ and, for a composite $f(Y_1,\ldots,Y_m)$, the second derivative
$$
\sum_j f_j Y_j''+\sum_{j,k}f_{jk}Y_j'Y_k'.
$$
The first two derivatives of the reciprocal are $-1/x^2$ and $2/x^3$. For an integral over a segment, enclose each affine input and its derivatives by the hull of the corresponding endpoint intervals. Bound the integrand for a fixed interpolation parameter uniformly along the segment and multiply by the mass of the nonnegative integration weight. In the integral obtained by dividing \eqref{eq.flag_motion} by $p$, a first derivative may cross a knot where the second derivative jumps. One may then use only first derivatives of the integrand, subtracting from the central lower bound the sum of their absolute bounds times the respective half-lengths.

\section{Quadratic forms for three and four colours}\label{sec.spectral_checks}

In each case we first enumerate the constant components and then reconstruct the remaining forms by ordinary support and label space. Three colours require only matrices of bounded order. For four colours we treat finitely many degrees directly, with a prescribed kernel in three degrees, and prove a uniform bound for the tail.

\subsection{Three colours}\label{sec.three_check}

We prove Lemma~\ref{lem.three_energy} in the notation of Section~\ref{sec.three_case}.

\paragraph{The constant component.}
Sort the three values $\varphi_{L_0}(X_0),\varphi_{L_1}(X_1),\varphi_{L_2}(X_2)$ in increasing order. Cross-feasibility leaves the seven types below. Conditional on the type, symmetry gives equal weight to its permutations. Putting $z:=\mathbb{E}[(F_0,G_{01})]$, we obtain
$$
2\mathcal Q_\varnothing
=z^\top\begin{pmatrix}
126&75&-6&-8\\75&88&23&-31\\-6&23&16&-12\\-8&-31&-12&8
\end{pmatrix}z .
$$
Here $\mathcal Q_\varnothing$ denotes the contribution to $\mathcal Q$ constant in both ordinary coordinates and labels. The terms $\mathcal I,\mathcal J,\mathcal J'$ have no constant component. In each remaining product replace both factors by their means.

Averaging over permutations within each type gives the following conditional values of $3z$ and $3\mathcal R$.
$$
\begin{array}{c|rrrr|r}
&3B&3K&3Q&3P&3\mathcal R\\\hline
000&0&0&0&0&0\\
001&1&0&0&0&38\\
002&1&1&0&0&102\\
011&2&0&1&0&97\\
012&2&1&1&1&147\\
022&2&2&1&3&148\\
111&3&0&3&0&195
\end{array}
$$
For a type with $j$ nonzero entries, of which $h$ equal two, the first four entries are $j,h,\binom j2,(j-1)h+\binom h2$.

Pass to a subsequence along which all type probabilities converge and use the same letters for their limits. By \eqref{eq.rainbow_marginals}, $9\mathbb{E}[xB_0+bK_0]\to5$. The table therefore gives
$$
\pi_{022}=5\pi_{000}+\tfrac{10}3\pi_{001}+2\pi_{002}+\tfrac53\pi_{011}+\tfrac13\pi_{012}.
$$
Set $v:=(\pi_{000},\pi_{001},\pi_{002},\pi_{011},\pi_{012},\pi_{111})$. Multiply $\mathcal R$ by the sum of all type probabilities to make it homogeneous of degree two, then eliminate $\pi_{022}$. This gives
$$
81(\mathcal Q_\varnothing-\mathcal R)\longrightarrow
\sum_{j\le i}c_{ij}v_iv_j,\qquad
(c_{ij})_{j\le i}:=\begin{pmatrix}
720\\
4884&3161\\
324&2061&0\\
5556&5669&2502&2258\\
294&994&36&1115&2\\
540&819&189&801&9&0
\end{pmatrix}.
$$
Each cross term is counted once. All coefficients are nonnegative. If the limit is zero, the probabilities with positive diagonal coefficients vanish and $\pi_{002}\pi_{111}=0$. The elimination identity and the total mass condition give
\begin{equation}\label{eq.rainbow_constant}
\pi_{111}\to1\qquad\text{or}\qquad
(\pi_{002},\pi_{022})\to(1/3,2/3).
\end{equation}

\subsubsection{Components with ordinary coordinates}

On each ordinary coordinate, with indices read modulo three, put
$$
a_i:=(3\mathbf{1}_{\{\text{colour}=i\}}-1)/\sqrt2,\qquad
b_i:=(a_{i+1}-a_{i+2})/\sqrt3.
$$
Fix a nonempty ordinary support $S$ of size $m:=|S|$. For the constant permutation component put $d:=m$. For the $\ell$th two-dimensional permutation space adjoin a position with $a_i:=h_\ell(L_i)$ and $b_i:=(a_{i+1}-a_{i+2})/\sqrt3$, and put $d:=m+1$. Denote these $d$ positions by $S'$ and set
$$
\begin{aligned}
r&:=(-1/2)^d,\qquad A_i:=\bigotimes_{j\in S'}a_i^{(j)},\\
C_i&:=\frac1{m\sqrt3}\sum_{e\in S} b_i^{(e)}\bigotimes_{j\in S'\setminus\{e\}}a_i^{(j)},\qquad
U:=(A_1+A_2)/2,\qquad V:=(C_1-C_2)/2 .
\end{aligned}
$$
The product in $A_i$ ranges over $S'$, but only the ordinary coordinates $S$ occur as marked positions in $C_i$, since $\mathcal I$ takes differences only there.

As $F_0$ depends only on $(X_0,L_0)$, its projection onto this component has the form $zA_0$ with coefficient vector $z:=(z_B,z_K)^\top$. Write $G:=(G_Q,G_P)^\top$ for the two projected tensors of $G_{12}$ and $u:=\langle G,U\rangle$, taking inner products componentwise. Conditioning on $(X_0,L_0)$ retains just the $A_0$ direction. Cycling the positions sends $G_{01}$ to $G_{12}$ and $A_0$ to $A_1$, while interchanging $1,2$ fixes $G_{12}$. Thus the coefficient of $\mathbb{E}_0[G_{01}]$ along $A_0$ is
$$
\langle G,A_1\rangle=\langle G,A_2\rangle=\langle G,U\rangle=u.
$$
Similarly the coefficient of $\mathbb{E}_0[B_1]$ is $rz_B$, since $\langle A_0,A_1\rangle=(-1/2)^d$.

To compute $\mathcal I$, change the colour of the marked coordinate from $2$ to $0$. The increments in $a_0,b_0$ are $3/\sqrt2,\sqrt{3/2}$. Since $a_0+b_0/\sqrt3=\sqrt2(\mathbf{1}_{\{0\}}-\mathbf{1}_{\{2\}})$, we have $\langle f,a_0+b_0/\sqrt3\rangle=\sqrt2(f(0)-f(2))/3$ for every function of the colour. The direction of monotonicity is common to $B,K$ and independent of the remaining coordinates, so its sign cancels in products of differences.

Remove this common sign and the factor $3/\sqrt2$. The projected coefficients of $D_B,D_K$ are then $z_B,z_K$. Let $V_e$ be the term of $V$ with mark $e$, multiplied by $m$, so $\sum_{e\in S}V_e=mV$. The coefficient of $H_e$ on the remaining support $S\setminus\{e\}$ and the same label component is $u_P+\langle G_P,V_e\rangle$. Indeed, cycling the positions gives $A_1$ and the corresponding term of $C_1$, and interchanging $1,2$ gives $A_2$ and the corresponding term of $-C_2$. Each mark receives weight $\int_0^1\rho^{m-1}\,d\rho=1/m$. Since $(2/9)(3/\sqrt2)^2=1$, the contribution to $\mathcal I$ is
$$
\begin{aligned}
&\frac1m\sum_{e\in S}(12z_B+6z_K)
\{2u_P+2\langle G_P,V_e\rangle-2z_K-z_B\}\\
&\qquad=(12z_B+6z_K)\{2u_P+2\langle G_P,V\rangle-2z_K-z_B\}.
\end{aligned}
$$
Use $\ell=0$ for the constant permutation component. Denote the form without $\mathcal J+\mathcal J'$ by $\mathcal Q^{(0)}$. Adding the contributions of $\mathcal R$ and of the conditional inner product gives
$$
\begin{aligned}
\mathcal Q^{(0)}_{S,\ell}={}&\mathcal A(z,z)+r\mathcal B(z,z)+\mathcal C(z,u)
+\mathcal D(z,\langle G,A_0\rangle)+4\|G\|^2\\
&+(-4u_Q+12u_P)(r z_B-u_Q)
+(12z_B+6z_K)(2u_P+2\langle G_P,V\rangle-2z_K-z_B).
\end{aligned}
$$
On the sign representation, $F_0,F_1$, the conditional expectation given $(X_0,L_0)$ and the first factor in the difference term all vanish. Only $4\|G\|^2$ remains in $\mathcal Q^{(0)}$. Here $\mathcal J$ is nonnegative since $\mathcal H(0,w)\ge0$, and the first factor of $\mathcal J'$ vanishes.

Set $\alpha:=\|U\|^2=(1+r)/2$ and $\omega:=\|V\|^2$. Multiplication over the positions gives
$$
\langle A_0,U\rangle=\langle A_0,V\rangle=r,\quad
\langle U,V\rangle=-r/2,\qquad
\omega=\frac{1-4r}{6m}+\frac r2 .
$$
Indeed the three $a_i$ at each position are unit vectors with pairwise inner product $-1/2$. We have $\langle b_i,a_i\rangle=0$, $\langle b_i,a_{i+1}\rangle=\sqrt3/2$ and $\langle b_i,a_{i+2}\rangle=-\sqrt3/2$, whence $\langle C_i,A_i\rangle=0$, $\langle C_i,A_{i+1}\rangle=-r$ and $\langle C_i,A_{i+2}\rangle=r$. In $\langle C_1,C_2\rangle$ there are $m$ terms with coincident marks and $m(m-1)$ with distinct marks. Thus
$$
\begin{aligned}
\|C_i\|^2&=\frac1{3m},\\
\langle C_1,C_2\rangle
&=\frac{m(-1/2)^d-\tfrac34m(m-1)(-1/2)^{d-2}}{3m^2}
=\frac r{3m}-\frac{m-1}m r,\\
\|V\|^2&=\frac12\left\{\frac1{3m}-\frac r{3m}+\frac{m-1}m r\right\}
=\frac{1-4r}{6m}+\frac r2.
\end{aligned}
$$
Put $L:=(3z_B+z_K,6z_B)$, $H':=(0,12z_B+6z_K)$ and $G':=G-uU/\alpha$. Completing the square in $G'$ gives
$$
\begin{aligned}
&4\|G'\|^2+2\langle G',L(A_0-rU/\alpha)+H'(V+rU/(2\alpha))\rangle\\
&\quad\ge-\tfrac14\|L(A_0-rU/\alpha)+H'(V+rU/(2\alpha))\|^2 .
\end{aligned}
$$
After multiplication by $8\alpha$ the right hand side equals
$$
-2\left\{(\alpha-r^2)|L|^2+(2\alpha r+r^2)L\cdot H'
+(\alpha\omega-r^2/4)|H'|^2\right\}.
$$
In the remaining terms substitute $u$, $ru/\alpha$ and $-ru/(2\alpha)$ for $\langle G,U\rangle$, $\langle G,A_0\rangle$ and $\langle G,V\rangle$, respectively, and $4|u|^2/\alpha$ for $4\|G\|^2$. This gives a lower bound for $8\alpha\mathcal Q^{(0)}_{S,\ell}$ in the variables $(z_B,z_K,u_Q,u_P)$.

\paragraph{Positivity of the reduced matrices.}
For $d\ge2$ we have $-1/8\le r\le1/4$. If $m\ge3$ or $d=2$, then $\omega\le(1-4r)/18+r/2$, since $1-4r=0$ when $d=2$. Using this upper bound can only decrease the reduced form. The upper triangle of its symmetric matrix is
$$
\mathcal L(r):=\begin{pmatrix}
51-33r-66r^2&7+27r+26r^2&-16-8r^2&-16+8r+24r^2\\
&57+115r+78r^2&42+50r&-38-62r\\
&&48+16r&-24-24r\\
&&&32
\end{pmatrix}.
$$
For $d=1$ we have $r=-1/2$ and $\omega=1/4$. Denote by $\mathcal L_1$ the matrix obtained by subtracting $6(2z_B+z_K)^2$ from the form of $\mathcal L(-1/2)$.

For $d\ge2$ put $r_-:=-1/8$ and $r_+:=1/4$. Writing $r=(1-\theta)r_-+\theta r_+$ gives
$$
\begin{aligned}
\mathcal L(r)&=(1-\theta)^2\mathcal L(r_-)+2\theta(1-\theta)\mathcal L_{01}+\theta^2 \mathcal L(r_+),\\
\mathcal L_{01}&:=2\mathcal L(1/16)-\{\mathcal L(r_-)+\mathcal L(r_+)\}/2 .
\end{aligned}
$$
\paragraph{Completing squares.}

Write $C[v]:=v^\top C v$ for a symmetric matrix $C$. For a quadratic form $F$ and coordinate vectors $e_i$, use
$$
\begin{aligned}
a_{ij}&:=\frac{F(e_i+e_j)-F(e_i-e_j)}4,\\
F(v)&=a_{11}\left(v_1+\frac{\sum_{j>1}a_{1j}v_j}{a_{11}}\right)^2
+\sum_{i,j>1}\left(a_{ij}-\frac{a_{i1}a_{1j}}{a_{11}}\right)v_i v_j.
\end{aligned}
$$
Use the second identity only when $a_{11}>0$.

Eliminating the variables in order gives the following pivots in the first two rows and strict lower bounds in the last two.
$$
\begin{array}{c|rrrr}
\mathcal L_1&27&23/3&401/23&0\\
\mathcal L(r_+)&309/8&8704/103&105/128&0\\
\mathcal L(r_-)&54&43&9&7\\
\mathcal L_{01}&50&60&6&1
\end{array}
$$
Direct multiplication gives kernel vectors $(1,1,1/4,3/4)$ and $(1,1,1,3)$ for the first two rows, respectively. These span the kernels by the pivot counts. Thus the uncorrected contributions considered so far are nonnegative. For $d\ge3$ we have $r\le1/16$, so $\theta\le1/2$ and the weight of $\mathcal L(r_-)$ is at least $1/4$. This gives a uniform positive multiple of $|z|^2+|u|^2$ as a lower bound for $\mathcal Q^{(0)}_{S,\ell}$.

The remaining case is $m=2,d=3$. Here $r=-1/8$ and $\omega=(1-4r)/12+r/2$, exceeding the value used in $\mathcal L(r)$ by $1/24$. Subtracting $2\alpha|H'|^2/24$ from the form of $\mathcal L(-1/8)$ gives the matrix
$$
\frac1{32}\begin{pmatrix}
1563&45&-516&-532\\
45&1361&1144&-968\\
-516&1144&1472&-672\\
-532&-968&-672&1024
\end{pmatrix}.
$$
Its four pivots in the same order are
$$
\frac{1563}{32},\qquad \frac{354203}{8336},\qquad
\frac{13901349}{1416812},\qquad \frac{506428}{94567}.
$$
This proves positivity also in the exceptional case and completes the uniform bound for $d\ge3$.

\subsubsection{Corrections from the label projections}

Both corrections vanish on the constant permutation component. On the $\ell$th two-dimensional space let $A_i^{\mathrm{ord}}$ denote the tensor with the label position removed and put $b_i^{\mathrm{lab}}:=(h_\ell(L_{i+1})-h_\ell(L_{i+2}))/\sqrt3$. Then $\mathcal D_L$ retains the direction $A_0^{\mathrm{ord}}\otimes b_0^{\mathrm{lab}}$ and $\mathcal D_0$ retains $A_0$. Put
$$
W:=\frac{A_1^{\mathrm{ord}}\otimes b_1^{\mathrm{lab}}-A_2^{\mathrm{ord}}\otimes b_2^{\mathrm{lab}}}{2\sqrt3},\qquad
w:=\langle G,W\rangle .
$$
Cycling the positions and using the invariance of $G$ under interchange of $1,2$ gives the coefficient $\sqrt3w$ for $\mathcal D_L G_{01}$. The corresponding coefficient of $\mathcal D_L F_1$ is $(-1/2)^m(\sqrt3/2)z=-\sqrt3 r z$. For $\mathcal D_0$ the coefficients of $F_0,F_1,G_{01}$ are $z,rz,u$, respectively. Thus the two corrections sum to
\begin{equation}\label{eq.label_correction}
3\mathcal H(-rz,w)+L_r(z,u),\qquad
L_r(z,u):=\frac{z_K}2\{z_B-3z_K+3(u_P-2u_Q+r(z_B-z_K))\}.
\end{equation}
This includes $m=0$, with the empty ordinary tensor. We show that the corrected contribution $\mathcal Q_{S,\ell}$ is bounded below by a uniform positive multiple of $|z|^2+|u|^2$, up to an additional $o(1)$ error for $m=0$.

\paragraph{Labels alone.} Here $r=-1/2$, $A_i=h_\ell(L_i)$ and $U=W=-A_0/2$, so $w=u$. Symmetry under interchange of $1,2$ gives $G=-2uA_0$, and $\mathcal I$ vanishes. By \eqref{eq.rainbow_marginals},
$$
5z_B+4z_K=9\mathbb{E}[G^{[L_0]}h_\ell(L_0)]=o(1).
$$
We can therefore put $z=(4y,-5y)$ at a cost of $o(1)$ in this bounded form of fixed dimension. Substitution of $\langle G,A_0\rangle=-2u$ and $\|G\|^2=4|u|^2$, followed by addition of \eqref{eq.label_correction}, gives
$$
\begin{aligned}
&\mathcal A(z,z)+r\mathcal B(z,z)+\mathcal C(z,u)+\mathcal D(z,-2u)+16|u|^2\\
&\quad+(-4u_Q+12u_P)(r z_B-u_Q)+3\mathcal H(-rz,u)+L_r(z,u).
\end{aligned}
$$
In the order $y,u_Q,u_P$ the pivots are $1987/4,55342/1987,2748971/110684$, all positive.

\paragraph{One or two ordinary coordinates.} The inner products at one position give
$$
\langle W,U\rangle=-r/2,\qquad
\langle W,A_0\rangle=r,\qquad
\langle W,V\rangle=r/2,\qquad
\|W\|^2=(1-r)/6 .
$$
In the third identity the two marks occupy distinct positions. Terms on the same side vanish, while those on opposite sides give $(-3/4)(-1/2)^{d-2}/3=-r$, leaving $r/2$ after subtraction and averaging. Restore the square discarded in the estimate for $G'$ by setting
$$
R:=G'+\tfrac14\{L(A_0-rU/\alpha)+H'(V+rU/(2\alpha))\}.
$$
Then $R$ is orthogonal to $U$ and the restored square is $4\|R\|^2$. Put $e:=\langle R,W\rangle$. The Cauchy inequality applied to $R$ and the projection of $W$ off $U$ gives
$$
\begin{aligned}
w&=w_0+e,\qquad
w_0:=-\frac r{2\alpha}u-\frac14\left\{\left(r+\frac{r^2}{2\alpha}\right)L
+\left(\frac r2-\frac{r^2}{4\alpha}\right)H'\right\},\\
4\|R\|^2&\ge c_m|e|^2,\qquad c_m:=\frac4{(1-r)/6-r^2/(4\alpha)} .
\end{aligned}
$$
Put $N_1:=\mathcal L(1/4)/5$ and let $N_2$ be the exceptional matrix for $m=2,d=3$ divided by $7/2$. For $m=1,2$ it suffices to test
$$
N_m[(z,u)]+c_m|e|^2+3\mathcal H(-rz,w_0+e)+L_r(z,u) .
$$

\paragraph{At least three ordinary coordinates.} Since $d=m+1\ge4$, we have $-1/32\le r\le1/16$ and $1/4\le\theta\le1/2$. The three-term decomposition of $\mathcal L(r)$ and $8\alpha\le9/2$ bound the uncorrected form below by $N_*[(z,u)]$, where
$$
N_*:=\mathcal L(r_-)/18+\mathcal L_{01}/12 .
$$
The quadratic part of $\mathcal H$ in $w$ is positive definite. For fixed $z$, the minimum of $\mathcal H(-rz,w)$ over $w$ is a nonpositive multiple of $r^2$ by homogeneity and the choice $w=0$. Hence $\min_e\mathcal H(-z/16,e)$ is a lower bound for $|r|\le1/16$. Since $L_r$ is affine in $r$, it suffices to test the following form at $r=-1/32,1/16$.
$$
N_*[(z,u)]+3\mathcal H(-z/16,e)+L_r(z,u) .
$$

\paragraph{Positive definiteness.} In the order $z_B,z_K,u_Q,u_P,e_1,e_2$, the four forms have the following strict lower bounds for their pivots.
$$
\begin{array}{c|rrrrrr}
m&z_B&z_K&u_Q&u_P&e_1&e_2\\\hline
1&13&15&4&0.20&46&37\\
2&15&10&5&2&35&28\\
\ge3,\ r\in\{-1/32,1/16\}&7&5&2&0.60&17&7
\end{array}
$$
These finitely many positive definite matrices have a common positive lower bound. Together with the two components involving labels alone this proves the claim.

\paragraph{Equality.}
We have $\mathcal Q\le\mathcal R$, while $\mathcal Q_\varnothing-\mathcal R\ge-o(1)$ and each of the two components involving labels alone contributes at least $-o(1)$. All other terms are nonnegative. Thus $\mathcal Q_\varnothing-\mathcal R\to0$, both $z,u$ tend to zero on the two label components and the sum over nonempty ordinary supports tends to zero. In the first case of \eqref{eq.rainbow_constant}, the measure of the middle level tends to one in all three rows. In the second case $\pi_{022}\to2/3$, $\bar m\to0$ and $\mathbb{E} Q_{01}\to2/9$.

\subsubsection{The linear relation on the kernel}

Consider the second case. On the space of $(X_0,L_0)$ put $\overline B:=\frac13\sum_{a=1}^3B^{[a]}$ and $Y:=\Pi_1\overline B$. Let $Z$ be the sum of the components of $B_0$ of total degree two. These comprise $\Pi_2\overline B$ and the degree-one Fourier component of the part with mean zero in the label. The kernels in degrees one and two give
$$
\begin{aligned}
B_0&=x+Y(X_0)+Z+o_{L^2}(1),\\
\mathbb{E}_0[Q_{01}]&=2/9+Y(X_0)/4+Z+o_{L^2}(1).
\end{aligned}
$$
Indeed the degree-one component involving only labels tends to zero. On the remaining components of degrees one and two the linear forms $u_Q-z_B/4$ and $u_Q-z_B$, respectively, vanish on the corresponding kernels. Their squares are bounded by constant multiples of the fixed quadratic forms. The higher degrees have a uniform positive lower bound. Thus the sum of the squared norms of the errors tends to zero.

Subtracting and using $x-2/9=3b/4$ gives
$$
B_0-\mathbb{E}_0[Q_{01}]=\tfrac34(Y(X_0)+b)+o_{L^2}(1).
$$

This proves \eqref{eq.three_projection}.

\subsection{Four colours}\label{sec.four_check}

We prove Lemma~\ref{lem.four_energy}. The constant term involves thirteen states. In the remaining terms the indicator functions interact with tensor powers at each position and with tensors in which one factor is replaced by an orthogonal direction. We complete squares directly at low degrees. At high degrees we bound the inner products between distinct positions and complete squares within each position.

\subsubsection{Rational forms and the constant component}

\paragraph{An integer test for positive definiteness.} Recover the matrix $C$ of a form $Q$ by polarisation, so $C_{ij}=(Q(e_i+e_j)-Q(e_i-e_j))/4$. For a matrix of order $n$ put $H:=2^{128}$ and $T_{ij}:=\lfloor H C_{ij}\rfloor-n\mathbf1_{\{i=j\}}$. For $a=1,\ldots,n$, provided $T_{aa}>0$, update all $i,j>a$ by
\begin{equation}\label{eq.qr_round}
T_{ij}\ \longleftarrow\
T_{ij}+\left\lfloor\frac{-T_{ia}T_{aj}}{T_{aa}}\right\rfloor-n\mathbf1_{\{i=j\}} .
\end{equation}
Use this directly for the small matrices. For the $159$ matrices at finite degrees, first remove the prescribed kernel variable when present. Put $b_i:=\min\{b\in\mathbb{Z}:4^b\ge C_{ii}\}$, multiply row and column $i$ by $2^{-b_i}$ and take $H:=2^{47}$. Diagonal congruence commutes with taking the corresponding Schur complement, so the pivot on the original scale is at least $2^{2b_i}T_{ii}/H$. Indeed a symmetric error matrix with entries of absolute value at most one has quadratic form bounded in absolute value by $(\sum_i|v_i|)^2\le n\sum_i v_i^2$. Thus the diagonal subtraction makes each rounding a lower bound in the positive semidefinite order. Taking a Schur complement preserves this order by minimisation over the eliminated variable. Positive lower bounds on the pivots therefore certify positive definiteness. One can equally complete squares over the rationals. Denote the last $12\times12$ principal block of $A$ by $A_G$. All twelve pivots of $A_G$ exceed $61000$ by \eqref{eq.qr_round}.

Whenever a kernel is prescribed we first verify $Cv=0$ using a common denominator, then apply the test to a complementary principal submatrix.

\paragraph{Signs of the exchange terms.}
For each $ij\in\{01,02,20\}$ and each fixed value $0,1,2$ at the untouched position, enumerate the pairs of remaining values in $\{0,1,2\}^2$ giving a triple with a zero or three ones. Group two such triples with different entries at $i$ into an unordered pair. This gives $45$ pairs for each $ij$. For each pair $u,w$ put $v:=Z(u)-Z(w)$ and compute $v_{2i}(Y_{ij}v)_0+v_{2i+1}(Y_{ij}v)_1$. The maxima in the stated order are $-3756,-3049,-6401$.

\paragraph{The thirteen states.} Number the states from zero in the order
$$
000,\ 001,\ 002,\ 010,\ 011,\ 012,\ 020,\ 021,\ 022,\ 110,\ 111,\ 120,\ 220 .
$$
Write $\tilde u$ for the state obtained by interchanging the first two positions of $u$, and set
$$
z_u:=\tfrac12(Z(u)+Z(\tilde u)),\qquad
r_u:=\tfrac12(A[Z(u)]+A[Z(\tilde u)]) .
$$
For each of the three positions add to $A$ the matrix of \eqref{eq.four_projform} with superscript $u$, obtaining a matrix $A_0$ of order $18$. At each position form the four input vectors directly from the eighteen coordinates before conditioning. On constants $P_i$ is the identity and $P_i'$ vanishes. Exchange symmetry gives
$$
\mathcal Q_\varnothing-\mathcal R=C[\pi],\qquad
C_{uw}:=z_u^\top A_0 z_w-(r_u+r_w)/2.
$$
Set $c(0):=0,c(1):=37,c(2):=64$ and $d_u:=(1,c(u_0)+c(u_1),u_2)^\top$. The marginal constraints are
$$
\pi\ge0,\qquad \sum_u d_u\pi_u=(1,74,1)^\top .
$$
Write $\delta$ for the unit mass at $111$. Direct substitution gives $C[\delta]=0$. Each distribution is a convex combination of $\delta$ and a distribution with $\pi_{111}=0$.

Suppose $\pi_{111}=0$. If the columns in the support are dependent, move in both directions along a dependence until a positive coordinate first vanishes. This writes the original distribution as a convex combination of two distributions with smaller supports. Iterate until the support consists of at most three independent columns. Denote the resulting set of vertices by $\mathcal V$ and number them from zero in increasing lexicographic order.

To enumerate them, take three increasing indices $i,j,k$ excluding state $111$ and form the matrix with columns $d_i,d_j,d_k$. For each nonsingular choice replace each column in turn by $(1,74,1)^\top$ and divide the resulting determinants by the original determinant. Keep just the nonnegative solutions and remove duplicates. Smaller independent sets extend to three independent columns, so this also covers smaller supports. There are $26$ vertices. The first has masses $1/2,17/54,5/27$ at indices $8,9,11$.

\paragraph{A square in the constant term.} Let $\theta$ have coordinates $-1,1,1,-1$ at $002,020,022,220$ and zero elsewhere. For $v\in\mathcal V$ put
$$
a(v):=\left(\frac{\langle v-\pi_*,\theta\rangle}4,\
v_0,v_1,v_3,v_4,v_5,v_7,v_9,v_{11}\right)^\top .
$$
The matrix of order nine $J_*$ specified in Appendix~\ref{sec.four_tables} is positive definite, with all nine pivots at least $710$ by \eqref{eq.qr_round}. On $\mathcal V$ we obtain
$$
\min_v \delta^\top C v=\frac{54257}{64},\qquad
v^\top C w\ge a(v)^\top J_* a(w).
$$
Specifically, substitute the determinant ratios into $v^\top C w-a(v)^\top J_* a(w)$ for every ordered pair. The difference vanishes for $v,w$ both among vertices $5,19$ and is at least $224$ otherwise. Since $a$ is affine, taking convex combinations gives $C[\pi]\ge J_*[a(\pi)]$. Equality $C[\pi]=0$ requires that only vertices $5,19$ occur and that $a(\pi)=0$. The support then lies in $002,020,022,220$. The unique dependence up to scaling among those four columns is $\theta$, so $\pi-\pi_*$ is a multiple of $\theta$. The first coordinate of $a(\pi)$ gives $\pi=\pi_*$. Every proper mixture with $\delta$ has strictly positive value by the cross term. This proves the first assertion of the lemma.

\subsubsection{The label space}

Use the uniform inner product on the twelve label configurations. For each type $\lambda$ let $W_\lambda$ denote one copy in the following orthogonal decomposition. The table lists the squared basis norms, the directions $l_i$ of the functions visible at the three positions, and the signs under interchange of $0,1$. We use column coordinates in dimension two. A zero direction means zero projection.
$$
\begin{array}{c|c|c|ccc|c}
\lambda&\text{copies}&\text{squared norms}&l_0&l_1&l_2&\text{swap }0,1\\\hline
0&1&1&1&1&1&+\\
1&3&(2/3,1/3)&(1,1)&(-1,1)&(0,1)&(-,+)\\
2&2&1&0&0&1&+\\
3&3&1&0&0&0&-
\end{array}
$$
The first row consists of constants. For the second, take an orthonormal basis of centred functions on the four labels. Each basis function $h$ gives the pair $(h(L_0)-h(L_1))/2$, $(h(L_0)+h(L_1))/2$. The norms follow from $\mathbb{E}[h(L_0)h(L_1)]=-1/3$. The third row consists of functions of the unordered pair $L_2$ orthogonal to the first two rows. Viewed as functions of the six edges on four vertices, these have zero sum at each vertex. The four constraints are independent and opposite edges have equal values. The fourth row is the remaining antisymmetric space orthogonal to the second row. The dimensions sum to twelve. Conditional expectation given $L_i$ acts on each copy as projection $P_{l_i}$ onto $l_i$, with $P_0=0$.

Let $S_{ij}$ average over exchanged labels given the original labels. It is the identity for $\lambda=0$. For $\lambda=1$ we have
$$
S_{01}=\begin{pmatrix}-1&0\\0&1\end{pmatrix},\qquad
S_{02}=\begin{pmatrix}1/2&-1/2\\-1&0\end{pmatrix},\qquad
S_{12}=\begin{pmatrix}1/2&1/2\\1&0\end{pmatrix},\qquad S_{ji}=S_{ij}.
$$
For instance $S_{02}$ sends $h(L_0)$ to $-(h(L_0)+h(L_1))/2$ and fixes $h(L_1)$. For $\lambda=2$ the vertex sums give $S_{01}=1$ and $S_{02}=S_{12}=-1/2$. Every $F_i$ vanishes on the fourth row, so its exchange operator is immaterial. Symmetry of the exchange kernel under the uniform measure gives the following correction on each component.
\begin{equation}\label{eq.four_exchange}
\frac12\sum_{i\ne j}\sum_{\alpha=0}^1\sum_{r=0}^{17}
(Y_{ij})_{\alpha r}\left\langle F_{i,\alpha},(1-S_{ij})Z_r\right\rangle .
\end{equation}
Here and below we use the same letter for a random variable and its projection when working on one component.

\subsubsection{Ordinary coordinates and symmetric tensors}

On an ordinary coordinate take the orthogonal basis $r:=(1,-1,0)$ and $s':=(1,1,-1)$ of the centred space, in order of the assigned position. The squared norms are $1/2,1$. Let $a_i$ be the indicator that the coordinate belongs to part $i$, minus $p_i$, with squared norm $\sigma_i:=p_i(1-p_i)$. Its coordinates in this basis are
$$
a_0=(1/2,1/4),\qquad a_1=(-1/2,1/4),\qquad a_2=(0,-1/2).
$$
On a fixed ordinary support of size $m$, a function of part $i$ lies along $a_i^{\otimes m}$. First consider tensors symmetric in the $m$ ordinary factors. Represent such a tensor by a homogeneous polynomial $\sum_{k=0}^m z_k X^k Y^{m-k}$ with $z_k\in W_\lambda$. Here $X^kY^{m-k}$ denotes the average of the distinct arrangements of $k$ copies of $r$ and $m-k$ copies of $s'$. Its orthogonality to the other monomials gives the squared norm of the polynomial as
$$
\sum_{k=0}^m \frac{\|z_k\|^2}{2^k\binom mk}.
$$
For $a_i=(a_{i1},a_{i2})$ abbreviate $a_i(X,Y):=a_{i1}X+a_{i2}Y$ and define
$$
x_h:=\frac{a_{h1}}{2\sigma_h},\qquad y_h:=\frac{a_{h2}}{\sigma_h},\qquad
V_h Z:=Z(x_h,y_h).
$$
Projecting each factor shows that conditioning on the ordinary bits of part $h$ gives $a_h(X,Y)^m V_h Z$. Mark one ordinary factor, take the difference of its values at $i,j$ and project the other $m-1$ factors onto the direction of part $h$. The coefficient is
\begin{equation}\label{eq.four_diffpoly}
D_{ij,h} Z:=\frac{(r_i-r_j)\partial_X Z(x_h,y_h)+(s'_i-s'_j)\partial_Y Z(x_h,y_h)}{m}.
\end{equation}
Here $r_i,s'_i$ denote the values of the basis vectors at $i$. The fraction of arrangements with the first basis vector at the mark is $k/m$, which yields the formula.

Impose the following constraints on every component other than $m=\lambda=0$.
\begin{enumerate}
\item For $i=0,1$ write $F_i=a_i(X,Y)^m l_i z$ with the same real two-dimensional column $z$, multiplying each entry by the label vector. Both vanish if $l_0=0$. For $m=0,\lambda=1$ the balance condition lets us take $z$ proportional to $(27,-37)^\top$ up to $o(1)$.
\item If $l_2\ne0$, then $F_2=a_2(X,Y)^m l_2(v,\epsilon v)^\top$ for a real $v$, where $\epsilon:=-(-1)^m c_\lambda$, $c_1:=-1$ and $c_0=c_2:=1$. Otherwise $F_2=0$. Indeed complementation of the ordinary bits multiplies degree $m$ by $(-1)^m$, complementation of the label pair acts by $c_\lambda$ on the three visible types, and \eqref{eq.four_dual} sends $(B,K)$ to $(1-K,1-B)$.
\item Write $\eta_\beta$ for the sign of the $\beta$th label basis vector in the last column of the table. In the last twelve polynomials, the coefficient of $X^kY^{m-k}$ in label component $\beta$ of entry $j$ equals that of entry $\mathfrak s(j)$ times $\eta_\beta(-1)^k$. This follows by interchanging positions $0,1$ simultaneously in colours and labels.
\end{enumerate}

\paragraph{Computing the component form.} We give the rules used both in finite degrees and in the tail estimate.
\begin{enumerate}
\item Use the polynomial inner product for $A$ and \eqref{eq.four_exchange}. For the two terms of \eqref{eq.four_projform} with superscripts $u,v$, replace each of the eighteen inputs by $P_{l_i}V_i Z$ and $(1-P_{l_i})V_i Z$, respectively. Take label inner products and multiply by $\sigma_i^m$. Form $D,E$ as linear combinations of the last twelve projected entries. For example the first entry of $D$ is the projection of $(B_iB_j)-(K_iB_j)$.
\item For $m\ge1$ evaluate each term in \eqref{eq.four_mark} at the projection position $h$ specified by its bracketed subscript. Replace every ordinary difference, including those in \eqref{eq.four_deficit}, by \eqref{eq.four_diffpoly}. For a function of part $i$ alone one may use $D_{ij,h}$ with any $j\ne i$ for $\partial_e$. Take the label inner product of the two resulting vectors. When $\omega=\mathrm a$, retain only the constant label type. Multiply by
$$
\frac14\sigma_h^{m-1}\lambda_m(\rho),\qquad
\lambda_m(\rho):=\begin{cases}1,&\rho=*,\\m\rho^{m-1},&0\le\rho\le1,\end{cases}
$$
and by the integer in the table. The $m$ choices of the mark give the factor $m$ and resampling the other coordinates gives $\rho^{m-1}$. Their product integrates to one. Omit these terms when $m=0$.
\end{enumerate}
Distinct ordinary supports do not interact. A difference retains only supports containing the mark, and these remain distinct after its removal. Ordinary projections act factor by factor and preserve supports. The distinct label types and copies within each type are orthogonal.

\subsubsection{One alternating factor and the finite degrees}

\paragraph{The other tensors.} For $m\ge2$ let $T_{ef}U$ place $r\otimes s'-s'\otimes r$ at distinct positions $e,f$ and a symmetric tensor $U$ of degree $m-2$ elsewhere. These tensors are orthogonal to the symmetric tensors. Their span is isometric to
$$
\left\{w\in\mathbb{R}^m:\sum_e w_e=0\right\}
\otimes\operatorname{Sym}^{m-2}(\mathbb{R}^2)
$$
under $T_{ef}U\mapsto(\mathbf e_e-\mathbf e_f)U/\sqrt2$, with $\mathbf e_e$ a coordinate vector and the ordinary inner product on the second factor. Indeed the alternating factor has squared norm one. When two pairs have just the first position in common, contraction there gives half the identity on the other two positions, hence inner product $\langle U,U'\rangle/2$. This also follows by normalising the basis, after which the alternating factor is the difference of two orthogonal unit tensors divided by $\sqrt2$. Disjoint pairs give zero by symmetry, and reversing one pair changes the sign. These are exactly the inner products of the indicated images.

A projected difference tests a tensor whose factors agree except possibly at the mark. Averaging over marks gives a symmetric tensor, and the difference between two choices of the mark is of the alternating type above. Hence the orthogonal complement of these two spaces contributes nothing to the difference corrections. Its ordinary conditional expectations and all its $F_i$ vanish, leaving only the positive definite form $A_G$.

It suffices to calculate on one copy $T_{ef}U$. Only marks $e,f$ contribute to a difference, with opposite coefficients, so the cross terms with the symmetric tensors cancel. On the zero-sum factor the mark sum gives the same form in every orthogonal unit direction. Here $F_i=0$. Use homogeneous polynomials of degree $m-2$ for the other twelve entries and exchange sign $-\eta_\beta(-1)^k$. Beside $A_G$ in the polynomial inner product, only the second line of \eqref{eq.four_mark} contributes. Replace \eqref{eq.four_diffpoly} by
$$
\big\{(r_i-r_j)y_h-(s'_i-s'_j)x_h\big\}Z(x_h,y_h)
$$
and the multiplier by $\sigma_h^{m-1}\lambda_m(\rho)/(2m)$, leaving the label calculation unchanged. The factor $2/m$ arises because only two marks contribute.

\paragraph{Kernels in the first three degrees.} For the symmetric components with $\lambda=0$ and $m=1,2,3$ we specify the proposed kernel vectors $v_m$. For $w\in\{0,1,2\}^3$ let $n_i(w)$ count the occurrences of $i$. Set
$$
u(w):=2(\mathbf1_{\{n_0(w)\ge1\}},\mathbf1_{\{n_1(w)\ge1\}},\mathbf1_{\{n_2(w)\ge2\}}) .
$$
The centred projection of the density of a point mass at colour $j$ is $2r_jX+s'_jY$ by the squared basis norms. Thus the three-centre construction projects on any fixed support of $m$ centres to
\begin{equation}\label{eq.qr_kernel}
v_m(X,Y):=\sum_{w\in\{0,1,2\}^3}
\frac{2^{n_2(w)}}{64} Z(u(w))\prod_{j=1}^m(2r_{w_j} X+s'_{w_j}Y).
\end{equation}
For instance the coefficients of $a_i(X,Y)^m$ in the $B$ entries are
$$
\begin{array}{c|rrr}
m&B_0&B_1&B_2\\\hline
1&9/16&9/16&1/2\\
2&-3/4&-3/4&0\\
3&1&1&-2
\end{array}
$$
The $K$ entries agree with their $B$ counterparts. Evaluating the bilinear form against \eqref{eq.qr_kernel} and each free coordinate vector gives zero, as detailed below.

\paragraph{Order of variables and arithmetic.} In the symmetric part take the two entries of $z$, then $v$, omitting variables forced to zero. For $m=0,\lambda=1$ list first the multiplier of $(27,-37)^\top$. In the three cases of \eqref{eq.qr_kernel}, after checking the kernel equation, set the first entry of $z$ to zero. This is a complementary space since the $B_0$ column above never vanishes. Next list the polynomial coefficients of entries
$$
6,\ 7,\ 8,\ 9,\ 15,\ 14,\ 17
$$
in this order, first by label basis vector and then by increasing $k$ within each entry. Skip coefficients forced to zero or already determined by exchange. The alternating part starts with these seven entries.

For a monomial $X^kY^{d-k}$ of degree $d$, projection at $h$ uses $x_h^k y_h^{d-k}$. In the symmetric part its difference is
$$
\frac{k}{d}(r_i-r_j)x_h^{k-1}y_h^{d-k}
+\frac{d-k}{d}(s'_i-s'_j)x_h^k y_h^{d-k-1},
$$
omitting terms with zero multiplier. Sum the matrices by the rules above and apply \eqref{eq.qr_round}. For the three kernel tests let $C_m$ denote the matrix before deleting the first variable. In the given variable order one obtains
$$
\begin{array}{c|rrr}
m&1&2&3\\\hline
\dim C_m&15&22&27\\
\sum_j |(C_m v_m)_j|&0&0&0
\end{array}
$$
For $0\le m\le20$ the symmetric part has $83$ matrices after omitting the constant label component at $m=0$. With the kernels removed as prescribed every pivot exceeds $2.5\cdot10^{-9}$. For $2\le m\le20$ the alternating part has $76$ matrices, with every pivot greater than $0.00021$. Their orders and numbers are independent of the size of the ground set.

\subsubsection{A uniform bound from degree twenty-one onwards}

Fix an ordinary support of size $m\ge21$ and one label component. At position $h$ write $a_h=(a,b')$ and put $c_h:=(2b',-a)$, orthogonal to $a_h$ with squared norm $2\sigma_h$. Use the unit tensors
$$
A_h':=a_h^{\otimes m}/\sigma_h^{m/2},\qquad
C_{he}:=\frac{1}{\sqrt2\,\sigma_h^{m/2}}\,c_h^{(e)}
\bigotimes_{j\ne e}a_h^{(j)},\quad 1\le e\le m.
$$
At a fixed position these are orthogonal. At distinct positions the normalised single-coordinate inner product $r_{hi}:=\langle a_h,a_i\rangle/\sqrt{\sigma_h\sigma_i}$ has absolute value at most $R:=1/\sqrt3$. The sum of the absolute off-diagonal entries in each row of the Gram matrix of all these unit tensors is at most
$$
2\max\{R^m+mR^{m-1},\ R^{m-1}+R^m+(m-1)R^{m-2}\}<1/250 .
$$
For $C_{he},C_{ie}$ we used that the normalised inner product of the two orthogonal directions is again $r_{hi}$. The bound holds at $m=21$ and each term subsequently decreases.

Write $G$ for the column of the last twelve ordinary tensors. Define $U_h,W_{he}$ by writing its orthogonal projections onto the above directions as
$$
a_h^{\otimes m} U_h,\qquad c_h^{(e)}\bigotimes_{j\ne e}a_h^{(j)}W_{he}.
$$
Write $Z_h$ for the coefficient of $F_h$ along $a_h^{\otimes m}$. These coefficients are vectors in direct sums of the chosen label space. Completing squares in $A_G$ and applying the Gram bound to each square gives
\begin{equation}\label{eq.tail_gram}
\|G\|_{A_G}^2\ge\frac{199}{200}\sum_h\sigma_h^m
\left(\|U_h\|_{A_G}^2+2\sum_e\|W_{he}\|_{A_G}^2\right)
+\frac1{1000}\|G\|_{A_G}^2 .
\end{equation}
Here $\|V\|_J^2:=\sum_{r,s}J_{rs}\langle V_r,V_s\rangle$. Indeed $\frac{199}{200}(1+1/250)+1/1000<1$.

\paragraph{Grouping by projection position.} Reserve the last term of \eqref{eq.tail_gram}. Group the terms using only $Z_h,U_h,W_{he}$ by position $h$, divide by $\sigma_h^m$ and write the result as an average over $e$. For one summand abbreviate $Z':=Z_h$, $U:=U_h$, $W:=W_{he}$.
\begin{enumerate}
\item Let $\mathcal Z$ have $F_h=Z'$, both other $F_i=0$ and last twelve entries $U$. Start with
$$
\|\mathcal Z\|_A^2-\frac1{200}\|U\|_{A_G}^2+\frac{199}{200}\,2m\|W\|_{A_G}^2 .
$$
Add the two terms in \eqref{eq.four_projform} at $h$, applying $P_{l_h}$ and $1-P_{l_h}$ to $\mathcal Z$. Add the terms in \eqref{eq.four_exchange} with first position $h$. All these products use the label inner product. Exchange symmetry allows averaging the coefficients of \eqref{eq.four_exchange} with those obtained by interchanging $0,1$.
\item Retain the terms of \eqref{eq.four_mark} with projection position $h$. Replace $\partial_e F_h$ by $Z'$ and temporarily set the other single-function differences to zero. For the differences $D_{ij}^e$ of the last twelve entries use
$$
(a_h(i)-a_h(j))U+(c_h(i)-c_h(j))W ,
$$
where $a_h(i),c_h(i)$ are the values at colour $i$. The multiplier is $\lambda_m(\rho)/(4\sigma_h)$. Indeed, conditioning on the bits of part $h$ at the other $m-1$ coordinates leaves just the two directions $a_h,c_h$ at the mark. The displayed expression is therefore the exact difference coefficient. Treat noise and label averaging as in the finite degrees.
\end{enumerate}

At $h=0$ impose no exchange constraint on $U,W$. Permutation gives the form at $h=1$. At $h=2$ the interchange fixes $a_2$ and negates $c_2$, so the signs of $U,W$ are $\eta_\beta,-\eta_\beta$, respectively. The entries of $Z'$ lie along $l_h$ and at $h=2$ retain the relative sign $\epsilon$. We show that each form is at least
\begin{equation}\label{eq.four_tail_margin}
64\big(\|Z'\|^2+\|U\|^2+40\|W\|^2\big).
\end{equation}

Reduce $2m$ to $40$, using positivity of $A_G$. Apart from the integrated terms the noise parameters are $0.83,0.88,0.92$. Since
$$
\frac{\lambda_m(\rho)}{\lambda_{20}(\rho)}=\frac m{20}\rho^{m-20}
$$
increases with $\rho$ and lies between zero and one at these values, the ordered triple of ratios is a convex combination of $000,001,011,111$. For each of these vertices use its entries times the corresponding $\lambda_{20}(\rho)$. Subtract \eqref{eq.four_tail_margin} and apply \eqref{eq.qr_round} for $h=0,2$ and each $\lambda$. At $h=2$ and $\lambda\ne3$ check both signs of $\epsilon$. This gives $(4+2\cdot3+1)\cdot4=44$ matrices. All pivots exceed $7700$.

Order the variables by taking the free coefficients of $Z'$ along $l_h$, then $U$, then $W$, in each of the latter two cases first by increasing index among the eighteen entries and then by label basis vector. Skip coefficients forced to zero or already determined. The cases $h=0,\lambda=3$ and $h=0,\lambda=2$ coincide. Taking a convex combination of the four vertices with the same sign now gives the bound.

\paragraph{Terms between different positions.} Put
$$
S:=\sum_h\sigma_h^m(\|Z_h\|^2+\|U_h\|^2).
$$
Restore the omitted terms. For the following norm bounds square and sum the indicated integer entries with their prescribed scaling and compare with the squared bound. Write $\|\cdot\|_{\mathrm F}$ for the Frobenius norm.
\begin{enumerate}
\item The three $2\times2$ blocks of $A$ linking single functions at distinct positions have Frobenius norms summing to less than $1280000$. By $2ab\le a^2+b^2$ the error is at most $1280000 R^m S$.
\item Write \eqref{eq.four_projform} as a symmetric matrix in the original order $T,V,P(B_i(F_j,F_k)),P(K_i(F_j,F_k))$. Its leading $4\times4$ block vanishes. For each projection the first four rows have Frobenius norm less than $567000$ for $i=0,1$ and less than $233000$ for $i=2$. The two label projections are orthogonal and projection from part $j$ to part $i$ in unit directions gives $r_{ij}^m$. Thus the error is at most $1367000R^m S$.
\item The Frobenius norms of the first six columns of $Y_{01},Y_{02},Y_{20}$ sum to less than $1068000$. Use $\|1-S_{ij}\|\le2$ and $2ab\le a^2+b^2$ for the two exchange copies to obtain an error at most $1068000R^m S$.
\item In the second group of differences all single-function differences lie at the projection position. In the first group restore only $\partial_e B_i,2\partial_e K_i$ in $R_i^B,R_i^C$ for $h\ne i$. The corresponding $d$ entries sum to $195970$ including the factor two in the second case and before exchange duplication. We have $\lambda_m(\rho)\le5$, $1/(4\sqrt{\sigma_i\sigma_h})\le4/3$ and projection factor $r_{hi}^{m-1}$ on the other coordinates. The error is at most $195970\cdot(20/3)R^{m-1}S$.
\end{enumerate}
Substituting $m=21$ and $R=1/\sqrt3$ bounds the sum by less than $60S$. Thus \eqref{eq.four_tail_margin} leaves at least $4S$ in addition to the last term of \eqref{eq.tail_gram}, giving a uniform positive bound on the full tail. The finite degrees have a common positive bound on the orthogonal complements of their kernels. In the nonconstant label components at $m=0$ the $o(1)$ error from balancing affects only bounded forms of fixed dimension. This proves Lemma~\ref{lem.four_energy}.

\subsubsection{Specifying the four-colour coefficients}\label{sec.four_tables}

Supplementary Table E.1 gives the integers. Index matrices and positions from zero and order tensor components with $B$ before $K$. In the records for $A,J_*$ and $Y_{ij}$ the three-digit offset is the index of the first entry on the line.

\begin{enumerate}
\item The records \texttt{A} and \texttt{S} give the upper triangles of $2A$ and $2J_*$, of orders $18$ and $9$, by rows starting at the diagonal. Reflect across the diagonal and divide by two.
\item The digits after \texttt{J} give the projection superscript ($0,1$ for $u,v$), position ($0,2$) and matrix index ($1,\ldots,5$). Each row gives one matrix of order four from \eqref{eq.four_projform} in row order. Position $1$ uses the matrices for position $0$. List the other two positions in increasing order throughout.
\item The two digits after \texttt{Y} give the indices of $Y_{01},Y_{02},Y_{20}$. Read each $2\times18$ matrix by rows. For the transposition $\gamma$ of $0,1$, set $(Y_{\gamma(i)\gamma(j)})_{\alpha r}:=(Y_{ij})_{\alpha,\mathfrak s(r)}$ to obtain the other three matrices.
\item The last two digits after \texttt{W} give the ordinary positions in \eqref{eq.four_mark}. A two-letter prefix specifies $d$, with first letter $B,K$ for $a=0,1$. A prefix of two digits and a letter specifies $e$, with digits $a,c$. In both cases the final letter specifies the defect type. Order the eight numbers first by $\omega=\mathrm s,\mathrm a$ and then by $\rho=*,0.83,0.88,0.92$, and divide by four. This factor is already included in the multipliers above. Also apply $\gamma$ to both final digits, counting a fixed pair only once. Unlisted entries vanish.
\end{enumerate}

\paragraph{Reconstructing the matrices.}
For fixed $(m,\lambda)$ assign a coordinate to each free coefficient in the order above. Represent each linear form by a sparse vector and recover omitted entries by exchange symmetry. For a term $a(u^\top z)(v^\top z)$ add $a(uv^\top+vu^\top)/2$ to the matrix. Apply the linear maps of conditioning and differencing to the vectors before multiplying. Clear denominators in each matrix to check the kernel identities and complete squares. Only the cardinality of the ordinary support enters this calculation.

\section{Comparison functions and recurrences}\label{sec.rec_checks}
\subsection{Parameters and the decreasing recurrence}\label{sec.cross_checks}

We specify the functions used in Section~\ref{sec.two_orders}. First we construct $F_-,G_-$ and verify the decreasing update. We then construct $U$ and verify its diagonal, tail and two-section bounds. The two sets of control values are in supplementary Tables E.2 and E.4.

\subsubsection{Bias intervals and splines}

For $5\le t\le19$ use the row for $p=1/t$. For $t\ge20$ divide $[0,1/20]$ at the knots
$$
0,\quad 1/96,\quad 1/40,\quad 1/25,\quad 1/20.
$$
Number the intervals from zero, in order of increasing bias. Use intervals $0,1,2,3$ for $t\ge96$, $40\le t\le95$, $25\le t\le39$ and $20\le t\le24$, respectively. On $[p_0,p_1]$ put $u:=(p-p_0)/(p_1-p_0)$ and interpolate linearly between the endpoint data. For an individual bias put $u:=0$. We include $p=0$ by continuity. Arguments involving $t$ positions apply only at $p=1/t>0$.

For a spline of degree $d$ take the stated knots including the endpoints and repeat each endpoint $d$ further times. Write $(z_i)_{i=0}^m$ for the resulting sequence. Put $N_{i,0}(v):=\mathbf1_{[z_i,z_{i+1})}(v)$ and
$$
N_{i,j}(v):=\frac{v-z_i}{z_{i+j}-z_i}N_{i,j-1}(v)
 +\frac{z_{i+j+1}-v}{z_{i+j+1}-z_{i+1}}N_{i+1,j-1}(v) .
$$
A term with zero denominator is zero, and at the rightmost endpoint we take left limits. The spline with controls $d_i$ is $\sum_{i=0}^{m-d-1}d_i N_{i,d}(v)$. The recurrence gives nonnegative basis functions summing to one. Apply this construction successively in the two variables for bivariate splines.

On each open knot interval differentiation and induction in the recurrence give
$$
N'_{i,j}=\frac{j N_{i,j-1}}{z_{i+j}-z_i}-\frac{j N_{i+1,j-1}}{z_{i+j+1}-z_{i+1}} .
$$
At an interior knot of multiplicity $r$, substituting in the recurrence at degree $r$ gives one basis function with both limits one and all others with both limits zero. Thus at degree $d\ge r$ the basis has $d-r$ continuous derivatives. Insert a knot $w$ with $z_k\le w<z_{k+1}$ in the old sequence. The new control at $i$ is $d_i$ for $i\le k-d$, $d_{i-1}$ for $i\ge k+1$, and otherwise
$$
(1-\lambda_i)d_{i-1}+\lambda_i d_i,\qquad \lambda_i:=\frac{w-z_i}{z_{i+d}-z_i}.
$$
Indeed, extend $\lambda_i$ by one on the first range and zero on the last. The basis relation is $N_{i,d}=\lambda_i N^{\rm new}_{i,d}+(1-\lambda_{i+1})N^{\rm new}_{i+1,d}$. In degree zero this just partitions an interval. Substitute the relation at the preceding degree into the recurrence and collect the three neighbouring basis coefficients to obtain the relation at degree $d$. After inserting each interior knot up to multiplicity $d$, the recurrence on each interval gives the Bernstein basis. All evaluations and differentiations below thus reduce to polynomial arithmetic.

\subsubsection{The decreasing update}

For $t\ge20$ put $k_1:=5/4$ and $k_2:=4/5$. The table below gives the smaller cases. Throughout take
$$
R(a):=\begin{cases}
\max(0.52,1-0.58a+0.13a^2),&0\le a\le1.6,\\
0.52,&a\ge1.6 .
\end{cases}
$$
This function is nonincreasing and convex, and $a+R(a)$ is increasing. Write $P_R(a):=1-0.58a+0.13a^2$. On $a\le1.6$ take $D_R(a):=1+P_R'(a)$, with the option of using $D_R(a):=1$ where $P_R(a)<0.52$. We check
$$
\max_{0\le h\le1}L_-(a+R(a),h)\le D_R(a)L_-(a,R(a)).
$$
To see why this suffices, put $u:=T_-(a,a+R(a))$. The function $a+R(a)$ is convex and $D_R(a)$ is nonnegative and at most its right derivative. Since $u\ge a$, this gives $u+R(u)\ge a+R(a)+D_R(a)(u-a)$. Hence
$$
\begin{aligned}
V_-(a+R(a))&=a+R(a)+p\max_{0\le h\le1}L_-(a+R(a),h)\\
&\le a+R(a)+pD_R(a)L_-(a,R(a))\\
&\le a+R(a)+D_R(a)(u-a)\le u+R(u).
\end{aligned}
$$
This proves \eqref{eq.negative_travel} for $a\le1.6$. Bound the right side below by interval arithmetic. On the left replace $a+R(a)$ and $p$ by their lower bounds. The former is at least one, so the expression is concave in $h$. Bisect at the change of sign of its derivative and use tangents for an upper bound. For $a\ge1.6$ we have $R(a)=0.52$ and $2k_1(a-1+0.52)\cdot0.52>1$. Thus the maximum on the left occurs at $h\le0.52$. Decreasing the first argument to $a$ gives $V_-(a+R(a))\le R(a)+T_-(a,a+R(a))=R(u)+u$ in this range.

For $F_-,G_-$ use quintic splines with knots
$$
\begin{aligned}
&0,\ 0.16,\ 0.36,\ 0.58,\ 0.78,\ 0.93,\ 1,\ 1,\ 1,\ 1,\\
&1.15,\ 1.35,\ 1.50,\ 1.65,\ 1.83,\ 2,\ 2.3,\ 2.65,\ 3.
\end{aligned}
$$
In supplementary Tables E.2 and E.4 a label starting with \texttt{t} gives the number of colours. The label \texttt{p00} denotes $p=0$ and the other labels starting with \texttt{p} give the reciprocal bias. Numerical offsets in a row label count from zero. For each pair, supplementary Table E.2 lists the $22$ controls of $G_-$ other than the penultimate one and the first nine controls of $F_-$. The remaining fourteen controls of $F_-$ agree with those of $G_-$. Divide by $10^{11}$ and take the penultimate control to be $121/100$ times the last. Put $\theta:=G_-(1)$ and $\alpha:=G_-(0)$. For $0\le p\le1/20$ interpolate linearly using just $0,1/40,1/20$. For $a\ge3$ put
$$
F_-(a)=G_-(a):=\frac{G_-(3)}{(1+0.6(a-3))^5}.
$$
The penultimate control ensures continuity of the first derivative at $3$. Both splines also have continuous first derivatives at $1$ and agree for $a\ge1$. Comparing controls gives $F_-\ge G_-$. Checking the derivatives on each piece gives strict decrease.

\paragraph{Large costs.}
For $a\ge3$ both bounds in \eqref{eq.flag_motion} reduce to the same function $F_-$. Its second derivative is positive and decreasing. Since
$$
\frac{F_-''(a)}{-2F_-'(a)}=\frac{1.8}{1+0.6(a-3)}\le k_1(a-1),
$$
for $L_-(a,h)\ge0$ we obtain
$$
\begin{aligned}
qF_-(a)+pF_-(a+h)
&\le F_-(a)+phF_-'(a)+\tfrac12ph^2 F_-''(a)\\
&\le F_-(a)+p\big(h-k_1(a-1)h^2\big)F_-'(a)\\
&\le F_-(a)+pL_-(a,h)F_-'(a)\le F_-(a+pL_-(a,h)).
\end{aligned}
$$
Here $h-L_-(a,h)\ge k_1(a-1)h^2$ and $F_-'(a)<0$. In the exceptional case replacing $a+h$ by $t$ can only decrease the weighted average on the left.

\paragraph{Remaining costs.}
In the ordinary case check $0\le a\le3$, $0\le h\le R(a)$, and in the exceptional case $1\le a\le3$, $0\le h\le1$. Require $L_-(a,h)\ge0$ in both. In the latter case use $F_-(t)=G_-(3)(p/(0.6-0.8p))^5$. Write $L:=L_-(a,h)$, $v:=a+h$ and $w:=a+pL$. For $B$ equal to $F_-$ or $G_-$, the difference without the alternative bounds, divided by $p$, is
$$
B(a)-B(z)+L\int_0^1 B'(a+ypL)\,dy .
$$
Near $h=0$ in the ordinary case also cancel $h^2$. Set $T_0:=1-(a-1+ph)h(k_1+k_2h^6)$, so $L=hT_0$, and put $I_B(v'):=\int_0^1(1-y)B''(w+y(v'-w))\,dy$. Expansion about $w$ reduces the comparison to
$$
-(a-1+ph)(k_1+k_2h^6)B'(w)-pq T_0^2 I_B(a)-(1-pT_0)^2 I_B(v)\ge0.
$$
The integral remainder remains valid across a jump of the second derivative by continuity of the first derivative and integration on each piece.

For the two alternatives in the second inequality of \eqref{eq.flag_motion}, bound $F_-(w)-pF_-(z)-q F_-^{(i)}$ directly. In the ordinary case both differences vanish at $a=h=0$. For $a\le2h$ one may check nonnegative derivatives along rays from the origin by testing the directions $\partial_h$ and $\partial_h+2\partial_a$ on the enclosing rectangle. For the minimum it suffices that one choice works on the whole box. Use the subdivision rule of Appendix~\ref{sec.replay}.

\subsubsection{The parameters at the two critical offsets}

Put $h_0:=1+qH_0$. Five colours require no allocation of decreasing coordinates, and for $t=6,7,8$ only the clique endpoint uses $h_0$. The parameter $\sigma_U$ enters a univariate upper bound below. Use the column scales shown in the table. The values of $10^5\theta$ are approximate with error less than $0.001$. Always use the spline value of $\theta$. With the controls of $G_-$ numbered $g_0,\ldots,g_{22}$ the repeated knot gives $\theta=(15g_9+7g_{10})/22$. In particular $\theta=0.5774$ exactly for five colours.
$$
\begin{array}{c|cc|ccc|c|rr}
 t&k_1&k_2&10^3\eta&10^3\omega&10^3\sigma_U&h_0&10^5\theta&10^5\alpha\\ \hline
5 &1.25&0&274&0&320&\text{none}&57740&96000\\
6 &1.25&0&247&76&320&2.25&58200&94500\\
7 &1.25&0&258&86&320&3.20&58700&94500\\
8 &1.25&0&260&76&320&2.40&59100&94500\\
9 &1.20&0.37&264&103&320&3.95&59426&93411\\
10&1.20&0.44&268&95&320&3.55&59658&93300\\
11&1.20&0.51&271&100&320&3.50&59846&93209\\
12&1.20&0.58&274&95&320&3.50&60000&93133\\
13&1.20&0.58&276&94&320&3.50&60130&93069\\
14&1.20&0.68&278&95&320&3.50&60241&93014\\
15&1.25&0.80&280&86&200&3.50&60333&92967\\
16&1.25&0.80&281&95&200&3.50&60413&92925\\
17&1.25&0.80&283&95&200&3.50&60482&92888\\
18&1.25&0.80&284&95&200&3.50&60544&92856\\
19&1.25&0.80&285&95&200&3.50&60600&92826
\end{array}
$$
For $t\ge20$ put $h_0:=3.50$, with $\sigma_U:=0$ if $t\ge96$ and $\sigma_U:=0.20$ otherwise. Interpolate $\eta,\omega$ at the five bias knots using the values
$$
\begin{aligned}
1000\eta&:\quad 260,265,273,281,286,\\
1000\omega&:\quad 86,87,90,94,95.
\end{aligned}
$$
The decreasing spline table gives $\alpha=0.923+0.10p$ and $|\theta-(0.616-0.19p)|<10^{-7}$.

For $t\ge9$ the parameters satisfy
$$
\begin{aligned}
0.367&<b<0.39, &0.59&<\theta<x<\alpha<1,\\
x-\theta&<0.017,& x/\theta&<1.03,\\
2b&<\alpha,& \theta(1-\alpha)&<(\alpha-\theta)^2 .
\end{aligned}
$$
For $5\le t\le8$ replace $0.39,0.59$ in the first line by $0.41,0.577$, respectively. Direct rational comparison suffices for $5\le t\le19$. For $p\le1/20$ use
$$
D_p:=-\log b=1-\sum_{i=1}^\infty\frac{p^i}{i(i+1)},\qquad b=\exp(-D_p).
$$
At zero take the continuous extension. Divide $[0,1/20]$ into one hundred equal parts. Keep fourteen terms with tail bounded by $2p^{15}$ and expand the exponential through degree eighteen with alternating error at most $1/19!$. The resulting intervals give the stated comparisons.

For $5\le t\le95$ compare successive $q^i$ with $x$ to find $\Delta_{\mathrm C},\Delta_{\mathrm S}$ and check the two conditions on $\alpha$ preceding \eqref{eq.base_rates}. For $t\ge96$ put $y:=\log x/\log q$. Then $\Delta_{\mathrm C}<y<\Delta_{\mathrm S}$ and $v\mapsto q^v(1+v/s)$ decreases for $v\ge y$ since $y>1$ and $-\log q>p$. Thus both quantities are bounded above by
$$
x(1+y/s)=x-x\log x/D_p .
$$
Put $x_0:=0.63213$. We have $D_p\ge1-p/(2q)\ge189/190$ and $x_0-x\ge e^{-1}(1-D_p)>0.367(1-D_p)$. The tangent upper bound for $-u\log u$ at $x_0$ and $-0.459<\log x_0<-0.458$ give
$$
x-x\log x/D_p
\le 1.459x_0+\frac{0.459x_0-(189/190-0.542)\cdot0.367}{189}
<0.923\le\alpha .
$$
The alternating series for $e^{-z}$ on $[0,1]$ through degrees eleven and twelve brackets the required constants.

\subsection{The bivariate comparison function and its boundary values}\label{sec.positive_aux}

\subsubsection{The increasing update and the bivariate spline}

Use a cubic spline $\Phi_{+}$ with knots $0,0.13,0.26,0.39,0.55,0.75,1$. The first column indexes rows. Divide the remaining entries by $10^4$.
$$
\begin{array}{c|rrrrrrrrr}
0&6322&6378&6619&6890&8231&10112&12289&10723&10000\\
1&6495&6544&6697&7274&8688&10593&12576&10778&10000\\
2&6408&6461&6658&7082&8460&10353&12433&10751&10000\\
3&7875&7957&8144&8771&8921&11179&13024&10763&10000
\end{array}
$$
Use row $3$ for five colours and row $1$ for $6\le t\le19$. For the remaining biases use rows $0,0,2,1,1$ at the five knots and interpolate linearly. Thus $\Phi_{+}\ge0.60$ and $\Phi_{+}(1)=1$.

The requirements on $T(z)=z^2\Phi_{+}(z)$ are affine in the controls. Check $2\Phi_{+}(z)+z\Phi_{+}'(z)\ge0$ and $T'(z)\le2$ for each row. For $0\le y\le z\le1$, verify $(1-y)(T(z)-T(y))\le z-y$ by any of three tests. First try the difference directly. Second, check $(1-y)T'\le1$ on $[y,z]$. Third, check $(1-y)T'\ge1$ on $[z,1]$, giving $(1-y)(1-T(z))\ge1-z$. Adding $(1-y)T(y)\ge0$ yields the claim. Bisect unresolved intervals or rectangles. Taking $y=0$ also gives $T(z)\le z$.

Define
$$
\begin{aligned}
F(a)&:=\frac{1-pa}{q(a+1/2)}, & C(v)&:=1+v+\frac1{1+v},\\
G(v)&:=\frac{2}{C(v)}, & U(a,v)&:=F(a)G(v)J_+(a,v).
\end{aligned}
$$
Here $J_+$ is one when $a\ge6$. On $0\le v\le a\le6$ use a bivariate quartic spline with the same knots in each variable,
$$
\begin{aligned}
&0,\ 0.17,\ 0.35,\ 0.53,\ 0.70,\ 0.84,\ 0.99,\ 1.13,\ 1.29,\ 1.48,\\
&1.70,\ 1.98,\ 2.30,\ 2.75,\ 3.30,\ 4.05,\ 4.90,\ 5.45,\ 6.
\end{aligned}
$$

Index the controls $d_{ij}$ from zero to twenty-one in each direction. Each mesh in supplementary Table E.4 gives $224$ free controls at scale $10^6$. Read them for $i=0,\ldots,17$ and within each row for $j=0,\ldots,i+4$, skipping $(0,0)$ and all entries with $j=1$. Put $d_{00}:=q/2$, $d_{i1}:=d_{i0}$ and all other unspecified controls equal to one. The last four rows are constant one, so derivatives through order three are continuous across $a=6$. Interpolate the controls in $u$ on each bias interval.

\subsubsection{A univariate upper bound}

Set $a_0^*:=1.24$ for $t=5,6$ and $a_0^*:=0.95$ otherwise. At $a_i:=i/10$ for $0\le i\le24$ put
$$
\widehat U_p(a_i):=b_i\frac{1-pa_i}{1-p\min\{0.94,0.68a_i+\sigma_U\max(0,\min(a_i,a_0^*-a_i))\}},
$$
with the following values of $10^5b_i$ in row order.
$$
\begin{array}{rrrrr}
100000&97900&95300&92300&89000\\
85400&81400&77000&72600&68400\\
64300&60700&57450&54500&51800\\
49300&47000&44950&43100&41400\\
39800&38400&37100&35800&34600.
\end{array}
$$
For $a\ge2.5$ take $\widehat U_p(a):=1.017F(a)$. Interpolate linearly between adjacent knots, including the interval from $2.4$ to $2.5$. The resulting function is strictly decreasing. For fixed $\sigma_U$ each knot value is nonincreasing in $p$, so on a bias interval the left endpoint gives an upper bound. The knots and the tail formula give
$$
\widehat U_p(1.7)<0.46,\qquad 1-\widehat U_p(a)\ge\min(a/5,3/5).
$$

\subsubsection{Monotonicity, diagonal bounds and auxiliary inequalities}

By construction $U(0,0)=1$ and $U(t,v)=0$. We check
\begin{equation}\label{eq.price_auxiliary}
\begin{aligned}
J_+(a,v)&\ge0, & \partial_v(G(v)J_+(a,v))&\le0,\\
J_+(a,v)&\le1.05 &&(2.38\le a\le4.10),\\
J_+(a,v)&\le1 &&(a\ge4.10),\\
U(a,0)&\le(1-a/7)G(a) &&(0\le a\le2.38),\\
U(a,0)&\le \widehat U_p(a) &&(0\le a\le t).
\end{aligned}
\end{equation}
Here $0\le v\le a\le t$ whenever $v$ occurs. We require the second and fourth lines only for $t\ge9$. For the first three lines it suffices to check the endpoints of each bias interval and each individual table. Clearing denominators in the derivative test gives
$$
(v+v^2/2)J_+-(1+v)(1+v+v^2/2)\partial_vJ_+\ge0 .
$$
The left side vanishes at $v=0$ since the first two columns of controls agree. On intervals touching zero first cancel $v$. To divide a Bernstein polynomial of degree $n$ by its affine coordinate $w$ when its constant control vanishes, remove that control and multiply the old coefficient at $i$ by $n/i$. Check the Bernstein coefficients on each knot rectangle, bisecting the longer side when needed and skipping rectangles wholly in $v>a$. For $a\ge4.10$ the upper bound also follows from the last rows of controls. For five colours truncate the last relevant rectangle at $a=5$. The last line for $a\ge4.1$ follows from the third line. For the remaining univariate comparisons use \eqref{eq.box_rule}, integrating along $a$ from zero if equality holds there.

Finally check the three initial bounds on the diagonal. For all $t\ge5$ take $\tau:=1/50$. By the vertex bound we obtain
$$
\begin{aligned}
U(c,c)&\ge F_-(\eta+(1-\eta)c) &&(0\le c\le\min(6,t-\tau)),\\
U(c,c)&\ge1-0.3c &&(0\le c\le\tau).
\end{aligned}
$$
For $6\le c\le t-\tau$ we have $1-pc\ge\tau/(c+\tau)\ge1/(51c)$. Since $\eta\le0.35$, we have $1+0.6(\eta+(1-\eta)c-3)\ge0.39c-0.59\ge0.29c$. Now $J_+=1$ and $G(c)\ge2/(c+1.15)$, so
$$
U(c,c)(0.29c)^5\ge\frac{2(0.29)^5c^2}{51\cdot1.09\cdot1.2}
>0.002\ge G_-(3).
$$
The tail formula for $F_-$ yields the first bound. For $t-\tau\le c\le t$ we need $U(c,c)\ge(1-pc)/s^2$. Factoring out $1-pc$, it suffices that
$$
J_+(c,c)\ge\frac{q(t+1/2)(1+t+1/(1+t))}{2s^2}.
$$
For $t\ge7$ the left side is one and the right side at most one. For $t=5,6$ restrict the last polynomial piece to $[t-\tau,t]^2$ and compare Bernstein coefficients. Section~\ref{sec.five_clique} also uses the bounds
$$
\begin{aligned}
U(c,0)&\le0.6018+0.47(1-c) &&(0.917\le c\le1.052),\\
U(c,0)&\le0.577399 &&(1.052\le c\le1.2).
\end{aligned}
$$
Both follow by the vertex test. For $c\ge1.2$ use $\widehat U_p(c)\le \widehat U_p(1.2)<0.5774$.

\subsubsection{Output cost at least six}

Here $t\ge9$. For $0\le r\le e\le a\le t$ put $v:=T_+(e,r)$, $c:=T_+(a,v)$, $h_1:=a-v$ and $h_2:=e-r$. We prove \eqref{eq.pos_bound} when $c\ge6$. If $h_1=0$ then $a=e=v=r=c$ and equality holds. Assume $h_1>0$.

\paragraph{The case $v\le119/50$.}
We have $\sigma(v)=1$ and $qh_1\ge1$, so $c=a/(1+ph_1)$. Write
$$
Z(a,v):=\frac{F(c)-qF(a)}p
=F(a)+\frac{(1+p/2)(1-v/a)}{q(1+1/(2a))(1+1/(2a)+p(1-v/a)/2)} .
$$
We claim $Z(a,0)\ge1$. Indeed, putting $w:=1/(2a)$ and multiplying $Z(a,0)-1$ by $q(1+w)(1+w+p/2)$ gives the nonnegative polynomial
$$
(1+p)w^2+\tfrac12p(3+p)w .
$$
Also $a(1-6p)\ge6(1-pv)$, so $a\ge6(1+18p/5)$. At fixed $a$,
$$
0\le-\partial_v Z(a,v)\le\frac{1+p/2}{qa(1+1/(2a))^2}
\le\frac{1+p/2}{q(a+1)}\le\frac17 .
$$
The last inequality follows by expansion using $p\le1/9$. As $G(e)\le G(v)$, \eqref{eq.price_auxiliary} now gives
$$
\frac{U(c,v)-qU(a,e)}p\ge G(v) Z(a,v)\ge G(v)(1-v/7)\ge U(v,r).
$$

\paragraph{The case $v\ge119/50$.}
Write $\chi_1:=\psi_*(h_1,v)/h_1$ and, when $h_2>0$, $\chi_2:=\psi_*(h_2,r)/h_2$. Put
$$
l:=\frac{F(c)-F(a)}{p(F(v)-F(a))}=\frac{(1+(c-1)\chi_1)(v+1/2)}{c+1/2}.
$$
For $h_2=0$ put $m:=1$. Otherwise let
$$
\begin{aligned}
m&:=\frac{G(v)-G(e)}{p(G(r)-G(e))}\\
&= (1+(v-1)\chi_2)\frac{(1+r)^2+1}{(1+v)^2+1}\frac{(1+e)(1+v)-1}{(1+e)(1+r)-1}\\
&\ge(1+(v-1)\chi_2)\frac{C(r)}{C(v)}.
\end{aligned}
$$
These identities follow from $a-c=p(h_1+(c-1)\psi_*(h_1,v))$ and $e-v=p(h_2+(v-1)\psi_*(h_2,r))$. Hence
\begin{equation}\label{eq.price_product_gain}
\begin{aligned}
&\frac{U(c,v)-qU(a,e)}p-F(v)G(r)\\
&\qquad=(lG(v)-G(r))(F(v)-F(a))+(m-1)(G(r)-G(e))F(a) .
\end{aligned}
\end{equation}

Since $\Phi_{+}\ge0.60$, we have $\chi_2\ge0.60qh_2\sigma(r)$ when $qh_2\le1$, and $\chi_2\ge\sigma(r)$ when $qh_2\ge1$. The analogous bounds hold for $\chi_1$. Also
$$
\sigma(r) C(r)\ge\min\{C(r),4\},\qquad \sigma(r)\ge4/9 .
$$
For $qh_2\ge1$ we have $\chi_2 C(r)\ge2$, so $m\ge2v/C(v)\ge1$. For $0<qh_2\le1$, use $r\ge v-9/8$ and $C(v)-C(r)\le h_2$ to get
$$
m-1\ge\frac{(v-1)(8/15)\min\{v-1/8,4\}-1}{C(v)}\,h_2\ge0.
$$
When $v\ge39/8$ these bounds give $m-1\ge3/5$ for $qh_2\ge1$ and $m-1\ge h_2$ for $qh_2\le1$, on using $C(v)\le v+1+8/47$.

For $119/50\le v\le41/10$ we have $qh_1\ge1$ and $\sigma(v)\ge4/4.1>0.85$. Thus
$$
\frac{lG(v)}{G(r)}
\ge\frac{12}{13}\cdot0.85\cdot\frac{2(v+1/2)}{C(v)}>\frac65,\qquad
\frac{F(a)}{F(v)}\le\frac{4.6}{6.5}<\frac34.
$$
By \eqref{eq.price_product_gain} we get $\{U(c,v)-qU(a,e)\}/p\ge(21/20)F(v)G(r)\ge U(v,r)$.

For $v\ge41/10$ it remains to show that the right side of \eqref{eq.price_product_gain} is nonnegative. If $qh_1\ge1$ and $r\ge2$, then
$$
\frac{lG(v)}{G(r)}\ge\frac{12}{13}\cdot0.39\cdot\frac{(v+1/2)C(2)}{C(v)}>1 .
$$
If $qh_1\ge1$ and $r<2$, then $qh_2\ge1$ and $\sigma(r)=1$. Thus $v=e/(1+p(e-r))\le t/(2q)$ and $\sigma(v)\ge q^2>0.69$. The preceding bound still exceeds one with $0.69,2$ in place of $0.39,C(2)$.

Finally suppose $qh_1<1$. Then $v\ge c-h_1>39/8$. Since $c\ge6$ and $c-v\le h_1$,
$$
l-1\ge\frac{(c-1)(v+1/2)\cdot0.60q\sigma(v)-1}{c+1/2}h_1
\ge \min\{0.4v,0.174t\}h_1 .
$$
For the last step with $\sigma(v)=1$, use $(c-1)/(c+1/2)\ge10/13$ and $1/(c+1/2)\le2/13$. With $\sigma(v)=qt/(2v)$, the coefficient divided by $t$ is at least
$$
\frac{10}{13}\cdot0.30\left(\frac89\right)^2\left(1+\frac1{2t}\right)-\frac{2}{13t}>0.174.
$$

It remains to consider $lG(v)<G(r)$. Then $h_2>0$ and
$$
h_2\ge C(v)-C(r)>(l-1)C(r),\qquad h_1\ge e-v=ph_2(1+(v-1)\chi_2).
$$
Our bounds on $\chi_2$ in the proof for $m$ give $C(r)(1+(v-1)\chi_2)\ge C(v)\ge v+1$. Thus the minimum in the estimate for $l-1$ cannot equal $0.174t$, since multiplication would give $1>0.174(v+1)$. We obtain $h_2>0.4v C(r)h_1$ and $t>0.4v(v+1)$. Since $a\le v+9/8$ and $v>39/8$, we have $1-pa>0.47$, so
$$
\frac{F(v)-F(a)}{F(a)}=\frac{h_1(1+p/2)}{(v+1/2)(1-pa)}<0.42 h_1\le m-1.
$$
For the last step use $0.42h_1<0.42\cdot9/8<3/5$ if $qh_2\ge1$ and $m-1\ge h_2>0.4v C(r)h_1$ otherwise. Now $G(r)-lG(v)\le G(r)-G(e)$, so the right side of \eqref{eq.price_product_gain} is nonnegative. This proves the comparison for $c\ge6$.

\subsubsection{Derivative bounds from the bivariate spline}
For the function $U$ above put $V(a,v,u):=qU(a,v)$ with $u$ the affine coordinate of the bias interval. If $J_0,J_1$ are the splines at its endpoints $p_0,p_1$, the quadratic Bernstein coefficients of $V$ in $u$ are
$$
\frac{G(v)}{a+1/2}\left((1-p_0a)J_0,\
 \frac{(1-p_1a)J_0+(1-p_0a)J_1}{2},\ (1-p_1a)J_1\right).
$$
Take partial derivatives in $a,v$ of total order up to four for these coefficients, up to three for those of $\partial_u V$ and up to two for those of $\partial_u^2V$. At a fixed bias only one coefficient is needed.

Put $X:=a+1/2$ and $Y:=(1+v+v^2/2)/8$, so $G(v)=(1+v)/(8Y)$. After $i$ derivatives in $a$ and $j$ in $v$ use the denominator $X^{i+1}Y^{j+1}$. If the numerator is $P$, one more differentiation in $a$ or $v$ replaces it respectively by
$$
X\partial_a P-(i+1)P,\qquad Y\partial_vP-(j+1)Y'P .
$$
Elevate the degrees of numerator and denominator to their coordinatewise maximum and restrict to the required rectangle. Divide corresponding Bernstein coefficients. The denominator coefficients are positive, so the function is a convex combination of these ratios and lies between their extrema. Multiplying Bernstein basis polynomials of degrees $d,e$ and indices $i,j$ gives the basis polynomial of degree $d+e$ and index $i+j$ times $\binom di\binom ej/\binom{d+e}{i+j}$. Multiplication by the expansion of one raises the degree. Repeated linear interpolation restricts to a subinterval. These rules follow by expanding the Bernstein basis.

Divide each knot interval into four equal parts and do the same beyond six with additional knots $7,9,12,16$. For $a\ge6$ we have $J_+=1$, so differentiate $F,G$ directly. In particular $\partial_u V=(p_0-p_1)aG(v)/(a+1/2)$ at both linear Bernstein controls and $\partial_u^2V=0$. For each input box take the hull of the bounds over the intersecting small rectangles. Only $v\le a$ and, where needed, one adjacent interval across the diagonal enter. For a vertex evaluation one can also expand around the midpoint of a knot interval and use nested multiplication in local coordinates, still rounding outwards.

\subsection{The two-section inequality}\label{sec.pair_check}

For $t\ge9$ only $c\le6$ remains. Use box coordinates $r,z,y,u$ with $t=+\infty$ at $p=0$. Take
$$
r\in[0,6],\qquad z\in[0,\min\{12,t\}],\qquad y,u\in[0,1],\qquad
a:=r+z,\quad h_2:=zy,\quad e:=r+h_2 .
$$
Omit $u$ for fixed bias. Restrict to $a\le t$. Indeed if $c\ge1$, then $\psi_*\le h_1$ gives $a-c\le pca\le c$, while $c<1$ implies $c\ge qa$. Thus $a\le12$ suffices. For $5\le t\le8$ cover the full domain by $0\le r\le t$, $Z,y\in[0,1]$ and $z:=Z(t-r)$ with the same definitions of $a,h_2,e$. This covers exactly $0\le r\le e\le a\le t$. In this case apply the vertex and derivative tests in the independent variables $r,Z,y$, varying $z$ accordingly.

Write
$$
\begin{aligned}
L_2&:=\frac{h_2+(e-1)\psi_*(h_2,r)}{1+p\psi_*(h_2,r)}, &v&:=e-pL_2,\\
h_1&:=z(1-y)+pL_2,\qquad
L_1:=\frac{h_1+(a-1)\psi_*(h_1,v)}{1+p\psi_*(h_1,v)},& c&:=a-pL_1.
\end{aligned}
$$
Set $A:=(a,e)$, $B:=(v,r)$, $P:=(c,v)$ and $L:=(L_1,L_2)$. Suppress $u$ in $V$ and take the gradient and Hessian in the first two arguments. Since $V=qU$ and $P=A-pL$, the difference in \eqref{eq.pos_bound} multiplied by $q/p$ is
$$
\begin{aligned}
\mathcal D&:=V(A)-V(B)+\frac{V(P)-V(A)}p\\
&=V(A)-V(B)-\int_0^1\nabla V((1-w)P+wA)\cdot L\,dw .
\end{aligned}
$$
At $p=0$ use the second line, where $P=A$ and the integral becomes a point value. At other vertices either evaluate the difference directly or expand at $A$ in direction $-L$ through degree three. After division by $p$ enclose the remainder by $p^3/24$ times the interval for the fourth directional derivative on the segment. Intersect the two enclosures when both are available.

\paragraph{Near the diagonal.}
Equality holds at $z=0$. For small $z$ we use a quotient with a continuous limit. In the branches $qh_2,qh_1\le1$ put
$$
\begin{aligned}
s_2&:=q y^2\Phi_{+}(qh_2)\sigma(r),& b_2&:=y+(v-1)zs_2,\\
j&:=1-y+pb_2,& h_1&=zj,\\
s_1&:=qj^2 \Phi_{+}(qh_1)\sigma(v),& b_1&:=j+(c-1)zs_1 .
\end{aligned}
$$
Then $L_i=zb_i$. For $D:=(b_1,b_2)$ and $E:=(j,y)-pD$ we have $A-P=pzD$ and $P-B=zE$. For two-dimensional vectors $X,Y$ define
$$
I(X,Y):=\int_0^1(1-w)Y^\top(\nabla^2V)((1-w)P+wX)Y\,dw .
$$
Expanding $V(A)$ and $V(B)$ at $P$ gives
$$
\begin{aligned}
\mathcal D
&=\frac{V(P)-qV(A)-pV(B)}p\\
&=z\nabla V(P)\cdot(E-qD)-z^2\{pqI(A,D)+I(B,E)\}.
\end{aligned}
$$
Since $E-qD=(j,y)-D=z((1-c)s_1,(1-v)s_2)$, we obtain
\begin{equation}\label{eq.diagonal_ratio}
\frac{\mathcal D}{z^2}
=(1-c)s_1\partial_1 V(P)+(1-v)s_2\partial_2 V(P)-pq I(A,D)-I(B,E).
\end{equation}
At $z=0$ use the right side. At vertices with $0<z<0.008$ one can evaluate $I(P+lY,Y)$ using the second and third directional derivatives at $P$ times $1/2,l/6$, respectively, plus $l^2/24$ times an enclosure of the fourth derivative on the segment. Bounds on each side of the finitely many knots suffice for the remainder. Differentiating \eqref{eq.diagonal_ratio} twice on a box requires derivatives of $V$ only through order four.

\paragraph{Branches and subdivision.}
For each update compare the two branches of $\sigma$ and the two of $\psi_*$ with the input intervals. Extend each possible formula to the whole box and check it there, continuing only the terminal polynomial piece beyond a knot range. For inputs $A_0\ge B_0$ set $h'_0:=A_0-B_0$ and $w:=\psi_*(h'_0,B_0)/h'_0$, extended continuously at zero. Require
$$
w\ge0,\qquad 1+(A_0-1)w\ge0,\qquad p(B_0-1)w\le q .
$$
These conditions ensure that the extended output lies between the inputs, so one can intersect its enclosure with that range. For the fractional branch of $\sigma$ also require $2pB_0\ge0.7$. For the short and long branches of $\psi_*$ require $qh'_0\le1.15$ and $qh'_0\ge0.75$, respectively. Bisect if any required condition is inconclusive. Only for $t\ge9$ may one discard branches with $v>6$ or $c>6$, since $c\ge v\ge r$. If $2p\cdot6<q$, neither update needs the branch $\sigma<1$ in this remaining region.

Scale the side lengths in $r,z,y,u$ by $1,1,\max(1/2,\max z),0.15$, respectively. For five to eight colours replace the $z$ length by $t$ times the $Z$ length. First reduce all scaled lengths to at most $1/2$ for a fixed bias or $3/4$ on a bias interval. Use \eqref{eq.diagonal_ratio} if $\min z=0$ or if $\max z$ is at most $0.48$ for fixed bias or $1/4$ for interpolation. Then $qz<1$ and both updates use only their short branches. On the remaining boxes use $\mathcal D$, differentiating the original difference directly at fixed bias. When a test is inconclusive and second derivative errors are available, bisect along the direction of greatest error unless its scale is less than $1/16$ of the largest scale. Otherwise bisect along the largest scale. Both closed halves must pass.

\paragraph{Certified bound.}
The direct tests give $\mathcal D\ge2^{-32}$ and the tests using \eqref{eq.diagonal_ratio} give a lower bound of $2^{-32}$ for the continuously extended quotient. Thus
$$
\mathcal D\ge 2^{-32}\min(1,z^2).
$$
More precisely, accept a branch if the lower interval endpoint reaches $2^{-32}$. Otherwise subtract the error in \eqref{eq.box_rule} from the lower bounds at the vertices or combine endpoint bounds one direction at a time, still requiring $2^{-32}$. Multiplying back preserves equality at $z=0$.

\section{Allocating decreasing coordinates and centres}\label{sec.alloc_checks}

Both allocations use the same piecewise linear fee bound $\mathcal D_p(e_0,\beta)$ in the variable $\beta$. We first derive and verify this bound from the ordered positions in a row. We then use it to check the chain of costs on the centres.

\subsection{Decreasing coordinates and the fee for a row}\label{sec.verify_negative}

We prove both assertions of Section~\ref{sec.fee_lemma}. All comparisons use rational bounds rounded outwards. For a bounded number of positions we enumerate them directly. To allow arbitrarily many positions we construct three majorants for the discrete recurrences in \eqref{eq.prefix_extra}.

\subsubsection{Sufficient conditions for the fee bounds}

Write $\widehat U_p^{-1}$ for the inverse of $\widehat U_p$, replacing negative inputs by zero. Given $e$, the individual costs satisfy
$$
v_*\le \widehat v_*:=\widehat U_p^{-1}(xe),\qquad v_i\le \widehat v_i:=\min\{\widehat v_*,\widehat U_p^{-1}(1-be/\rho_i)\}.
$$
Choose either $q\bar v+p\widehat v_*$ or $\bar v+pH_0$ as an upper bound on $P_L$ and write it as $\xi\bar v+\pi$. For any $\nu\ge0$ choose nonnegative weights $w_i$ and put
$$
w_i\ge\beta\xi\max_{0\le c\le \widehat v_i}\frac{(c-\nu)_+}{1-\widehat U_p(c)},\qquad
W(l):=\frac1s\sum_{i=1}^l w_i .
$$
At zero take the right limit. Then $\beta P_L\le\beta(\xi\nu+\pi)+s^{-1}\sum_i w_i(1-u_i)$. Conditional on $Y$, the weighted defect in the last term is exactly
$$
T(h,j,k'):=\theta W(h)+(\alpha-\theta)W(j)+(1-\alpha)W(k').
$$
Take $\zeta\ge W(s)$ and $0\le z_0\le\zeta$. Suppose that for every $h,j,k'$ we have
$$
T(h,j,k')\le \mathcal E(Y)+(\zeta-z_0)D(h,j,k')+z_0 ,
$$
and when $h=0$ also
$$
T(0,j,k')\le \mathcal E(Y)+\left(\zeta+\frac{b z_0}{1-2b}\right)D(0,j,k').
$$
Then $T(h,j,k')\le\mathcal E(Y)+\zeta d_Y+z_0m_Y$. Indeed, if $\varphi(Y)=1$, use $m_Y=1-d_Y$ in the first estimate. If $\varphi(Y)=2$, use $m_Y\ge b d_Y/(1-2b)$ in the second. If $\varphi(Y)=0$, the assertion follows from $\zeta\ge W(s)$ alone. Averaging and using $d\le be$ bounds the left side of \eqref{eq.price_fee} by
\begin{equation}\label{eq.fee_test}
\beta(\xi\nu+\pi-1)+(\delta_0+z_0)(1-e)+\zeta be-\rho(e) .
\end{equation}
Bound $e$ on an interval and choose $\nu,\zeta,z_0$ separately for each interval. Since the original quantity is affine in $\beta$, after checking a finite list of values one may use the lower convex hull of the bounds. For the first assertion omit $\mathcal E(Y)$, fix $v_*$ and use $d\le d_{\max}:=b\widehat U_p(v_*)/x$. Apply the same argument on $v_i\le\min\{v_*,\widehat U_p^{-1}(1-d_{\max}/\rho_i)\}$.

\paragraph{Extra defect at initial value two.}
Set $d'_Y:=d_Y+(1-\alpha)\mathbb E_Z[K-J\mid Y]$. By \eqref{eq.base_rates}, $\mathbb{E} d'_Y\le be-\rho(e)$. If $\varphi(Y)=2$ and $k'>0$, then $d'_Y\ge d_Y+(1-\alpha)b$. For $J(Y)=0$ use $Z=\varnothing$. For $J(Y)=1$ every singleton gives value two and none has the additional indicator equal to one. Otherwise every pair containing that singleton has value two and remains nonzero after adding any further point. Every point would then occur in a nonzero triple, contradicting $k'>0$. Thus all singletons contribute, with total probability $b$.

\paragraph{Splitting the positions by cost.}
Where \eqref{eq.extra_dual} is used, replace $\widehat v_*$ by $\widehat U_p^{-1}(xe+\rho(e))$. At the clique endpoint for $6\le t\le8$ one may also use $\widehat v_*:=\widehat U_p^{-1}(r_{\mathrm C} e)$. Replace $be$ by $be-\rho(e)$ in $\widehat v_i$. Fix a threshold $v_0$. Replacing a designated coordinate by a weaker one preserves every witness, so $v_1\ge\cdots\ge v_s$. It therefore suffices to enumerate the length $l$ of the prefix with $v_i\ge v_0$. Use $[v_0,\widehat v_i]$ for $i\le l$ and $[0,\min(v_0,\widehat v_i)]$ otherwise. Discard a branch with an empty interval.

Choose $w_i\ge0$ and real $a_i$ so that throughout the corresponding interval
$$
\beta\xi c\le a_i+w_i(1-\widehat U_p(c)).
$$
Check only the endpoints and all internal knots, since $\widehat U_p$ is convex on its final piece. Keeping the definition of $W$, the bound replacing \eqref{eq.fee_test} is
\begin{equation}\label{eq.split_fee}
\beta(\pi-1)+\frac1s\sum_{i=1}^s a_i+\delta_0(1-e)-\rho(e)
 +\zeta(be-\rho(e))+z_0(1-e).
\end{equation}
To justify it, still require $0\le z_0\le\zeta$ and $\zeta\ge W(s)$. It suffices to check
$$
T(h,j,k')\le \mathcal E(Y)+\zeta d'_Y+z_0m_Y .
$$
At initial value one the right side is $\mathcal E(Y)+(\zeta-z_0)d_Y+z_0$, so apply \eqref{eq.extra_dual} with $z=\zeta-z_0$. At initial value two we have $h=0$ and the left side vanishes for $k'=0$. For $k'>0$ either of two estimates suffices,
$$
\begin{aligned}
\mathcal E(Y)+\zeta d'_Y+z_0m_Y
&\ge \mathcal E(Y)+\bigg(\zeta+\frac{b z_0}{1-2b}\bigg)d_Y,\\
\mathcal E(Y)+\zeta d'_Y+z_0m_Y
&\ge \mathcal E(Y)+\zeta d_Y+\zeta(1-\alpha)b.
\end{aligned}
$$
Apply \eqref{eq.extra_dual} with the indicated coefficient of $d_Y$. At initial value zero use $\zeta\ge W(s)$. Taking expectations gives \eqref{eq.split_fee}.

\subsubsection{Endpoint estimates}

The univariate majorant satisfies $1-\widehat U_p(c)\ge\min(c/5,3/5)$ and $1-\widehat U_p(c)\ge0.19c$ for $c\le4$. Check the affine endpoints and the final piece, where $1-\widehat U_p$ is concave. Write $L_0:=1.017$, so $\widehat U_p(c)=L_0(1-pc)/(q(c+1/2))$ for $c\ge5/2$.

\paragraph{Average singleton defect.}
Interpolate $D(h,j,k')$ linearly between consecutive integers in each variable. It is a sum of three concave functions. The $h$ term is affine, the $j$ term a concave quadratic at integer points, and the second difference from $k'$ to $k'+2$ is $-p^2q^{k'}+b/s^2\le0$ for $k'\le s-2$. Thus checking the four vertices of the ordered region gives
$$
d\ge \sigma\frac1s\sum_{i=1}^s(1-u_i),\qquad
\sigma:=\min\left\{x,\frac{1-2b}{1-\theta},
 \frac{1-(2+(s-1)/(2s))b}{1-\alpha}\right\}.
$$
Likewise $\rho_i\ge\sigma i/s$. For $t\ge26$ we have $\theta\ge b/x$ and $\alpha\ge3b/(2x)$, so $\sigma=x$ and $\rho_i=1-q^i$. Indeed $i/(1-q^i)$ increases, as does $i(2-(i+1)/(2s))/(1-q^i)$. For the latter write $1-q^i=p\sum_{l=0}^{i-1}q^l$ and the numerator as $\sum_{l=0}^{i-1}(2-(l+1)/s)$. The termwise ratios are nondecreasing since $2-(l+1)/s\ge1+1/s$ for $0\le l\le s-2$. Hence both comparisons with $1-q^i$ follow from the endpoint $i=s$. For all $t\ge9$ we have $\sigma>1/2$, using direct substitution of the parameters and $b=q^s$ for $9\le t\le25$.

\paragraph{Large values of the distinguished cost.}
At the clique endpoint for $6\le t\le8$ we have $d\le(1-r_{\mathrm C})e\le (1-r_{\mathrm C})\widehat U_p(v_*)/r_{\mathrm C}$. The formula for $\sigma$ gives lower bounds $0.46,0.50,0.52$, respectively. For $v_*\ge0.98t$ substitution yields $d<0.002$. Since $\rho_i\ge\sigma/s$, we have $1-u_i<0.002s/\sigma<1/5$, so $v_i<1$ and $\bar v\le5d/\sigma$. If $v_*<t$ then
$$
\frac{q \bar v}{1-p v_*}\le\frac{5(1-r_{\mathrm C})L_0}{\sigma r_{\mathrm C}(v_*+1/2)}<1.
$$
For $v_*=t$ both $d$ and $\bar v$ vanish.

Now take $t\ge9$. If $v_*\ge0.98t$ then $d\le b\widehat U_p(v_*)/x<0.016/t$. Thus $\rho_i\ge1/(2s)$ yields $v_i<1$ and $\bar v\le5d/\sigma$. For $v_*<t$ we obtain $q\bar v/(1-pv_*)\le5bL_0/(x\sigma(v_*+1/2))<1$ using $b<0.39$, $x>0.61$ and $v_*\ge0.98\cdot9$. Hence $q\bar v+p v_*<1$ unless $v_*=t$. If $25\le v_*<0.98t$ then $t\ge26$. Concavity of $1-\widehat U_p$ on the tail and the earlier linear lower bound give $1-u_i\ge v_i(1-\widehat U_p(v_*))/v_*$. Thus
$$
\frac{q \bar v}{1-p v_*}\le\frac{bL_0/x^2}{1+1/(2v_*)-L_0(1-p v_*)/(q v_*)}<1 .
$$
For $26\le t<40$ the denominator exceeds one and the numerator is below one. For $t\ge40$ use $b<0.373$ and $q\ge39/40$. Here $b$ decreases with $t$ by monotonicity of $(1+1/s)^s$.

\paragraph{A further endpoint bound for unbounded $t$.}
For $t\ge96$ we claim that $v_*\ge32$ or $e\le0.03$ implies $P_L\le0.65$. Put $l:=\lfloor s/30\rfloor$. Give weight $0.96$ to the first $l$ positions and $0.30$ to the rest. The resulting weighted average singleton defect is still at most $d$. By the same concavity argument it suffices to take $h,j,k'$ from $0,l,s$ in order. For $k'\le l$ use
$$
1-q^l\ge lp-\binom l2p^2>0.97\,l/s,\qquad b<0.371
$$
in $D(l,l,l)$, $D(0,l,l)$ and $D(0,0,l)$. When $k'=s$ and $j\le l$, the weighted defect is at most $0.96/30+0.322(1-\alpha)$ and $D\ge1-2.5b$. For $j=k'=s$ and $h\le l$ use $0.96/30+0.322(1-\theta)$ and $D\ge1-2b$. The case $h=s$ is immediate.

Both cases of the claim give $d<0.019$. For $i>l$ we have $1-q^i>0.032$, hence $v_i<4$. Put $v':=\max(v_*,32)$. Use $1-u_i\ge v_i(1-\widehat U_p(v'))/v'$ on the prefix and $1-u_i\ge0.19v_i$ elsewhere. Since $0.30\cdot0.19>0.96/32$, we obtain
$$
\bar v\le \frac{d v'}{0.96(1-\widehat U_p(v'))}.
$$
For $v_*\ge32$ substitute $d\le b\widehat U_p(v_*)/x$. The right side is at most $0.65(1-pv_*)$ since $q(1+1/(2v_*))-L_0(1/v_*-p)>0.98$. Use $P_L\le\bar v+pH_0$ and $H_0<0.65v_*$. For $v_*<32$ and $e\le0.03$, substituting $d\le0.03b$ gives $\bar v<0.40$. Also $v_*\ge32$ implies $e<0.12$, so the claim is needed only at $e_0=0$.

\subsubsection{Piecewise linear bounds for arbitrarily many positions}

Throughout this subsection $t\ge96$. Divide $[0,1/96]$ into ten equal parts and fix one containing $p$, with left endpoint $p_0$ rounded down if necessary. Put $\mu:=0.47p_0$ and define
$$
L_z(a,h):=h-(a-1+zh)\chi(h),\qquad
V_z(a,d'):=\max_{0\le h\le\min(1,d'-a)}L_z(a,h) .
$$
Allow $d'=+\infty$. Then $V_z(a,d')$ is nonincreasing in $a,z$ and nondecreasing in $d'$. We construct piecewise linear upper bounds on the discrete costs directly for all $s$.

Put $n_1:=3000$ and $y_i:=i/n_1$. Construct a function $A$ and then a function $C_i$ for each $i$, always interpolating linearly on this grid. They bound the costs when only the empty set has value one and when some singletons may also have value one, respectively. Start with $A(0):=1$ and put
$$
A(y_{l+1}):=A(y_l)+\frac{1-p_0}{n_1}V_\mu(A(y_l),+\infty).
$$
Round each new value up and check $A(1)\le1.59$. Set $C_i:=A$ on $[0,y_i]$. For $l\ge i$ put
$$
C_i(y_{l+1}):=C_i(y_l)+\frac{1-\mu}{n_1}
 V_\mu\big(C_i(y_l),A(y_{l+1})\big).
$$
Round up and cap at $A(y_{l+1})$. The cap is valid since $V_\mu(a,d')\le d'-a$ for $a\ge1$. Both functions are nondecreasing and $1\le C_i\le A$. On each open segment monotonicity of $V_\mu$ gives
$$
A'\ge(1-p_0)V_\mu(A,+\infty),\qquad
C_i'\ge(1-\mu)V_\mu(C_i,A).
$$
On the initial segments where $C_i=A$, the right side of the second inequality is zero. At a capped step the slope $n_1(A(y_{l+1})-C_i(y_l))$ also satisfies this bound.

\paragraph{Comparison at the actual step size.}
Take either function $Y$, put $a:=Y(y)$ and consider the step $\Delta':=1/s=p/q$ with $y+\Delta'\le1$. Choose $h$ attaining $V_p$ with initial value $a$ and second input $+\infty$ or $A(y)$, as appropriate. Set $v:=L_\mu(a,h)\ge0$. For the slope of $A$ on this step one may keep the same $h$. For $C_i$ at $y'\ge y$ reduce it to $\min\{h,A(y')-C_i(y')\}$, a reduction of at most $Y(y')-a$. Since $\partial_hL_\mu(c,h)\le1$ for $c\ge1$, in either case
$$
Y'(y')\ge\lambda\{v-R(Y(y')-a)\},\qquad
(\lambda,R):=\begin{cases}
(1-p_0,\chi(h)),&Y=A,\\
(1-\mu,1+\chi(h)),&Y=C_i.
\end{cases}
$$
On $0\le r\le\Delta'$ compare $w(r):=Y(y+r)-a$ with $B(r):=\lambda vr(1-\lambda Rr/2)$. We have $B'\le\lambda(v-RB)$. On any open interval where $w-B<0$ this gives $(w-B)'\ge0$ except at the breakpoints, contradicting the zero value at its left endpoint. Hence
$$
Y(y+\Delta')-a\ge\Delta'\lambda v(1-\Delta'\lambda R/2)\ge p L_p(a,h).
$$
For the last inequality write $R=\chi(h)+d$ with $d=0$ or $1$. Since $0\le v\le h$, $p-\mu\ge0.53p$ and $0.53q^2>1/2$,
$$
\frac{\lambda^2 p}{2q^2}v\chi(h)\le(p-\mu)h\chi(h),\qquad
\frac{\lambda^2 p}{2q^2}v d\le(\lambda/q-1)v.
$$
The second inequality for $d=1$ uses $\lambda-q=p-\mu$. Substitute $L_p(a,h)=v-(p-\mu)h\chi(h)$ to conclude.

By monotonicity of the actual update $T_-$, induction first on $A_l$ and then on $a_{h,j}$ gives, for every $i$ with $y_i\ge h/s$,
$$
A_l\le A(l/s),\qquad a_{h,j}\le C_i(j/s).
$$
Indeed $C_i(h/s)=A(h/s)$ and the slope comparison applies at every subsequent step.

\paragraph{Value two at the empty set.}
For $0\le a\le d'\le1.59$ and $0\le z\le1/95$, the maximum in $V_z(a,d')$ occurs at $h=\min(1,d'-a)$. It suffices to check $z\chi(h)+(a-1+zh)\chi'(h)\le1$. This is immediate when $a-1+zh\le0$. Otherwise $a>1-1/95$, $h<0.61$ and $a-1+zh\le0.59-(1-z)h$. Substitute $h(0.59-(1-z)h)\le0.59^2/(4(1-z))$ in the derivative bound. This also evaluates the maximum in the construction of $C_i$.

Let $\Delta_{\max}$ bound $p/q$ on the current subinterval. Construct a final piecewise linear function $K_0$ starting at $K_0(0):=0$ and using the following slope on $[y_i,y_{i+1}]$.
$$
\max_{\max(0,i-\lceil n_1\Delta_{\max}\rceil)\le l\le i}
(1-z_l)V_{z_l}(K_0(y_l),A(y_{l+1})),\qquad
z_l:=\frac{(i-l-1)_+}{n_1+(i-l-1)_+}.
$$
Round up at grid points and check $K_0(y_l)\le A(y_{l+1})$. We claim $a'_{0,j}\le K_0(j/s)$ by induction over the actual steps. If a step starts in segment $l$ and crosses segment $i$, then $l$ lies in the indicated range and $p\ge z_l$. Increase the two initial values to the value of $K_0$ at the start and $A(y_{l+1})$. If the first bound exceeds the second, use the second alone since the update cannot exceed its second input. Otherwise the displayed slope on every segment crossed is at least the average slope required for this step, because $K_0$ is nondecreasing and $V_z$ is nonincreasing in its first argument and in $z$. Integration proves the claim.

\subsubsection{Reducing the positions to bounded intervals}

Put $n_0:=150$, so $n_1=20n_0$. On $0\le h/s\le j/s\le1$ bound $\mathcal E_-(h,j)$ below on squares of side $1/n_1$. Monotonicity allows evaluating cost upper bounds at the upper right corner and rounding them up to multiples of $1/50000$ before evaluating $G_-$. Use $q^{s-j}=b^{1-j/s}$ for the prefix probability and include the possibility of value two at the empty set in the first column. Combine fine squares into squares of side $1/n_0$. At each coarse vertex take the minimum of all incident square bounds. Split each square along the diagonal from lower left to upper right. Affine interpolation on either triangle still gives a lower bound.

For the sum in \eqref{eq.prefix_extra} use a step function $L(u)$ of the length fraction $u$. On each coarse interval take the minimum vertex bound over all grid triangles that can have second coordinate in $[u-\Delta_{\max},u]$ for some $u$ in the interval, with arbitrary first coordinate. Then $\int_{j/s}^{k'/s}L(u)\,du$ bounds the sum including its factor $1/s$ from below, since on $[(l-1)/s,l/s]$ the integrand is at most the corresponding minimum. For $j=0$ use zero and lower to zero on adjacent triangles if needed. Check that the combined lower bound is at most both $1/16$ and $D(h,j,k')/4$.

For the position constraint use $\rho_i=1-b^{i/s}$. Divide $[0,1]$ into $n_0$ equal intervals. On each use the left endpoint lower bound on $\rho$ for a uniform upper bound on the weight. In the first interval use just $\widehat v_*$ to bound the cost. Take the weight of actual rank $i$ to be the average over $[(i-1)/s,i/s]$. Then $W$ is the restriction of a piecewise linear function on the coarse grid to the actual ranks, and the fee criterion remains valid.

We need only check triples on the coarse grid. Put $y_1:=h/s$, $y_2:=j/s$, $y_3:=k'/s$ and $g:=1/s$. The defect lower bound is the sum of three univariate functions,
$$
b y_1+b y_2(1-(y_2+g)/2)+1-b^{y_3}-b y_3(2-(y_3+g)/2).
$$
The first two functions lie above their chords. The second derivative of the last is at most $b(1-(\log b)^2)$. Subtract its positive part divided by $8n_0^2$ at the nonzero vertices and interpolate linearly for a lower bound by \eqref{eq.box_rule}. The first segment is concave, so the value at zero needs no reduction. Ordering the three fractions cuts the grid boxes into simplices with grid vertices, on which all comparisons are affine. To enclose $b$ and its powers use
$$
-\log b=1-\sum_{j=1}^{\infty}\frac{p^j}{j(j+1)}
$$
with fourteen terms and tail bound $2p^{15}$, followed by the alternating series for the negative exponential through degree eighteen. The remainder is less than $2^{-39}$.

\subsubsection{Checking the fee bounds for all numbers of positions}

In supplementary Table E.3 the first column gives $100e_0$, with row labels
$$
e_0\in\{0,0.12,0.20,0.28,0.36,0.44,0.52,0.60,0.68,0.76\}.
$$

Divide the entries by $10^6$. The column labels $1000\beta$ for $6\le t\le95$ and $t\ge96$, respectively, are
$$
\begin{aligned}
&0,8,16,24,32,38,44,48,52,68,\\
&0,8,16,20,24,32,34,36,38,40,42,44,46,52,68 .
\end{aligned}
$$
Each heading gives the number or range of colours and paired tables share their row labels. For each row take the lower convex hull of the points with these abscissae and the given fees. Its piecewise linear function is $\mathcal D_p(e_0,\beta)$. The original expression is affine in $\beta$, so one needs to check only the vertices. Use one table for each $6\le t\le19$ and one for each of the four intervals for $t\ge20$. For $t=6,7,8$ the entries are nonnegative and checked at the clique endpoint. At the star endpoint use zero directly.

At each column use the bound of the left row for $e$ between successive row labels, continuing the last interval to one. Entries in each column are nonincreasing down the rows, so this covers all $e\ge e_0$. Merge consecutive intervals with equal bounds if desired. First bound $d,\widehat v_*$ above throughout the interval and then each $\widehat v_i$. For $t\ge96$ restrict $p$ to each tenth of $[0,1/96]$ in turn and use the preceding interpolation.

For $6\le t\le95$ bound $A_i,a_{h,j},a'_{0,j}$ directly. Monotonicity permits using upper bounds on both previous inputs. For $L_-$ it suffices to bound the maximum at an endpoint or near a change of sign of the derivative. The derivative is positive when $a-1+ph\le0$ and decreases thereafter. Isolate the maximum by bisection and use interval evaluation or a tangent on the concave part. Use the resulting lower bounds on $\mathcal E_-(h,j)$, reducing them to at most $\theta D(h,j,j)$ if necessary. Check on every triple that the combined bound is at most $1/16$ and $D(h,j,k')/4$.

\paragraph{Two maximisations at a fixed middle rank.}
Write $D(h,j,k')=D_1(h)+D_2(j)+D_3(k')$ using the preceding decomposition. Let $s_{hj}$ be the prefix lower bound and $s'_{jk'}$ the lower bound for the sum, with $s_{00}=s'_{0k'}=0$. Given the weights and $z\ge0$, for initial value one take the maximum of zero and
$$
\begin{aligned}
\max_j\bigg\{&(\alpha-\theta)W(j)-zD_2(j)\\
 &+\max_{h\le j}\{\theta W(h)-zD_1(h)-s_{hj}\}\\
 &+\max_{k'\ge\max(1,j)}
 \{(1-\alpha)W(k')-zD_3(k')-s'_{jk'}-B_{jk'}(z)\}\bigg\}.
\end{aligned}
$$
Here $B_{jk'}(z):=\min(C_{j,k'},zA_{j,k'})$ when using the improvement in \eqref{eq.extra_dual}, and zero otherwise. Call the resulting maximum $P_{\mathrm{req}}(z)$. Taking $r\ge P_{\mathrm{req}}(z)$, $\zeta:=z+r$ and $z_0:=r$ gives all comparisons for initial value one. Initial value zero also requires $r\ge W(s)-z$.

For initial value two take $h=0$. For each $j,k'$ write $Y:=T(0,j,k')-s_{0j}-s'_{jk'}$. In the two constraints from \eqref{eq.extra_dual} put $d_*:=D(0,j,k')$ or $d_*:=D(0,j,k')+(1-\alpha)b$ when using the extra initial defect. To ensure $Y\le y d_*+B_{jk'}(y)$ it suffices to have
$$
y\ge\max\left\{0,\frac{Y-C_{j,k'}}{d_*},\frac{Y}{d_*+A_{j,k'}}\right\}.
$$
Without the improvement set $C_{j,k'}=A_{j,k'}:=0$. For $k'\ge1$ the denominators are positive. Use $y:=z+r(1-b)/(1-2b)$ without the extra initial defect and $y:=z+r$ with it, corresponding to the two bounds above. Maximising the required lower bounds over pairs gives another lower bound on $r$. When $k'=0$ we have $T=0$ and no constraint.

For fixed $z$ use the maximum of the lower bounds for $r$ in \eqref{eq.fee_test} or \eqref{eq.split_fee}. With the improved defect estimate one can use $\zeta(be-\rho(e))$ in place of $\zeta be$. For a simultaneous test at both endpoints bound $\rho(e)$ below by $\min\{\gamma_{\mathrm C}e,(x-r_{\mathrm S})(1-e)\}$, optionally reducing the second coefficient to $\min(\delta_0,x-r_{\mathrm S})$. For $t\ge96$ use zero. Any feasible multipliers give a valid upper bound.

\paragraph{Choosing the weights.}
For the ordinary comparison take $\nu$ from the following list divided by $200$.
$$
0,1,2,3,5,7,9,12,16,20,24,30,36,45,55.
$$
Compute $w_i$ from the formula preceding \eqref{eq.fee_test}. It suffices to consider $\widehat v_i$ and the knots up to $\widehat v_i$. On the final piece $1-\widehat U_p$ is concave, so its affine minorant need only be checked at the endpoints. The right endpoint of the first affine piece also handles the limit at zero.

If the ordinary bound does not suffice, use \eqref{eq.split_fee} for the following seven values of $t$. The threshold $v_0$ may first be rounded up to the dyadic grid.
$$
\begin{array}{c|rrrrrrr}
t&6&7&8&9&11&13&15\\ \hline
v_0&1.30&1.35&1.25&1.45&1.15&1.15&1.15
\end{array}
$$
For positions after the prefix, cap the interval at $v_0$, using the ordinary rule with the additional options
$$
200\nu\in\{0,2,4,8,10,13,17,21,26,32,40,52\}.
$$
On the prefix start with the secant ratio on $[v_0,\widehat v_i]$,
$$
w:=\frac{\widehat v_i-v_0}{\widehat U_p(v_0)-\widehat U_p(\widehat v_i)}.
$$
Round this up and cap at $60$. If the interval length is at most $10^{-4}$ or the denominator lower bound is nonpositive, use $w:=3$. Try $w$, $1.2w$, $1.5w$ and
$$
\lambda w+(1-\lambda)\min(w,2.5),\qquad
100\lambda\in\{0,15,30,45,60,80\}.
$$
For each proposed slope $w$ use weight $\beta\xi w$ and intercept $\beta\xi$ times the maximum of $c-w(1-\widehat U_p(c))$ over the endpoints and all internal knots. One successful choice suffices. Rounding the common factor $\beta\xi$ upwards is valid since $c\ge0$.

For the two bounds on $q\bar v+pv_*$ following \eqref{eq.min_reserve} use $\bar v\le v_*$ when $v_*\le1.57$. Bisect $[1.57,h_0]$ and $[h_0,\min(25,0.98t)]$ separately. Take $\beta=1$, omit all extra terms and improvements involving $\rho$, and replace the univariate bound for $v_*$ by its interval upper endpoint. Use $m\le1$, $d\le b\widehat U_p(v_*)/x$ and only the affine expression $q\bar v+pv_*$ itself. Compare strictly with $1.57$ and one on the respective intervals. For $t=6,7,8$ use $d\le(1-r_{\mathrm C})\widehat U_p(v_*)/r_{\mathrm C}$ and allow thresholds $1.25,1.30,1.25$, respectively. At initial value two use only $d_Y\ge D(0,j,k')$, omitting $(1-\alpha)b$. In the unbounded range the second interval stops at $25$. The endpoint arguments above cover the rest.

\paragraph{Choosing multipliers for a given bound.}
Without splitting off a prefix, subtract all terms independent of $z,r$ from the target to leave $b_{\mathrm{rem}}$. Let $d_{\max},m_{\max}$ be upper bounds for $be,1-e$ on the interval. It suffices to find $z,r\ge0$ satisfying
$$
\begin{aligned}
d_{\max} z+(d_{\max}+m_{\max})r&\le b_{\mathrm{rem}},& r&\ge P_{\mathrm{req}}(z),\\
z+r&\ge W(s),& z+r(1-b)/(1-2b)&\ge y_{\min},
\end{aligned}
$$
where $y_{\min}$ is the maximum of the lower bounds for $y$ at initial value two. Given $z$, one may try the largest grid value of $r$ permitted by the budget. Alternatively solve this linear feasibility problem exactly. Expand $r\ge P_{\mathrm{req}}(z)$ over all triples, using both affine constraints for each $-\min(C,zA)$. Comparing each lower bound for $r$ with the budget upper bound gives linear constraints on $z$ to intersect. When $d_{\max}+m_{\max}=0$ check the constant term alone. One can use a maximising triple to adjust $z$ and bisect in $e$ if needed. Accept multipliers only after checking every position. Take the upper endpoint of the interval for the column label divided by $1000$ and decrease the target by $128\cdot2^{-43}$. This covers a loss of at most $2^{-43}$ from rounding $\beta$ up since $P_L\ge0$.

\paragraph{Verifying the piecewise linear bounds.}
For each bias interval first compute lower bounds for $D_1,D_2,D_3$ and all prefixes. Form each lower hull by adding points in increasing abscissa order. Whenever the last two slopes fail to increase strictly, delete their middle point and repeat until they do. Affineness in $\beta$ makes the deleted points redundant. For each retained vertex use the following procedure.
\begin{enumerate}
\item Start with the closed interval in $e$ between the current threshold and the next. Bound $\widehat v_*,\widehat v_i$ outwards using the endpoints. Enumerate all possible prefix lengths when required.
\item Try the two affine upper bounds in turn. For each proposed choice of slopes compute the weights and form $W(j)$ by cumulative sums. With $z$ fixed, fix $j$ in turn and maximise separately over $h$ and $k'$ to get $P_{\mathrm{req}}(z)$. Add the lower bounds on $r$ for initial values zero and two.
\item Substitute the multipliers into the fee bound and compare with the tabulated target after rounding up. Each prefix length needs just one feasible pair. If any length fails, bisect the interval in $e$ and choose multipliers anew on each half. Accept only once both halves and all possible lengths pass.
\end{enumerate}
This reduces the enumeration of ordered triples to two calculations over pairs of ranks. The multipliers may vary discontinuously between boxes since each substitution suffices on its entire box.

\subsection{The five levels of the allocation on the centres}\label{sec.verify_positive}

For the smaller parameters the following table gives the probability caps, scaled by $10^6$. Check each row by the finite formulas in Lemma~\ref{lem.allocation_five}.
$$
\begin{array}{c|rrrr}
t&10^6r_2^*&10^6r_3^*&10^6r_4^*&10^6r_5^*\\ \hline
5&207452&39002&702&0\\
6&231662&46002&2002&102\\
7&223512&52002&7002&402\\
8&226052&54002&10002&702\\
9&203002&55802&16002&3002\\
10&209902&57702&16602&3102\\
11&215502&59202&17002&3202\\
12&220102&60502&17402&3302\\
13&223902&61502&17702&3302\\
14&227102&62402&17902&3402\\
15&229902&63202&18202&3402\\
16&232402&63902&18402&3402\\
17&234602&64502&18502&3502\\
18&236502&65002&18702&3502\\
19&238202&65502&18802&3502
\end{array}
$$

\paragraph{Thresholds and the two ranges.}
Since $a\ge1-0.57\omega$, it suffices to check $0.935\le a\le a_{\max}$. End each interval at $a_{\max}$ if it would extend further. For five colours the fee vanishes. Take $M_2:=0$ and omit the fee threshold and derivative tests. Otherwise choose the fee row by the left endpoints
$$
0.935,\ 1.245,\ 1.39,\ 1.57,\ 1.77,\ 2.03,\ 2.42,\ 2.96,\ 3.96,\ 5.94,
$$
corresponding in order to the ten row labels $e_0$. For nonzero labels use \eqref{eq.box_rule} to verify $U(a,\max(0,y_1-0.57\omega/q))\le(1-e_0)\theta$. Split the range of $a$ at $1.2,1.6,2.7$ and use $M_2:=0.126,0.107,0.14,0.20$, respectively, except that for $t=6,7,8$ the second bound is also $0.126$. The vertex test also gives
$$
-\partial_v U(a,v)\le M_2\qquad
(0\le v\le\min(a,y_1),\ v\ge y_1-0.57\omega/q).
$$

For $a<1$ use only the first range with $c_{\mathrm{lo}}=c_{\mathrm{hi}}:=a$. Otherwise split the range of $c_{\max}$ as follows. Put $d_0:=0.125$ for five colours and $d_0:=0.028$ otherwise, except that $d_0:=0.025$ for $t\ge96$ and $1.77\le a<1.90$. Set
$$
d_1:=\begin{cases}
(a-1)/4+d_0,&1\le a<2.168,\\
0.31,&2.168\le a\le8,\ t=13,\\
0.32,&2.168\le a\le8,\ t\ne13 .
\end{cases}
$$
In the first range $c_{\max}\le y_1+d_1$ put $c_{\mathrm{lo}}:=y_1$ and $c_{\mathrm{hi}}:=\min(a,y_1+d_1)$. In the second range $c_{\max}\ge y_1+d_1$ put $c_{\mathrm{lo}}:=y_1+d_1$, $c_{\mathrm{hi}}:=a$ and replace $M_2$ by zero. For $a\ge4.6$ cap $c_{\mathrm{hi}}$ at two in both ranges, since the analytic comparison covers larger $c_{\max}$.

\paragraph{Allocation coefficients.}
In supplementary Table E.4 divide the allocation entries by $10^7$. The first five columns and the last five columns correspond to the two ranges, each ordered by $j=1,\ldots,5$. The twenty entries in each column define a cubic spline with knots
$$
\begin{aligned}
&0.935,\ 0.975,\ 1,\ 1.05,\ 1.13,\ 1.23,\ 1.36,\ 1.50,\ 1.65,\\
&1.83,\ 2,\ 2.3,\ 2.7,\ 3.2,\ 4,\ 5,\ 6.4,\ 8.
\end{aligned}
$$
Evaluate these splines for $\tau_j$ at the vertices used in the $a$ direction. At each table endpoint compute $\lambda:=\sum_j j\tau_j/q$. Within a box interpolate $\lambda,\tau_2,\ldots,\tau_5$ bilinearly, first in $u$ then in $a$, and put $\tau_1:=q\lambda-\sum_{j=2}^5 j\tau_j$. Thus it suffices to check at the four vertices that
$$
0<\lambda\le1.441,\qquad 0\le\tau_j\le r_j^*\lambda\quad(2\le j\le5),
$$
to ensure feasibility throughout the box. Indeed $\sum_{j\ge2}jr_j^*\le q$ also gives $\tau_1\ge0$. For $t\ge9$ we obtain $0\le\beta_-\le\beta_+\le0.39\cdot0.104(1.441+0.20\cdot9/8)<0.068$. For five to eight colours use $0.41\cdot0.086(1.441+0.20\cdot5/4)<0.068$. Either valid choice suffices on a common boundary. Lemma~\ref{lem.allocation_five} allows the coefficients to be chosen independently for each row.

\paragraph{The quantity to bound.}
Divide \eqref{eq.head_test} by $b$. Put $w_j:=\pi_j/b$, so $w_1=1$ and $w_j=w_{j-1}(1-jp)/(qj)$ for $2\le j\le5$. The fee is the maximum of the affine functions $A+B\beta$ extending its segments. Taking the larger value at $\beta_-,\beta_+$, the normalised fee is the maximum of the expressions
$$
\frac A b + B\omega\left(\lambda+\mathbf1_{\{B>0\}} M_2/q\right).
$$
The normalised linear term is
$$
\sum_{j=1}^5\tau_j(c_j-y_j)
=\lambda\big(q(c_1-a)+a-1\big)
  +\sum_{j=2}^5\tau_j\big(c_j-jc_1+(j-1)a\big).
$$
By monotonicity the first term $U(a,\max(c_1,c_{\mathrm{lo}}))$ is the minimum of $U(a,c_1)$ and $U(a,c_{\mathrm{lo}})$. We interpolate and bound the errors separately for these choices before taking the minimum.

\paragraph{Backward induction along a chain.}
Fix a vertex in $(a,u)$. Use spacings $1/L,2/L,4/L$ on $[0,2],[2,4],[4,8]$, respectively, with $L:=128$ for $t\ge96$ and $L:=120$ otherwise. This gives common grid points $0=x_0<\cdots<x_{4L}=8$.

For each grid interval $I$ of length $h$ define two errors as follows. At a node $x_i$ take $e_i,f_i$ to be the respective maxima of these errors over the incident intervals.
$$
\begin{aligned}
e(I)&:=\tfrac18 h^2\max\left\{0,
 \sup_{x\in I,\ 0\le y\le\max I}(-U_{11}(x,y)),
 \sup_{x\in I}\left(-\frac{d^2}{dx^2}U(x,x)\right)\right\},\\
f(I)&:=\tfrac18 h^2\max\left\{0,\sup_{y\in I,\ y\le x\le8}(-U_{22}(x,y))\right\}.
\end{aligned}
$$
In the second bound include adjacent rectangles across the diagonal that can enter interpolation. Set $U^+_{ij}:=U(x_i,x_j)+e_i+f_j$. Interpolating these values bounds $U$ from above. For variables in distinct intervals this is \eqref{eq.box_rule} applied to $-U$. In a common interval $[d,d+h]$ with $d\le y\le x\le d+h$, first interpolate in $y$ between $U(x,d)$ and $U(x,x)$ and then interpolate these values in $x$. This gives the affine interpolant from $(d,d),(d+h,d),(d+h,d+h)$ with error bounded by the two terms above. Retain the corresponding error also at $y=0$.

Put $c_6:=0$. For $c_j=x_i$ bound the sum from level $j$ to five by the recurrence
$$
\begin{aligned}
H_5(i)&:=w_5(U^+_{i0}-1)+\tau_5(x_i-y_5),\\
H_j(i)&:=\tau_j(x_i-y_j)+\max_{0\le k\le i}\{w_j(U^+_{ik}-1)+H_{j+1}(k)\}
\qquad(1\le j<5).
\end{aligned}
$$
For continuous variables round each $c_j$ randomly to an endpoint with the affine interpolation probabilities. Use independent uniform variables on different intervals and a common uniform variable within each interval, choosing the right endpoint with increasing probability. This preserves order and gives exactly the rectangular or triangular interpolation weights for each adjacent pair. Thus linear interpolation of $H_1(i)$ in $c_1$ bounds the sum along the chain. At the nodes add either $U(a,c_{\mathrm{lo}})$ or $U(a,x_i)+f_i$ for the first term and in each case add the maximum fee at that vertex.

\paragraph{Interpolation over the parameters.}
Start the partition of $a$ with the union of the thresholds and the knots of both spline families. Divide $u$ initially into six equal parts on bias interval zero and four parts on the other three intervals. Omit this dimension for fixed $t\le19$. Apply the vertex bound in $(a,u)$ for each fixed ordered real chain before substituting the results of the backward induction at the vertices. This avoids differentiating a maximum.

Specifically, for $z:=a$ or $u$ and each choice for the first term $l:=c_{\mathrm{lo}}$ or $c_1$, bound the negative part of the second derivative in $z$ of the following expression and multiply by one eighth of the squared side length in this direction.
$$
\begin{aligned}
 &U(a,l)+\sum_{j=1}^5w_j(U(c_j,c_{j+1})-1)
 +\lambda\big(q(c_1-a)+a-1\big)\\
 &\quad +\sum_{j=2}^5\tau_j\big(c_j-jc_1+(j-1)a\big)
 +\frac A b+B\omega\left(\lambda+\mathbf1_{\{B>0\}}M_2/q\right).
\end{aligned}
$$
Take negative parts separately for the first term and the terms involving $w_j$. The second derivatives of the linear term are $2p\partial_a\lambda+2\sum_{j=2}^5(j-1)\partial_a\tau_j$ in $a$ and $2(\partial_u\lambda)(\partial_u q)(c_1-a)$ in $u$. Take the largest error among the affine functions defining the fee. For $1/b=\exp(D_p)$ the second derivative in $p$ has absolute value at most three since $|D_p'|\le1/(2q)$, $|D_p''|\le1/(3q^2)$ and $1/b<3$. If $c_1$ or the threshold slightly exceeds $a$ at a vertex, continue the formula on the adjacent spline rectangle. Since the intervals of $a$ split at the knots, vertex interpolation requires at most the next grid point after the right endpoint of the interval in $a$.

Interpolate each set of nodal upper bounds bilinearly from the four vertices, add the errors above and finally interpolate linearly in $c_1$. One may also restrict to a smaller parameter box and maximise at its four vertices for each node. On each subinterval of $0\le c_1\le c_{\mathrm{hi}}$ the smaller of two affine upper bounds must be strictly negative. It suffices to check the endpoints and the intersection if present. Use an upper bound on $c_{\mathrm{hi}}$ over the box and truncate the last interval there if necessary. Subdivide the parameter box whenever the sign is inconclusive. The same checks pass after adding $2^{-32}$ at every node of both affine bounds. Thus the left side of \eqref{eq.head_test} divided by $b$ is strictly less than $-2^{-32}$.

\endgroup

\clearpage
\phantomsection
\addcontentsline{toc}{section}{References}
\bibliographystyle{alpha}
\bibliography{ref}

\end{document}